\documentclass[12pt,a4paper]{article}
\usepackage{amsmath,amssymb,amsthm,mathtools}
\usepackage[T1]{fontenc}
\usepackage{lmodern}
\usepackage{microtype}
\usepackage{tikz}
\usetikzlibrary{arrows.meta,positioning,decorations.pathreplacing,calc,patterns,shapes.geometric}
\usepackage[shortlabels]{enumitem}
\usepackage{array,booktabs,placeins,needspace}
\usepackage[numbers,square,sort&compress]{natbib}
\usepackage{xcolor}
\usepackage[a4paper,left=19.5mm,right=19.5mm,top=17.5mm,bottom=17.5mm,headheight=14.5pt]{geometry}
\usepackage{fancyhdr}
\usepackage[bottom]{footmisc}
\usepackage{hyperref}
\newcommand{\bibdoi}[1]{\url{https://doi.org/#1}}
\usepackage{bookmark}
\usepackage{aliascnt}
\usepackage[capitalise,nameinlink,noabbrev]{cleveref}
\numberwithin{equation}{section}
\theoremstyle{plain}
\newtheorem{theorem}{Theorem}[section]
\newaliascnt{lemma}{theorem}
\newtheorem{lemma}[lemma]{Lemma}
\aliascntresetthe{lemma}
\newaliascnt{proposition}{theorem}
\newtheorem{proposition}[proposition]{Proposition}
\aliascntresetthe{proposition}
\newaliascnt{corollary}{theorem}
\newtheorem{corollary}[corollary]{Corollary}
\aliascntresetthe{corollary}
\newtheorem*{tracelemma}{Lemma}
\newtheorem*{energyproposition}{Proposition}

\theoremstyle{definition}
\newaliascnt{definition}{theorem}

\aliascntresetthe{definition}

\theoremstyle{remark}
\newaliascnt{remark}{theorem}

\aliascntresetthe{remark}

\numberwithin{figure}{section}
\crefname{definition}{Definition}{Definitions}
\crefname{remark}{Remark}{Remarks}
\newcommand{\keywords}[1]{\par\noindent\textbf{Keywords.} #1}
\allowdisplaybreaks[2]

\definecolor{ReferenceBlue}{HTML}{1752A2}
\definecolor{curvegreen}{HTML}{246149}
\definecolor{curverust}{HTML}{A14E23}
\definecolor{curveplum}{HTML}{704883}
\definecolor{PaperMuted}{HTML}{515B55}
\definecolor{PaperRule}{HTML}{C5D1CA}
\colorlet{continuum}{curvegreen!11}
\tikzset{
  diagram/.style={font=\small,>=Stealth,line cap=round,line join=round},
  axis/.style={->,draw=PaperMuted},
  guide/.style={draw=PaperRule!60!PaperMuted,densely dotted},
  primary/.style={draw=curvegreen,line width=1pt},
  secondary/.style={draw=curverust,line width=1pt,dashed},
  tertiary/.style={draw=curveplum,line width=1pt,dash dot}
}
\newcommand{\R}{\mathbb R}
\newcommand{\e}{\mathrm e}
\newcommand{\ii}{\mathrm i}
\newcommand{\dd}{\,\mathrm d}

\title{\textbf{Acoustic Thresholds and Benjamin--Feir Instability of Compressible Stokes Waves in Deep Water}}
\author{Zhibo Hou\textsuperscript{1},\quad Liang Li\textsuperscript{2},\quad and Quan Wang\textsuperscript{3,*}\\[4pt]
  \small \textsuperscript{1}School of Science, Xihua University, Chengdu 610039, China\\
  \small \textsuperscript{2}School of Mathematics, Guangxi University, Nanning 530004, China\\
  \small \textsuperscript{3}College of Mathematics, Sichuan University, Chengdu 610065, China}
\date{}
\hypersetup{
  colorlinks=true,
  linkcolor=ReferenceBlue,
  citecolor=ReferenceBlue,
  urlcolor=ReferenceBlue,
  filecolor=ReferenceBlue,
  pdfauthor={Zhibo Hou, Liang Li, Quan Wang},
  pdftitle={Acoustic thresholds and Benjamin--Feir instability of compressible Stokes waves in deep water},
  pdfsubject={Spectral analysis of the free-surface barotropic Euler equations},
  bookmarksdepth=2,
  pdfkeywords={Benjamin--Feir instability, barotropic Euler equations, Stokes waves, acoustic threshold, physical vorticity}
}

\makeatletter
\renewcommand{\section}{\@startsection{section}{1}{\z@}%
   {-2.5ex \@plus -.7ex \@minus -.2ex}{1.05ex \@plus .2ex}%
   {\normalfont\Large\bfseries}}
\renewcommand{\subsection}{\@startsection{subsection}{2}{\z@}%
   {-2.05ex \@plus -.6ex \@minus -.2ex}{.75ex \@plus .2ex}%
   {\normalfont\large\bfseries}}
\renewcommand{\subsubsection}{\@startsection{subsubsection}{3}{\z@}%
   {-1.75ex \@plus -.45ex \@minus -.2ex}{.55ex \@plus .15ex}%
   {\normalfont\normalsize\bfseries}}
\makeatother
\AtBeginDocument{%
  \setlength{\abovedisplayskip}{8pt plus 2pt minus 4pt}%
  \setlength{\belowdisplayskip}{8pt plus 2pt minus 4pt}%
  \setlength{\abovedisplayshortskip}{3pt plus 2pt minus 1pt}%
  \setlength{\belowdisplayshortskip}{3pt plus 2pt minus 1pt}%
  \setlength{\jot}{3pt}%
}

\begin{document}
\maketitle
\begingroup
\renewcommand{\thefootnote}{}
\setlength{\footnotemargin}{0pt}
\footnotetext[0]{%
  \textsuperscript{1}\,\href{mailto:houzhibo@mail.xhu.edu.cn}{\nolinkurl{houzhibo@mail.xhu.edu.cn}}\\
  \textsuperscript{2}\,\href{mailto:liliang18781904610@163.com}{\nolinkurl{liliang18781904610@163.com}}\\
  *Corresponding author: \href{mailto:xihujunzi@scu.edu.cn}{\nolinkurl{xihujunzi@scu.edu.cn}}%
}
\endgroup
\vspace{-2.5em}

\begin{abstract}
We prove that the acoustic cutoff transition for small irrotational
Stokes waves in a barotropic fluid of infinite depth persists under
short-range changes of the pressure law. In a class of analytic
monotone profiles with
$\beta(H)=b_\infty+\theta[(1+H)^{-1}+O((1+H)^{-1-\mu})]$, $\mu>0$,
set $D=b_\infty/4-q^2/b_\infty$, where $q$ is the Floquet exponent. Let $D_*$ be the exact cutoff of
the positive intrinsic-frequency surface mode and $E_+$ and
$E_{\rm e}$ the squared intrinsic frequencies of the mode and the
acoustic edge. As the steepness $A$, $q$ and $\theta$ tend to zero
with $0<\theta\le c q^{3/2}$, write $a_*=\theta D_*$ and
$\delta=D_*-D>0$. If $\delta=o(a_*)$, then
$b_\infty(E_{\rm e}-E_+)\sim3a_*\delta$ uniformly. If
$\delta/a_*\to L>0$, then $b_\infty(E_{\rm e}-E_+)/a_*^2\to v_L$,
where
\[
 L=\sqrt{v_L}-\log(2\sqrt{v_L})
       -\psi\!\left(1+\frac{1}{2\sqrt{v_L}}\right)
\]
and $\psi$ is the digamma function. Since $v_L>3L$, the linear law
fails at detunings comparable to $a_*$, even though
$\delta/D_*\to0$. The cutoff supports a finite-energy eigenfunction.
The short-range profile enters the location of the cutoff through a
density normalization and a surface coefficient. On the attractive side, for $0<-D=o(D_*)$, the squared-frequency
distances of the surface mode and the accumulating acoustic levels
have separate scales $D_*^2/b_\infty$ and $(\theta|D|)^2/b_\infty$,
with uniform errors at each fixed acoustic index. We also obtain
the Benjamin--Feir figure eight, the split isothermal cutoffs and
their localized pressure response, and acoustic counts with bounded
remainders for long-range and polytropic laws.
\end{abstract}

\keywords{Benjamin--Feir instability; compressible Euler equations; Stokes waves;
Bloch spectrum; acoustic thresholds; constant physical vorticity.}
\par\smallskip
\noindent\textbf{MSC 2020.} 35Q31, 35R35, 76B15.

\begingroup
\small
\setcounter{tocdepth}{2}
\hypersetup{linkcolor=black}
\tableofcontents
\endgroup
\medskip

\section{Introduction}\label{chap:intro}

\subsection{The spectral problem}\label{sec:intro-problem}
We consider the stability of small periodic gravity waves on a
compressible fluid of infinite depth. For incompressible water,
Benjamin and Feir \citep{BenjaminFeir} showed that long sidebands can
destabilize a Stokes wave \citep{Stokes}. Closely related conclusions
were obtained from modulation theory and the envelope equation
\citep{Benjamin,Lighthill,Whitham,Zakharov}; see also the historical
account in \citep{ZakharovOstrovsky}. Bridges and Mielke
\citep{BridgesMielke} proved instability for the finite-depth Euler
equations. Nguyen and Strauss \citep{NguyenStrauss} proved it in deep
water. Berti, Maspero, and Ventura \citep{BMV} determined all four
eigenvalues near the origin in deep water. The unstable pair traces a
figure eight, and the other pair stays on the imaginary axis.

In the barotropic Euler equations, the wave tends to a hydrostatic
state at depth. The temporal spectral parameter then enters both
the boundary condition and the bulk equation. The gravity
dispersion relation alone leaves open whether a surface profile
has finite energy. In the isothermal problem we show that the two
surface eigenvalues reach the acoustic essential spectrum at
different compressibilities. For a polytrope the vertical problem instead
gives a growing cluster of discrete acoustic modes at small
horizontal wave number. We determine the Benjamin--Feir pair and
the acoustic spectrum on their respective low-frequency scales.

The spectral analysis concerns the invariant irrotational class.
We derive the Euler pencil and specify its period-cell spectral
space in \Cref{chap:model,sec:low-complete}. Spatially constant
physical vorticity leads to the separate classification in
\Cref{chap:rotation}.

\subsubsection{Scaling and constitutive assumptions}\label{sec:units}
Let $g$ be gravity, $k>0$ the carrier wave number and $\rho_a$ the surface density. Write $s(H)$ for the physical sound speed at dimensionless enthalpy $H$ and $a$ for the dimensional first cosine coefficient of the surface. Set
\[
 \begin{aligned}
 &c_0=\sqrt{g/k},\qquad X=k(x-ct),\quad Y=ky,\quad T=kc_0t,
 \qquad A=ka,\quad C=c/c_0,\\
 &\beta(H)=\frac{c_0^2}{s(H)^2},\qquad
 \mathcal R(H)=\exp\left(\int_0^H\beta(s)\dd s\right),
 \qquad R(Y)=\mathcal R(-Y),\\
 &0<b=\beta(0)<1,\qquad
 0<\beta(H)\le b,\quad \beta'(H)\le0\quad(H\ge0).
\end{aligned}
\]
Assume that $\beta$ is holomorphic in an $e_0$-neighborhood of $[0,\infty)$ and
\begin{equation}\label{eq:eos-class}
 \sup_{H\ge0,\ |s|<e_0}\left|\frac{\beta(H+s)}{\beta(H)}\right|<\infty .
\end{equation}
\[
 \beta(H)=
 \begin{cases}
 b,&\text{isothermal},\\
 b/(1+bH/m),\quad m=1/(\gamma-1)>0,&\text{polytropic}.
 \end{cases}.
\]
Define
\begin{equation}\label{eq:moment}
 d=\frac{\int_{-\infty}^{0}R(Y)\e^{4Y}\dd Y}
         {\int_{-\infty}^{0}R(Y)\e^{2Y}\dd Y},\qquad
 a_*=|A|,\qquad \kappa=q/a_* .
\end{equation}

A Bloch mode is the real part of \(\e^{\lambda T+\ii qX}\) times
a \(2\pi\)-periodic profile in \(X\), where \(q\) is the Floquet
exponent and \(\lambda\) is the temporal exponent. Instability
corresponds to \(\Re\lambda>0\).

\subsection{Main results}\label{sec:intro-results}
A finite limiting sound speed and a decaying correction to it can
produce both an acoustic continuum and infinitely many discrete
modes below its edges. To resolve this transition we use
$\beta(H)=b_\infty+\theta/(1+H)$, with $b_\infty>0$ and $\theta\ge0$.
The isothermal endpoint is $\theta=0$. The other endpoint
$b_\infty=0$, $\theta>0$, belongs to the polytropic family.

\begin{theorem}\label{th:intro-long-range}
For small $|A|$, $q>0$, $0\le\theta\le\theta_0$ and
$q\le b_\infty\le3q$, put
\[
 E_{\rm e}=q^2/b_\infty+b_\infty/4 .
\]
For a fixed sufficiently large $H_0$, let $\mathcal N_\sigma(E)$
count acoustic eigenvalues at $\lambda=\ii(Cq+\sigma s)$,
$H_0q<s<\sqrt E$, with $E<E_{\rm e}$ and $\sigma=\pm1$.
These eigenvalues are semisimple, and the count on either side is
\[
 \mathcal N_\sigma(E)=
 \frac{\theta(q^2/b_\infty-b_\infty/4)_+}
      {2\sqrt{b_\infty(E_{\rm e}-E)}}+O(1).
\]
The remainder is uniform in the indicated parameter range. If
$b_\infty\ge2q$, there is at most one eigenvalue on each side.
At $b_\infty=2q$ and fixed $q$, for sufficiently small $\theta$ and
small nonzero $A$, exactly one eigenvalue lies in the positive gap
and none lies in the negative gap. The positive one satisfies
$q-E_+(A)\sim L(q,\theta)|A|^{4/(1-\theta)}$ with $L(q,\theta)>0$.
\end{theorem}

The coefficient $L(q,\theta)$ and the domains of uniformity are
given in \Cref{th:long-count,th:long-critical}. The two signs of the surface
coefficient persist for $0\le\theta\le c q^{3/2}$ with $c$ independent
of small $q$, by \Cref{prop:long-uniform-sign}. At the spectral edge,
conjugation of the horizontal mean by $R^{1/2}$ gives the tail
\[
 \frac{\theta(b_\infty/4-q^2/b_\infty)}{1+x}
 +\frac{\theta(\theta-2)}{4(1+x)^2}.
\]
The change of sign of the first coefficient governs accumulation.
At $b_\infty=2q$ only the inverse-square term remains, and it
determines the exponent in the surface binding law. For small fixed
$q$ and $\theta>0$, the transition takes place on the scales
\[
 \begin{aligned}
 &b_\infty/4-q^2/b_\infty=O(|A|^{2/(1-\theta)}),\\
 &E_{\rm e}-E=O(|A|^{4/(1-\theta)}).
 \end{aligned}
\]
\Cref{th:long-match} identifies the limiting weighted half-line
operator. Its boundary coefficient depends on the sign of the
intrinsic frequency, and \Cref{th:long-error} gives an $O(A^2)$
scaled error for each fixed level at fixed scaled detuning.
On the attractive side with $0<-D=o(\ell_A)$,
\Cref{th:long-inner-ladder} resolves the remaining levels on the
finer squared-frequency scale $D^2/b_\infty$ and identifies their
indices relative to the surface level. Here $D=b_\infty/4-q^2/b_\infty$
and $\ell_A=|A|^{2/(1-\theta)}$. On the repulsive side the full pencil
has a finite-energy eigenfunction at the exact cutoff
(\Cref{th:long-edge-state}). If $d=D/\ell_A$, the gap eigenvalue
reaches the edge according to
\[
 \frac{b_\infty(E_{\rm e}-E_\sigma)}{\ell_A^2}
    =(d_{*,A}-d)
       \left(\frac{6\theta d_*}{2-\theta}
                    +O(|A|+d_{*,A}-d)\right).
\]
Here $d_{*,A}$ is the scaled cutoff and $d_*$ its limit. The estimate
in \Cref{th:long-slope} is uniform down to arbitrarily small
positive $d_{*,A}-d$ at fixed sufficiently small amplitude.
In the joint limit $0<\theta\le c q^{3/2}$, \Cref{th:corner-main}
identifies the shrinking linear neighborhood about the actual cutoff
$D_*=D(b_{\infty,+}^*(A))$. Writing $\delta=D_*-D$,
\[
 b_\infty(E_{\rm e}-E_+)\sim 3\theta D_*\delta
 \qquad\text{if}\qquad \delta=o(\theta D_*).
\]
At $\delta\asymp\theta D_*$ the detachment follows a distinct
Coulomb curve. On the attractive side \Cref{th:corner-ladder}
gives a uniform error for the individual levels on the finer
scale $(\theta|D|)^2/b_\infty$ and separates them from the surface
level without imposing a relation between $A$ and $q$.
\Cref{th:robust-tail} extends both limits to analytic monotone
profiles with the same $\theta/(1+H)$ tail and an integrable
correction of order $\theta(1+H)^{-1-\mu}$. The tail density
normalization and the exact surface coefficient determine the
cutoff. Normalization by the actual cutoff eliminates both
coefficients from the transition curve. At fixed $\theta>0$,
\Cref{cor:robust-Robin} also identifies the change of the Robin
condition in the limiting spectral problem.

\begin{theorem}\label{th:poly8}
Suppose that \eqref{eq:eos-class} holds. There is a local analytic
branch of irrotational Stokes waves. Fix \(K>4\sqrt d\).
For \(a_*>0\) small and \(0<q\le Ka_*\), the two carrier eigenvalues
in \(|\lambda-\ii q/2|\le R_*a_*q\) satisfy
\begin{equation}\label{eq:poly8-form}
 \begin{aligned}
 &\lambda_\pm=\ii q/2+a_*q(\ii\tau\pm\sqrt\Delta),\qquad
 C=1+dA^2+O(A^4),\\
 &\tau=O(a_*),\qquad 
 q_c=4\sqrt d\,a_*+O(a_*^2),\\
 &\Delta=\frac d4-\frac{q^2}{64a_*^2}+O(a_*),\qquad 
 \operatorname{sgn}\Delta=\operatorname{sgn}(q_c-q).
\end{aligned}
\end{equation}
Take \(R_*\) sufficiently large. The constants may depend on the
pressure law and on \(K\). The functions \(\tau,\Delta\) are real
analytic for \(q>0\). At \(q=q_c\), \(\Delta\) vanishes simply and
the double eigenvalue has a one-dimensional eigenspace.
For \(0<q<q_c\) the common imaginary part increases strictly from zero.
The conjugate branches for negative \(q\) close the figure eight. The slopes at the origin and the maximum growth are given by
\[
 \lim_{q\downarrow0}\frac{\Re\lambda_\pm}{q}
  =\pm a_*\Bigl[\frac{\sqrt d}{2}+O(a_*)\Bigr],\qquad
 \max_{0<q<q_c}\Re\lambda_+=dA^2+O(a_*^3),
 \qquad q_{\rm peak}=\sqrt{8d}\,a_*+O(a_*^2).
\]
The maximizing exponent $q_{\rm peak}$ is unique.
\end{theorem}

\begin{figure}[!htbp]
\centering
\begin{tikzpicture}[diagram,x=1cm,y=1cm,scale=.94,transform shape]
\begin{scope}[x=1.75cm,y=1.30cm]
  \draw[axis] (-1.28,0)--(1.35,0);
  \node[above,anchor=south west] at (.84,.06) {$\Re\lambda/(dA^2)$};
  \draw[axis] (0,-1.18)--(0,1.19)
    node[above] {$2\Im\lambda/q_c$};
  \draw[primary] plot[domain=-90:90,samples=121]
    ({sin(2*\x)},{sin(\x)});
  \draw[primary] plot[domain=-90:90,samples=121]
    ({-sin(2*\x)},{sin(\x)});
  \fill[curvegreen] (0,1) circle[radius=1.7pt]
    (0,-1) circle[radius=1.7pt];
  \node[left] at (0,1) {$1$};
  \node[left] at (0,-1) {$-1$};
  \node at (-1.12,1.26) {\textup{(a)}};
\end{scope}
\begin{scope}[shift={(3.8,-1.09)},x=4.3cm,y=2.08cm]
  \draw[axis] (-.04,0)--(1.12,0) node[right] {$s$};
  \draw[axis] (0,-.03)--(0,1.16)
    node[above] {$\Re\lambda_+/(dA^2)$};
  \draw[guide] (0,1)-|({1/sqrt(2)},0);
  \draw[primary] plot[domain=0:90,samples=121]
    ({sin(\x)},{sin(2*\x)});
  \fill[curvegreen] ({1/sqrt(2)},1) circle[radius=1.7pt]
    (1,0) circle[radius=1.7pt];
  \node[left] at (0,1) {$1$};
  \node[below] at ({1/sqrt(2)},0) {$1/\sqrt{2}$};
  \node[below] at (1,0) {$1$};
  \node[below left] at (0,0) {$0$};
  \node at (.49,1.37) {\textup{(b)}};
\end{scope}
\end{tikzpicture}
\caption{Leading Benjamin--Feir spectrum and growth. (a) Scaled carrier coordinates $(\pm2s\sqrt{1-s^2},s)$ for $|s|\le1$. Dots mark the band-edge collisions. (b) Growth peaks at $s=1/\sqrt{2}$.}
\label{fig:carrier-eight}
\end{figure}
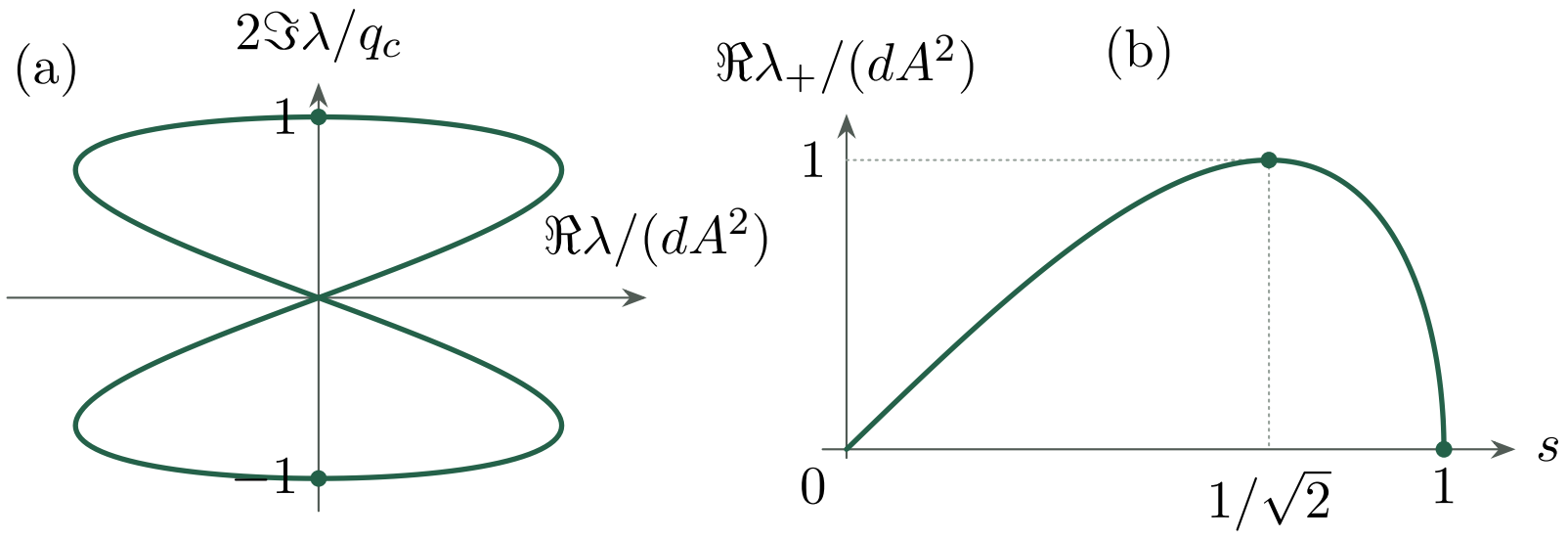

Write $s=q/q_c$. \Cref{fig:carrier-eight} shows the leading scaled carrier spectrum and the growth rate stated in \Cref{th:poly8}.
\FloatBarrier

The constitutive effect on the leading carrier instability is explicit:
\[
 \frac{2-b}{4-b}\le d<\frac12,\qquad
 \frac{q_c}{|A|}\longrightarrow4\sqrt d,\qquad
 \frac{\max\Re\lambda_+}{A^2}\longrightarrow d .
\]
The lower bound for \(d\) is attained by the isothermal law. The
incompressible value \(d=1/2\) gives the leading coefficients of
\citet*{BMV}. The monotonicity with respect to the entire compressibility
profile is proved in \Cref{sec:hydrostatic-moments}.

The other two long-wave modes persist when $b/q$ is sufficiently
small. For either pressure law in \Cref{sec:units}, fix $S>1$ and
$K>2\sqrt2$. For $0<q\le K|A|$ and $0<b/q\le\epsilon_S$,
\Cref{th:four-mode-block,th:ultralong-surface,th:ultralong-four}
give four eigenvalues counted with algebraic multiplicity in
$|\lambda-\ii Cq|<S\sqrt q$.
Besides the carrier pair, the modes are simple and imaginary:
\[
 \lambda_{{\rm s},\pm}=\ii Cq\pm\ii\sqrt q+O(A^2q^{3/2}).
\]
The four-dimensional Riesz projection is bounded in the
form--mass norm, including $q=o(A^2)$. The two $2\times2$ blocks
have a reversible symplectic realization, and the surface block
has positive energy. We next follow these modes through the
isothermal cutoff.

\begin{theorem}\label{th:intro-acoustic}
For the isothermal law there are two acoustic cutoffs for \(q>0\)
and \(0<|A|<A_0\) sufficiently small:
\begin{equation}\label{eq:intro-isothermal-cutoffs}
 \begin{aligned}
 &b_\sigma=2q+\sigma\,4q^{5/2}A^2[1+O(A^2+q)],\qquad  \sigma=\pm1,\\
 &\lambda_{{\rm e},\sigma}=\ii(Cq+\sigma\omega_{\rm e}),\qquad  \omega_{\rm e}=\sqrt{q^2/b+b/4}.
\end{aligned}
\end{equation}
\begin{enumerate}
 \item For $0<q\le K|A|$ with fixed $K>2\sqrt2$ and $b/q$ near $2$, a scaled window containing the carrier pair and both edges has isolated
 eigenvalue count with algebraic multiplicity
 \[
   N_{\rm iso}=2+\mathbf 1_{\{b<b_-\}}+\mathbf 1_{\{b<b_+\}} .
 \]
 In that window the acoustic rays
 $\lambda=\ii Cq+\ii s$, $|s|\ge\omega_{\rm e}$, contain no
 finite-energy eigenvalues. The sum of the isolated projections is
 uniformly bounded in the form--mass spectral space. On data at fixed
 depth \(L\) the disappearing projection has norm
 \(O_L(\sqrt{\alpha_{\rm t}/q})\), where \(\alpha_{\rm t}>0\) is the
 decay rate of the density-conjugated tail. Its distance from the
 orthogonal projection onto the leading tail is
 \(O(\sqrt q+\sqrt{\alpha_{\rm t}/q})\).
 \item For the edge of sign $\sigma$, set
 \[
  k_*=2q^{5/2}A^2,\quad d_*=q^{7/2}A^4,\quad
  b=b_\sigma-2k_* \mu,\quad
  v_A=1-\ii\zeta'_{A,0},\quad
  \mathcal V_Aj=v_A\langle j,v_A\rangle_{L^2}.
 \]
 Here \(\zeta_{A,0}\) is the incompressible elevation at amplitude
 \(A\), and the inner product is taken with normalized period measure.
 Let \(\mathcal K_\sigma^{\rm p,loc}\) be the
 frequency-localized pressure-to-displacement kernel defined by
 the resolvent jump at this edge and the residue of the bound state
 when present. Its input is the spatial Bloch amplitude
 \(j\in L^2(\mathbb T)\). For rescaled time \(\theta>0\),
 \begin{equation}\label{eq:intro-pressure-limit}
 \frac{\pi k_*}{q d_*}\,\ii\sigma
   \e^{-\lambda_{{\rm e},\sigma}\theta/d_*}
   \mathcal K_\sigma^{\rm p,loc}(\theta/d_*)
 =
 \mathcal F_\sigma(\theta,\mu)\mathcal V_A+O_{\mathcal L(L^2)}(\sqrt q),
 \end{equation}
 where $\mu_+=\max(\mu,0)$ and
 \[
 \mathcal F_\sigma(\theta,\mu)
 =\int_0^\infty \e^{\ii\sigma\theta\nu}\frac{\sqrt\nu}{\nu+\mu^2}\dd\nu
    +2\pi\mu_+\e^{-\ii\sigma\theta\mu^2}.
 \]
 The kernel includes the cutoff resolvent jump and the residue
 of the bound state in the same window. The error is uniform for
 \(0<|A|\le A_0\) with \(A_0\) fixed and sufficiently small,
 bounded real \(\mu\), and \(\theta\) in compact subsets of \((0,\infty)\).
\end{enumerate}
\end{theorem}

For the count and projections see
\Cref{th:cutoff-centre,th:threshold-complete-window,th:sharp-edge-projection,cor:matched-isothermal-window}.
The pressure formula follows from \Cref{th:pressure-displacement}
and \eqref{eq:physical-pressure-demodulation}. The first term in
\(\mathcal F_\sigma\) comes from the continuum and the second from
the bound state. A pressure with zero mean can contribute through
its pairing with \(\zeta'_{A,0}\).

At fixed isothermal \(0<b<1\), a small fixed disk about the
origin contains just the two carrier eigenvalues by \Cref{th:bf}.
For the polytropic law the spectrum outside the carrier disk is
discrete and the number of eigenvalues grows as \(q\downarrow0\).

\begin{theorem}\label{th:intro-polytropic}
Fix \(m>0\) and \(0<b<1\). There are \(C_1,\Omega_0>0\) such
that for sufficiently small \(|A|\) and \(q>0\), the only possible
nonimaginary spectrum in \(|\lambda-\ii C(A)q|<\Omega_0\) consists of
the carrier pair in \(|\lambda|<C_1q\).
The remaining eigenvalues in that disk are imaginary and semisimple.
For any fixed \(H>C_1+2\), let \(N^\pm_{\rm ac}(\Omega)\) count them
with algebraic multiplicity on
\(\lambda=\ii(C(A)q+s)\), \(\pm s\in(Hq,\Omega)\).
Then
\[
 N^\pm_{\rm ac}(\Omega)=\frac{m\Omega^2}{2q}+O(1)
\]
uniformly for small \(|A|\) and for \(\Omega\) in compact
subintervals of \((0,\Omega_0)\). See \Cref{th:uniform-cluster}.
\end{theorem}

The constant-vorticity result is a rigidity theorem for the steady
problem. With positive density and sound speed and polynomial
velocity growth at depth, every periodic traveling graph with
nonzero constant physical vorticity has a flat surface, hydrostatic
density, and an affine horizontal shear. The classification
includes either sign of the vorticity and allows stagnation. See
\Cref{chap:rotation} and Supplement~S2.

\subsection{Effect of compressibility and proof strategy}\label{sec:intro-methods}
The Stokes wave perturbs the reference acoustic pencil by localized
couplings, while the compressibility tail acts at arbitrarily large
depth. Eliminating the nonzero harmonics and using the translation
mode to control the carrier inverse yields a scalar mean form with
exponentially localized error. The negative index of that form
counts the imaginary crossings in the gap. A comparison with two
half-line Coulomb operators gives a remainder bounded through the
change of sign of the Coulomb coefficient. At its zero the
inverse-square term gives a unit-trace form proportional to
$k_E^{1-\theta}$, where $k_E^2=b_\infty(E_{\rm e}-E)$.
The order-$A^2$ surface correction then gives the binding law of
\Cref{th:long-critical}. In the joint limit, all wave terms concentrate
at the boundary of the rescaled depth interval. The associated
trace form survives and leads to the Robin coefficient in
\Cref{th:long-match}. The flat surface contribution cancels the
missing Coulomb integral under constant extension, an identity used
in \Cref{th:long-error} to control the individual levels. At the
repulsive edge a weighted estimate controls the bulk mass even at
zero energy. Comparing the resulting trace minima yields the
detachment rate in \Cref{th:long-slope}.

In incompressible deep water, a harmonic extension reduces the
problem to boundary operators, and a fixed contour isolates the
four near-zero eigenvalues \citep{BMV}. The temporal Euler pencil
\eqref{eq:weakp} has both surface and bulk mass. The carrier pair
lies on the scale $|\lambda|=O(q)$, whereas the long surface modes
lie on the scale $|\lambda-\ii Cq|=O(\sqrt q)$. On the latter scale,
the flat mean stiffness $N_q$ and bulk mass $D_q$ satisfy
\[
 qD_q[f]\le (b/q)N_q[f]\qquad (f(0)=0).
\]
Thus $b/q$ determines whether the bulk term is perturbative in
the reduction at the surface frequencies. At carrier frequencies,
$N_q\ge qD_q$ gives the complementary inverse, but the mean trace
estimate deteriorates as $q\downarrow0$. We use the exact
horizontal translation as the phase coordinate. Its first-order
pairing against a constant mean potential vanishes on the moving
domain. Estimating the remaining pairing against the difference
from the surface value gives the factors of $q$ in
\eqref{eq:phasefact} and resolves the splitting on the scale
$\lambda-\ii q/2=O(|A|q)$.

At $b/q=2$ the flat surface mode has zero vertical decay rate.
The phase coordinate must then be rescaled before eliminating the
carrier block. In the signed vertical decay variable the resulting
scalar equation is analytic through the acoustic edge. The
vertical-translation and horizontal Galilean identities cancel a
common displacement of the cutoffs that could dominate their
order-$q^{5/2}A^2$ separation. A weighted half-line estimate keeps
the conjugated mean tail nonzero at the cutoff, uniformly as
$q\downarrow0$. This excludes an eigenfunction at the edge and
identifies which signed roots correspond to finite-energy modes.
The displacement observable retains the translation component
$-\ii\zeta_{A,0}'$ in both the resolvent jump and the pole residue.

For a polytrope with fixed $b$, shrinking acoustic gaps require an
estimate on the entire cluster. We bound the reduced mean pencil
in the frequency-dependent norm \eqref{eq:nr}. Definite crossings
give semisimplicity and identify the count with a change of
negative index. Comparison with the flat vertical forms then
gives the $O(1)$ remainder in \eqref{eq:acoustic-weyl}.

\subsection{Related work and plan of the paper}\label{sec:intro-literature}

The Hamiltonian formulation of the incompressible free-surface problem
is due to Zakharov \citep{Zakharov}. See also \citep{CraigSulem,Lannes}.
Deconinck and Oliveras \citep{DeconinckOliveras} computed the spectrum
numerically, and Creedon and Deconinck \citep{CreedonDeconinck} derived
higher-order sideband expansions in finite and infinite depth.
Classical Coulomb spectral theory describes the influence of a
short-range perturbation on levels accumulating at the continuum
\citep{Seaton}. Here the long-range strength vanishes at the transition.
The limiting boundary condition in \Cref{th:long-match} comes from the
full free-surface Euler pencil.

The limit $b/q\to0$ in \Cref{sec:joint} recovers the incompressible
carrier and surface scales in \citep{BMV}.

For finite-depth incompressible gravity waves, the sideband spectrum
and its degeneracy at the critical depth were studied in
\citep{BMVfinite,BMVcritical}. The capillary-gravity problem was treated
in \citep{HsiaoMaspero}. See \citep{CraigNicholls} for the construction
of the underlying traveling waves. Hur and Johnson \citep{HurJohnson} gave a modulational instability
criterion for periodic waves of the Whitham model.
Chen and Su \citep{ChenSu} proved nonlinear modulational instability for
the incompressible deep-water Euler equations.

For a survey of steady water waves, see \citep{HaziotEtAl}.
Ramadan and Walsh construct steady compressible waves, including
finite-depth periodic waves continued from the incompressible problem,
in their preprint \emph{Compressible steady water waves}
(2026, \href{https://arxiv.org/abs/2610.01883}{arXiv:2610.01883}).
The branch used below bifurcates from a hydrostatic state in infinite
depth at fixed compressibility. For incompressible rotational waves,
local existence and regularity are treated in
\citep{ConstantinStrauss,ConstantinVarvaruca}. Computations at constant
vorticity and an envelope calculation for its effect on modulation
are given in \citep{DyachenkoHur,ThomasKharifManna}, respectively. In the
barotropic equations it is the ratio of vorticity to density that is
transported. Requiring the physical vorticity itself to be constant
gives a separate rigidity problem.

\Cref{chap:model} derives the equations and constructs the Stokes
branch. The carrier spectrum is determined in \Cref{chap:carrier}.
\Cref{chap:acoustic} treats the acoustic counts, including the
long-range stratification, and the four-mode reduction.
\Cref{chap:threshold} gives the isothermal cutoffs and the pressure
response. \Cref{chap:rotation} concerns constant physical
vorticity. The supplement gives the quadratic mean interaction (S1, see also
\citep{Buhler}),
the neutral-mode analysis for affine shear (S2), the higher-order
coefficients (S3--S4) and auxiliary spectral estimates (S5--S6).

\FloatBarrier
\section{Euler model and Stokes waves}\label{chap:model}

\subsection{From the free-surface Euler equations to the wave problem}\label{sec:model}
\subsubsection{Dimensional equations and the irrotational class}
\begin{figure}[!htbp]
\centering
\begin{tikzpicture}[diagram,x=1cm,y=.83cm]
  \fill[continuum] (-5,-2.28)
    -- plot[domain=-5:5,samples=120](\x,{.05+.27*cos(100*\x)})
    --(5,-2.28)--cycle;
  \fill[top color=continuum,bottom color=white,draw=none]
    (-5,-3.03) rectangle (5,-2.28);
  \draw[guide] (-5,0)--(5,0) node[right,black] {$y=0$};
  \draw[primary] plot[domain=-5:5,samples=120](\x,{.05+.27*cos(100*\x)});
  \node[above,anchor=west] at (-4.86,.52) {$y=\eta(x,t)$};
  \node[above,anchor=east] at (4.88,.52) {$P=P_{\rm atm}$};
  \node at (0,-.65) {$\Omega(t)$};
  \draw[axis] (-3.84,-.77)--(-3.84,-1.82)
    node[right,pos=.72] {$-g\boldsymbol e_y$};
  \draw[axis] (-5.5,-1.04)--(-5.5,.52) node[above] {$y$};
  \draw[axis] (-5.5,-1.04)--(-4.7,-1.04) node[above right] {$x$};
  \draw[axis] (0,-1.09)--(0,-1.81);
  \node[below] at (0,-1.81) {$(\boldsymbol u,\rho)\to(0,\bar\rho(y))$ as $y\to-\infty$};
\end{tikzpicture}
\caption{Periodic free-surface graph and hydrostatic rest state at infinite depth, shown in physical coordinates. The dotted reference level is the flat equilibrium surface.}
\label{fig:euler-domain}
\end{figure}
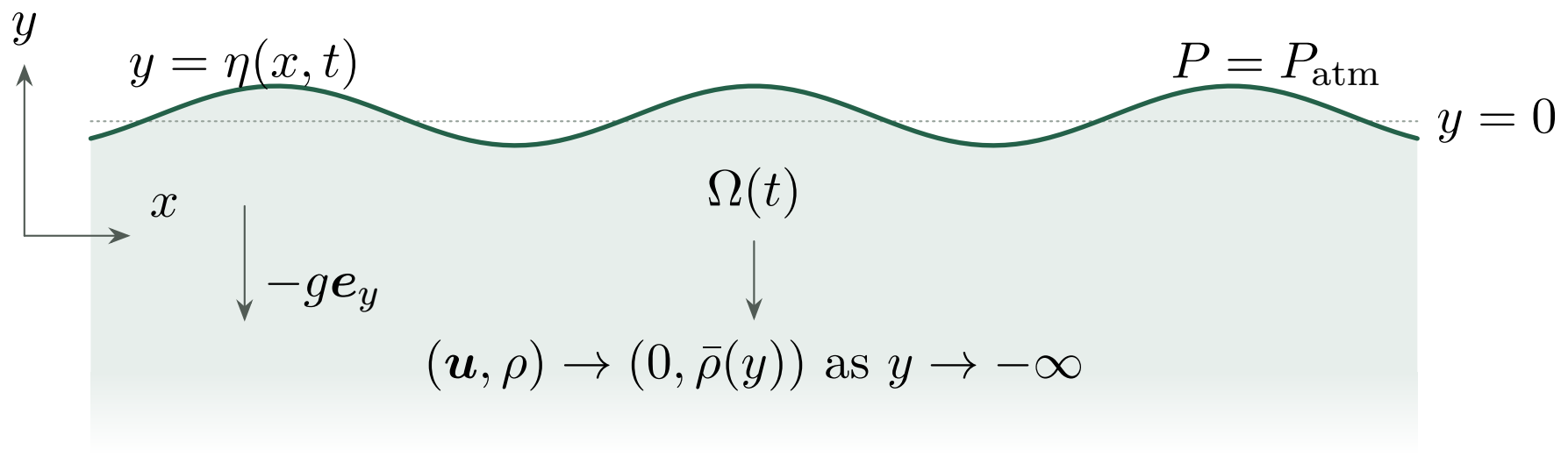

Let $x$ be horizontal, let $y$ increase upwards, and write
\[
 \Omega(t)=\{(x,y):y<\eta(x,t)\},\qquad
 \boldsymbol u=(u_1,u_2),\qquad \boldsymbol e_y=(0,1).
\]
Let $\rho>0$ be density, $P(\rho)$ the pressure and $P_{\rm atm}$ the atmospheric pressure. For zero viscosity and surface tension,
\begin{align}
 &\partial_t\rho+\nabla\cdot(\rho\boldsymbol u)=0,\qquad
 \rho\big(\partial_t\boldsymbol u+(\boldsymbol u\cdot\nabla)\boldsymbol u\big)
       +\nabla P(\rho)=-\rho g\boldsymbol e_y\qquad \text{in }\Omega(t),\label{eq:euler-vector}\\
 &\partial_t\eta+u_1\partial_x\eta=u_2,\qquad P(\rho)=P_{\rm atm}\qquad \text{at }y=\eta(x,t).\label{eq:euler-surface}
\end{align}
With $D_t=\partial_t+\boldsymbol u\cdot\nabla$, the kinematic identity and hydrostatic state are
\[
 D_t(y-\eta)|_{y=\eta}=0,\qquad
 (\eta,\boldsymbol u,\rho)=(0,0,\bar\rho),\qquad
 P'(\bar\rho)\bar\rho'=-g\bar\rho,\quad \bar\rho(0)=\rho_a .
\]
\Cref{fig:euler-domain} shows the free boundary and the hydrostatic far field. At depth the waves approach this hydrostatic state.

For
$\omega_{\rm v}=\partial_xu_2-\partial_yu_1$,
\[
 D_t\omega_{\rm v}=-\omega_{\rm v}\nabla\cdot\boldsymbol u,\qquad
 D_t\rho=-\rho\nabla\cdot\boldsymbol u
 \quad\Longrightarrow\quad D_t(\omega_{\rm v}/\rho)=0.
\]
In the invariant irrotational class, the circulation over a horizontal period is independent of depth and tends to zero there. Thus $\boldsymbol u=\nabla\phi$ with a periodic potential on the basic wave. With the time gauge fixed by the hydrostatic state,
\[
 h(\rho)=\int_{\rho_a}^{\rho}\frac{P'(r)}{r}\dd r,\qquad
 \nabla h=\rho^{-1}\nabla P,\qquad
 \nabla\bigl(\phi_t+\tfrac12|\nabla\phi|^2+h(\rho)+gy\bigr)=0.
\]
The potential equations are
\begin{align}
 &\rho_t+\nabla\cdot(\rho\nabla\phi)=0,\qquad
 \phi_t+\tfrac12|\nabla\phi|^2+h(\rho)+gy=0\qquad \text{in }\Omega(t),\label{eq:euler}\\
 &\eta_t+\phi_x\eta_x=\phi_y,\qquad h(\rho)=0\qquad \text{at }y=\eta(x,t).\nonumber
\end{align}

\subsubsection{Nondimensionalization in the wave frame}
With $(X,Y,T,C)$ as in \Cref{sec:units}, put
\[
 \begin{aligned}
 &\Psi=k\phi/c_0,\quad Z=k\eta,\quad
 \varrho=\rho/\rho_a,\quad H=h(\rho)/c_0^2,\quad
 W=\nabla_{X,Y}\Psi-C\boldsymbol e_X,\quad \boldsymbol e_X=(1,0),\\
 &\partial_t\longmapsto kc_0(\partial_T-C\partial_X),\qquad
 \nabla_{x,y}\longmapsto k\nabla_{X,Y},\qquad
 \frac{\dd H}{\dd\varrho}=\frac{P'(\rho_a\varrho)}{c_0^2\varrho}.
\end{aligned}
\]
Hereafter $\nabla=\nabla_{X,Y}$. Bernoulli's equation gives
\begin{equation}\label{eq:moving-bernoulli}
 H=-\Psi_T+C\Psi_X-\tfrac12|\nabla\Psi|^2-Y,\qquad
 \varrho=\mathcal R(H),
\end{equation}
The flat state is $(H,\varrho,W)=(-Y,R(Y),-C\boldsymbol e_X)$. The dimensionless equations are
\begin{align}
 &\partial_T\varrho+\nabla\cdot(\varrho W)=0\qquad \text{for }Y<Z(X,T),\label{eq:moving-euler}\\
 &Z_T+(\Psi_X-C)Z_X=\Psi_Y,\qquad H=0\qquad \text{at }Y=Z(X,T).\nonumber
\end{align}
All derivatives in boundary expressions are evaluated in the fluid and then traced to the surface.

\subsubsection{Steady wave and principal part}
For a $2\pi$-periodic stationary solution $(\Psi,Z)=(\Phi,\zeta)$, let $w=\nabla\Phi-C\boldsymbol e_X$. Then
\[
 \begin{aligned}
 &\nabla H=-D^2\Phi\,w-\boldsymbol e_y,\\
 &0=\Delta\Phi+\beta(H)w\cdot\nabla H
 \ \Longleftrightarrow\ 
 (I-\beta(H)w\otimes w):D^2\Phi=\beta(H)\Phi_Y,\\
 &\operatorname{spec}(I-\beta(H)w\otimes w)=\{1,1-\beta(H)|w|^2\}.
\end{aligned}
\]
In the subsonic region $\beta(H)|w|^2<1$. Equivalently,
\begin{align}
 &\Delta\Phi=\beta(H)\big\{C^2\Phi_{XX}+\Phi_Y
 -2C\nabla\Phi\cdot\nabla\Phi_X+D^2\Phi[\nabla\Phi,\nabla\Phi]\big\},
 \label{eq:body}\\
 &(\Phi_X-C)\zeta'=\Phi_Y,\qquad
 \zeta-C\Phi_X+\tfrac12|\nabla\Phi|^2=0
 \quad\text{at }Y=\zeta(X).\label{eq:top}
\end{align}
Here $H=C\Phi_X-\tfrac12|\nabla\Phi|^2-Y$ and $D^2\Phi[a,a]=a\cdot D^2\Phi\,a$.

\subsection{Hydrostatics and the surface mode}\label{sec:linear}
Use dimensional variables and let \(s(y)^2=P'(\bar\rho(y))\).
For a mode \(f(y)\exp(\ii kx-\ii\omega t)\), \(k>0\), the enthalpy
perturbation is \(-\phi_t\). The surface conditions
\(\eta_t=\phi_y\) and \(\phi_t+g\eta=0\) give the vertical problem
\begin{equation}
 -(\bar\rho f')'+k^2\bar\rho f=\omega^2\bar\rho s^{-2}f,\qquad gf'(0)=\omega^2 f(0).\label{eq:pencil}
\end{equation}
Define $N[f]=\int_{-\infty}^0\bar\rho(|f'|^2+k^2|f|^2)\dd y$ and
$D[f]=\rho_a|f(0)|^2/g+\int_{-\infty}^0\bar\rho s^{-2}|f|^2\dd y$. Use the completion of smooth functions supported away from $-\infty$ in the $N+D$ norm, allowing arbitrary trace at zero.
\begin{theorem}\label{th:factor}
The quadratic forms satisfy
\[
 N[f]-gkD[f]=\int_{-\infty}^0\bar\rho|f'-kf|^2\dd y.
\]
If $\int_{-\infty}^0\bar\rho\e^{2ky}\dd y<\infty$, then $\omega^2=gk$ is the lowest eigenvalue of \eqref{eq:pencil} and is simple. If the integral diverges, equality in the form inequality is impossible for nonzero $f$.
\end{theorem}
\begin{proof}
Expand the square and integrate $-k\bar\rho (|f|^2)'$. Its endpoint contribution is $-k\rho_a|f(0)|^2$ and the remaining term is $-gk\int\bar\rho s^{-2}|f|^2$. Pass to the completion. Equality requires $f'=kf$. The resulting exponential solves both equations in \eqref{eq:pencil}. The stated integral guarantees membership by cutoff, since $s(y)\ge s(0)>0$.
\end{proof}
For the pressure family $P=P_{\rm atm}+\rho_a\Pi(\rho/\rho_a)/\varepsilon$ with $\Pi(1)=0$ and $\Pi'(1)=1$, the isothermal law $\Pi(r)=r-1$ gives $\bar\rho/\rho_a=\exp(-\varepsilon gy)$. The condition in \Cref{th:factor} then reads $k>\varepsilon g/2$. For $\Pi(r)=(r^\gamma-1)/\gamma$ with $\gamma>1$, the ratio is $[1-(\gamma-1)\varepsilon gy]^{1/(\gamma-1)}$. Every $k>0$ is admissible. This distinction concerns the spectrum at arbitrarily long wavelengths even when the carrier itself satisfies exactly $\omega^2=gk$.

\subsection{Acoustic spectrum at constant sound speed}\label{sec:iso}
\begin{figure}[!htbp]
\centering
\begin{tikzpicture}[diagram,x=2.3cm,y=1.1cm]
\fill[continuum] (0,3.7)--(3.35,3.7)-- plot[domain=3.35:0,samples=70](\x,{sqrt(1+\x*\x)})--cycle;
\draw[->] (0,0)--(3.65,0) node[right] {$u$};
\draw[->] (0,0)--(0,3.85) node[above] {$v$};
\draw[curvegreen,thick] plot[domain=0:3.35,samples=70](\x,{sqrt(1+\x*\x)});
\draw[curverust,very thick] plot[domain=1:3.35,samples=70](\x,{sqrt(2*\x)});
\draw[dotted] (1,0)--(1,1.414);
\draw[fill=white] (1,1.414) circle (1.7pt);
\node[below] at (1,0) {$1$};
\node at (1.25,3.23) {acoustic continuum};
\node[curverust] at (2.55,1.55) {surface mode};
\end{tikzpicture}
\caption{Positive rest-frame frequencies for the isothermal law. With $u=2|\xi|/\alpha$ and $v=2\omega/(s\alpha)$, the acoustic edge is $v=\sqrt{1+u^2}$. The surface eigenfrequency $v=\sqrt{2u}$ exists for $u>1$. The open circle marks the loss of square integrability.}
\label{fig:flat-iso-spectrum}
\end{figure}
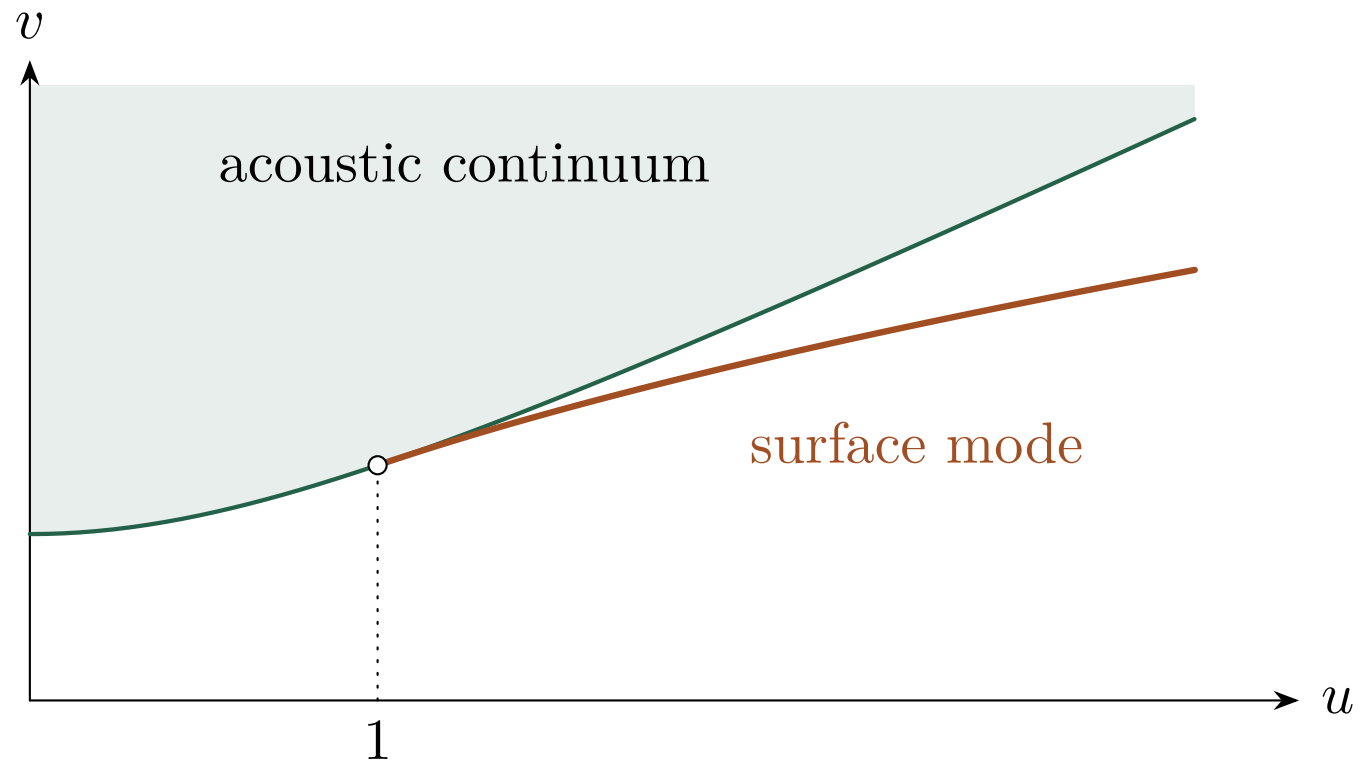

Let $s>0$ be constant, $\alpha=g/s^2$, and $\xi$ a horizontal frequency of either sign. The substitution $f=\e^{\alpha y/2}v$ in \eqref{eq:pencil} gives
\[
 -v''+(\xi^2+\alpha^2/4)v=(\omega^2/s^2)v,\qquad
 v'(0)=(\omega^2/g-\alpha/2)v(0).
\]
The mass form still includes the surface term \(\rho_a|f(0)|^2/g\).
\begin{proposition}\label{prop:gap}
The continuous spectrum in $\omega^2$ starts at $s^2(\xi^2+\alpha^2/4)$. Below it there is precisely one eigenvalue $g|\xi|$ if $|\xi|>\alpha/2$, and none otherwise. In a frame traveling at speed $|c|<s$ the acoustic frequencies are separated from zero by at least $(g/2s)\sqrt{1-c^2/s^2}$.
\end{proposition}
\begin{proof}
Translated cutoff plane waves yield the continuous half-line, and the oscillatory and threshold affine solutions are outside $L^2$ after conjugation. Below threshold the decaying Green kernel leaves the scalar condition $\omega^2=gr$ for $f=\e^{ry}$ with $r>\alpha/2$. Substitution gives $r=|\xi|$. Minimizing $s\sqrt{\xi^2+\alpha^2/4}-|c\xi|$ gives the moving-frame gap.
\end{proof}
The positive-frequency dispersion in \Cref{prop:gap} is shown in \Cref{fig:flat-iso-spectrum}.

\subsection{Polytropic acoustic spectrum and surface response}\label{sec:poly}
For a polytrope with \(\gamma>1\), put \(m=1/(\gamma-1)\),
\(s_a=s(0)\), and \(\ell=ms_a^2/g\). Then \(x=\ell-y\ge\ell\),
\(s^2=gx/m\), and \(\bar\rho=\rho_a(x/\ell)^m\).
Here \(q>0\) is the dimensional horizontal wave number of the long
perturbation. Plane-parallel polytropes also arise in stellar
oscillations \citep{ogilvie}. In this problem the surface density is
positive and contributes the trace mass in \eqref{eq:pencil}.

\begin{theorem}\label{th:ladder}
At each $q>0$ the flat vertical problem has a discrete sequence $\omega_j^2(q)$, indexed from $j=0$ in increasing order. For each fixed $j\ge0$,
\[
 \frac{\omega_j^2(q)}{gq}=1+\frac{2j}{m}+O_{m,j}(q\ell)
 \qquad(q\ell\downarrow0).
\]
The $j=0$ formula is exact without a remainder. Thus the number of vertical modes in any fixed neighborhood of zero temporal frequency grows without bound as $q\downarrow0$, including in a frame of fixed horizontal speed.
\end{theorem}
\begin{proof}
Put $z=qx$, $t=q\ell$, $\Lambda=\omega^2/(gq)$. In the quotient for $\Lambda$ the two forms are
\[
 N_t=\int_t^\infty z^m(|F'|^2+|F|^2)\dd z,\qquad
 D_t=m\int_t^\infty z^{m-1}|F|^2\dd z+t^m|F(t)|^2.
\]
The boundary condition \(-F'(t)=\Lambda F(t)\) gives the trace term.
For \(t>0\), compactness of \(H^1\) on bounded depth intervals controls
the local mass and trace. The mass beyond \(R\) is bounded by \(mN_t/R\).
These bounds give compactness in the mass norm. The second-order
equation with the surface condition gives simplicity.

At $t=0$ take the finite-energy form with its natural endpoint condition. The functions
$F_j(z)=\e^{-z}L_j^{(m-1)}(2z)$, where $L_j^{(m-1)}$ denotes the generalized Laguerre polynomial \citep[Ch.~18]{NIST}, give eigenvalues $1+2j/m$: substitution reduces the equation to the Laguerre differential equation. Their flux $z^m F_j'$ vanishes at zero. Integration by parts proves the weak eigenvalue equations, first on smooth functions up to the endpoint and then by form closure. They are complete in the mass space since Laguerre polynomials are complete for the weight $w^{m-1}\e^{-w}$ on the positive half-line. Here the limiting form is the closure of smooth functions allowed to take nonzero values at zero. Constant continuations used below belong to it by smoothing at $t>0$.

Extend \(F\) constantly to \([0,t]\). This preserves \(D_t\) and
adds \(t^{m+1}|F(t)|^2/(m+1)\le tD_t/(m+1)\) to \(N_t\).
The min--max principle \citep{Davies} gives
\(\Lambda_j(t)\ge 1+2j/m-t/(m+1)\). For the upper bound restrict the
first \(j+1\) limiting modes to \([t,\infty)\). On their span the changes
in both forms are \(O(t^{m+1})\) relative to the limiting mass norm
squared. In the mass form the constant term of the omitted integral
cancels the added trace term. This proves the eigenvalue estimate.
The ground mode follows exactly from \Cref{th:factor}. For each fixed
\(J\) all modes \(0\le j\le J\) eventually enter any fixed frequency
neighborhood of zero, since the frame shift is \(O(q)\).
\end{proof}

\begin{figure}[!htbp]
\centering
\begin{tikzpicture}[diagram,x=6.5cm,y=.63cm]
  \draw[axis] (0,0)--(1.13,0) node[right] {$1/m$};
  \draw[axis] (0,0)--(0,7.65)
    node[above] {$\displaystyle\lim_{q\ell\downarrow0}\frac{\omega_j^2}{gq}$};
  \foreach \v in {1,3,5,7} {
    \draw[guide] (0,\v)--(1,\v);
    \node[left] at (0,\v) {$\v$};
  }
  \draw[guide] (1,0)--(1,7);
  \draw (0,0) node[below left] {$0$};
  \draw (1,0) node[below] {$1$};
  \draw[primary] (0,1)--(1,1) node[right] {$j=0$};
  \draw[secondary] (0,1)--(1,3) node[right] {$j=1$};
  \draw[tertiary] (0,1)--(1,5) node[right] {$j=2$};
  \draw[black,line width=1pt,densely dotted] (0,1)--(1,7)
    node[right] {$j=3$};
\end{tikzpicture}
\caption{First four polytropic levels in the fixed-index long-wave limit, $1+2j/m$. For $j=0$ the level equals one for every $q>0$.}
\label{fig:polytropic-ladder}
\end{figure}
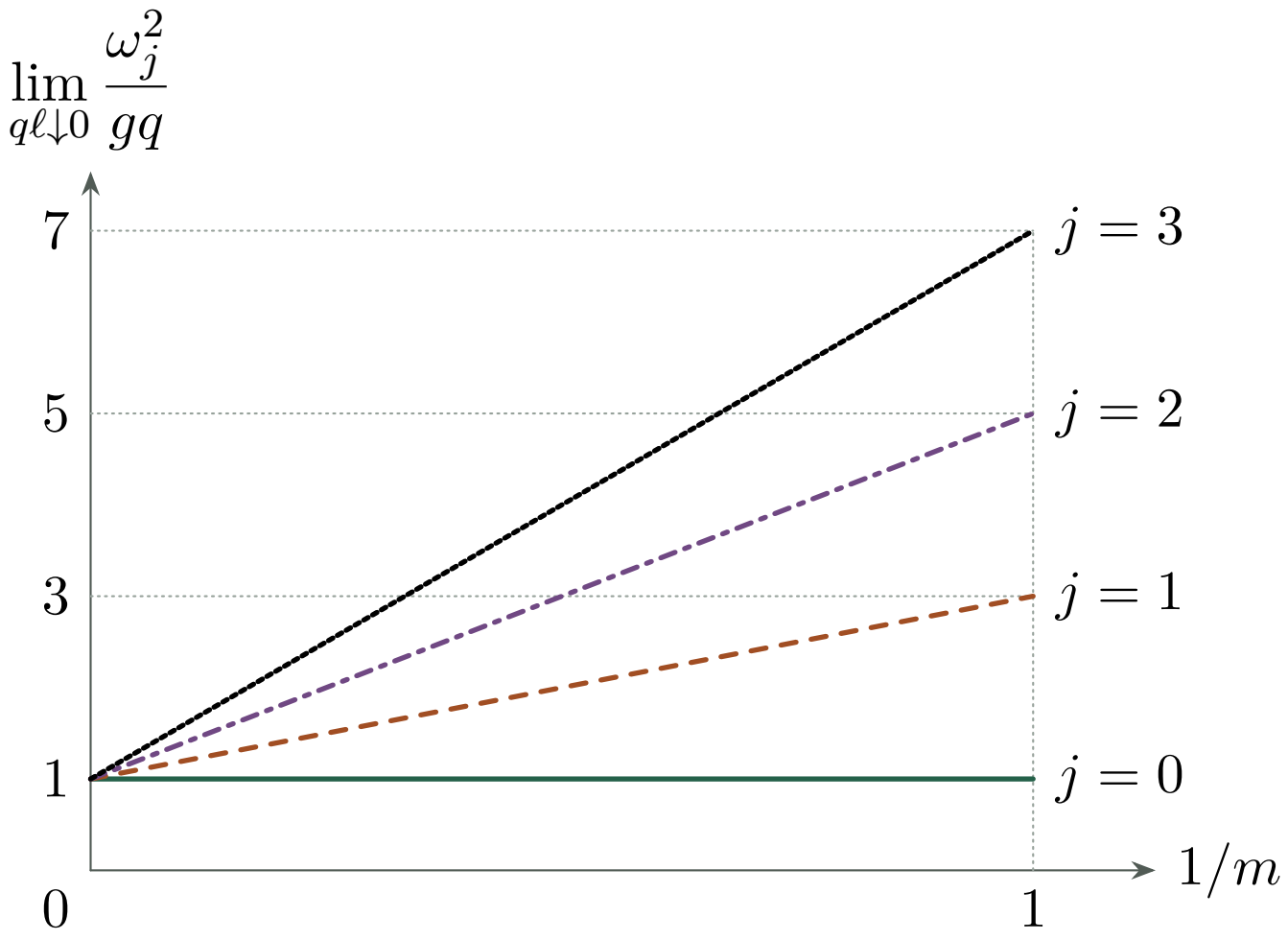

The limiting levels of \Cref{th:ladder} are shown in \Cref{fig:polytropic-ladder}.

\begin{proposition}\label{prop:imp}
Let $M(q)$ be the outward derivative at $y=0$ of the finite-energy solution of $-(\bar\rho f')'+q^2\bar\rho f=0$ with $f(0)=1$. Set $\nu=(m-1)/2$ and denote by $K_\nu$ the decaying modified Bessel function \citep[Ch.~10]{NIST}. Then
\[
 M(q)=q\frac{K_{\nu+1}(q\ell)}{K_\nu(q\ell)}
 \ \sim\ \begin{cases}
 (m-1)/\ell,&m>1,\\
 [\ell\log(1/(q\ell))]^{-1},&m=1,\\
 2^m\,\Gamma((1+m)/2)\,\ell^{-m}q^{1-m}/\Gamma((1-m)/2),&0<m<1 .
 \end{cases}
\]
For real intrinsic frequencies $|\omega|\le Cq$, the full dynamic boundary residual per unit trace, expressed in derivative units, equals $M(q)[1+O_C(q)]$ as $q\downarrow0$ with all physical parameters fixed.
\end{proposition}
\begin{proof}
The decaying solution in the depth variable is proportional to $x^{-\nu}K_\nu(qx)$. Differentiate at $x=\ell$, recall $\partial_y=-\partial_x$, and apply the small-argument formulas for $K_\nu$, including $K_0(z)\sim\log(1/z)$ and $K_{-\nu}=K_\nu$. For the dynamic claim use the forms $N,D$ of \Cref{sec:linear} with $k=q$. At fixed unit trace the static minimum is $\rho_a M(q)$. For $\omega^2<gq$, \Cref{th:factor} gives
\[
 (1-\omega^2/(gq))N\le N-\omega^2D\le N.
\]
At unit trace the minimum of the middle expression divided by $\rho_a$ equals $f_\omega'(0)-\omega^2/g$ by integration by parts, where $f_\omega$ solves the dynamic bulk equation. Existence and uniqueness follow by coercivity at fixed $q$. Minimization of the inequalities proves the relative estimate. For complex $\omega$ the same form bound gives invertibility of the zero-trace correction by a Neumann series when $|\omega|^2<gq$. The order comparison uses real frequencies.
\end{proof}

\subsection{Stokes waves and their speed}\label{sec:branch}
We fix the phase by symmetry and construct the branch by a
Lyapunov--Schmidt reduction at the simple carrier mode
\citep{CrandallRabinowitz}. The cubic equation gives the speed
coefficient.
Take the elevation even and the potential odd. Fix \(j\ge4\) and
\(0<\vartheta<1\), with \(j\) an integer. Flatten the strip by
\(Y=z+\chi(z)\zeta(X)\), where \(\chi=1\) near zero and \(\chi=0\)
below \(-1\). On \(z\le0\) use the norm
\(\|\e^{-\delta z}u\|_{C^{j,\vartheta}}\), with \(b<\delta<1\).
The bulk and boundary data have orders \(j-2\) and \(j-1\), respectively.
The flattening coefficients are rational functions of \(1+\chi'\zeta\).
By \eqref{eq:eos-class} and Cauchy's estimates, composition with
\(-z+h\) is analytic for the coefficient \(\beta\) when \(h\) is
uniformly small. The integral formula for \(\mathcal R\) gives the same
property for \(\mathcal R(-z+h)/R(z)\).

\begin{proposition}\label{th:branch}
The steady problem \eqref{eq:body}--\eqref{eq:top} has a local analytic curve parameterized by the first cosine coefficient $A$. It exhausts nearby nonflat solutions in the even-surface, odd-potential class above. In the flattened strip its first terms are $\zeta=A\cos X+O(A^2)$ and $\Phi=A\e^z\sin X+O(A^2)$. The laboratory-frame perturbation velocity has finite hydrostatically weighted energy, and $C=1+dA^2+O(A^4)$ with $d$ from \eqref{eq:moment}.
\end{proposition}
\begin{proof}

The flat bulk operator is
\[
 (1-C^2\beta_0)\partial_X^2+\partial_z^2-\beta_0\partial_z,
 \qquad \beta_0(z)=\beta(-z).
\]
Write $\beta_0=\beta(-z)$. For $C$ close to one, $1-C^2\beta_0\ge\eta_0>0$. After conjugation by $\e^{\delta z}$ the zeroth-order coefficient is $\delta^2-\beta_0\delta-n^2(1-C^2\beta_0)$. At $C=1$ and $n=1$ it equals $(\delta-1)(\delta+1-\beta_0)$ and is uniformly negative. For $n>1$ the additional term is $-(n^2-1)(1-C^2\beta_0)$. Thus for $C$ close to one the coefficient is bounded above by $-\eta_2 n^2$ for some $\eta_2>0$, all $n\ge1$. The Neumann boundary operator is $v_n'+\delta v_n$. On truncated intervals with zero Dirichlet data at the bottom, the maximum principle gives
\[
 \|v_n\|_\infty\le C_1\big(n^{-2}\|\e^{-\delta z}F_n\|_\infty+n^{-1}|h_n|\big)
\]
for bulk and Neumann data $F_n,h_n$. Indeed a constant multiple of $n^{-2}\|\e^{-\delta z}F_n\|_\infty$ controls the bulk source. A multiple of $(\theta n+\delta)^{-1}|h_n|\e^{\theta n z}$ controls the boundary load: choose $\theta>0$ sufficiently small that adding $\theta n(2\delta-\beta_0)+\theta^2n^2$ preserves the negative zeroth-order bound. Finite-interval solvability follows from the scalar linear initial-value problem and homogeneous uniqueness. Passing to the half-line on compact intervals gives existence. For uniqueness a bounded homogeneous solution with homogeneous Neumann data is bounded in absolute value on $[-T,0]$ by a multiple of $\exp[-\theta n(z+T)]$. This auxiliary exponential has nonpositive bulk residual when $\theta$ is sufficiently small relative to $\eta_2$. To handle its boundary derivative, add
$\exp(-\theta nT)\exp(\theta n z)$ with the same coefficient. The sum has nonnegative Robin derivative. Taking $T\to\infty$ gives uniqueness. The mode bounds are summable, since the boundary Fourier coefficients are $O(n^{-1})$ already for differentiable data. The constructed solution satisfies the equations distributionally. Local interior and boundary Schauder estimates on strips of fixed width give the stated weighted H\"older inverse. The same argument, using the boundary value instead of a Robin derivative, gives the Dirichlet inverse. The analytic implicit function theorem now solves the bulk and kinematic equations in the same spaces using the analytic composition estimate above.

Let $r_n(C)$ be the normal derivative at the surface of the flat steady bulk solution of unit trace at wave number $n$. It is the minimum of
\[
 \int_{-\infty}^0 R\bigl(|u'|^2+n^2(1-C^2\beta_0)|u|^2\bigr)\dd z
 \quad (u(0)=1).
\]
For $C$ near one, $r_n(C)\ge\eta_1 n$ with $\eta_1=\min(1,\eta_0)$ by the unweighted trace inequality, and testing with $\e^{nz}$ gives $r_n(C)\le 2n^2/(2n-b)$. At $C=1$ the first lift is exactly $\e^z$, so $r_1(1)=1$. For $n\ge2$ the upper estimate implies $r_n(1)<n^2$ with a uniform relative gap. The linearized elevation residual, after solving the kinematic equation, has symbol $t_n(C)=1-C^2n^2/r_n(C)$. Its reciprocal gains one derivative off the first harmonic. Here is one way to check the symbol bounds used in that assertion. Regard $n$ as a positive real parameter. In a complex disk $|\widetilde n-n|<\epsilon n$ the zero-trace bulk form is a small relative perturbation of the positive form at $n$. The exponential unit-trace lift at $n$ has squared bulk norm $O(n)$. Solving for its zero-trace correction gives a holomorphic surface symbol bounded by $O(n)$ on that disk, by pairing the solution with the fixed unit-trace lift. Cauchy estimates give $|\partial_n^j r_n|\le C_j n^{1-j}$. The real lower bound on $r_n$ and the gap to $n^2$ give order $-1$ bounds for the reciprocal of $t_n(1)$. After reflection to negative frequencies these bounds give the periodic H\"older multiplier estimate by dyadic localization and summation by parts in the Fourier kernel. The zero elevation mode has derivative one.

Finally differentiating the minimum value at $n=C=1$ gives $r_1'(1)=-2\int R\beta_0\e^{2z}\dd z$. The lift variation has zero trace and does not enter. Hence $t_1'(1)=-2-2\int R\beta_0\e^{2z}\dd z\ne0$. Solve the complementary elevation equation analytically and divide the first-harmonic residual by $A$. The transversality just computed gives a scalar implicit function problem for $C$, proving existence and local uniqueness. Since $R(z)\le \e^{-bz}$ and $2\delta>b$, the velocity has the asserted finite energy.

Translation by $\pi$ changes $A$ to $-A$ and preserves the symmetry class. Hence $C$ is even. Write $C=1+d A^2+O(A^4)$ and compute the Taylor coefficients of the potential in physical coordinates, obtained by undoing the flattening at each order. The first potential is $\Phi_1=\e^Y\sin X$. The quadratic bulk nonlinearity vanishes because $\partial_X|\nabla\Phi_1|^2=0$. The order-two boundary equations then have the normalized solution $\Phi_2=0$, $\zeta_2=\cos(2X)/2$, by substitution and the complementary inverse. The bracket multiplying $\beta$ in \eqref{eq:body} is zero at both orders one and two on these coefficients. Consequently only $\beta_0=\beta(-Y)$ multiplies the cubic bracket.

Let $U(Y)\sin X$ be the first harmonic of the cubic potential. The cubic interior source from $D^2\Phi_1[\nabla\Phi_1,\nabla\Phi_1]$ is $\e^{3Y}\sin X$. Expanding \eqref{eq:top}, the first harmonic of the cubic elevation is zero by normalization. In the kinematic equation the cubic first-harmonic coefficient of $\Phi_X\zeta'$ is $-3/4$ in sine units, and evaluation of $A\Phi_{1Y}$ at the displaced surface contributes $-1/8$. In the dynamic equation evaluation of $A\Phi_{1X}$ contributes $5/8$ and the kinetic term contributes $1$. These give $U'(0)=d-5/8$ and $U(0)=3/8-d$. With $Q=U'-U$ the bulk equation and surface data become
\[
 Q'+(1-\beta_0)Q=\beta_0(-2d\e^Y+\e^{3Y}),\qquad Q(0)=2d-1.
\]
Multiplication by $\e^Y R(Y)$ and integration give $2d(1+I_2)=1+I_4$ with $I_p=\int_{-\infty}^0 R\beta_0\e^{pY}\dd Y$. The lower endpoint vanishes by the exponential weight and $b<1$. Since $R'=-\beta_0R$, integration by parts yields $1+I_p=p\int R\e^{pY}\dd Y$. This proves \eqref{eq:moment}.
\end{proof}

\begin{proposition}\label{prop:analytic-profile}
For any fixed horizontal strip width $\sigma_*>0$ the local branch can be taken analytic in $A$ with values in periodic function spaces that extend holomorphically to $|\Im X|<\sigma_*$. Its amplitude interval may depend on $\sigma_*$. In particular if $\psi(X)=\Phi(X,\zeta(X))$ is the surface potential, then in those spaces
\begin{align*}
 &\zeta = A\cos X+\tfrac12 A^2\cos(2X)+O(A^3),\\
 &\psi = A\sin X+\tfrac12 A^2\sin(2X)+O(A^3),\qquad
 C=1+d A^2+O(A^4).
\end{align*}
\end{proposition}
\begin{proof}
In the flattened strip use the analytic Fourier norm
\[
 \sum_{n\in\mathbb Z}\e^{\sigma_*|n|}
   \sum_{\ell=0}^{j}\langle n\rangle^{j-\ell}
    \|\partial_z^\ell(\e^{-\delta z}u_n)\|_{L^\infty(z\le0)},\qquad
 \langle n\rangle=1+|n|,
\]
with $\delta$ as in \Cref{th:branch}. For surface variables use the corresponding Fourier norm with weight $\e^{\sigma_*|n|}\langle n\rangle^j$. Bulk and boundary data have respectively orders $j-2$ and $j-1$. Fourier convolution and the Leibniz rule give the product estimates at each integer order. Analytic composition follows by the convergent power series of the coefficients about the flat state. For the enthalpy coefficient this uses \eqref{eq:eos-class} and Cauchy's bounds, also after differentiating in $z$ up to order $j$.

The flat odd Neumann inverse is bounded in these spaces. To see the derivative gains explicitly, for the conjugated coefficient $v_n=\e^{-\delta z}u_n$ use the order-zero estimate of \Cref{th:branch}. The scalar equation together with the one-dimensional interpolation inequality
\[
 \|v_n'\|_\infty\le \epsilon\|v_n''\|_\infty+C\epsilon^{-1}\|v_n\|_\infty
\]
on the half-line, with $\epsilon$ a small multiple of $\langle n\rangle^{-1}$, gives $\|v_n'\|_\infty\le C(\langle n\rangle\|v_n\|_\infty+\langle n\rangle^{-1}\|\e^{-\delta z}F_n\|_\infty)$. The equation then bounds $v_n''$. Repeated differentiation in $z$ gives the higher-order estimates with the weights in the analytic norm, because the derivatives of the zeroth-order coefficient are bounded by $C_j\langle n\rangle^2$ and those of the first-order coefficient are bounded. Summing the mode estimates gives two derivatives from the bulk data and the required gain from the Neumann data. For the complementary surface inverse the pointwise order $-1$ estimate of $1/t_n(1)$ suffices in the weighted Fourier sum. Thus the same analytic implicit function and scalar bifurcation arguments apply. Uniqueness in a lower-order H\"older class identifies the constructed branch with the earlier one, using $j$ large enough for the embedding.

The quadratic physical-coordinate potential coefficient is zero by \Cref{th:branch}. Evaluating its first-order term $A\e^Y\sin X$ at $Y=\zeta=A\cos X+O(A^2)$ adds $A^2\cos X\sin X$. This gives the asserted expansion of $\psi$. The other expansions were obtained in the steady proof. The holomorphic graph trace is the value at $z=0$ of the flattened potential, so the estimates are in the stated analytic norms.
\end{proof}

\begin{proposition}\label{prop:weak-b-regularity}
For the isothermal family and each fixed polytropic exponent use a fixed exponential rate $\delta_0\in(0,1)$ in \Cref{th:branch}, and take sufficiently small $b\ge0$. In the flattened coordinates the branch satisfies
\[
 \|(\Phi_b,\zeta_b)-(\Phi_0,\zeta_0)\|_{\delta_0}\le C b|A|,
 \qquad |C_b-C_0|\le Cb A^2 .
\]
The comparison is analytic in $A$ on a fixed neighborhood and one-sided in real $b$.
\end{proposition}
\begin{proof}
For $\beta_b=b/(1+bH/m)$ with real $b\ge0$, the coefficient and the required derivatives of its composition with enthalpy are $O(b)$ on a fixed complex neighborhood of the hydrostatic ray. The isothermal coefficient is constant. Thus the steady residual and its derivatives in the unknowns differ from their $b=0$ counterparts by $O(b)$ on a common ball in the weighted spaces. The uniform inverses from \Cref{th:branch} first solve the complementary equations with an $O(b)$ comparison on a common complex $A$ disc. The remaining scalar residual vanishes at $A=0$, so division by $A$ preserves that comparison on a smaller disc by Cauchy's estimate. Its uniform transversality gives the same comparison for the implicit solutions. The profiles vanish and the speeds equal one at $A=0$. The speeds are even in $A$. Applying Cauchy's estimate to these zeros gives the stated orders. For the localized hydrostatic coefficients one also uses $|R_b(-x)-1|\le b x\e^{bx}$ for $x\ge0$. The fixed depth weight absorbs this factor and its polynomial moments, including after amplitude differentiation on a smaller disc.
\end{proof}

\subsection{Consequences of the hydrostatic moment formula}\label{sec:hydrostatic-moments}
Write $x=-Y$ and define the probability measure
\[
 \dd\mu_R(x)=\frac{\mathcal R(x)\e^{-2x}\dd x}
                    {\int_0^\infty\mathcal R(s)\e^{-2s}\dd s},
 \qquad d=\mathbb E_{\mu_R}[\e^{-2x}].
\]
Compare two hydrostatic density profiles \(\mathcal R_1,\mathcal R_2\)
and put \(r=\mathcal R_2/\mathcal R_1\). Their moment ratios satisfy
\[
 d_2-d_1=\frac{\operatorname{Cov}_{\mu_{R_1}}(r,\e^{-2x})}
                          {\mathbb E_{\mu_{R_1}}[r]},\qquad
 2\operatorname{Cov}_{\mu}(f,g)
   =\iint (f(x)-f(y))(g(x)-g(y))\dd\mu(x)\dd\mu(y).
\]
Hence $\beta_2\ge\beta_1$ implies $r'\ge0$ and $d_2\le d_1$, strictly for distinct profiles. Applying this to $\beta=0$ and $\beta=b$ gives
\begin{equation}\label{eq:ratio-bounds}
 \frac{2-b}{4-b}\le d<\frac12 .
\end{equation}
Equality in the lower bound holds precisely for constant \(\beta=b\).
At a fixed surface sound speed the isothermal law therefore gives
the smallest leading unstable bandwidth and peak growth. Two examples
covered by \eqref{eq:eos-class} are
\[
 \begin{aligned}
 &\beta(H)=b(1+H/L)^{-\theta},\quad 0<\theta<1,\ L>0,\qquad \log\mathcal R(H)=\frac{bL}{1-\theta}[(1+H/L)^{1-\theta}-1],\\
 &\beta(H)=\frac{b}{1+bH/m},\quad m>0,\qquad d=\tfrac12-\tfrac b8+O_m(b^2)\quad(b\downarrow0).
\end{aligned}
\]
For the second expansion, use
$\int_0^\infty(1+bx/m)^m\e^{-px}\dd x=p^{-1}+bp^{-2}+O_m(b^2)$
at $p=2,4$. For both laws, \Cref{th:factor} and~\ref{th:poly8} give the surface mode and the same figure-eight geometry.

\FloatBarrier
\section{Carrier spectrum and Hamiltonian reduction}\label{chap:carrier}

\subsection{Reduction of the temporal Euler pencil}\label{sec:interior}
Apply the Bloch decomposition in the horizontal direction
\citep{Kuchment}. In the weak equation both the density variation
and the surface trace contribute to the mass form. Luke's
variational formulation \citep{luke} gives the corresponding
incompressible free-surface principle.
\subsubsection{Linearization and Bloch boundary problem}\label{sec:bloch-model}
Fix a real wave \((\Phi,\zeta,C)\) on the steady branch. Denote its
enthalpy and density by \(H\) and \(\rho\), and set
\(w=\nabla\Phi-C\boldsymbol e_X\) and \(\beta_A=\beta(H)\). The
Eulerian potential perturbation \(u\) is taken at fixed \((X,Y)\)
before flattening. Write \(\mathfrak h\) for the vertical surface
displacement. The Bloch factor
\(\e^{\lambda T+\ii qX}\) leaves \(u\) and \(\mathfrak h\) periodic.
For \(q\in[-1/2,1/2)\) it specifies the quasiperiodicity over one cell.
Removing this factor gives
\[
 \partial_q=\partial_X+\ii q,\qquad
 \nabla_q=(\partial_q,\partial_Y),\qquad
 D_\lambda=\lambda+w\cdot\nabla_q,\qquad
 D_\lambda^s=\lambda+w_1^s\partial_q .
\]
Use \(s\) as a superscript or subscript for traces on \(Y=\zeta(X)\).
The variation of \(\Psi(X,Z(X,T),T)\) is \(u_s+\Phi_Y^s\mathfrak h\).
Subtracting the contribution from the displaced graph gives \(u_s\),
the surface good unknown in \citep{BMV}. The interior potential and
density perturbations remain in the compressible problem. Tangency,
\(w_2^s=w_1^s\zeta'\), gives \((D_\lambda u)_s=D_\lambda^s u_s\).
The variations \(\widehat H,\widehat\rho\) of the enthalpy and density
follow from \eqref{eq:moving-bernoulli}:
\begin{equation}\label{eq:bloch-reconstruct}
 \widehat H=-D_\lambda u,\qquad
 \widehat\rho=\rho\beta_A\widehat H,\qquad
 \widehat{\boldsymbol u}=\nabla_q u .
\end{equation}
Linearizing \eqref{eq:moving-euler} in the interior gives
\[
 \lambda\widehat\rho+\nabla_q\cdot(w\widehat\rho+\rho\nabla_q u)=0 .
\]
Thus, after eliminating $\widehat\rho$, the equation for the potential is
\begin{equation}\label{eq:strong-bloch}
 -\nabla_q\cdot(\rho\nabla_q u)
 +\lambda(\rho\beta_A D_\lambda u)
 +\nabla_q\cdot(\rho\beta_A wD_\lambda u)=0 .
\end{equation}

At the disturbed surface the trace of the enthalpy has first variation $\widehat H_s+H_Y^s\mathfrak h$. Let $a_s=-H_Y^s=1+O(A)>0$. The dynamic condition and the linearization of $Z_T+(\Psi_X-C)Z_X=\Psi_Y$ give, respectively,
\begin{align}
 &D_\lambda^s u_s+a_s\mathfrak h=0,\label{eq:bloch-dyn}\\
 &(\lambda+w_1^s\partial_q)\mathfrak h
   =u_Y^s-\zeta'(\partial_q u)^s
    +(\Phi_{YY}^s-\zeta'\Phi_{XY}^s)\mathfrak h .
 \label{eq:bloch-kin}
\end{align}
In \eqref{eq:bloch-kin}, the last term accounts for evaluating the base velocity on the displaced surface. The steady mass equation implies $\nabla\cdot w=0$ on the surface, since $H$ is constant there and $w$ is tangent. It follows that $\Phi_{YY}^s-\zeta'\Phi_{XY}^s=-\partial_X w_1^s$. Hence the kinematic equation can also be written as
\begin{equation}\label{eq:bloch-normal-flux}
 u_Y^s-\zeta'(\partial_q u)^s=\lambda\mathfrak h+\partial_q(w_1^s\mathfrak h).
\end{equation}

The instability problem is to find a nonzero finite-energy solution of \eqref{eq:strong-bloch}--\eqref{eq:bloch-kin} with a real $q$ close to zero and $\Re\lambda>0$. Its physical growth rate is $kc_0\Re\lambda$ and its modulation wave number is $kq$. At $A=0$ and $C=1$, the harmonic $n\in\mathbb Z$ in the periodic factor has wave number $\xi=n+q$ and $D=\lambda-\ii\xi$. Its vertical profile $f$ obeys
\[
 -(Rf')'+\xi^2 Rf=-D^2R\beta(-Y)f,\qquad f'(0)=-D^2 f(0).
\]
These are the dimensionless counterparts of \eqref{eq:pencil} with intrinsic frequency squared $-D^2$. The two harmonics $n=\pm1$ are the origin of the carrier pair studied in \Cref{th:poly8}.

\subsubsection{The weak temporal pencil}
In physical graph coordinates let horizontal integrals be period averages. The identities used in integration by parts are
\[
 w\cdot(-\zeta',1)=0,\qquad \rho_s=1,\qquad
 \int[\lambda\mathfrak h+\partial_q(w_1^s\mathfrak h)]\bar v_s
       =-\int\mathfrak h\,\overline{D^s_{-\bar\lambda}v_s},
 \qquad \mathfrak h=-D^s_\lambda u_s/a_s.
\]
Therefore the bulk equation and boundary condition give
\begin{align}
 &K_A(u,v)={}\int_{Y<\zeta}\rho\big[\nabla_q u\cdot\overline{\nabla_q v}
 -\beta_A D_\lambda u\,\overline{D_{-\bar\lambda}v}\big]\dd X\dd Y\nonumber\\
 &-\int\frac{D^s_\lambda u_s\,\overline{D^s_{-\bar\lambda}v_s}}{a_s}\dd X .
 \label{eq:weakp}
\end{align}
For smooth tests the converse follows by taking interior tests first and then arbitrary surface traces:
\[
 K_A(u,\cdot)=0\quad\Longrightarrow\quad
 \eqref{eq:strong-bloch},\ \eqref{eq:bloch-normal-flux},\ \eqref{eq:bloch-dyn}.
\]
Pullback by $Y=z+\chi(z)\zeta(X)$ uses the Jacobian in the volume measure and the inverse-transpose in the gradients. All trace operators below act at $z=0$.

\subsubsection{Energy space and complementary inverse}
For $0<q<1/4$ write $u_n$ for horizontal Fourier coefficients and $\xi_n=n+q$. Complete smooth functions vanishing sufficiently deep in the norm
\[
 \|u\|_q^2=\sum_n\left[\int_{-\infty}^0 R(|u_n'|^2+\xi_n^2|u_n|^2)\dd z+
                         \xi_n^2|u_n(0)|^2\right].
\]
Here $R=\mathcal R(-z)$. Let $V_q$ impose zero traces at $n=\pm1$ only. The missing two coordinates are lifted by $\e^z\cos X,\e^z\sin X$, uniformly bounded in this norm. Use the same complex traces for test functions. At $q=\lambda=0$ use the analogous completion, taking just the derivative norm for the horizontal mean. A derivative in $L^2(R\dd z)$ represents such a mean, by density of compactly supported derivatives integrated up from depth. No mean trace at zero frequency is required.

For any fixed $C_*>0$, the restriction of $K_0$ to $V_q$ has a bounded inverse uniformly for small $q$ and $|\lambda|\le C_*q$. We give the estimates. At $q=\lambda=0$ the $n\ne0$ bulk form is
\[
 B_n(u)=\int R\{|u'|^2+n^2(1-\beta)|u|^2\}\dd z,
 \qquad \beta=\beta(-z),
\]
It bounds $(1-b)$ times the bulk norm. On unit-trace functions its minimum $r_n$ satisfies
\[
 (1-b)|n|\le r_n\le 2n^2/(2|n|-b).
\]
For the lower bound use $R\ge1$ and the unweighted trace inequality. For the upper bound test $\exp(|n|z)$ and use $R\le\exp(-bz)$. Orthogonal splitting in $B_n$ into the minimizing lift and zero-trace functions leaves scalar coefficient $r_n-n^2$ on the trace. For $|n|\ge2$ its absolute value is bounded below by a fixed multiple of $n^2$ since $2|n|-b>3$. For $|n|=1$ just the coercive zero-trace component occurs in $V_q$. These splittings and their inverses are uniformly bounded in the stated norm, since the trace term already controls $n^2|u_n(0)|^2$. Changes in $q,\lambda$ are $O(q+|\lambda|)$ in operator norm on nonzero harmonics, where $|n+q|\asymp |n|$. On the mean use $N_q\ge qD_q$. The flat form there is $N_q+(\lambda-\ii q)^2D_q$, differing from $N_q$ relatively by $O(q)$, with $q^2|u_0(0)|^2\le qN_q$. At $q=\lambda=0$ the mean derivative form is its own Riesz isomorphism.

On the flattened strip the full form differs from the flat one by $O(|A|)$ in these same operator norms, and has a Taylor expansion through degree two in $A$ with uniform $O(|A|^3)$ remainder. Here are the coefficient bounds behind this assertion. The metric, Jacobian and surface coefficients are analytic in $A$ in bounded multiplier norms. The density divided by $R$ and the compressibility factor divided by $\beta$ have the same property: hydrostatic enthalpy in flattened coordinates differs from $-z$ by a bounded analytic perturbation, so \eqref{eq:eos-class} and the integral representation of $\mathcal R$ apply. Material derivatives consist of bounded multiples of the horizontal Bloch and vertical derivatives and the multiplication by $\lambda$. On nonzero modes $\lambda u$ is bounded in the bulk norm (with weight $R\beta$) and trace norm by $O(q)\|u\|_q$. On the mean the bound is $O(\sqrt q)\|u\|_q$ by $N_q\ge qD_q$. At the surface, tangency permits the full derivative of the trace. This requires only tangential trace derivatives. These inequalities also apply to mixed harmonics by weighted Cauchy--Schwarz before Fourier decomposition. The same proof at $q=\lambda=0$ only pairs mean derivatives. A Neumann series now inverts $K_A|_{V_q}$ with uniform bound, including all iterated visits to the mean. It is holomorphic in $\lambda$ on the indicated open window.

Fix a real reference $q_0>0$ and use $\|\cdot\|_{q_0}$ for $|q-q_0|<\eta q_0$ with small fixed $\eta>0$ and $|\lambda|=O(q_0)$. Put $\bar q$ in the conjugated test factors of \eqref{eq:weakp}, keeping $-\bar\lambda$ there. The resulting pencil is holomorphic in $q,\lambda$. On the flat mean, the relative spatial change is at most $|q^2-q_0^2|/q_0^2=O(\eta)$ in the bulk norm $N_{q_0}$. The temporal change is $O(q_0)$ by $N_{q_0}\ge q_0D_{q_0}$. Changes on the nonzero harmonics are $O(q_0)$. The same complementary inverse bounds and Taylor estimates therefore hold throughout each relative disk. The coefficients and inverses are analytic in $A$ in a fixed disk, by analytic continuation of the real multiplier coefficients.

Eliminate $V_q$ in the trial and dual equations, retaining the two trace coordinates in the order $\cos X,\sin X$. Denote the resulting two-by-two matrix by $E(A,q,\lambda)$, dividing each row by its squared basis norm. A kernel reconstructs a weak Bloch solution of the linearized Euler problem via \eqref{eq:weakp} and its algebraic surface equation. The form norm ensures finite bulk and surface perturbation energy. Conversely any such finite-energy solution with that trace regularity satisfies the reduced equation by uniqueness of the complementary inverse. Translation through $\pi$ changes $A$ to $-A$ and acts as $-I$ on the two traces, so that $E$ is even in $A$ and
\[
 E(A,q,\lambda)=E(0,q,\lambda)+A^2 E_2(q,\lambda)+O(A^4).
\]

For $|\lambda|=O(q_0)$ on the relative $q$ disks, the coefficient of $A^2$ has the form
\[
 E_2=E^{\rm dir}_2-r(K_{0,V}^{-1}\ell),\qquad
 E_2^{\rm dir}(q,\lambda)-E_2^{\rm dir}(0,0)=O(q_0).
\]
Here $K_{0,V}$ is the flat complement. The two first-order loads are supported on $n=0,\pm2$ and use flat carrier lifts that vary by $O(q_0)$ in an exponential norm. The $n=\pm2$ exchange changes by $O(q_0)$. On the mean let $B$ be the flat block and $v_*,w_*$ the stationary lifts for the two limiting derivative loads. For the mean load $\int f_0\bar v'\dd z$,
\[
 v_*(z)=\int_{-\infty}^z f_0(r)/R(r)\dd r,\qquad
 \|\ell-B(v_*,\cdot)\|+\|r-B(\cdot,w_*)\|\lesssim\sqrt{q_0}.
\]
The last estimate uses the mean trace cost
$q_0(1+M(q_0)^{-1/2})\lesssim\sqrt{q_0}$ and
\[
 N_{q_0}\ge q_0D_{q_0},\qquad
 q^2\|v_*\|_{L^2(R)}/q_0=O(q_0),\qquad
 |\lambda|^2D_{q_0}[v_*]^{1/2}/\sqrt{q_0}=O(q_0).
\]
In these formulas $M(q_0)=\inf_{v(0)=1}N_{q_0}[v]$. If the localized trial coefficient of the mean load is changed by $O(q_0)$, its pairing with either stationary localized profile changes by $O(q_0)$. In the appropriate trial and dual pairings the difference identity is
\[
 \begin{aligned}
 &r(B^{-1}\ell)
 =r(v_*)+\ell(w_*)-B(v_*,w_*)\\
 &+[r-B(\cdot,w_*)]B^{-1}[\ell-B(v_*,\cdot)] .
\end{aligned}
\]
The first line differs from the stationary value by $O(q_0)$, and the last term is $O(q_0)$ by the two residual bounds. Thus $E_2(q,\lambda)=E_2(0,0)+O(q_0)$.

To determine the sign and normalization of $E_2(0,0)$, let $J=\partial_X$ on the first harmonics, and let $T=\partial_\lambda E(0,0,0)$, where this derivative is taken on the decoupled flat carrier fibers. The unit-trace flat pencil there has scalar symbol $r(D)+D^2$, where $D=\lambda-\ii n$ and $r(D)$ is the outward derivative for the Dirichlet bulk form with potential $n^2+\beta D^2$. Differentiating the unit-trace variational value at $n=\pm1,D=-\ii n$ gives $2D\int R\beta\e^{2z}\dd z$ for the derivative of $r$. The variation of the lift has zero trace and drops out. Hence
\[
 T=-2\left(1+\int R\beta\e^{2z}\dd z\right)J .
\]
This is invertible. A translation of the steady wave gives a stationary nullvector whose Eulerian potential is $u_T=\Phi_X$ evaluated before flattening. Its carrier trace divided by $A$ tends to $\cos X$. Differentiation along the branch gives $u_R=\partial_A\Phi$ at fixed physical coordinates, with carrier trace tending to $\sin X$. In the frame traveling with the unperturbed wave, variation of its speed produces the exact linearized solution with potential $u_R-tC'(A)u_T$ and the corresponding surface displacement. Thus the constant term in the time-polynomial equation gives
\[
 K_A(0)u_R=C'(A)K_A'(0)u_T,\qquad K_A(0)u_T=0
\]
as identities against smooth test functions at $q=0$. Here the prime on the pencil denotes the temporal derivative. The algebraic surface equation may be eliminated even on a time polynomial. Its time derivative is included in $K_A'$. Both potential profiles and their Taylor coefficients decay at depth, since differentiating at fixed physical coordinates merely adds the localized flattening correction.

The coefficient comparison uses only the stationary inverse on the complement. If $P_1$ is the first-harmonic trace projection, then
\[
 \begin{aligned}
 &P_1(u_T/A)=\cos X+O(A),\qquad P_1 u_R=\sin X+O(A),\\
 &C'(A)K_A'(0)u_T=2dA^2 K_0'(0)(\e^z\cos X)+O(A^3),\qquad
 E(A,0,0)=A^2E_2(0,0)+O(A^4).
\end{aligned}
\]
At order $A^2$ the flat complementary-corrected test lifts annihilate all complementary corrections, and the leading right-hand side acts only on the first harmonics. Hence
\[
 E_2(0,0)\cos X=0,\qquad E_2(0,0)\sin X=2dT\cos X,\qquad
 T=-2\Bigl(1+\int R\beta\e^{2z}\dd z\Bigr)J .
\]

\subsection{Spectral realization and algebraic multiplicity}\label{sec:low-complete}
On the product of the form and mass spaces, the quadratic pencil
gives a closed first-order operator. We use the contour
projections of this operator \citep{Kato}.
For $q\ne0$ let $\mathcal H_q$ be the form space of \Cref{sec:interior}. Its temporal mass space $\mathcal M$ is the completion of smooth potentials in
\[
 M_A[u]=\int_{Y<\zeta}\rho\beta_A |u|^2\dd X\dd Y
                   +\int a_s^{-1}|u_s|^2\dd X .
\]
We use the flattened coordinates to identify these spaces for small real $A$. Their mass norms are uniformly equivalent to the corresponding norm at $A=0$. The map from $\mathcal H_q$ into $\mathcal M$ uses both the bulk function and its trace. The two components may be specified independently in the mass completion, by approximating the trace with arbitrarily thin smooth boundary lifts. For the isothermal law the same construction applies at $q=0$ by the weighted estimate below.

Write $K_A(q,\lambda)=B+\lambda G+\lambda^2 M$, where $M$ is the operator of the mass form $M_A$. The coefficient $B:\mathcal H_q\to\mathcal H_q'$ is bounded. Also $G:\mathcal H_q\to\mathcal M'$ is bounded at each fixed $q$, including $q=0$ in the isothermal case. Indeed the bulk cross term from the material derivative is the difference of two first-order pairings. Tangency of $w$ permits integration by parts with no boundary flux in the bulk. The coefficient produced by differentiation is $\nabla\cdot(\rho\beta_A w)=\rho w\cdot\nabla\beta_A$. The ratio of this coefficient to $\rho\beta_A$ is bounded by \eqref{eq:eos-class}, Cauchy's estimate, and boundedness of $\nabla H$. On the surface the same calculation differentiates $w_1^s/a_s$ along the graph. All remaining trial derivatives are controlled by $\mathcal H_q$ and can be paired against mass tests.

The first-order realization acts on $\mathcal H_q\times\mathcal M$ by
\[
 \mathcal L_{A,q}(u,v)=(v,-M^{-1}(Bu+Gv)),\qquad
 u,v\in\mathcal H_q,\quad Bu+Gv\in\mathcal M'.
\]
Smooth pairs with compact depth support belong to the domain by integration by parts in the bulk and on the surface. They are dense in the energy product space. Whenever $K_A(q,\lambda)$ is invertible from $\mathcal H_q$ onto $\mathcal H_q'$, the equation $(\lambda-\mathcal L_{A,q})(u,v)=(f,g)$ has the bounded solution
\[
 K_A(q,\lambda)u=Mg+(G+\lambda M)f,\qquad v=\lambda u-f .
\]
The second resolvent equation gives the domain condition and the
bounded resolvent proves closedness. On a spectral window with a
holomorphic inverse on the complement, the reduced determinant
accounts for every singularity. To see that its zero orders give the
algebraic multiplicities, take a Jordan chain for the first-order
operator. Its first component satisfies \(v_j=\lambda_0u_j+u_{j-1}\).
Substitution in the second component gives the chain equation for
\(K_A\) at \(\lambda_0\), with coefficient \(M\) on \(u_{j-2}\).
Analytic block elimination preserves these chains, and in the
resulting matrix pencil the determinant order is the sum of their
elementary lengths. For operator-valued contour counts, see
\citep{GohbergSigal}.

\begin{proposition}\label{prop:fredholm-transfer}
If the pencil is Fredholm, $\lambda-\mathcal L_{A,q}$ is Fredholm with the same index.
\end{proposition}
\begin{proof}
Define $J_\lambda(f,g)=Mg+(G+\lambda M)f$. The component equations give
\[
 \ker(\lambda-\mathcal L_{A,q})=\{(u,\lambda u):K_A(q,\lambda)u=0\},
 \quad \operatorname{Ran}(\lambda-\mathcal L_{A,q})
       =J_\lambda^{-1}(\operatorname{Ran}K_A).
\]
For the range equality, if $K_Au=J_\lambda(f,g)$, then $v=\lambda u-f$ satisfies $Bu+Gv=M(g-\lambda v)$, which is the domain condition. The range is closed when the pencil is Fredholm. Since $\mathcal H_q$ embeds densely in $\mathcal M$, $M\mathcal M$ is dense in $\mathcal H_q'$. Its image in the finite-dimensional quotient by $\operatorname{Ran}K_A$ is the entire quotient. This gives equality of codimensions.
\end{proof}

Write $\mathbb E_q=\mathcal H_q\times\mathcal M$ for the
form--mass spectral space. At a flat isothermal wave and $\xi=n+q>b/2$, the gravity eigenvalues $\ii C\xi\pm\ii\sqrt{\xi}$ have the same potential profile $e_\xi=\e^{\ii nX+\xi z}$. On their invariant span the datum $(u,\partial_Tu)=(e_\xi,0)$ gives
\[
 u(T)=\e^{\ii C\xi T}[\cos(\sqrt{\xi}T)-\ii C\sqrt{\xi}\sin(\sqrt{\xi}T)]e_\xi .
\]
After normalization by $\|e_\xi\|_q$, its first component has norm $|C|\sqrt{\xi}$ at $T=\pi/(2\sqrt{\xi})$. The times tend to zero as $\xi\to\infty$. Thus the full flat evolution does not define a strongly continuous semigroup in this space. Time evolution below is defined on finite-dimensional Riesz subspaces or through a localized resolvent jump. For the full flat problem the material derivative $\partial_T-C(\partial_X+\ii q)$ enters the physical density and surface energies.

\subsection{The Benjamin--Feir eigenvalues}\label{sec:origin}
Fix a law satisfying \eqref{eq:eos-class}, with \(0<b<1\).
The determinant at \(\lambda-\ii q/2=O(a_*^2)\) gives the
carrier splitting for \(q\asymp a_*\). To determine the sign down to
\(q/a_*=0\) we need the exact \(q^2\) factor obtained from the
translation mode.

\begin{proof}
For the first-harmonic trace map $P_1$, use the two lifts
\[
 p_A=\frac{\Phi_X}{c(\Phi_X)},\qquad
 r_A=\frac{\partial_A\Phi}{s(\partial_A\Phi)},\qquad
 P_1p_A=\cos X,\quad P_1r_A=\sin X .
\]
All derivatives are Eulerian before pullback, and $c,s$ denote the first cosine and sine trace coefficients. By the analyticity and regularity of \Cref{th:branch},
\[
 \begin{aligned}
 &c(\Phi_X)=A+O(A^2),\qquad s(\partial_A\Phi)=1+O(A),\\
 &p_A\to\e^z\cos X,\qquad r_A\to\e^z\sin X\qquad(A\to0).
\end{aligned}
\]
Thus the lifts extend analytically at $A=0$. The complementary space is still $V_q=\ker P_1$. Translation gives
\begin{equation}\label{eq:pnull}
 K_A(0,0)(p_A,v)=K_A(0,0)(v,p_A)=0 .
\end{equation}
This holds in the stationary derivative norm by density.

Write $\lambda=qL_1$, with $L_1$ bounded and possibly complex. Expand
\[
 K_A(q,qL_1)=K_A(0,0)+qK_A^{[1]}(L_1)+q^2K_A^{[2]}(L_1).
\]
Here the test factors use $\bar q$ and $-\bar\lambda$ as in \Cref{sec:interior}. We claim that, in either trial or test variable, the first-order form coupling $p_A$ with the constant potential vanishes. The constant denotes evaluation of the localized coefficient integrals in this claim. To prove it, use $\psi=\Phi_X$ prior to normalization and physical coordinates prior to pullback. The steady Bernoulli relation gives $w\cdot\nabla\psi=-H_X$. Along the surface, $H_X=a_s\zeta'$, and $w$ is tangent. Also $\rho_X=\rho\beta_A H_X$ and $\partial_X w_1=\psi_X$, with these derivatives taken at fixed physical height. Substitution into \eqref{eq:weakp} shows that the coefficient of $q$ in its pairing with $1$ is
\begin{align*}
 &K_A^{[1]}(L_1)(\psi,1)
 ={}-L_1\left(\int_{Y<\zeta}\rho_X+\int\zeta'\right)\\
 &-\ii\left(\int_{Y<\zeta}\partial_X(\rho w_1)+\int w_1|_s\zeta'\right)=0.
\end{align*}
\[
 \int_{Y<\zeta}\partial_X F=-\int F^s\zeta',\qquad
 F\in\{\rho,\rho w_1\},\qquad \rho^s=1 .
\]
The identity follows by truncation below the trough and passage to depth. The reverse pairing follows by adjoint symmetry. Dividing by the phase normalization gives the same identities for $p_A$. For the mean test coefficient and the flat trace minimum,
\[
 |v_0(z)-v_0(0)|\le |z|^{1/2}\|v\|_{q_0},\qquad
 |v_0(0)|\le M(q_0)^{-1/2}\|v\|_{q_0},\qquad M(q_0)\ge q_0 .
\]
Accordingly, on $|q-q_0|<\eta q_0$ with bounded $L_1=\lambda/q$,
\[
 \begin{aligned}
 &\|K_A^{[1]}(L_1)(p_A,\cdot)\|_{V_q'}\qquad \lesssim1,\\
 &\|qK_A^{[2]}(L_1)(p_A,\cdot)\|_{V_q'}\lesssim
 |q|(1+M(q_0)^{-1/2})\lesssim \sqrt{q_0},\\
 &\|K_A(q,qL_1)(p_A,\cdot)\|_{V_q'}\lesssim |q|.
\end{aligned}
\]
The first bound uses the canceled constant mean term and exponential decay of the coefficients, the second uses the trace estimate, and the third uses \eqref{eq:pnull}. The reverse estimates hold in the trial slot. All bounds extend to a fixed complex disk in $A$ by the analytic lift and coefficient extensions.

Use the convention that matrix indices $1,2$ refer to the phase and amplitude traces, respectively. Write $E^{\rm fl}=E(0,q,\lambda)$. We claim
\begin{align}
 &E_{11}-E^{\rm fl}_{11}=O(A^2|q|^2),\nonumber\\
 &E_{12}-E^{\rm fl}_{12},\quad E_{21}-E^{\rm fl}_{21}=O(A^2|q|),\label{eq:phasefact}\\
 &E_{22}-E^{\rm fl}_{22}=A^2[E_2(0,0)]_{22}
                      +O(A^2|q|+A^4).\nonumber
\end{align}
Let $K_{VV}$ be the restriction to $V_q$ and let $\ell_j,r_j$ be the two complementary loads for trial and test, with $j=1,2$ corresponding to $p_A,r_A$. Then
\[
 \begin{aligned}
 &K_A(q,qL_1)(p_A,p_A)=O(q^2),\qquad
 K_A(q,qL_1)(p_A,r_A)=O(q),\\
 &\|\ell_1\|+\|r_1\|\lesssim |q|,\qquad
 \|\ell_2\|+\|r_2\|\lesssim1,\qquad
 \|K_{VV}^{-1}\|\lesssim1,\\
 &|r_1K_{VV}^{-1}\ell_1|\lesssim q_0^2,\qquad
 |r_1K_{VV}^{-1}\ell_2|+|r_2K_{VV}^{-1}\ell_1|\lesssim q_0 .
\end{aligned}
\]
The first line follows from \eqref{eq:pnull} and the skewness of the linear spectral pairing on a real trial. Since $E(-A,q,\lambda)=E(A,q,\lambda)$, Cauchy's estimate on the quotients by $q^2$ and $q$ gives the first two lines of \eqref{eq:phasefact}. For its last line use $E_2(q,\lambda)=E_2(0,0)+O(q_0)$ from \Cref{sec:interior}.

Let $T=tJ$ with $t=-2(1+\int R\beta\e^{2z}\dd z)$ as above and $z_*=\lambda-\ii q/2$. The zeros of the flat carrier fibers follow from the exact surface mode in \Cref{th:factor}. They are $\ii(1+q-\sqrt{1+q})$ and $\ii(-1+q+\sqrt{1-q})$, each simple by the nonzero derivative computed in \Cref{sec:interior}. Factoring each scalar symbol into its simple zero and its analytic unit gives
\[
 E^{\rm fl}=t z_* J+(t q^2/8)I+O(|q|^3+|qz_*|+|z_*|^2).
\]
The amplitude entry of $E_2(0,0)$ is $-2dt$ by the stationary coefficient identity. Substitute $z_*=a_* q Z$. Uniformly for $0<q_0\le K a_*$, the relative disks about $q_0$, and bounded $Z$, equation \eqref{eq:phasefact} therefore yields
\[
 \frac{\det E}{t^2 a_*^2 q^2}
 =Z^2-\left(\frac d4-\frac{q^2}{64a_*^2}\right)+O(a_*).
\]
Divide the two diagonal entries by $tq^2$ and $t a_*^2$, and the off-diagonal entries by $t a_*q$ to form this determinant. The normalized entries tend uniformly to $1/8$, $q^2/(8a_*^2)-2d$, $Z$ and $-Z$, respectively. The two factors of $q$ are thus preserved even when $q/a_*$ tends to zero.

Use the normalized determinant $G=\det E/(t^2 a_*^2q^2)$ and one fixed enclosing circle $\Gamma$ in $Z$. Rouch\'e's theorem and the two contour moments give
\[
 \begin{aligned}
 &S_j=\frac{1}{2\pi\ii}\oint_\Gamma Z^j\partial_ZG/G\,\dd Z,\quad j=0,1,2,\\
 &S_0=2,\qquad \ii\tau=S_1/2,\qquad \Delta=S_2/2-S_1^2/4.
\end{aligned}
\]
In the relative disks, $S_1=O(a_*)$ and $S_2=2(d/4-\kappa^2/64)+O(a_*)$. Reality and reversal compose to $Z\mapsto-\bar Z$ at real $q$, so $\tau,\Delta$ are real. For $\kappa$ near $4\sqrt d$, Cauchy's estimate gives
\[
 \begin{aligned}
 &\partial_\kappa\Delta=-\kappa/32+O(a_*),\qquad
 \Delta=(\kappa_c-\kappa)L_A(\kappa),\\
 &\kappa_c=4\sqrt d+O(a_*),\qquad
 L_A(\kappa_c)=\sqrt d/8+O(a_*)>0,\\
 &E_{11}/(tq^2)=1/8+O(a_*)\quad\Longrightarrow\quad
 \dim\ker E(A,q_c,\lambda_+)=1 .
\end{aligned}
\]
Away from $\kappa_c$, the sign follows from the limiting polynomial. On the unstable arc, $q\partial_q\tau=O(a_*)$ gives
\[
 \partial_q\Im\lambda_\pm=\tfrac12+O(a_*^2)>0,
 \qquad \Re\lambda_\pm=\pm a_*q\sqrt{\Delta}.
\]
Thus each half-band makes a simple loop, and the loops for positive and negative $q$ meet only at zero.

To compute the tangent slopes, keep $A$ fixed. With $\lambda=qL_1$, the two complementary phase loads divided by $q$ tend, in the varying dual norm, to their first-order functionals in the homogeneous stationary space. These limiting functionals act only on the derivative of the mean and on the nonzero harmonics. Indeed the first-order constant cancellation permits the mean difference $v_0(z)-v_0(0)$ to be written as an integral of $v_0'$. The second-order load divided by $q$ tends to zero by the preceding $O(\sqrt{q_0})$ bound. The amplitude loads tend in the same sense to their stationary values. To compare the complement contractions, solve the limiting stationary complement problem for one such load and approximate its solution in the homogeneous norm by compact-depth test functions in the complementary space. For each fixed approximant $v$, $(K_A(q,qL_1)-K_A(0,0))(v,\cdot)$ tends to zero in the reference dual norm. Every term contains $q$ or $q^2$, is supported at bounded depth in this pairing, and costs at most $O(1+M(q_0)^{-1/2})$ on the undifferentiated mean. The approximation error in the stationary form is bounded in the reference dual norm by its homogeneous bound, since the homogeneous norm is controlled by the reference norm. Uniform inversion and boundedness of the other load then prove convergence of the contraction by first sending $q$ to zero and then refining the approximation. This argument is uniform for bounded $L_1$ and on the relative disks. Consequently $E_{11}/q^2$, the off-diagonal entries divided by $q$, and $E_{22}$ have limits at fixed $A$ as $q\to0$ with bounded $L_1$. For the diagonal phase entry use the direct second-order form and the contraction of the two phase loads divided by $q$. This proves convergence of the normalized determinant uniformly on bounded $Z$ and hence of its two simple roots near $q=0$. Their real parts are $\pm(\sqrt d/2+O(a_*))$ in the $Z$ variable. If the derivative along the arcs is taken before the endpoint, applying Cauchy's estimate to the convergent roots on the relative disks gives $q\partial_q Z\to0$. Thus $\lambda_\pm/q$ and $\partial_q\lambda_\pm$ have the same finite limits. This proves the tangent assertion.

Finally on the growing branch the squared real part divided by $a_*^4$ is $\kappa^2\Delta(A,a_*\kappa)$. It converges uniformly on the band to $\kappa^2(d/4-\kappa^2/64)$, with error $O(a_*)$. That polynomial has its unique positive maximum in the band at $\kappa=\sqrt{8d}$. In a fixed small interval about that maximizer, analytic continuation on the relative disks gives the same error through two derivatives in $\kappa$. Strict negativity of the second derivative there and separation of the limiting maximum elsewhere prove uniqueness and the stated location and value.
\end{proof}

\begin{corollary}\label{cor:stable-rectangle}
Under the hypotheses of \Cref{th:poly8}, there are $A_0,q_0>0$ such that, for $0<|A|<A_0$ and $0<q<q_0$, the two carrier eigenvalues have nonzero real parts exactly when $q<q_c(A)$. At $q=q_c(A)$ they coincide and have a one-dimensional eigenspace. For $q>q_c(A)$ they are simple and purely imaginary. On the wedge $|A|\le c q$ for a fixed sufficiently small $c>0$, they satisfy
\[
 \lambda_\pm=\ii q/2\pm\ii q^2/8+O(q^3+A^2).
\]
The classification concerns the two carrier roots in $|\lambda|\lesssim q$.
\end{corollary}
\begin{proof}
Set $\lambda=\ii q/2+q^2 Z$ in the Schur matrix of \Cref{sec:origin}. The flat expansion and \eqref{eq:phasefact} give
\[
 (tq^2)^{-1}E=ZJ+\tfrac18 I+O(q+A^2/q^2)
\]
for bounded complex $Z$. Choose two disjoint fixed discs about $\pm\ii/8$. Taking $c$ and then $q_0$ sufficiently small gives one simple zero in each disc, displaced by $O(q+A^2/q^2)$. The symmetry $Z\mapsto-\bar Z$ preserves each disc. The inner carrier count on $|\lambda|=C_1q$ is two by the phase-rescaled determinant comparison in the proof of \Cref{th:fixed-acoustic}. The comparison uses only \eqref{eq:phasefact} and the flat carrier expansion. Thus the discs exhaust the carrier pair in the wedge. For $q\le |A|/c$ use \Cref{th:poly8} with $K>1/c$.
\end{proof}

\subsection{Carrier block, energy signatures and evolution}\label{sec:carrier-block}

Take $0<q\le Ka_*$, $a_*=|A|>0$, with $K>4\sqrt d$ fixed. The carrier space $\mathcal C_{A,q}$ is the algebraic spectral subspace of $\mathcal L_{A,q}$ for the two roots in \eqref{eq:poly8-form}. Use $c(u),s(u)$ for the cosine and sine coefficients of the first surface trace of the potential $u$. Define
\begin{equation}\label{eq:balanced-carrier-trace}
 \begin{aligned}
 &z_0=\ii\tau,\qquad
 \lambda_0=\ii q/2+a_*qz_0,\qquad
 Z=\frac{\lambda-\ii q/2}{a_*q},\quad
 p(Z)=(Z-z_0)^2-\Delta,\\
 &D_{\rm tr}=\operatorname{diag}(q,a_*),\qquad
 \mathcal T(u,v)=D_{\rm tr}\binom{c(u)}{s(u)},\qquad
 \Delta_0(\kappa)=\frac d4-\frac{\kappa^2}{64},\quad \kappa=q/a_* .
\end{aligned}
\end{equation}

\begin{theorem}\label{th:balanced-carrier}
For sufficiently small $a_*$ there is a basis
$\mathcal F=(W_0,W_1):\mathbb C^2\to\mathcal C_{A,q}$, real analytic in $q>0$, including at $q=q_c(A)$. Uniformly on $0<q\le Ka_*$,
\begin{equation}\label{eq:carrier-normal-form}
 \mathcal F^{-1}\mathcal L_{A,q}\mathcal F
   =\lambda_0 I+a_*q N,\qquad
 N=\begin{pmatrix}0&1\\ \Delta&0\end{pmatrix},\qquad
 S=\mathcal T\mathcal F
   =\begin{pmatrix}0&-8\\1&0\end{pmatrix}+O(a_*).
\end{equation}
The quadratic energy form and its signs on the carrier eigenvectors are
\begin{equation}\label{eq:carrier-signatures}
 \begin{aligned}
 &\mathfrak e(u,v)=B(u,u)+M(v,v),\\
 &\lambda_\pm=\lambda_0\pm\ii a_*q\sqrt{-\Delta}
 \quad(q_c<q\le Ka_*),\\
 &\operatorname{sgn}\mathfrak e(W_+)=-1,
 \qquad \operatorname{sgn}\mathfrak e(W_-)=+1,
 \qquad \mathfrak e(W_0)=0\quad(q=q_c).
\end{aligned}
\end{equation}
Here $B$ and $M$ are the energy forms from \Cref{sec:low-complete}, and $W_\pm$ denotes either eigenvector with the indicated frequency.
\end{theorem}

\begin{proof}
Let $E$ be the Schur matrix with phase and amplitude traces in that order, and use the scalar normalization
\[
 \mathfrak t=-2\Bigl(1+\int_{-\infty}^0R\beta\e^{2z}\dd z\Bigr)<0,
 \qquad
 L(Z)=\mathfrak t^{-1} D_{\rm tr}^{-1}E(A,q,\ii q/2+a_*qZ)D_{\rm tr}^{-1}.
\]
The estimates \eqref{eq:phasefact} give, on a fixed complex disk containing both roots,
\begin{equation}\label{eq:balanced-leading}
 L(Z)=
 \begin{pmatrix}1/8 & Z\\-Z&\kappa^2/8-2d\end{pmatrix}+O(a_*),
 \qquad
 \xi(Z)=\binom{-L_{12}(Z)/L_{11}(Z)}{1}
       =\binom{-8Z+O(a_*)}{1}.
\end{equation}
Let $u(Z)$ solve the complementary equations with trace coordinates $D_{\rm tr}^{-1}\xi(Z)$, and put $W(Z)=(u(Z),(\ii q/2+a_*qZ)u(Z))$. Its only remaining residual is the amplitude trace, proportional to
\[
 f(Z)=L_{22}(Z)-\frac{L_{21}(Z)L_{12}(Z)}{L_{11}(Z)}
      =U(Z)p(Z),\qquad U(Z)=8+O(a_*).
\]
The factor $U$ is holomorphic after removing the zeros of $p$. The estimate for $U-8$ on a fixed enclosing circle follows from \eqref{eq:balanced-leading} and $p(Z)=Z^2-\Delta_0+O(a_*)$. The same estimate inside follows by the maximum principle.

With a positively oriented circle $\Gamma$ enclosing both roots strictly inside this disk, set
\begin{equation}\label{eq:carrier-frame-integral}
 W_j=\frac1{2\pi\ii}\oint_\Gamma
             \frac{(Z-z_0)^{1-j}W(Z)}{p(Z)}\dd Z,
 \qquad j=0,1.
\end{equation}
For $h^2=\Delta\ne0$ let $W_\pm=W(z_0\pm h)$. Then
\[
 W_0=\frac{W_++W_-}{2},\qquad
 W_1=\frac{W_+-W_-}{2h},\qquad
 (\mathcal L_{A,q}-\lambda_0)(W_0,W_1)
       =a_*q(\Delta W_1,W_0).
\]
At $\Delta=0$, the two contour integrals give $W(z_0)$ and $W'(z_0)$. Differentiating the complementary equations and $f(z_0)=f'(z_0)=0$ gives the pencil chain
\[
 K_A(q,\lambda_0)u(z_0)=0,\qquad
 K_A(q,\lambda_0)u'(z_0)
   +a_*q\,\partial_\lambda K_A(q,\lambda_0)u(z_0)=0 .
\]
The first-order realization carries this chain to $(\mathcal L_{A,q}-\lambda_0)W_1=a_*q W_0$. With $\mathcal T W(Z)=\xi(Z)$, evaluation of \eqref{eq:carrier-frame-integral} on the leading vector $(-8Z,1)^{\mathsf T}$ and its $O(a_*)$ remainder yields
\[
 S=\begin{pmatrix}-8z_0&-8\\1&0\end{pmatrix}+O(a_*),
 \qquad \det S=8+O(a_*) .
\]
Thus $\mathcal F$ is a basis in the stated window. The contour formula gives analyticity in each relative complex $q$ disk.

For the energy identity let $\lambda=\ii\omega$, $y=(\omega-q/2)/(a_*q)$, so $Z=\ii y$. The pencil is Hermitian on this axis, so $f(\ii y)$ and $U(\ii y)$ are real there. Directly from $K_A(q,\ii\omega)u=0$,
\begin{equation}\label{eq:carrier-energy-derivative}
 \mathfrak e(u,\ii\omega u)
   =-\omega\,\partial_\omega K_A(q,\ii\omega)(u,u).
\end{equation}
At an eigenvalue, derivatives of the lifted trial and test give zero, since $K_A(q,\ii\omega)$ is Hermitian and $u$ is in its kernel. The value on the lift before differentiation is $K_A(q,\ii\omega)(u(\ii y),u(\ii y))=(\mathfrak t/2) f(\ii y)$, where $1/2$ is the period average of $\sin^2X$. On the roots,
\[
 \frac{\dd}{\dd y}f(\ii y)=-2U(\ii y)(y-\tau),\qquad
 \mathfrak e(u,\ii\omega u)
   =\frac{\omega\mathfrak t}{a_*q}U(\ii y)(y-\tau).
\]
Since $\omega>0$ and $U(\ii y)>0$, this gives \eqref{eq:carrier-signatures}.
\end{proof}

\subsection{Carrier projections and finite-dimensional evolution}\label{sec:carrier-energy}

Retain $a_*=|A|$, $\kappa=q/a_*$ and $0<q\le Ka_*$. Write
\[
 \mathbb E_q=\mathcal H_q\times\mathcal M,\qquad
 \|(u,v)\|_{\mathbb E_q}^2=\|u\|_q^2+\|v\|_{\mathcal M}^2,\qquad
 \gamma(u,v)=\binom{c(u)}{s(u)}.
\]
Let $P_{\rm c}$ be the Riesz projection onto $\mathcal C_{A,q}$.
For the flat mean form set
\begin{equation}\label{eq:energy-mean-cost}
 M_0(q)=\inf_{f(0)=1}N_q[f],\qquad
 L_q=1+M_0(q)^{-1/2}.
\end{equation}
Thus $M_0(q)$ is the static trace minimum denoted by $M(q)$ in \Cref{sec:interior} and~\ref{sec:fixed-amplitude}. In this section $M$ without an argument denotes the temporal mass form.

\begin{theorem}\label{th:carrier-physical-projection}
For a fixed pressure law in \eqref{eq:eos-class}, uniformly on $0<q\le Ka_*$,
\begin{equation}\label{eq:physical-trace-equivalence}
 \gamma:\mathcal C_{A,q}\xrightarrow{\;\cong\;}\mathbb C^2,\qquad
 \|W\|_{\mathbb E_q}\asymp |\gamma W|,\qquad
 \|P_{\rm c}\|_{\mathbb E_q\to\mathbb E_q}\lesssim 1+a_*L_q.
\end{equation}
In the unscaled trace coordinates $\gamma$ the matrix $\mathsf A_{\rm c}=\gamma\mathcal L_{A,q}(\gamma|_{\mathcal C_{A,q}})^{-1}$ satisfies
\begin{equation}\label{eq:physical-carrier-matrix}
 \mathsf A_{\rm c}-\lambda_0 I
  =\begin{pmatrix}
     O(a_*^2q)&q^2/8-2d a_*^2+O(a_*^3)\\
     -q^2/8+O(a_*q^2)&O(a_*^2q)
    \end{pmatrix},
 \qquad
 (\mathsf A_{\rm c}-\lambda_0 I)^2=(a_*q)^2\Delta I .
\end{equation}
In particular the full two-mode Riesz projection is uniformly bounded for $c a_*^2\le q\le Ka_*$ with any fixed $c>0$. For fixed isothermal $b>0$ it is uniformly bounded throughout $0<q\le Ka_*$.
\end{theorem}

\begin{proof}
\emph{Unscaled matrix.}
With $\mathcal F,S,N$ from \eqref{eq:carrier-normal-form} and $D_{\rm tr}=\operatorname{diag}(q,a_*)$,
\begin{equation}\label{eq:physical-matrix-conjugation}
 \begin{aligned}
 &\gamma\mathcal F=D_{\rm tr}^{-1}S,\\
 &\frac{\mathsf A_{\rm c}-\lambda_0 I}{a_*q}
   =D_{\rm tr}^{-1}SNS^{-1}D_{\rm tr},\\
 &SNS^{-1}=\begin{pmatrix}0&-8\Delta_0\\-1/8&0\end{pmatrix}+O(a_*).
\end{aligned}
\end{equation}
This gives \eqref{eq:physical-carrier-matrix} and $\|\mathsf A_{\rm c}\|\lesssim q+a_*^2$. In particular the estimates do not require $q/a_*$ to stay away from zero.

\emph{Stationary lifts and dynamic correction.}
Let $\mathcal Z_\eta$ be the flattened space with norm
\[
 \|f\|_{\mathcal Z_\eta}^2
   =\int R(z)\e^{-2\eta z}(|f|^2+|\nabla f|^2)\dd X\dd z
                                     +\|f^s\|_{H^1(\mathbb T)}^2
\]
for a fixed small $\eta>0$. We use the stationary complement at $q=\lambda=0$ with its mean derivative norm. For a localized load whose mean component annihilates constants, its inverse has a representative in $\mathcal Z_\eta$. Indeed, write the mean load as $\int R g\,\bar f'_0\dd z$, with $g\in L^2(R\e^{-2\eta z}\dd z)$. For a localized zeroth-order load of integral zero, this representation follows by integrating its primitive, after including the trace load in the zero-integral condition. If $u$ is the stationary complementary solution, its flat equation in the mean gives
\[
 u'_0=g-g_A[u],\qquad
 \|g_A[u]\|_{L^2(R\e^{-2\eta z})}
    \lesssim |A|\|u\|_{\mathcal H_0}.
\]
Use the reference hydrostatic form at drift $C(A)$. Its mean stationary block is $N_0$. The nonzero block differs from the drift-one form by $O(A^2)$. The coefficients of the remaining difference decay exponentially. In the mean it acts on the test only through $f'_0$, giving $g_A[u]$. In the nonzero harmonics it gives a weighted dual load. The reference nonzero inverse stays bounded after $\partial_z\mapsto\partial_z+\eta$ by a small perturbation of the forms. For the mean primitive, use
\[
 u_0(z)=\int_{-\infty}^z u'_0(r)\dd r,\qquad
 \|u_0\|_{L^2(R\e^{-2\eta z})}\le \eta^{-1}\|u'_0\|_{L^2(R\e^{-2\eta z})},
\]
which follows from $R(r)\ge R(z)$ for $r\le z$ and convolution with $\e^{-\eta(z-r)}$. These estimates also give $O(|A|)$ weighted differences from the flat stationary lifts.

Let $p_A,s_A$ now denote the stationary lifts with exact traces $\cos X,\sin X$, respectively. The former is the translation lift. The latter is obtained by correcting $r_A$ in the stationary complement. Write $u_{\rm p}(\lambda),u_{\rm s}(\lambda)$ for their dynamic lifts with the same traces and vanishing complementary residual. The first-order phase loads in $q,\lambda$ annihilate a constant mean by \Cref{sec:origin}. Define $P_q,P_\lambda\in\mathcal Z_\eta\cap V_q$ by the stationary inverse applied to the negatives of these loads. They are bounded independently of $q$. Thus for $|\lambda|\le Cq$,
\begin{equation}\label{eq:energy-carrier-lifts}
 \begin{aligned}
 &u_{\rm p}(\lambda)=p_A+qP_q+\lambda P_\lambda+r_{\rm p}(\lambda),\qquad \|r_{\rm p}\|_q\lesssim q^2 L_q,\\
 &u_{\rm s}(\lambda)=s_A+r_{\rm s}(\lambda),\qquad \|r_{\rm s}\|_q\lesssim qL_q .
\end{aligned}
\end{equation}
For these remainder bounds, the localized trial estimate is
\[
 \begin{aligned}
 &|f_0(z)-f_0(0)|\le |z|^{1/2}\|f\|_q,\qquad
 |f_0(0)|\le M_0(q)^{-1/2}\|f\|_q,\\
 &|(K_A(q,\lambda)-K_A(0,0))(U,f)|
       \lesssim qL_q\|U\|_{\mathcal Z_\eta}\|f\|_q,
       \qquad |\lambda|\lesssim q .
\end{aligned}
\]
The phase trial cancels the entire first-order residual, leaving $O(q^2L_q)$. The dynamic complementary inverse of \Cref{sec:interior} then gives \eqref{eq:energy-carrier-lifts}.

\emph{Norm of the inverse trace map.}
Write
\[
 I_{\rm c}=(\gamma|_{\mathcal C_{A,q}})^{-1},\qquad
 I_{\rm c}e=(U_e,U_{\mathsf A_{\rm c}e}),\qquad e=(e_1,e_2)^\mathsf T .
\]
The second component follows from the first row of $\mathcal L_{A,q}$. Insert \eqref{eq:energy-carrier-lifts} into the contour formula \eqref{eq:carrier-frame-integral}, with
\[
 u(Z)=\frac{\xi_1(Z)}{q}\,u_{\rm p}(\lambda)
                               +\frac1{a_*}u_{\rm s}(\lambda).
\]
The terms linear in $\lambda$ give $\mathsf A_{\rm c}e$ after applying $\mathcal L_{A,q}$, or by residues and continuation through the double root. The total remainder on the contour is bounded in $\mathcal H_q$ by $C(qL_q+qL_q/a_*)$. Since $I_{\rm c}=\mathcal F S^{-1}D_{\rm tr}$ and $\|S^{-1}D_{\rm tr}\|\lesssim a_*$, we obtain
\begin{equation}\label{eq:energy-lift-decomposition}
 \begin{aligned}
 &U_e=V_e+R_e,\qquad
 V_e=(p_A+qP_q)e_1+s_Ae_2+P_\lambda(\mathsf A_{\rm c}e)_1,\\
 &\|V_e\|_{\mathcal Z_\eta}\lesssim |e|,\qquad
 \|R_e\|_q\lesssim qL_q|e|.
\end{aligned}
\end{equation}
The flat mass inequality and coefficient equivalence give
\begin{equation}\label{eq:energy-lift-mass}
 \begin{aligned}
 &\|f\|_{\mathcal M}\lesssim q^{-1/2}\|f\|_q,\qquad
 \sqrt q L_q\lesssim1,\\
 &\|U_e\|_q+\|U_e\|_{\mathcal M}\lesssim|e|,\qquad
 \|U_{\mathsf A_{\rm c}e}\|_{\mathcal M}\lesssim(q+a_*^2)|e|.
\end{aligned}
\end{equation}
Here $N_q\ge qD_q$ supplies both inequalities involving $q^{-1/2}$. Together with $|\gamma W|\lesssim\|W\|_{\mathbb E_q}$ this proves the norm equivalence.

\emph{Projection from the full energy space.}
For $X=(u,v)$ and $Y=(\tilde u,\tilde v)$ define the skew-Hermitian form
\begin{equation}\label{eq:carrier-symplectic-form}
 \mathfrak s(X,Y)=M(v,\tilde u)-M(u,\tilde v)+G(u,\tilde u).
\end{equation}
The pencil symmetries give $B^*=B$, $M^*=M$, $G^*=-G$ and
\[
 \mathfrak s(\mathcal L_{A,q}X,Y)+\mathfrak s(X,\mathcal L_{A,q}Y)=0 .
\]
Consequently $\mathfrak s(P_{\rm c}X,Y)=\mathfrak s(X,P_{\rm c}Y)$, by integrating the resolvent identity
$\mathfrak s((z-\mathcal L_{A,q})^{-1}X,Y)
 =-\mathfrak s(X,(-\bar z-\mathcal L_{A,q})^{-1}Y)$
on a contour enclosing the pair, invariant under $z\mapsto-\bar z$.

Here are the bounds needed to evaluate this form. As an operator in the first variable the sesquilinear $G$ obeys
\[
 |G(f,g)|\lesssim\|f\|_q\|g\|_{\mathcal M}+\|f\|_{\mathcal M}\|g\|_q .
\]
Let $V_e^{\,0}=\e^z(e_1\cos X+e_2\sin X)$. By \eqref{eq:energy-lift-decomposition} and stationarity,
\[
 \begin{aligned}
 &\|V_e-V_e^{\,0}\|_{\mathcal Z_\eta}\lesssim (a_*+q)|e|,\qquad
 \|M V_e\|_{\mathcal H_q'}\lesssim L_q|e|,\\
 &\|G V_e\|_{\mathcal H_q'}\lesssim (1+(a_*+q)L_q)|e|.
\end{aligned}
\]
The mean pairing of $G$ at $A=0$ with $V_e^{\,0}$ vanishes for all $q$, by Fourier separation. In the remaining mean pairing an undifferentiated test costs $L_q$ on localized coefficients. Nonzero tests and mean derivative tests cost a bounded factor. The two remainder bounds are
\[
 \|M R_e\|_{\mathcal H_q'}\lesssim L_q|e|,\qquad
 \|G R_e\|_{\mathcal H_q'}\lesssim\sqrt q L_q|e|.
\]
These follow from \eqref{eq:energy-lift-decomposition} and the mass inequality. The same estimates applied with $e$ replaced by $\mathsf A_{\rm c}e$ give
\[
 |\mathfrak s(X,I_{\rm c}e)|\lesssim (1+a_*L_q)\|X\|_{\mathbb E_q}|e|,
 \qquad 0<q\le Ka_*.
\]
On $\mathcal C_{A,q}$ the matrix $Q_{ij}=\mathfrak s(I_{\rm c}e_j,I_{\rm c}e_i)$ satisfies
\begin{equation}\label{eq:carrier-gram}
 Q=\frac{\mathfrak t}{2}\begin{pmatrix}0&1\\-1&0\end{pmatrix}
                          +O(a_*+\sqrt q).
\end{equation}
Indeed $G(V_{e_j}^{\,0},V_{e_i}^{\,0})$ has the indicated stationary flat value. The cross terms with one $R$ are $O(q L_q[1+(a_*+q)L_q])$, those with two are $O(q^{3/2}L_q^2)$, and the terms containing velocities are $O(q+a_*^2)$ by \eqref{eq:energy-lift-mass}. Since $qL_q^2\lesssim1$ and $\mathfrak t\ne0$, the inverse of $Q$ is uniformly bounded. Thus
\[
 P_{\rm c}X=I_{\rm c}Q^{-1}
       \binom{\mathfrak s(X,I_{\rm c}e_1)}{\mathfrak s(X,I_{\rm c}e_2)}
 \quad\Longrightarrow\quad
 \|P_{\rm c}\|_{\mathbb E_q\to\mathbb E_q}\lesssim 1+a_*L_q .
\]
Finally $M_0(q)\ge q$ by $N_q\ge qD_q$. For fixed isothermal $b$,
write $V=e^{-bz/2}f$. The mean derivative identity in
\Cref{sec:low-complete} gives, for $f(0)=1$,
\[
 N_q[f]=\int_{-\infty}^0\left(|V'|^2+
               (q^2+b^2/4)|V|^2\right)\dd z+b/2 .
\]
The unit-trace minimizer is $V=e^{\sqrt{q^2+b^2/4}\,z}$. Hence
$M_0(q)=b/2+\sqrt{q^2+b^2/4}\ge b$. This proves all assertions.
\end{proof}

The carrier skew form can be normalized exactly, as in the symplectic reduction of \citet*{BMV}. Define
\[
 Q_0=\frac{\mathfrak t}{2}\begin{pmatrix}0&1\\-1&0\end{pmatrix},
 \qquad T_0=Q_0^{-1}Q,\qquad J_0=T_0^{-1/2}.
\]
The inverse square root is defined by the analytic series at $I$ in view of \eqref{eq:carrier-gram}. Then
\[
 T_0^*Q_0=Q_0T_0,\qquad
 J_0^*QJ_0=Q_0,\qquad
 \widetilde{\mathsf A}_{\rm c}=J_0^{-1}\mathsf A_{\rm c}J_0,\qquad
 \widetilde{\mathsf A}_{\rm c}^*Q_0+Q_0\widetilde{\mathsf A}_{\rm c}=0 .
\]
Thus the basis $I_{\rm c}J_0$ gives a constant skew form on the two-dimensional carrier subspace, and is uniformly equivalent to the form--mass spectral norm there.

For the polytropic law, \Cref{prop:imp} makes the projection bound explicit:
\[
 \|P_{\rm c}\|_{\mathbb E_q\to\mathbb E_q}\lesssim
 \begin{cases}
 1,&m>1,\\
 1+a_*\sqrt{|\log q|},&m=1,\\
 1+a_*q^{-(1-m)/2},&0<m<1 .
 \end{cases}
\]
The implied constants may depend on the fixed polytropic parameters.

\begin{corollary}\label{cor:carrier-physical-gain}
Equip $\mathcal C_{A,q}$ with the norm of $\mathbb E_q$. For $q\ne q_c$, let $\Pi_\pm^{\rm c}$ be the two single-root projections restricted to that space. Uniformly for sufficiently small nonzero $a_*$,
\begin{equation}\label{eq:carrier-projection-two-regimes}
 \|\Pi_\pm^{\rm c}\|_{\mathbb E_q}\asymp
 \begin{cases}
  a_*/q,&0<q\le\kappa_0 a_*,\\
  |\kappa-\kappa_c(A)|^{-1/2},&0<|\kappa-\kappa_c(A)|<\epsilon ,
 \end{cases}
\end{equation}
where $\kappa_0,\epsilon>0$ are sufficiently small fixed constants. Write
$\mathcal U_{\rm c}(T)=\exp[T(\mathcal L_{A,q}|_{\mathcal C_{A,q}}-\lambda_0 I)]$.
For every fixed $s_0>0$,
\begin{equation}\label{eq:energy-transient-gain}
 \|\mathcal U_{\rm c}(T)\|_{\mathbb E_q}\asymp 1+a_*^2|T|
 \quad
 \begin{cases}
 0<q\le\kappa_0 a_*,\quad |a_*qT|\le s_0,\\
 q=q_c(A),\hfill T\in\mathbb R .
 \end{cases}
\end{equation}
The same comparisons hold for the full single-root Riesz projections
$\Pi_\pm^{\rm c}P_{\rm c}$ whenever $a_*L_q$ is bounded, in particular throughout the collision regime.
\end{corollary}

\begin{proof}
Set $D=\mathsf A_{\rm c}-\lambda_0 I$ and $h^2=\Delta$. By \eqref{eq:physical-trace-equivalence}, it suffices to use a matrix norm on $\mathbb C^2$. Equations \eqref{eq:physical-carrier-matrix} and \eqref{eq:carrier-normal-form} give
\[
 D^2=(a_*q)^2 h^2 I,\qquad
 \|D\|\asymp a_*^2
 \quad\text{for }\ 0<\kappa\le\kappa_0\ \text{or}\ |\kappa-\kappa_c(A)|<\epsilon .
\]
For the first region use $D_{12}=-2d a_*^2+O(\kappa_0^2a_*^2+a_*^3)$. For the second use $D_{21}=-q^2/8+O(a_*q^2)$. Now
\[
 \gamma\Pi_\pm^{\rm c} I_{\rm c}=\tfrac12(I\pm D/(a_*q h)),\qquad
 |h|\asymp
 \begin{cases}
 1,&0<\kappa\le\kappa_0,\\
 |\kappa-\kappa_c(A)|^{1/2},&|\kappa-\kappa_c(A)|<\epsilon .
 \end{cases}
\]
The triangle and reverse triangle inequalities give \eqref{eq:carrier-projection-two-regimes}. For $s=a_*qT$ in the first region,
\[
 \gamma\mathcal U_{\rm c}(T) I_{\rm c}
   =\cosh(sh)I+T\,\frac{\sinh(sh)}{sh} D,\qquad
        1\le\frac{\sinh(sh)}{sh}\le C_{s_0}.
\]
At the collision the matrix is $I+TD$. In both cases its determinant equals one, and its trace-free part has norm comparable to $a_*^2|T|$. These two facts give the lower bound in \eqref{eq:energy-transient-gain}. The same formulas give the upper bound. The full Riesz estimate follows from
\[
 \|\Pi_\pm^{\rm c}\|_{\mathbb E_q}\le
 \|\Pi_\pm^{\rm c}P_{\rm c}\|_{\mathbb E_q\to\mathbb E_q}
 \le \|\Pi_\pm^{\rm c}\|_{\mathbb E_q}\|P_{\rm c}\|_{\mathbb E_q\to\mathbb E_q}.
\]
\end{proof}

\subsection{Analytic refinement at fixed isothermal compressibility}\label{sec:bf}
Fix $b\in(0,1)$ and write $d=(2-b)/(4-b)$. At the flat point the carrier roots are
\[
 \lambda_+=\ii(1+q-\sqrt{1+q}),\qquad
 \lambda_-=\ii(-1+q+\sqrt{1-q}),
\]
by \Cref{th:factor,prop:gap}. Their squared half-difference is
$-q^4/64+O(q^6)$.

\begin{theorem}\label{th:bf}
Fix the isothermal law and $0<b<1$. For sufficiently small $|A|+|q|$, a fixed disk about $\lambda=0$ contains exactly two eigenvalues counted algebraically. The Riesz subspace admits a basis analytic in $(A,q)$. The eigenvalues are
\[
 \lambda_{1,2}=\ii q F(A^2,q^2)\pm\sqrt{q^2 J(A^2,q^2)},
 \quad
 F=\tfrac12+O(A^2+q^2),\qquad
 J=\tfrac d4 A^2-\tfrac{q^2}{64}+O((A^2+q^2)^2),
\]
with $F,J$ real analytic. The figure-eight band and its maximum satisfy
$q_c=4\sqrt d\,|A|+O(|A|^3)$ and
$\max\Re\lambda_+=dA^2+O(A^4)$.
\end{theorem}

\begin{proof}
At fixed $b$ the vertical mean is controlled at $q=0$, since for $V=\e^{-bz/2}u_0$,
\[
 \int_{-\infty}^0\e^{-bz}|u_0'|^2
 =\int_{-\infty}^0(|V'|^2+b^2|V|^2/4)+(b/2)|V(0)|^2 .
\]
Cutoff and completion justify the identity. Thus the $\mathcal H_q$ norms near zero are equivalent on a fixed space and the continued pencil is holomorphic in $(A,q,\lambda)$. The inverse on the two-trace complement in \Cref{sec:interior} is bounded at the origin and persists in a fixed spectral disk. The reduced determinant starts with $\lambda^2\det T$ at $A=q=0$, where $T$ is invertible. The argument principle and \Cref{sec:low-complete} give exactly two eigenvalues, with a resolvent elsewhere in the disk. Integrating it on the boundary gives an analytic Riesz projection. Its images of the two flat carrier vectors give an analytic basis.

Weierstrass preparation gives the monic quadratic $(\lambda-\Lambda)^2-\mathcal D$. The half-period translation makes both coefficients even in $A$. Reality and reversal give $\Lambda=\ii q F(A^2,q^2)$ and make $\mathcal D$ even in $q$. At $q=0$ translation gives a zero root and the $\lambda\mapsto-\lambda$ symmetry forces a double zero, so $\mathcal D=q^2J(A^2,q^2)$. Both $F$ and $J$ are real. The flat roots give $F(0,0)=1/2$ and $J(0,q^2)=-q^2/64+O(q^4)$. Along $q=\kappa|A|$, the two roots of \Cref{th:poly8} are in the fixed disk and exhaust the count. Matching their squared half-difference gives $\partial_{A^2}J(0,0)=d/4$. The simple zero of $J$ and the simple maximum of $q^2J$ give
$q_c^2=16dA^2+O(A^4)$ and $q_{\rm peak}^2=8dA^2+O(A^4)$, respectively. The imaginary part is strictly monotone on each unstable half-band by $\partial_q(qF)=1/2+O(A^2+q^2)$.
\end{proof}

\FloatBarrier
\section{Acoustic spectra and the four-mode limit}\label{chap:acoustic}

\subsection{Fixed-compressibility spectral windows}\label{sec:fixed-b-windows}
For fixed isothermal compressibility the count follows from
\Cref{th:bf}. We first count the polytropic eigenvalues in a window
of radius \(O(\sqrt q)\).

\subsubsection{Polytropes: fixed-index acoustic windows}
Use the polytropic law with $m=1/(\gamma-1)>0$. In dimensionless coordinates write
\[
 \nu_j(q)=\omega_j(q)^2/q,\qquad \nu_j^*=1+2j/m
\]
for the flat vertical eigenvalues of \Cref{th:ladder}. In particular $\nu_0(q)=1$ and $\nu_j(q)=\nu_j^*+O_{m,b,j}(q)$ for fixed $j$. The frequencies here use the units of \Cref{sec:model}.

Supplement~S5 tracks separated roots with error \(O(A^2)\) under
\(|A|\lesssim q\), or on the acoustic disks with \(A^2\lesssim\sqrt q\).
The result below allows a fixed small nonzero \(A\) as \(q\downarrow0\).

\subsubsection{Acoustic count at fixed amplitude}\label{sec:fixed-amplitude}
Let \(M(q)=\inf_{v(0)=1}N_q[v]\) for the polytrope.
By \Cref{prop:imp}, \(q/M(q)\to0\). Rescaling the exact translation
coordinate gives a bounded carrier inverse without a smallness
condition on \(A^2/\sqrt q\).

\begin{theorem}\label{th:fixed-acoustic}
Fix $m,b$, with $m>0$ and $0<b<1$, and fix $J\ge0$ and $S$ with $\sqrt{\nu_J^*}<S<\sqrt{\nu_{J+1}^*}$. There are $A_J,q_J>0$ such that for $|A|\le A_J$ and $0<q<q_J$ the disk
\[
 |\lambda-\ii C(A)q|<S\sqrt q
\]
contains precisely $2+2(J+1)$ eigenvalues with algebraic multiplicity. Two are carrier eigenvalues in $|\lambda|\le C_1q$, with a fixed $C_1$ independent of $q,A$. The other eigenvalues are simple and imaginary, and obey
\begin{equation}\label{eq:fixed-acoustic}
 \lambda_{j,\pm}(A,q)=\ii C(A)q\pm\ii\omega_j(q)
          +O_{J,m,b}\!\left(\sqrt q\,\frac{q}{M(q)}\right),
 \qquad 0\le j\le J.
\end{equation}
In particular the count and the limits of each listed pair divided by $\sqrt q$ hold as $q\downarrow0$ with any $0<|A|\le A_J$ fixed. For fixed nonzero $A$ these windows contain the unstable carrier pair for all sufficiently small $q$.
\end{theorem}
\begin{proof}
Use the pencil on the space in \Cref{sec:low-complete}. Start
with \(C_1q\le|\lambda|\le(S+1)\sqrt q\), enlarging \(S+1\) slightly
if needed to cover the disks. For the estimates put \(r=q+|\lambda|\).
Split the potential into the mean, the trace lifts \(p_A,r_A\) of
\Cref{sec:origin}, and the nonzero harmonics \(W_*\) with vanishing
first-harmonic traces. The phase lift \(p_A\) may have a mean
component. The trace constraints still make the sum direct.
The flat block on \(W_*\) is invertible by the bulk and trace
decomposition in \Cref{sec:interior}. Since the undifferentiated
nonzero harmonics are controlled in the form norm, this block
changes by \(O(|A|+q+|\lambda|)\). Eliminate \(W_*\) first.

Write \(B_c\) for the carrier trace block after eliminating
\(W_*\) and retaining the mean. At \(A=0\) it is
\(t(\lambda-\ii q/2)J+O(r^2)\), where \(tJ=T\) as in
\Cref{sec:interior}. Its difference from the flat block satisfies
\[
 (B_c-B_c^{\rm fl})_{11}=O(A^2r^2),\qquad
 (B_c-B_c^{\rm fl})_{12},(B_c-B_c^{\rm fl})_{21}=O(A^2r),
 \qquad
 (B_c-B_c^{\rm fl})_{22}=O(A^2).
\]
The argument parallels \eqref{eq:phasefact} and uses only the inverse on $W_*$. The exact phase vector has zero stationary pairing with every test. Its direct diagonal pairing starts at order $r^2$ because the linear spectral terms are skew on real arguments. Its loads on $W_*$ are $O(r)$ in either slot, by localization and the nonzero-mode norm. The off-diagonal direct pairing starts at order $r$, and the eliminated off-diagonal term has one phase load. These bounds apply for complex $A$ by analytic continuation of the real coefficient expressions and lifts. The half-period shift acts by $-I$ on the two retained traces and preserves $W_*$. Consequently the three bounded quotients are even in $A$, and subtracting the flat value costs $O(A^2)$ by Cauchy's estimate.

Use $D_r=\operatorname{diag}(r^{-1},1)$ for both carrier slots. The rescaled matrix $D_r B_c D_r$ has bounded phase entry, amplitude entry $O(r^2+A^2)$, and off-diagonal entries
\[
 t(\lambda-\ii q/2)/r+O(r+A^2),
 \qquad -t(\lambda-\ii q/2)/r+O(r+A^2).
\]
For large fixed $C_1$ we have $|\lambda-\ii q/2|/r\ge c_1>0$. The determinant is therefore bounded away from zero for all sufficiently small $A,q$ in the annulus. The rescaled inverse is uniformly bounded. The scaling uses $|\lambda|$ only to prove bounds. The original blocks and their inverses are holomorphic in $\lambda$ wherever they are defined.

Use on the mean the norm $N_q^{1/2}$. The phase-to-mean and mean-to-phase couplings, divided by $r$, are $O(|A|)$ as operators in these norms. To check this before eliminating $W_*$, expand the form on the phase lift in the two spectral variables $q,\lambda$. The zeroth-order term vanishes. The linear terms that pair with a constant mean vanish separately in $\lambda$ and $q$, by the mass-flux identity of \Cref{sec:origin}. For a mean test $v$, use $v(z)-v(0)=\int_0^z v'(s)\dd s$ in those linear terms. The remaining estimate costs at most $C r\sqrt{N_q[v]}$, by exponential localization and $R\ge1$. The quadratic spectral terms cost at most $Cr^2(1+M(q)^{-1/2})\sqrt{N_q[v]}$, which is $O(r)\sqrt{N_q[v]}$ since $r=O(\sqrt q)$ and $M(q)\ge q$. The pairing with a mean test vanishes identically at $A=0$. Analyticity gives the extra factor $|A|$ in these estimates. Elimination through $W_*$ preserves them since the phase load to $W_*$ is $O(r)$ and the $W_*$ coupling with the mean is $O(A)$. The amplitude-to-mean and mean-to-amplitude loads are $O(A)$ without rescaling, by the uniformly bounded full form in this frequency window and flat Fourier decoupling.

The mean diagonal differs from the flat hydrostatic form
\[
 B_m^{C}=N_q+(\lambda-\ii Cq)^2D_q
\]
by a localized coefficient perturbation of size $O(|A|)$ in the mean norm before either elimination. To see the localization, subtract the hydrostatic state with relative velocity $(-C,0)$. The density and sound-speed ratios, the derivatives of the steady potential, and the flattening coefficients then differ by exponentially decaying functions of depth, with boundary coefficients at $z=0$. This follows from the steady weighted norm and \eqref{eq:eos-class}. In the off-diagonal blocks any horizontally constant coefficient from this reference form pairs the mean with no nonzero harmonics. The nonflat phase lift is itself exponentially localized. Its weighted coefficients in constant-test pairings decay because the steady weight satisfies $\delta>b$. After both eliminations the scalar problem on the mean thus has form
\begin{equation}\label{eq:fixed-Schur}
 B_m^{C}+\mathcal B_A,\qquad
 \|\mathcal B_A\|_{N_q\to N_q'}\le C|A| .
\end{equation}
The correction from $W_*$ uses two $O(A)$ couplings. The correction from the carrier block uses two $O(A)$ rescaled couplings and its bounded rescaled inverse. In particular, neither correction has a growing power of $q^{-1}$.

Let $f_j$ be a flat mode with $N_q[f_j]=1$ and $D_q$ eigenfrequency $\omega_j(q)$, where $j\le J$. In terms of $x=-z$, it solves the scalar initial-value equation
\[
 f_{j,xx}+\beta(x) f_{j,x}=(q^2-\omega_j(q)^2\beta(x))f_j,\qquad
 f_{j,x}(0)=-\omega_j(q)^2 f_j(0).
\]
Here $\beta(x)=\beta(H)|_{H=x}>0$. Since $\omega_j(q)^2=O_J(q)$, the integrating factor for the damped derivative equation and Gronwall's inequality give
\[
 |f_j(x)|\le C\e^{C\sqrt q\,x}|f_j(0)|,\qquad
 |f_{j,x}(x)|\le Cq(1+x)\e^{C\sqrt q\,x}|f_j(0)|.
\]
For the first bound, apply the integral inequality to $|f_j|+q^{-1/2}|f_{j,x}|$, using that the evolution of the homogeneous derivative equation has modulus at most one in the direction of increasing $x$. The second bound then follows by integrating the derivative equation once more. Also $|f_j(0)|\le M(q)^{-1/2}$ by unit-trace minimization.

Set $\epsilon(q)=\sqrt{q/M(q)}$. In pairings against exponentially localized coefficients, the derivatives $f_j'$ and $q f_j$, and the temporal factor $\lambda f_j$, have size $O(\epsilon(q))$. This statement holds in exponentially weighted bulk norms and at the surface for the temporal and horizontal factors. We spell out how it applies to the eliminated terms. The direct perturbation of the mean form on one slot $f_j$ has dual norm $O(\epsilon(q))$, and on both slots $f_j$ it is $O(\epsilon(q)^2)$, since each factor is a spatial or material derivative and the coefficient difference is localized. The loads from the mean vector $f_j$ on $W_*$ and on the amplitude trace are $O(\epsilon(q))$ in either direction. For the phase trace divided by $r$, the stationary contribution vanishes, the linear terms use $f_j'$ and $f_j(x)-f_j(0)$, and the quadratic terms have a remaining factor $r$ multiplying $f_j$. The displayed profile bounds make this rescaled load $O(\epsilon(q))$ as well. The $W_*$ correction to this load uses a bounded phase load after rescaling and the $O(\epsilon(q))$ load on $W_*$. These statements hold for the dual loads by the same estimates. Thus both inverse contractions preserve the bounds
\begin{equation}\label{eq:fixed-mode-bounds}
 \|\mathcal B_A(f_j,\cdot)\|_{N_q'}+
 \|\mathcal B_A(\cdot,f_j)\|_{N_q'}=O(\epsilon(q)),
 \qquad |\mathcal B_A(f_j,f_j)|=O(\epsilon(q)^2).
\end{equation}
The localization constants are uniform for small $A$ and the finitely many indices. The exponential factor in the profile bound is absorbed by the fixed localization rate once $q$ is small.

Use $s=(\lambda-\ii Cq)/\sqrt q$. In the complement of a fixed flat mode $f_j$, the flat mean inverse is uniformly bounded in separated small $s$-disks about $\pm\ii\sqrt{\nu_j^*}$. The gaps follow from \Cref{th:ladder}, using the fixed-index limits and monotonic ordering of the remaining levels. Estimate \eqref{eq:fixed-Schur} preserves the inverse for $|A|\le A_J$. Its scalar Schur complement on $f_j$ is
\[
 1+s^2/\nu_j(q)+O(\epsilon(q)^2).
\]
Indeed the direct term and both complementary loads have the bounds \eqref{eq:fixed-mode-bounds}. The estimate is uniform through the contours. Rouch\'e's theorem gives exactly one root per disk and the shift in \eqref{eq:fixed-acoustic}. Each disk is preserved by $\lambda\mapsto-\bar\lambda$ at real parameters, so each simple root is imaginary. Outside these disks and inside $|s|\le S$ in the annulus, the flat mean form is uniformly invertible. Equation \eqref{eq:fixed-Schur} then excludes all additional roots, by making $A_J$ small relative to these finitely many gaps.

It remains to count $|\lambda|<C_1q$. Use the carrier matrix $E$ with the full complement eliminated as in \Cref{sec:origin}. The inverse estimates hold throughout this disk. On the circle $|\lambda|=C_1q$, rescale both phase coordinates by $q^{-1}$. The phase entry is $O(1)$ by \eqref{eq:phasefact} and the flat Taylor expansion. The amplitude entry is $O(A^2+q^2)$. The off-diagonal entries are $\pm t(\lambda-\ii q/2)/q+O(q+A^2)$. The resulting determinant differs from $t^2(\lambda-\ii q/2)^2/q^2$ by $O(A^2+q)$, with constants depending on $C_1$. Hence Rouch\'e's theorem counts exactly two carrier zeros. All the Schur reductions used in the proof have holomorphic complementary inverses, so the energy realization gives the asserted spectral count including algebraic multiplicities. For fixed nonzero $A$ and sufficiently small $q$, the carrier roots of \Cref{th:poly8} lie in this inner disk and are unstable as a pair.
\end{proof}

By \Cref{prop:imp}, the error bound in \eqref{eq:fixed-acoustic} has order $q^{3/2}$ for $m>1$, $q^{3/2}\log(1/q)$ for $m=1$, and $q^{m+1/2}$ for $0<m<1$. The bound \eqref{eq:fixed-acoustic} gives a vanishing relative error as $q\downarrow0$ independently of $q/|A|$.

The amplitude bound in \Cref{th:fixed-acoustic} depends on the
highest vertical index.

\subsection{The whole acoustic cluster in a fixed frequency window}\label{sec:cluster}
We count the polytropic acoustic spectrum in a fixed frequency
interval. A frequency-dependent energy and a definite crossing
argument give the count and confinement to the imaginary axis.
The amplitude bound is independent of the number of modes in
the window.

\begin{theorem}\label{th:uniform-cluster}
Fix a polytropic law with $m>0$ and $0<b<1$. There are $A_0,q_0,\Omega_0>0$ and $C_1>0$ such that for real $|A|\le A_0$, $0<q<q_0$, the following assertions hold.
\begin{enumerate}
\item In the disk $|\lambda-\ii C(A)q|<\Omega_0$, the two carrier eigenvalues in $|\lambda|<C_1q$ are the only possible nonimaginary spectrum. Outside that inner disk the spectrum in the fixed disk is discrete, imaginary and semisimple. For $q>0$ sufficiently small at fixed nonzero $A$, the carrier pair is the unstable pair of \Cref{th:poly8}.
\item Fix $0<\Omega<\Omega_0$. On each side of the intrinsic imaginary frequency axis, count all eigenvalues with algebraic multiplicity in
\[
 \lambda=\ii(C(A)q+s),\qquad
       \pm s\in(Hq,\Omega),
\]
where $H>C_1+2$ is fixed. Denote these counts by $\mathcal C_\pm(A,q;\Omega)$. Then
\begin{equation}\label{eq:acoustic-weyl}
 \mathcal C_\pm(A,q;\Omega)=\frac{m\Omega^2}{2q}+O(1),
 \qquad q\downarrow0 ,
\end{equation}
uniformly for $|A|\le A_0$ and for $\Omega$ in compact subintervals of $(0,\Omega_0)$. The interval convention at $\Omega$ is the open interval.
\end{enumerate}
\end{theorem}

\subsubsection{Frequency-dependent form bound}
We prove the first assertion on a slightly larger reference annulus $c_1q\le|\lambda|\le 2\Omega_0$, with $c_1$ large and $\Omega_0$ small. Estimates involving disks or derivatives will be used strictly inside this annulus. Put $r=q+|\lambda|$. For the horizontal mean use the quadratic norm
\begin{equation}\label{eq:nr}
 \|v\|_{q,r}^2=N_q[v]+r^2D_q[v].
\end{equation}
For each $q>0$ this is equivalent to $N_q$, with equivalence constants allowed to depend on $q,r$. The static, horizontal and temporal factors $v'$, $qv$ and $rv$ are bounded in $L^2(R)$, $L^2(R)$ and $L^2(R\beta)$ respectively by this norm. The last factor also has its surface value bounded. In particular the estimates do not require $|\lambda|=O(\sqrt q)$. Use the earlier nonzero-mode norms for the other horizontal modes.

Eliminate $W_*$ of \Cref{sec:fixed-amplitude} and retain the mean together with $p_A,r_A$. Let $B_c$ be the trace block. With $D_r=\operatorname{diag}(r,1)$,
\[
 \begin{aligned}
 &D_r^{-1}(B_c-B_c^{\rm flat})D_r^{-1}=O(A^2),\\
 &D_r^{-1}B_cD_r^{-1}
 =\begin{pmatrix}
   O(1)&t(\lambda-\ii q/2)/r+O(r+A^2)\\
   -t(\lambda-\ii q/2)/r+O(r+A^2)&O(r^2+A^2)
   \end{pmatrix},\\
 &|\lambda|\ge c_1q \quad\Longrightarrow\quad
 \|(D_r^{-1}B_cD_r^{-1})^{-1}\|\lesssim1 .
\end{aligned}
\]
Here $tJ=T$ as in \Cref{sec:interior}. The inverse of the $W_*$ block is uniformly bounded by the flat nonzero-mode gaps and small coefficient perturbations. Write $z_*=\lambda-\ii C(A)q$. Elimination of the trace block gives
\begin{equation}\label{eq:mean-uniform}
 \mathcal S_A(\lambda)=N_q+z_*^2D_q+\mathcal B_A(\lambda),
 \qquad
 \|\mathcal B_A(\lambda)\|_{(q,r)\to(q,r)'}\le C|A|.
\end{equation}
The direct mean difference is $O(A)$ in the norm \eqref{eq:nr}, and the amplitude-to-mean and $W_*$-to-mean loads are $O(A)$. For the phase-to-mean load the successive bounds are
\begin{center}
\begin{tabular}{@{}ll@{}}
\toprule
Term & Bound and trace identity \\
\midrule
Stationary & $0$ \\
Linear & $Cr\|v\|_{q,r}$,\quad $v(x)-v(0)=\int_0^x v'(s)\dd s$ \\
Quadratic & $Cr\|v\|_{q,r}$,\quad $r|v(0)|\le\|v\|_{q,r}$ \\
\bottomrule
\end{tabular}
\end{center}
The linear replacement uses the two constant-mean cancellations of \Cref{sec:origin}. The flat phase-to-mean load vanishes, so analyticity supplies an additional factor $|A|$ in both trial and test estimates. Thus the scaled trace coupling is $O(A)$ before and after eliminating $W_*$. In \eqref{eq:mean-uniform} its contraction is $O(A^2)$, and the direct mean difference is $O(A)$.

For the localized estimate take $\delta_1>0$ small and independent of $q,r$, and put
\[
 \mathcal I_{q,r}[v]=\int_0^\infty \e^{-\delta_1 x}R(-x)
          \big(|v'|^2+q^2|v|^2+r^2\beta(x)|v|^2\big)\dd x
         +r^2|v(0)|^2 .
\]
At real $A,q$, the diagonal estimate strengthens to
\begin{equation}\label{eq:loc-bnd}
 |\mathcal B_A(\lambda)(v,v)|\le C|A|\mathcal I_{q,r}[v].
\end{equation}
Indeed the direct perturbation has a coefficient difference exponentially localized in depth after subtracting the reference drift $C(A)$. The mean-to-nonzero couplings against that reference have no horizontally constant contribution. The $W_*$ and rescaled amplitude loads thus satisfy the stronger bound $C|A|\mathcal I_{q,r}[v]^{1/2}$, by putting the depth weight on the mean factor in each product. The same holds for the rescaled phase load. In its first-order contribution, the integral of $v'$ giving $v(x)-v(0)$ is controlled locally by Cauchy--Schwarz with weight $\e^{-\delta_1 x}R(-x)$. Its resulting growth factor is absorbed by the more rapid decay of the coefficients. The second-order term uses $r|v(0)|$ and the same local difference estimate. All profiles in the phase and amplitude lifts decay exponentially, and their differences from flat values and the perturbation of the basic coefficients are $O(A)$ in their weighted norms. Elimination through $W_*$ preserves the improved trace load bounds. Contracting two loads and adding the direct mean difference proves \eqref{eq:loc-bnd}.

\subsubsection{Imaginary spectrum and crossing signature}
For each $q>0$ the form $D_q$ is compact relative to $N_q$ by the compactness argument of \Cref{th:ladder}. Relative to $N_q+r^2D_q$, the pencil in \eqref{eq:mean-uniform} is the identity plus a compact operator and a perturbation of norm at most $C|A|$. Thus it is Fredholm of index zero for small $A$. Although the Hilbert norm used for estimates varies with $r$, it is equivalent at fixed $q$ to $N_q$, where the operator family is holomorphic. There are invertible points off the imaginary axis by a perturbation of the positive flat form, for example at $\lambda$ real positive with $|\lambda|/q$ sufficiently large and $|\lambda|<\Omega_0$. Analytic Fredholm theory therefore gives a discrete set of roots in the reference annulus. On its complement the resolvent of the first-order realization follows from \Cref{sec:low-complete}.

Suppose $\mathcal S_A(\lambda)v=0$ for a nonzero mean vector in the smaller annulus $C_1q\le|\lambda|$ and $|z_*|<\Omega_0$. Here $C_1$ is chosen sufficiently larger than $c_1$, and $\Omega_0$ can be decreased to give room for complex circles. From \eqref{eq:mean-uniform},
\begin{equation}\label{eq:angle-control}
 |N_q[v]+z_*^2D_q[v]|\le C|A|\big(N_q[v]+r^2D_q[v]\big).
\end{equation}
Since $r\asymp |z_*|$, the triangle inequality first gives $N_q[v]\asymp |z_*|^2D_q[v]$. Dividing by $|z_*|^2D_q[v]$ shows that $z_*/|z_*|$ lies within $O(|A|)$ of $\ii$ or $-\ii$. In particular $|\Im z_*|\asymp r$ and $|\Re\lambda|=O(|A|)r$.

The adjoint relation for \eqref{eq:weakp} at real $q$ is $K_A(\lambda)^*=K_A(-\bar\lambda)$. It passes to each Schur complement in its fixed decomposition into the mean, the trace lifts, and $W_*$. In particular $\mathcal B_A(\ii y)$ is Hermitian for real $y$. On a disk of radius $c r$ about $\ii\Im\lambda$, with fixed small $c$, the estimate \eqref{eq:mean-uniform} applies and its norms are comparable to the reference norm \eqref{eq:nr}. Cauchy's derivative estimate gives
\[
 |\Im\mathcal B_A(\lambda)(v,v)|
     \le C |A|\,|\Re\lambda|\, r^{-1}\big(N_q[v]+r^2D_q[v]\big).
\]
The imaginary part of the flat pairing is $2\Re\lambda\,\Im z_*\,D_q[v]$. Using \eqref{eq:angle-control}, if $\Re\lambda\ne0$ the two estimates would give $2|\Im z_*|\le C |A|r$, impossible for small $A$. Thus every root in this annulus is imaginary.

At an imaginary root $\lambda=\ii(Cq+s)$, the same pairing and Cauchy estimate yield, for any nonzero $v$ in its kernel,
\[
 \frac{\dd}{\dd s}\mathcal S_A(\ii(Cq+s))(v,v)
      =-2sD_q[v]+O(|A||s|D_q[v]).
\]
The derivative is negative for $s>0$ and positive for $s<0$. The restriction of the derivative to the kernel is definite. Eliminating the orthogonal complement of that kernel locally gives a reduced pencil with invertible first derivative at the zero. Thus each eigenvalue is semisimple and its algebraic multiplicity is the dimension of its kernel. This argument also fixes the change of the negative index at an imaginary root. In the remaining inner disk, the carrier count on $|\lambda|=C_1q$ is exactly two by the last paragraph of the proof of \Cref{th:fixed-acoustic}, whose inner-disk argument has no dependence on $J$. This proves the confinement and the count of possible nonimaginary roots.

\subsubsection{Counting the imaginary branches}
Let $n_-(B)$ denote the number of negative eigenvalues of a self-adjoint form, counted with multiplicity relative to a positive form norm. The mean forms at imaginary $\lambda$ have only finitely many negative directions. This follows from \eqref{eq:mean-uniform} relative to \eqref{eq:nr}, since $D_q$ is compact and the perturbation has small norm. At $s=\pm Hq$, \eqref{eq:mean-uniform} and $N_q\ge qD_q$ give strict positivity for small $q$. By the definite derivative on each kernel, the negative index increases by the multiplicity at each crossing as $|s|$ increases from $Hq$. Consequently
\begin{equation}\label{eq:spectral-flow-count}
 \mathcal C_\pm(A,q;\Omega)=n_-(\mathcal S_A(\ii(Cq\pm\Omega))).
\end{equation}
A root exactly at the outer endpoint is excluded on both sides of this equality. The negative index there counts crossings strictly before the endpoint since the kernel crossing in the outward direction is strictly negative.

First count the flat modes on the depth tail $x>T$ with Dirichlet data at $T$, for fixed $T\ge0$. For a frequency $\sigma>0$, denote it by
\[
 n_-^T(q;\sigma):=n_-\big(N_q-\sigma^2D_q\text{ on }x>T,\ v(T)=0\big).
\]
No surface mass occurs in this Dirichlet tail. With the polytropic depth offset $\ell=m/b$, set $y=q(x+\ell)$ and $t=q(T+\ell)$. Up to a positive factor the form on $y>t$ is
\[
 \int_t^\infty y^m(|F'|^2+|F|^2)\dd y
     -\frac{m\sigma^2}{q}\int_t^\infty y^{m-1}|F|^2\dd y .
\]
On $(0,\infty)$ with natural endpoint at zero, the Laguerre basis in \Cref{th:ladder} gives the count $m\sigma^2/(2q)+O(1)$ exactly to within an integer rounding error. Restricting to $F(t)=0$ changes a finite negative index by at most one, and splits the form at $t$. On $(0,t)$ rescale $y=t u$. After division by $t^{m-1}$ the derivative form is $\int_0^1 u^m|F'|^2\dd u$, and the magnitude of the mass coefficient is $m\sigma^2 t/q=m\sigma^2(T+\ell)$, fixed as $q$ tends to zero. For a bound uniform in $T$, use $y=qv$ on the left instead. After a common factor is removed the form on $0<v<T+\ell$ is
\[
 \int_0^{T+\ell}v^m\big(|F'|^2+q^2|F|^2\big)\dd v
       -m\sigma^2\int_0^{T+\ell}v^{m-1}|F|^2\dd v .
\]
Neumann bracketing at $v=1$ and at subsequent integer points enlarges the form domain. Each interval beyond $1$ gives a uniformly bounded count by comparison with the ordinary Neumann Laplacian on an interval of length at most one. The ratio of the largest to smallest spatial weight is uniformly bounded there, and $v^{m-1}/v^m\le1$. The segment near $0$ contributes a bounded count as well. Imposing a Dirichlet condition at its right endpoint costs at most one dimension. In the Dirichlet space on $(0,1)$ the derivative norm embeds compactly into $L^2(v^{m-1}\dd v)$, since the tail near zero is uniformly small by
\[
 |F(v)|^2\le \left(\int_v^1 s^{-m}\dd s\right)
              \int_0^1 s^m|F'(s)|^2\dd s ,
\]
and compactness away from zero is ordinary one-dimensional compactness. A shorter segment is bounded by the same argument after rescaling. Therefore the left count is $O(1+T)$ and
\begin{equation}\label{eq:flat-weyl-tail}
 n_-^T(q;\sigma)=\frac{m\sigma^2}{2q}+O_{m,b,\sigma}(1+T).
\end{equation}
The argument also accounts for equality at a flat eigenvalue by the strict negative index convention.

Fix $s=\pm\Omega$ in \eqref{eq:spectral-flow-count} and a compact interval $I\Subset(0,\Omega_0)$ for $\Omega$. By \eqref{eq:loc-bnd} the Schur form lies between $Q_\pm=N_q-\Omega^2D_q\pm C|A|\mathcal I_{q,r}$. Here $r=q+|\lambda|\asymp_I1$. Put $\varepsilon=C|A|\e^{-\delta_1x}$. In the volume part of $Q_\pm$ the derivative weight is $p_\pm=R(-x)(1\pm\varepsilon)$, and the coefficient of $|v|^2$ is $q^2p_\pm-R(-x)\beta(x)(\Omega^2\mp r^2\varepsilon)$. We take $A_0$ small enough that $1-\varepsilon$ is positive.

Impose $v(T)=0$ at a fixed $T>1$ to be chosen independently of $q$ and $A$. This changes each negative index by at most one. On $[0,T]$ the endpoint mass changes the index by at most one, and the volume form has bounded negative index by comparison with a uniformly elliptic Neumann problem on a fixed interval. It remains to count on the Dirichlet tail. With $w=\sqrt{p_\pm}v$, integration by parts gives the form
\[
 \int_T^\infty
 \bigl[|w'|^2+\{q^2+U_\Omega(x+\ell)+E_\pm(x)\}|w|^2\bigr]\dd x,
 \qquad U_\Omega(t)=-\frac{m\Omega^2}{t}+\frac{m(m-2)}{4t^2}.
\]
Indeed the potential equals $q^2+(\sqrt{p_\pm})''/\sqrt{p_\pm}
-\beta(\Omega^2\mp r^2\varepsilon)/(1\pm\varepsilon)$. Since $R(-x)=(1+x/\ell)^m$, this formula gives $|E_\pm(x)|\le C_I\e^{-\delta_1 x}$, using the first two derivatives of $\varepsilon$. The conjugation identity extends from smooth compact-depth Dirichlet tests by form density.

For sufficiently large $t$, $U_\Omega'(t)\ge c_I t^{-2}$. Thus $T$ can be chosen so large, uniformly for $\Omega\in I$, that
\[
 U_\Omega(x+\ell-1)\le U_\Omega(x+\ell)+E_\pm(x)
                         \le U_\Omega(x+\ell+1)
 \qquad(x\ge T).
\]
The comparison potentials are translates of the flat potential. After shifting depth by $-1$ or $1$, their negative indices are precisely $n_-^{T-1}(q;\Omega)$ and $n_-^{T+1}(q;\Omega)$, respectively. Both are $m\Omega^2/(2q)+O_I(1)$ by \eqref{eq:flat-weyl-tail} with fixed cutoffs. The finite left interval, the two comparison inequalities and \eqref{eq:spectral-flow-count} give \eqref{eq:acoustic-weyl}.
\begin{corollary}\label{cor:acoustic-quantiles}
Order the positive intrinsic frequencies of the acoustic eigenvalues above $Hq$ as $s_j^+(A,q)$, starting at $j=1$ and repeating values by multiplicity. Order the magnitudes of the negative intrinsic frequencies below $-Hq$ in the same way, as $s_j^-(A,q)$. If $s_j^\pm$ belongs to a fixed compact subinterval of $(0,\Omega_0)$, then
\[
 (s_j^\pm(A,q))^2=\frac{2jq}{m}+O(q)
\]
uniformly for $|A|\le A_0$. In particular when $qj\to\alpha$ with $0<\alpha<m\Omega_0^2/2$, the frequencies on both lists tend to $\sqrt{2\alpha/m}$.
\end{corollary}
\begin{proof}
Apply \eqref{eq:acoustic-weyl} with cutoffs approaching $s_j^\pm$ from the left and the right. The index $j$ lies between the two resulting counts up to one, including when the frequency has multiplicity greater than one. Uniformity on a slightly larger compact subinterval yields the squared-frequency estimate, including frequencies at the ends of the original subinterval. For the last claim, fixed cutoffs on either side of $\sqrt{2\alpha/m}$ place the $j$th frequency between them by the counting law, for all sufficiently small $q$.
\end{proof}

\subsection{The joint weak-compressibility and long-wave limit}\label{sec:joint}
Let \(b\) and \(q\) tend to zero together. A window of radius
\(O(\sqrt q)\) includes the second pair of the incompressible
spectrum in \citep{BMV}. We consider the isothermal law and the
polytropic law with fixed \(m>0\).

\subsubsection{The flat transition by compressibility ratio}
Use the dimensionless flat mean forms
\[
 N_q[f]=\int_{-\infty}^0 R(|f'|^2+q^2|f|^2)\dd z,\qquad
 D_q[f]=\int_{-\infty}^0 R\beta(-z)|f|^2\dd z+|f(0)|^2.
\]
Let $\nu=\omega^2/q$ be the scaled squared intrinsic frequency and $\theta=b/q$. The square identity of \Cref{th:factor} gives $N_q\ge qD_q$ in these units. On the subspace $f(0)=0$ the mass has no surface term, so
\begin{equation}\label{eq:joint-zero-trace}
 N_q[f]\ \ge\ (q^2/b)D_q[f].
\end{equation}
By the codimension-one variational principle, at most one mean spectral level can lie below $q/b=1/\theta$ in the scaled variable $\nu$. If $b<2q$ the function $\e^{qz}$ is in the energy space since $R(z)\le\e^{-bz}$. It is a simple eigenvector with $\nu=1$. A useful operator version of \eqref{eq:joint-zero-trace} is that $qD_q$ relative to $N_q$ consists of a rank-one surface form and an interior form of norm at most $\theta$.

\begin{figure}[!htbp]
\centering
\begin{tikzpicture}[diagram,x=1.33cm,y=1.28cm]
 \draw[->] (0,0)--(5.7,0) node[right] {$\theta=b/q$};
 \draw[->] (0,0)--(0,3.2) node[above] {$\nu=\omega^2/q$};
 \fill[continuum] (0.36,2.87) plot[domain=0.36:5.4,samples=110] (\x,{1/\x+\x/4})
    -- (5.4,2.87)--cycle;
 \draw[curvegreen,thick] plot[domain=0.36:5.4,samples=110] (\x,{1/\x+\x/4});
 \draw[curverust,very thick] (0.04,1)--(2,1);
 \draw[dotted] (2,0)--(2,1);
 \draw[fill=white] (2,1) circle (1.8pt);
 \node[below] at (2,0) {$2$};
 \node[left] at (0,1) {$1$};
 \node[curvegreen] at (3.45,2.47) {acoustic continuum};
 \node[curverust,below] at (0.98,0.97) {surface mode};
\end{tikzpicture}
\caption{The isothermal crossover at the flat state. The surface pair exists below the continuum for $\theta<2$. Its endpoint at $\theta=2$ has finite frequency and is outside the finite-energy point spectrum.}
\label{fig:flat-iso-crossover}
\end{figure}
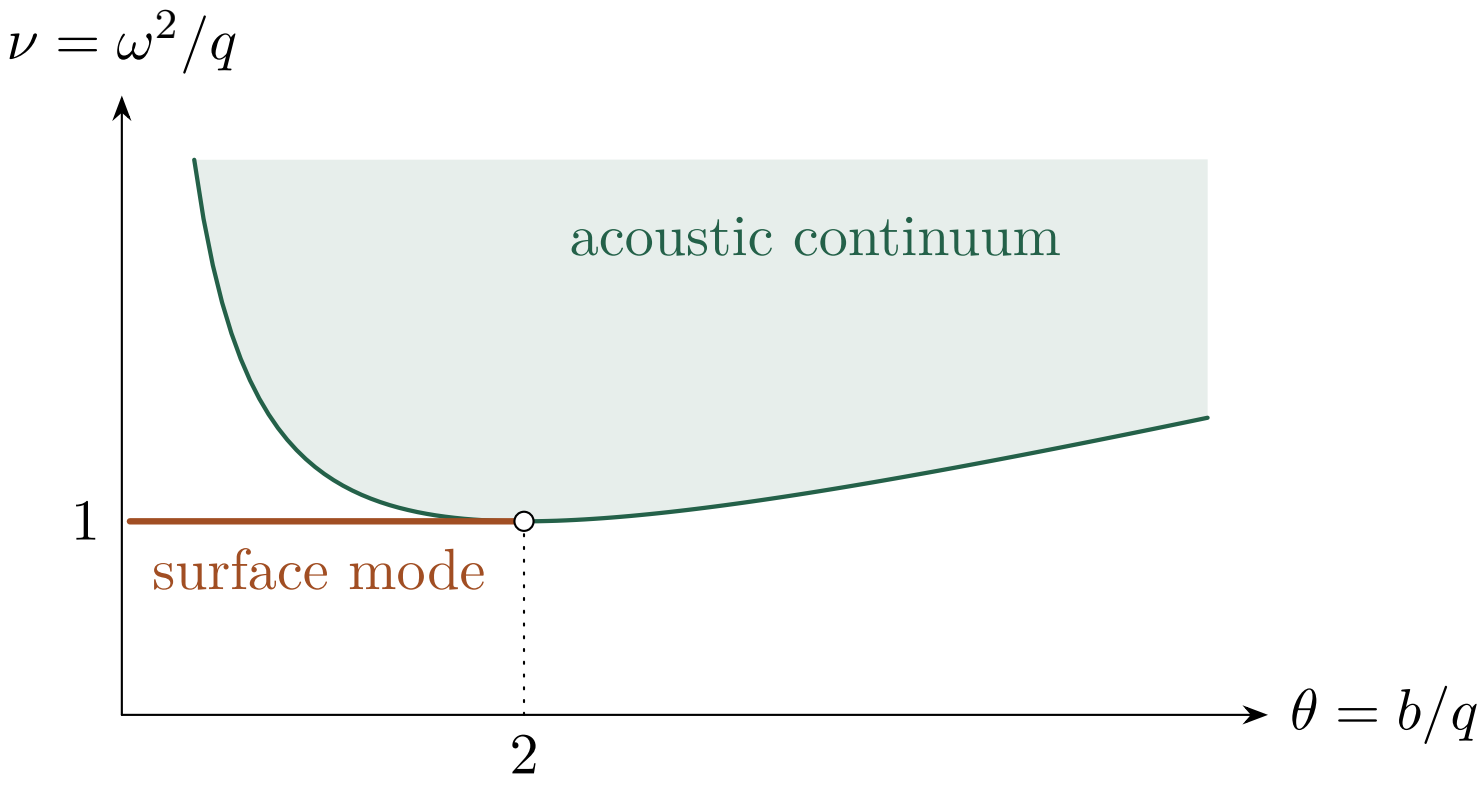

For the isothermal law, \Cref{prop:gap} gives the exact scaled essential edge
\begin{equation}\label{eq:joint-iso-edge}
 \nu_{\mathrm{ess}}(\theta)=\theta^{-1}+\theta/4,\qquad \theta>0.
\end{equation}
Below it there is just one eigenvalue, $\nu=1$, for $\theta<2$. There are none for $\theta\ge2$. At $\theta=2$ the exponential surface profile has ceased to be square integrable. The edge tends to infinity as $\theta\to0$ (\Cref{fig:flat-iso-crossover}).

For a polytrope let $t=mq/b=m/\theta$. The eigenvalues $\nu_j(t)$ are defined by the quotient
\begin{equation}\label{eq:joint-poly-quotient}
 \frac{\displaystyle\int_t^\infty y^m(|F'|^2+|F|^2)\dd y}
      {\displaystyle m\int_t^\infty y^{m-1}|F|^2\dd y+t^m|F(t)|^2}.
\end{equation}
This is an exact scaling for all $t>0$, as follows by putting $y=q(-z+m/b)$. At $t=0$ the limit is the natural-endpoint problem of \Cref{th:ladder}, and $\nu_j(0)=1+2j/m$.

\begin{proposition}\label{prop:transition-curves}
The ground level $\nu_0(t)$ is identically $1$. For $j\ge1$, $\nu_j(t)$ is strictly increasing and real analytic on $0<t<\infty$. It converges to $1+2j/m$ as $t\downarrow0$ and tends to infinity as $t\to\infty$. If $F_j$ is chosen real with the denominator in \eqref{eq:joint-poly-quotient} equal to one, then
\begin{equation}\label{eq:transition-derivative}
 \nu_j'(t)=t^m(\nu_j(t)^2-1)|F_j(t)|^2 .
\end{equation}
\end{proposition}
\begin{proof}
At any positive $t$, translate the left endpoint to zero. The two translated forms on a fixed domain constitute an analytic family in a neighborhood of $t$, since the weights at nearby parameters and their convergent Taylor series are relatively bounded by the weights at $t$. The mass is compact relative to the numerator, and each eigenvalue is simple by its decaying second-order equation and scalar boundary condition. For example, analytic dependence follows by applying the simple-eigenvalue implicit function theorem on the complement of the normalized eigenvector. Thus we may differentiate the quotient at the normalized eigenfunction. Terms containing the variation of the eigenfunction cancel by stationarity. Equivalently, varying $t$ while holding that profile fixed in physical $y$ leaves the derivative of the numerator equal to $-t^m(F_j'(t)^2+F_j(t)^2)$. The derivative of the denominator is $2t^mF_j(t)F_j'(t)$, since the derivative of the surface weight cancels the moving lower limit of the volume mass. The surface condition is $-F_j'(t)=\nu_j(t)F_j(t)$. Substitution proves \eqref{eq:transition-derivative}. The same formula follows in the translated coordinates by integration by parts. Both $F_j(t)$ and $F_j'(t)$ cannot vanish for a nontrivial eigenvector. The exact ground level and its simplicity give $\nu_j(t)>1$ for $j\ge1$, hence strict monotonicity. The limit at zero follows from \Cref{th:ladder}, and \eqref{eq:joint-zero-trace} gives $\nu_j(t)\ge t/m$ for $j\ge1$.
\end{proof}

\subsubsection{Uniform transfer to the Stokes wave}
We state the joint spectral result using a separation condition on the flat scaled spectrum. This condition specifies a contour away from threshold collisions.

\begin{theorem}\label{th:joint-windows}
Fix a scaled radius $S>0$. Take any set of positive $b,q$ with $b,q$ sufficiently small on which the flat scaled mean spectrum has the following separations, uniform in $b,q$. The cutoff $S^2$ is separated from the spectrum. The spectrum in $[0,S^2)$ consists of finitely many simple levels $\nu_1^{\rm in},\ldots,\nu_N^{\rm in}$, with uniform positive gaps between these levels and from the rest of the spectrum. The number $N$ is bounded on the parameter set, and $N=0$ is allowed. For each such set there is an amplitude bound $A_*>0$, independent of $b,q$ in the set after shrinking their upper bounds, with the following property. For $|A|\le A_*$ the disk
\[
 |\lambda-\ii C(A,b)q|<S\sqrt q
\]
has exactly $2+2N$ eigenvalues, counted algebraically. Two are the carrier eigenvalues at $|\lambda|=O(q)$. The others are simple, purely imaginary, and satisfy
\begin{equation}\label{eq:joint-pair-formula}
 \lambda_{\ell,\pm}
 =\ii C(A,b)q\pm\ii\sqrt{q\nu_\ell^{\rm in}}+O(A^2\sqrt q),
 \qquad 1\le\ell\le N .
\end{equation}
At a fixed scaled positive distance from the edge and the flat levels there are no other spectral points in the disk.
\end{theorem}

\begin{proof}
All estimates below are for fixed $m$ in the polytropic case. They are uniform in sufficiently small $0<b\le b_0$. We first explain this uniformity for the two carrier variables. Choose $b_0<1$ and the exponential weight of \Cref{th:branch} fixed in $(b_0,1)$. The steady Neumann and Dirichlet proofs there use only the uniform ellipticity margin, the uniform weighted zero-order bounds and finitely many coefficient derivatives. These bounds are uniform here. Indeed
\[
 1\le R(-x)\le \e^{b_0x},\qquad
 0<\beta(H)\le b\quad(H\ge0),
\]
and the ratios $\beta(H+h)/\beta(H)$ and their derivatives are uniformly bounded for the small complex increments used in the nonlinear construction. In the polytropic case this follows directly from $\beta(H)=b/(1+bH/m)$. Thus the local implicit-function construction, its coefficient expansions, and the localization of $p_A,r_A$ in \Cref{sec:origin} have uniform constants. The derivative of the first scalar steady residual is bounded away from zero, as follows from its integral formula in \Cref{th:branch}. On nonzero modes the flat higher-harmonic gaps and the first-mode zero-trace inverse are also uniform. The mass-flux cancellation of the translation mode is an identity at every $b$. In the low frequency sector $|\lambda|=O(q)$ the mean inverse uses $N_q\ge qD_q$, with constant one, and the trace estimate uses $M(q)\ge q$. In the stationary limit estimates for the quadratic coefficient the localized derivative loads and their primitives remain uniformly exponential, using the same fixed weight. Hence the phase estimates \eqref{eq:phasefact}, the carrier determinant expansion, and the inner count on $|\lambda|=C_1q$ are uniform as $b\downarrow0$. This yields two carrier eigenvalues in the inner disk. On $q\asymp|A|$ their leading split is the one in \Cref{th:poly8}, with $d=d(b)$ tending to $1/2$. The same uniform phase estimates and relative complex $q$ disks give its band-edge and origin estimates for $b$ sufficiently small.

On the outer annulus $C_1q\le|\lambda|\le (S+1)\sqrt q$ eliminate the nonzero variables with the exact phase and amplitude lifts. The rescaling proof in \Cref{sec:cluster} uses only uniform nonzero-mode inverse bounds and the stationary phase cancellation. It therefore applies with the constants just described. One may use the mean norm $N_q^{1/2}$ here, since $(|\lambda|+q)^2D_q\le C_S N_q$. The resulting mean Schur complement is
\begin{equation}\label{eq:joint-Schur}
 N_q+(\lambda-\ii Cq)^2D_q+\mathcal B,\qquad
 \|\mathcal B\|_{N_q\to N_q'}\le C_S A^2 .
\end{equation}
For the order of the error, its direct mean block differs from the reference drift-$C$ block by $O(A^2)$. The mean block is even in $A$ under a half-period translation, as is $C(A,b)$, and their difference vanishes at $A=0$. The eliminated corrections are products of two $O(A)$ couplings. The phase coupling has this bound after the phase coordinate is divided by $r=q+|\lambda|$, by the exact constant-mean cancellation. The inverse of the rescaled two-trace block is uniformly bounded. This gives \eqref{eq:joint-Schur} on the whole outer annulus, with holomorphic inverses on neighborhoods of the contours used below.

Write $s=(\lambda-\ii Cq)/\sqrt q$. Relative to $N_q$ the reference form in \eqref{eq:joint-Schur} is $I+s^2\mathcal T_q$, where $\mathcal T_q$ is the positive self-adjoint operator representing $qD_q$. This description applies also in the isothermal case with essential spectrum. Its nonzero spectral values are the reciprocals of the scaled mean levels, including reciprocals of the essential spectrum. Use the gaps in the theorem to take disjoint disks of fixed minimum radius about $\pm\ii\sqrt{\nu_\ell^{\rm in}}$, strictly inside $|s|<S$. On the complement of the selected mode in its disk the reference inverse is uniformly bounded. So it is after perturbation by \eqref{eq:joint-Schur} with $|A|$ sufficiently small. Its one-dimensional Schur complement is $1+s^2/\nu_\ell^{\rm in}+O(A^2)$. The argument principle gives exactly one simple root in each such disk. The nonzero derivative of the flat scalar expression bounds its displacement by $O(A^2)$ in $s$. Reality and reversibility send $\lambda$ to $-\bar\lambda$ at fixed real $q$ and preserve the individual disks. Each root is therefore imaginary. Outside the disks in the outer annulus the resolvent of the reference mean form is uniformly bounded by spectral separation. A Neumann series excludes every other spectral point there, including essential spectrum. The count in the inner disk was already established. This proves the theorem.
\end{proof}

\begin{corollary}\label{cor:joint-four}
Fix $S>1$. There is an $\epsilon_S>0$ such that, for either law with $0<b/q\le\epsilon_S$, the disk $|\lambda-\ii C(A,b)q|<S\sqrt q$ contains exactly four eigenvalues for sufficiently small $|A|,q$. The noncarrier pair is simple and imaginary and is given by
\[
 \lambda_{0,\pm}=\ii C(A,b)q\pm\ii\sqrt q+O(A^2\sqrt q).
\]
In particular, as $A,q\to0$ with $q\asymp|A|$ and $b=o(q)$, the carrier discriminant and the leading noncarrier frequencies recover those of the incompressible theorem. The carrier band-edge coefficient tends to $2\sqrt2$, and the peak growth coefficient tends to $1/2$ in the present normalization.
\end{corollary}
\begin{proof}
Choose $\epsilon_S<2$ with $\epsilon_S^{-1}>S^2$ by a fixed margin. The exact ground mode and \eqref{eq:joint-zero-trace} give the required gap in both models. Apply \Cref{th:joint-windows} and the carrier estimates there. The hydrostatic moment ratio satisfies $d(b)\to1/2$ by dominated convergence, so the leading carrier coefficients have the stated limits.
\end{proof}

For a finite positive limiting ratio $\theta_*$ in the polytropic case, use the levels $\nu_j(m/\theta_*)$. If $S^2$ avoids these levels, the number of imaginary pairs in the window equals the number with $\nu_j(m/\theta_*)<S^2$, for sufficiently small amplitudes and ratios sufficiently close to $\theta_*$. \Cref{prop:transition-curves} orders their entries as $\theta$ increases. Indeed for each $j\ge1$ with $S^2>1+2j/m$ there is exactly one flat transition ratio at which the $j$th level equals the cutoff. \Cref{th:joint-windows} locates the nonflat frequencies away from that equality. Ratios tending to infinity with $b\to0$ use $t\downarrow0$ and \Cref{th:ladder} when the cutoff avoids the limiting Laguerre levels. In the isothermal case, if $S^2$ lies strictly below the edge \eqref{eq:joint-iso-edge}, the count includes the imaginary surface pair for $\theta<2$ and $S>1$, and just the carrier pair if there is no scaled level below $S^2$. \Cref{sec:threshold} continues the isothermal surface root through the continuum threshold at fixed small positive $q$.

\subsection{A four-dimensional symplectic and reversible reduction}\label{sec:four-mode-block}

Fix $S>1$, $K>2\sqrt2$ and $c_1>0$, and restrict the weak-compressibility window of \Cref{cor:joint-four} to
\begin{equation}\label{eq:four-window}
 0<|A|\ll1,\qquad c_1|A|\le q\le K|A|,\qquad
 0<\theta=b/q\le\epsilon_S .
\end{equation}
For the polytropic law $m>0$ is fixed. Denote the carrier subspace by $\mathcal C$, the two simple surface-mode lines by $\mathcal D_+$ and $\mathcal D_-$, and their sum with $\mathcal C$ by $\mathcal E_4$. Use the skew form $\mathfrak s$ of \eqref{eq:carrier-symplectic-form}, the energy $\mathfrak e$ of \eqref{eq:carrier-signatures} and the positive norm of $\mathbb E_q$. For $f_q=\e^{qz}$ set
\begin{equation}\label{eq:surface-flat-mass}
 \mathcal M_q=D_q[f_q]
 =1+\int_{-\infty}^0 R\beta\,\e^{2qz}\dd z,\qquad
 1\le\mathcal M_q\le 1+\frac{\theta}{2-\theta}.
\end{equation}
We take $\epsilon_S<2$. The upper bound in \eqref{eq:surface-flat-mass} uses $R\le\e^{-bz}$ and $\beta\le b$.

\begin{theorem}\label{th:four-mode-block}
Under \eqref{eq:four-window}, the full Riesz projection $P_4$ onto $\mathcal E_4$ and the two surface-mode Riesz projections $P_{\rm s,\pm}$ satisfy
\begin{equation}\label{eq:four-projection-bound}
 \|P_4\|_{\mathbb E_q\to\mathbb E_q}
       +\sum_{\sigma=\pm1}\|P_{\rm s,\sigma}\|_{\mathbb E_q\to\mathbb E_q}
 \lesssim 1 .
\end{equation}
Choose $W_\sigma=(u_\sigma,\ii\omega_\sigma u_\sigma)$ on $\mathcal D_\sigma$ with horizontal mean potential trace one. Then $\omega_\sigma=Cq+\sigma\sqrt q[1+O(A^2)]$ and
\begin{equation}\label{eq:four-energy-sign}
 \begin{aligned}
 &\mathfrak s(W_\sigma,W_\sigma)
   =2\ii\sigma\sqrt q\,\bigl[\mathcal M_q+O(A^2)\bigr],\\
 &\mathfrak e(W_\sigma)
   =2\omega_\sigma\sigma\sqrt q\,\bigl[\mathcal M_q+O(A^2)\bigr]>0,\\
 &\mathcal E_4=\mathcal C\oplus_{\mathfrak s}\mathcal D_+
                                  \oplus_{\mathfrak s}\mathcal D_- .
\end{aligned}
\end{equation}
In a reversible basis with constant skew matrix $J_2\oplus J_2$, $J_2=\begin{pmatrix}0&1\\-1&0\end{pmatrix}$, the restricted operator takes the exact form
\begin{equation}\label{eq:block-four-matrices}
 \mathcal L_{A,q}|_{\mathcal E_4}
 \ \sim\ \operatorname{diag}\left(
      B_{\rm c},\,
      \ii\bar\omega I+\delta_\omega J_2\right),
 \qquad
 \begin{aligned}
 &\bar\omega=(\omega_++\omega_-)/2=Cq+O(A^2\sqrt q),\\
 &\delta_\omega=(\omega_+-\omega_-)/2=\sqrt q[1+O(A^2)] .
\end{aligned}
\end{equation}
Here $B_{\rm c}$ is similar to the carrier matrix \eqref{eq:carrier-normal-form}, including at $q=q_c(A)$. The basis and blocks are real analytic in the parameters locally at each positive $b,q$ in \eqref{eq:four-window}.
\end{theorem}

\begin{proof}
\emph{Surface profiles.}
In the mean Schur complement \eqref{eq:joint-Schur}, use $N_q$ as reference norm, set $s=(\lambda-\ii Cq)/\sqrt q$ and split relative to $f_q$ in that norm. The restriction to the orthogonal complement of $f_q$ is uniformly invertible on fixed disks about $s=\pm\ii$. Indeed, \eqref{eq:joint-zero-trace} and \Cref{cor:joint-four} give a fixed spectral gap there. Since $N_q[f_q]=q D_q[f_q]$ and the remaining form error is $O(A^2)$,
\begin{equation}\label{eq:four-mean-profile}
 v_\sigma=f_q+w_\sigma,\qquad
 N_q(w_\sigma,f_q)=0,\qquad
 \|w_\sigma\|_{N_q}\lesssim A^2\sqrt q,\qquad
 D_q[v_\sigma]=\mathcal M_q+O(A^2).
\end{equation}
The last estimate uses $N_q\ge qD_q$. Recover the eliminated variables using the rescaled trace inverse in the proof of \eqref{eq:joint-Schur}, with $r=q+|\lambda|\asymp\sqrt q$. The first column below is for the coefficient of the unscaled phase lift, the second for the amplitude lift, and the third for the zero-carrier-trace nonzero variables:
\[
 \bigl(r\,|c_{\rm ph}|,\ |c_{\rm am}|,\ \|w_{\rm nz}\|_q\bigr)
                    \lesssim |A|\|v_\sigma\|_{N_q}(1,1,1).
\]
The phase lift has mean trace $O(A)$ since it has no mean at $A=0$. The amplitude lift has the same bound. The horizontal mean trace of the reconstructed profile therefore differs from one by $O(A^2)$, including the mean correction in \eqref{eq:four-mean-profile}. Renormalization to exact trace one leaves all the displayed bounds valid, with $\|v_\sigma-f_q\|_{N_q}\lesssim A^2\sqrt q$. In particular,
\begin{equation}\label{eq:four-surface-norm}
 \|u_\sigma\|_q\lesssim\sqrt q+|A|\lesssim\sqrt q,\qquad
 \|u_\sigma\|_{\mathcal M}\lesssim1,\qquad
 \|W_\sigma\|_{\mathbb E_q}\lesssim\sqrt q.
\end{equation}

\emph{Skew form, energy, and projections.}
At an imaginary eigenvalue the eliminated variations pair to zero because the pencil is Hermitian and $u_\sigma$ is in its kernel. For $\mathcal K_{\rm mean}$ denoting the mean Schur form, the identity for its derivative is
\[
 \begin{aligned}
 &\partial_\omega K_A(q,\ii\omega)(u_\sigma,u_\sigma)
  \big|_{\omega_\sigma}
 = \partial_\omega\mathcal K_{\rm mean}(\ii\omega)(v_\sigma,v_\sigma)
  \big|_{\omega_\sigma}\\
 &= -2(\omega_\sigma-Cq)D_q[v_\sigma]+O(A^2\sqrt q).
\end{aligned}
\]
Here Cauchy's estimate for \eqref{eq:joint-Schur} gives
$\|\partial_\omega\mathcal B\|_{N_q\to N_q'}\lesssim A^2/\sqrt q$, and $N_q[v_\sigma]\lesssim q$. Use
\[
 \mathfrak s(W_\sigma,W_\sigma)=-\ii\,\partial_\omega K_A(q,\ii\omega)
 (u_\sigma,u_\sigma)\big|_{\omega_\sigma},\qquad
 \mathfrak e(W_\sigma)=-\omega_\sigma\,\partial_\omega K_A(q,\ii\omega)
 (u_\sigma,u_\sigma)\big|_{\omega_\sigma}.
\]
Together with \eqref{eq:four-mean-profile}, these give \eqref{eq:four-energy-sign}. Each surface line is skew-orthogonal to the other surface line and to the carrier subspace by the resolvent form identity of \Cref{sec:carrier-energy}. This remains valid for the carrier Jordan chain.

For $X=(f,g)\in\mathbb E_q$ and $\sigma=\pm1$, use \eqref{eq:four-surface-norm}, the mass inequality and the bilinear bound for $G$:
\[
 \|f\|_{\mathcal M}\lesssim q^{-1/2}\|f\|_q,\qquad
 |\mathfrak s(X,W_\sigma)|\lesssim\|X\|_{\mathbb E_q},\qquad
 P_{\rm s,\sigma}X=
 W_\sigma\,\frac{\mathfrak s(X,W_\sigma)}{\mathfrak s(W_\sigma,W_\sigma)} .
\]
The quotient formula follows from the same skew-orthogonality applied to the full Riesz complement. The carrier bound of \Cref{th:carrier-physical-projection} is uniform here. In its proof the steady and nonzero inverses have the uniform bounds used in \Cref{th:joint-windows}, the localized primitives have a fixed weight, and $M_0(q)\ge q$. Therefore $1+|A|L_q\lesssim1$ and $P_4=P_{\rm c}+P_{\rm s,+}+P_{\rm s,-}$ satisfies \eqref{eq:four-projection-bound}.

\emph{Constant skew form and reversal.}
On $\mathcal C$, first use the constant skew form $Q_0$ obtained after \eqref{eq:carrier-gram}. Since $Q_0=(\mathfrak t/2)J_2$ with $\mathfrak t<0$, the constant rescaling $\sqrt{2/|\mathfrak t|}\operatorname{diag}(1,-1)$ changes it to $J_2$. On the surface lines use
\[
 W_\sigma^\#=
  \frac{W_\sigma}{\sqrt{|\mathfrak s(W_\sigma,W_\sigma)|}},\qquad
 U_0=\frac1{\sqrt2}\begin{pmatrix}1&-\ii\\1&\ii\end{pmatrix},\qquad
 U_0^*\begin{pmatrix}\ii&0\\0&-\ii\end{pmatrix}U_0=J_2.
\]
The conjugation of $\operatorname{diag}(\ii\omega_+,\ii\omega_-)$ by $U_0$ gives the second block in \eqref{eq:block-four-matrices}.

For the anti-linear involution $\mathcal R_{\rm v}(u,v)=(\bar u(-X,z),-\bar v(-X,z))$, the reflected material derivative in \eqref{eq:weakp} gives
\[
 \mathcal R_{\rm v}\mathcal L_{A,q}=-\mathcal L_{A,q}\mathcal R_{\rm v},
 \qquad \mathfrak s(\mathcal R_{\rm v}X,\mathcal R_{\rm v}Y)
                   =-\overline{\mathfrak s(X,Y)} .
\]
The normalized $W_\sigma^\#$ are fixed by $\mathcal R_{\rm v}$ since their mean trace is positive. After $U_0$ the involution acts by $\operatorname{diag}(1,-1)$ followed by conjugation. On $\mathcal C$ the unscaled cosine and sine traces have these same parities. If $R_2=\operatorname{diag}(1,-1)$, both $Q$ and $Q_0$ satisfy $R_2\bar Q R_2=-Q$. Hence $Q_0^{-1}Q$ and its analytic inverse square root commute with $e\mapsto R_2\bar e$, so the carrier normalization preserves reversal. The contour lifts, simple roots and the matrix inverse square root are locally real analytic, including the carrier collision. This proves \eqref{eq:block-four-matrices}.
\end{proof}

\subsection{Surface modes for arbitrarily long sidebands}\label{sec:ultralong-surface}

Use the isothermal law or a polytropic law with fixed $m>0$. Fix $\Theta>0$, taking $\Theta<2$ for the isothermal law. Throughout this section let
\begin{equation}\label{eq:ultralong-ratio-range}
 0\le |A|\ll1,\qquad 0<q\ll1,\qquad 0<\theta=b/q\le\Theta .
\end{equation}
Choose $S>1$ with a fixed gap from the rest of the flat scaled spectrum:
\[
 1<S^2<
 \begin{cases}
 \Theta^{-1}+\Theta/4,&\text{isothermal},\\
 1+2/m,&\text{polytropic}.
 \end{cases}
\]
In the first case the edge \eqref{eq:joint-iso-edge} decreases on $0<\theta<2$. The second case follows from \Cref{prop:transition-curves}. The simple flat ground state at scaled level one is $f_q=\e^{qz}$. It is finite energy for the isothermal range above and for all finite polytropic ratios. \Cref{th:joint-windows} gives the separated four-mode window with this $S$. In particular the estimates below apply to the weak-compressibility window of \Cref{cor:joint-four}. In that window one may instead use any $S>1$ and the corresponding $\epsilon_S$ from that corollary. Write $P_{{\rm s},\pm}$ for its two noncarrier surface projections. No comparison between $q$ and $|A|$ is required in \Cref{th:ultralong-surface}.

\begin{theorem}\label{th:ultralong-surface}
With the sign $\sigma=\pm1$ of the intrinsic frequency,
\begin{equation}\label{eq:ultralong-assertions}
 \begin{aligned}
 &\lambda_{{\rm s},\sigma}
       =\ii C(A,b)q+\ii\sigma\sqrt q+O(A^2q^{3/2}),\\
 &\|P_{{\rm s},\sigma}\|_{\mathbb E_q\to\mathbb E_q}\lesssim 1,\qquad
 \sup_{T\in\mathbb R}
 \left\|\e^{T\mathcal L_{A,q}|_{\mathcal D}}
            (P_{{\rm s},+}+P_{{\rm s},-})\right\|_{\mathbb E_q\to\mathbb E_q}
 \lesssim1 ,
\end{aligned}
\end{equation}
where $\mathcal D$ is the sum of the two surface lines. The estimates hold uniformly as $q/|A|\to0$. If the potential component of a surface eigenvector is normalized by its horizontal mean surface trace, its positive Euler energy satisfies
\begin{equation}\label{eq:ultralong-positive-energy}
 \mathfrak e(W_\sigma)
   =2q\bigl[\mathcal M_q+O(A^2+\sqrt q)\bigr],
 \qquad \mathcal M_q=D_q[\e^{qz}].
\end{equation}
\end{theorem}

\begin{proof}
Put $r=\sqrt q$, $\Lambda=\lambda-\ii Cq=\ii r s$, with real $s$ near $\sigma$ in either fixed surface disk. Let $K_{\rm ref}$ be the hydrostatic form at drift $C$. Its mean kernel candidate $f_q=\e^{qz}$ satisfies
\begin{equation}\label{eq:ultralong-reference}
 (N_q+\Lambda^2D_q)(f_q,v)=q(1-s^2)D_q(f_q,v),\qquad
 N_q[f_q]=q\mathcal M_q .
\end{equation}
In the ratio range \eqref{eq:ultralong-ratio-range},
\[
 \mathcal M_q=D_q[f_q]=
 \begin{cases}
 1+\dfrac{\theta}{2-\theta},&\text{isothermal},\\[4pt]
 1+\theta\displaystyle\int_0^\infty
          (1+\theta x/m)^{m-1}\e^{-2x}\dd x,&\text{polytropic}.
 \end{cases}
\]
In particular $1\le\mathcal M_q\le C_\Theta$, with the constant also depending on $m$ in the second case.
We use physical graph coordinates for the trial
\begin{equation}\label{eq:ultralong-corrected-trial}
 f=\Phi_Y,\qquad U=\e^{qY}+\Lambda f .
\end{equation}
The symbol $U$ denotes its pullback when the form is used on the strip. The radial trace coefficient of $f$ is $O(|A|)$ and its phase trace and mean trace are zero by reflection. The phase trace of $\e^{qY}$ is $O(|A|q)$. Its flattened mean differs from $f_q$ by a localized $O(A^2q)$ term. This follows by averaging
$\e^{qz}(\e^{q\chi(z)\zeta(X)}-1)$ and using $\langle\zeta\rangle=O(A^2)$.

\emph{Elimination with a rescaled phase.}
Use the direct sum of the mean coordinate, the phase and amplitude lifts $p_A,r_A$ of \Cref{sec:origin}, and the zero-carrier-trace nonzero space $W_*$. If either lift contains a mean profile, the mean coordinate is taken after subtracting both lifts. Define $\ell$ to be the coefficient of $f_q$ in the $N_q$-orthogonal splitting of this mean coordinate. By \eqref{eq:ultralong-reference},
\[
 \ell(v)=D_q(v,f_q)/\mathcal M_q
 \quad\text{on the mean},\qquad
 \ell(U)=1+O(A^2q).
\]
Indeed the amplitude lift is odd, and the phase lift has localized mean $O(|A|)$ multiplied here by a coefficient $O(|A|q)$. On the complement $\ell=0$ use the norm
\[
 \|v\|_{\rm red}=\|v_{\rm m}\|_{N_q}
               +r|c_{\rm ph}|+|c_{\rm am}|+\|v_*\|_q .
\]
The inverse on this complement is uniform in the indicated norm and its dual. This follows by eliminating $W_*$ and the two rescaled traces as in \eqref{eq:joint-Schur}. The remaining restriction to the $N_q$-orthogonal complement of $f_q$ has a fixed gap by \eqref{eq:joint-zero-trace}. All of these estimates hold on slightly larger fixed disks in $s$.

We show that the residual of $U$ on the complement is $O(|A|r^2)$ in the dual norm. Let $\mathcal B,\mathcal G,\mathcal M$ be the stationary, linear temporal, and quadratic temporal forms at $(q,\lambda)=(0,0)$ on the current wave. The vertical transformation $(\Phi,\zeta)\mapsto(\Phi(X,Y-h)-hT,\zeta+h)$ is valid for both pressure laws, since it translates the enthalpy profile. Differentiating gives the exact identity
\[
 \mathcal B(f,\cdot)+\mathcal G(1,\cdot)=0.
\]
Consequently the term of degree one in $r$ in $K_A(U,\cdot)$ vanishes. On nonphase nonzero tests this gives a residual $O(|A|r^2)$ directly, by exponential localization and flat Fourier separation. On the phase test the terms of degree two reduce to
\begin{equation}\label{eq:ultralong-phase-cancel}
 q\mathcal B(Y,p_A)+\ii q\mathcal Q(1,p_A)
       +\Lambda^2\bigl[\mathcal G(f,p_A)+\mathcal M(1,p_A)\bigr].
\end{equation}
Here $\ii q\mathcal Q$ is the linear Floquet term with the drift subtracted, as in \eqref{eq:full-cutoff-pencil}. The first term is zero by the stationary phase kernel, tested on $Y$ by cutoffs. The second is zero by the first-order phase-to-constant cancellation of \Cref{sec:origin}. The bracket is zero at $b=0$ by \eqref{eq:vertical-phase}. Its error at the current $b$ is $O(|A|b)$, since the flat value vanishes for all $b$. Hence $K_A(U,p_A)=O(|A|r^3)$. Division by $r$ gives the desired estimate for the scaled phase.

For a pure mean test $v$ put
\[
 \mathfrak r(v)=K_A(U,v)-K_{\rm ref}(f_q,v).
\]
All coefficients in this difference are localized in depth, after subtracting the common tail and using the pullback. The stationary and first temporal orders cancel. Thus its moments multiplying $v'$ and $v-v(0)$ are $O(|A|r^2)$ in exponentially localized norms. The remaining constant moment is evaluated after the tail subtraction, by depth cutoffs. It obeys
\begin{equation}\label{eq:ultralong-constant-cancel}
 \mathfrak r(1)=O(|A|r^3).
\end{equation}
To verify this, on the constant test the stationary and linear Floquet terms of degree two vanish, and the coefficient of $\Lambda^2$ at $b=0$ is
\[
 \mathcal G(f,1)+\mathcal M(1,1)-1
  =\int\frac{W\partial_X f_s}{a}\dd X
     +\int\frac1a\dd X-1=0.
\]
Here $a=a_s$, $W=w_1^s$, $1+W\partial_X f_s=a$ and horizontal integrals are period averages. The subtraction is local, so replacing the current $b=O(r^2)$ by zero in this Taylor coefficient costs $O(|A|b)$. This proves \eqref{eq:ultralong-constant-cancel}. Using
\[
 |v(z)-v(0)|\le |z|^{1/2}\|v\|_{N_q},
 \qquad
 |v(0)|\le r^{-1}\|v\|_{N_q},
\]
we obtain $|\mathfrak r(v)|\lesssim |A|r^2\|v\|_{N_q}$. For mean tests with $\ell(v)=0$ the reference term is zero by \eqref{eq:ultralong-reference}. This completes the residual bound on the entire complement.

The localized expansions used in these estimates are uniform for both laws. Indeed $R\le\e^{-bz}$ on $z\le0$, the nonflat coefficient differences have a fixed depth weight, and $0\le\beta\le b$. On localized profiles the coefficient changes from $b=0$ are bounded by $Cb$ times a fixed polynomial in $|z|$. For the polytropic law this follows from $\beta(H)=b/(1+bH/m)$ and the integral formula for $R$. The one-sided comparison in \Cref{prop:weak-b-regularity} controls the steady branch and localized coefficients after amplitude differentiation on smaller discs. Thus these estimates can also be applied after one or two amplitude differentiations. Vanishing at $A=0$ then supplies the factors of $|A|$ in the residual estimates.

\emph{The scalar dispersion equation.}
Correct $U/\ell(U)$ in the complement and denote the scalar Schur value by $\mathcal F(A,q,b,s)$. For real $s$ the form is Hermitian. The residual estimate and the bounded inverse give
\begin{equation}\label{eq:ultralong-F-compare}
 \mathcal F(A,q,b,s)
   =|\ell(U)|^{-2}K_A(U,U)+O(A^2 r^4).
\end{equation}
It remains to evaluate the direct difference through degree three. In the following formula $f,a$ and the graph in the integrals are evaluated at $b=0$. Changing a degree-two or degree-three coefficient to this value only affects terms of degree at least four. The volume and surface differences in the pairing are
\begin{equation}\label{eq:ultralong-pairing-cancel}
 \begin{aligned}
 &K_A(U,U)-K_{\rm ref}(f_q,f_q)
 ={}r^2s^2
       \left[\int_{Y<\zeta}|\nabla f|^2-\int(a-1)\right]\\
 &+2rsq\left[\int_{Y<\zeta}\partial_X f-\int\Phi_X^s\right]+O(A^2r^4)
   =O(A^2r^4).
\end{aligned}
\end{equation}
For the first line, the leading material derivative of the trial on the surface is $\Lambda a$. Its degree-two imaginary correction is $\ii q\Phi_X^s$. The other degree-two terms are real and have zero cross term with $\Lambda a$. In the bulk, the first potential correction is $\Lambda f$. Its spatial square and its cross term with $\ii q$ give the two volume integrals shown. The bulk acoustic factors in the difference have the extra factor $\beta=O(r^2)$. The spatial terms from the exponential alone have degree at least four after the flat subtraction. The degree-two bracket vanishes by \eqref{eq:vertical-energy}. The degree-three bracket equals $-\int (f_s\zeta'+\Phi_X^s)=0$ by periodicity of the surface potential. The remaining pairing is even in $A$ by half-period translation and vanishes at $A=0$. Its localized Taylor remainder has uniformly bounded second amplitude derivatives after division by $r^4$, which gives the stated $A^2$ factor. Since $|\ell(U)|^{-2}=1+O(A^2r^2)$, \eqref{eq:ultralong-reference} and \eqref{eq:ultralong-F-compare} give
\[
 \mathcal F(A,q,b,s)=q(1-s^2)\mathcal M_q+O(A^2q^2).
\]
The existence, simplicity and reality of $s$ on each surface disk follow from \Cref{th:joint-windows}. Evaluating the last formula at its zero yields $s=\sigma+O(A^2q)$, proving the dispersion estimate.

\emph{Uniform energy bounds.}
The complement correction in the reduced norm is $O(|A|r^2)$.
Write the corrected lift as
\[
 U/\ell(U)+w_{\rm m}+\gamma p_A+\delta r_A+w_* ,
 \qquad \ell(w_{\rm m})=0,\qquad \langle w_*\rangle=0 .
\]
Then $|\gamma|\lesssim |A|r$ and $|\delta|+\|w_*\|_q\lesssim |A|r^2$.
For the mean coordinate one can improve the bound to
$\|w_{\rm m}\|_{N_q}\lesssim A^2r^2$. Indeed, translation by $\pi$
takes $A$ to $-A$, changes the sign of the normalized first
harmonic coordinates and leaves the mean coordinate invariant.
It carries the trial, the constraint $\ell=1$, and the complementary
equations at $A$ to their counterparts at $-A$. Uniqueness of
the complementary solution therefore makes $w_{\rm m}$ even in
$A$. At $A=0$ the trial $f_q$ satisfies the complementary
equations for every $s$ in the surface disks by
\eqref{eq:ultralong-reference}, so $w_{\rm m}|_{A=0}=0$. The
$O(r^2)$ bound on a fixed complex amplitude disk follows from
the localized coefficient estimates and the scaled inverse
above. Cauchy's estimate on a smaller disk gives the stated
$O(A^2r^2)$ bound.

Consequently the surface trace satisfies
$|w_{\rm m}(0)|\lesssim r^{-1}\|w_{\rm m}\|_{N_q}\lesssim A^2r$. The physical mean trace of the correction
from the phase lift is bounded by
$C|A|\,|\gamma|\lesssim A^2r$, and the amplitude lift is odd.
The mean trace of the trial is $1+O(A^2q)$ by half-period
translation and the expansion of its exponential on the graph;
the division by $\ell(U)=1+O(A^2q)$ preserves this order. Thus the
corrected lift has physical mean trace $1+O(A^2r)$ before
normalization. The nonzero part of the trial also has size
$O(|A|r)$ in the form norm. After normalizing the actual mean
trace to one, we obtain
\[
 \|u_\sigma\|_q\lesssim r,\qquad
 \|u_\sigma\|_{\mathcal M}\lesssim1,\qquad
 \|W_\sigma\|_{\mathbb E_q}\asymp r .
\]
The time component and unit mean trace give the lower bound. The mean coordinate of the trace-normalized lift differs from
$f_q$ by $O(A^2r^2)$ in $N_q^{1/2}$. For the trial this follows
from the localized $O(A^2q)$ mean correction and the $O(A^2q)$
normalization in $\ell$; the further trace normalization
multiplies a vector of norm $O(r)$ by $1+O(A^2r)$.
Hence $N_q\ge qD_q$ gives $D_q[v_\sigma]=\mathcal M_q+O(A^2r)$
for that mean coordinate. The Schur derivative identity in the
proof of \Cref{th:four-mode-block} still applies, since
\eqref{eq:joint-Schur} is uniform on these disks for all small
$A,q$. It gives
\[
 \mathfrak s(W_\sigma,W_\sigma)
    =2\ii\sigma r[\mathcal M_q+O(A^2)],
 \qquad
 |\mathfrak s(X,W_\sigma)|\lesssim\|X\|_{\mathbb E_q}.
\]
Here $\|f\|_{\mathcal M}\lesssim r^{-1}\|f\|_q$ for an arbitrary potential datum, which exactly balances the improved $O(r)$ profile bound in the skew pairing. The rank-one quotient formula therefore gives $\|P_{{\rm s},\sigma}\|\lesssim1$. The two lines have zero cross energy and positive energies \eqref{eq:ultralong-positive-energy}. Equivalently, their projected evolution is the sum of $P_{{\rm s},\sigma}\e^{\lambda_{{\rm s},\sigma}T}$, which proves the uniform-in-time estimate.
\end{proof}

\begin{theorem}\label{th:ultralong-four}
In addition to the hypotheses of \Cref{th:ultralong-surface}, suppose $0<q\le K|A|$, with fixed $K>2\sqrt2$. Then
\[
 \|P_{\rm c}\|_{\mathbb E_q\to\mathbb E_q}
 +\|P_4\|_{\mathbb E_q\to\mathbb E_q}\lesssim1
\]
uniformly, including $q=o(A^2)$. The constant-skew-form reversible splitting
$\mathcal E_4=\mathcal C\oplus_{\mathfrak s}\mathcal D_+\oplus_{\mathfrak s}\mathcal D_-$
of \Cref{th:four-mode-block} extends to this range.
\end{theorem}

\begin{proof}
Use $I_{\rm c}e=(U_e,U_{\mathsf A_{\rm c}e})$ and the decomposition
$U_e=V_e+R_e$ of \eqref{eq:energy-lift-decomposition}, where $e\in\mathbb C^2$. Put $a_*=|A|$, $r=\sqrt q$, and $L_q=1+M_0(q)^{-1/2}$. The localized inverse bounds in that decomposition are uniform for small $b$ by the proof of \Cref{th:four-mode-block}. We first refine the phase-column remainder:
\begin{equation}\label{eq:ultralong-phase-lift-remainder}
 \|R_{e_1}\|_q\lesssim q^2L_q,\qquad e_1=(1,0)^{\mathsf T}.
\end{equation}
Indeed $\gamma\mathcal F=D_{\rm tr}^{-1}S$ with $S_{21}=1$, $S_{22}=0$ and $|S_{12}|\asymp1$. Thus $I_{\rm c}e_1=(q/S_{12})W_1$. In the $W_1$ integral of \eqref{eq:carrier-frame-integral}, the part of the potential remainder due to $r_{\rm p}$ is bounded by $\|r_{\rm p}\|_q/q\lesssim qL_q$. The coefficient of the amplitude trial is $1/a_*$, independent of $Z$. Therefore $r_{\rm s}(\lambda_0)$ can be subtracted from its integrand, since $\oint_\Gamma p(Z)^{-1}\dd Z=0$. By \eqref{eq:energy-carrier-lifts} and Cauchy's estimate on a $\lambda$ disk of radius comparable to $q$,
\[
 a_*^{-1}\|r_{\rm s}(\lambda)-r_{\rm s}(\lambda_0)\|_q
     \lesssim a_*^{-1} L_q\,|\lambda-\lambda_0|
     \lesssim qL_q .
\]
Multiplying by $q/S_{12}$ gives \eqref{eq:ultralong-phase-lift-remainder}.

For $d_e=\mathsf A_{\rm c}e$, \eqref{eq:physical-carrier-matrix} now yields
\begin{equation}\label{eq:ultralong-velocity-lifts}
 \begin{aligned}
 &|(d_e)_1|\lesssim(q+A^2)|e|,\qquad |(d_e)_2|\lesssim q|e|,
 \qquad |\mathsf A_{\rm c}^2 e|\lesssim q(q+A^2)|e|,\\
 &V_{d_e}=p_A(d_e)_1+O_{\mathcal Z_\eta}(q|e|),\qquad
 \|R_{d_e}\|_q\lesssim q^2L_q|e|,\qquad
 \|M R_{d_e}\|_{\mathcal H_q'}\lesssim qL_q|e|.
\end{aligned}
\end{equation}
The last inequality uses the mass inequality on both arguments. Here $\mathcal Z_\eta$ is the stationary localized space in the proof of \Cref{th:carrier-physical-projection}.

It remains to control the constant-mean test in the skew form. Write $\mathcal B,\mathcal G,\mathcal M$ at $q=\lambda=0$ on the \emph{current} wave, with $M=\mathcal M$. For both pressure laws the exact vertical identities are
\begin{equation}\label{eq:ultralong-vertical-affine}
 \mathcal B(f,\cdot)=-\mathcal G(1,\cdot),\qquad
 \mathcal B(Y,\cdot)=\mathcal G(f,\cdot)+\mathcal M(1,\cdot),
 \qquad f=\Phi_Y .
\end{equation}
The first was used in \Cref{th:ultralong-surface}. For the second, set $L=w\cdot\nabla$ in physical graph coordinates. In the bulk the difference of the left and right sides is
\[
 \int_{Y<\zeta}\bigl(\rho\,\partial_Y\bar v
            -\rho\beta_A(1+Lf)\bar v\bigr)
          =\int\bar v_s ,
\]
using $\rho_Y=-\rho\beta_A(1+Lf)$. The surface difference is $-\int\bar v_s$ by $W\zeta'=f_s$ and $1+(Lf)^s=a_s$. Thus the identity holds for localized tests. It gives $\mathcal B(p_A,Y)=0$ as well, by taking an affine cutoff in the stationary phase relation.

Take $W=I_{\rm c}e$. The potentially large constant coefficient of the localized part of
$\mathfrak s(W,(\tilde u,\tilde v))$ is
\[
 \mathcal G(V_e,1)+M(V_{d_e},1)
        =\mathcal B(V_e,f)+M(V_{d_e},1)
\]
at zero Floquet exponent. Testing the second row of the realization on $f$ gives the exact identity
\[
 B_q(U_e,f)+G_q(U_{d_e},f)+M(U_{\mathsf A_{\rm c}^2 e},f)=0 .
\]
For the localized terms, replacing $B_q,G_q$ by $\mathcal B,\mathcal G$ costs $O(q|e|)$. The terms containing $R_e,R_{d_e}$ cost $O(qL_q|e|)$, by \eqref{eq:energy-lift-decomposition}, \eqref{eq:ultralong-velocity-lifts} and the mass estimate. The term containing $\mathsf A_{\rm c}^2e$ is $O(q|e|)$ by \eqref{eq:energy-lift-mass}. Consequently \eqref{eq:ultralong-vertical-affine} gives
\begin{equation}\label{eq:ultralong-dual-cancellation}
 \begin{aligned}
 &\mathcal G(V_e,1)+M(V_{d_e},1)
 = -\mathcal G(V_{d_e},f)+M(V_{d_e},1)+O(qL_q|e|)\\
 &= \mathcal B(V_{d_e},Y)+O(qL_q|e|)
  = O(qL_q|e|).
\end{aligned}
\end{equation}
In the last line use $V_{d_e}=p_A(d_e)_1+O_{\mathcal Z_\eta}(q|e|)$ and the stationary phase kernel. The same bound holds if $\mathcal G(V_e,1)$ in the left side is replaced by $G_q(V_e,1)$.

For a general mean test, separate $\tilde u_0(z)-\tilde u_0(0)$ from the constant $\tilde u_0(0)$. The first has the local derivative bound and the second costs at most $r^{-1}\|\tilde u\|_q$. By \eqref{eq:ultralong-dual-cancellation} the latter costs only $qL_q/r\lesssim1$. All nonzero tests against $V_e,V_{d_e}$ have bounded norms, and the other terms satisfy
\[
 \|G_q R_e\|_{\mathcal H_q'}\lesssim rL_q|e|\lesssim |e|,
 \qquad \|M R_{d_e}\|_{\mathcal H_q'}\lesssim |e|,
 \qquad |M(U_e,\tilde v)|\lesssim|e|\|\tilde v\|_{\mathcal M}.
\]
We obtain $|\mathfrak s(I_{\rm c}e,\tilde W)|\lesssim |e|\|\tilde W\|_{\mathbb E_q}$. The inverse of the carrier skew matrix $Q$ in \eqref{eq:carrier-gram} is uniformly bounded. Thus the carrier skew-projection formula gives $\|P_{\rm c}\|\lesssim1$. Adding the surface projections of \Cref{th:ultralong-surface} proves the bound for $P_4$. The same skew-orthogonality and normalization as in \Cref{th:four-mode-block} give the reversible splitting.
\end{proof}

\subsection{Long-range stratification and acoustic accumulation}\label{sec:long-range}
Use the dimensionless variables of \Cref{sec:model}. Consider the pressure
law specified by
\begin{equation}\label{eq:long-law}
 \begin{aligned}
 &\beta(H)=b_\infty+\frac{\theta}{1+H},\\
 &R(-x)=\e^{b_\infty x}(1+x)^\theta,\\
 &b=\beta(0)=b_\infty+\theta<1 .
 \end{aligned}
\end{equation}
Here $x=-z$ is the flattened depth, $b_\infty>0$ and $\theta\ge0$.
The law is isothermal for $\theta=0$. For $b_\infty=0,\theta>0$ the
same formula gives a polytrope with depth offset one and exponent
$m=\theta$. The proofs below use $b_\infty>0$. The steady estimates of
\Cref{sec:branch} are uniform when $b\le b_0<1$. In particular
$\beta(H+h)/\beta(H)$ and its derivatives are bounded uniformly for
$|h|<1/4$ by the explicit formula in \eqref{eq:long-law}.

For the flat horizontal mean let $E$ denote the squared intrinsic
frequency. Conjugation by $R^{1/2}$, with $u=R^{1/2}v$, gives
\begin{equation}\label{eq:long-conjugate}
 \begin{aligned}
 &E_{\rm e}=\frac{q^2}{b_\infty}+\frac{b_\infty}{4},
 \qquad k_E^2=b_\infty(E_{\rm e}-E),\\
 &a_E=\theta(E-b_\infty/2),
 \qquad h_\theta=\frac{\theta(\theta-2)}4,\\
 &Q(E)[u]=\int_0^\infty
 \left[|u'|^2+
 \left(k_E^2-\frac{a_E}{1+x}+\frac{h_\theta}{(1+x)^2}\right)|u|^2\right]\dd x\\
 &\hspace{4.5em}+\big(\beta(0)/2-E\big)|u(0)|^2 .
 \end{aligned}
\end{equation}
The surface term follows from the mass term $|v(0)|^2$ and integration
of the derivative cross term. The form domain for $q,b_\infty>0$ after
conjugation is $H^1(0,\infty)$. In particular the far-field constant is
$k_E^2$, and $a_{E_{\rm e}}$ has the sign of $2q-b_\infty$ for $\theta>0$.

\begin{theorem}\label{th:long-count}
Fix $0<\theta_0<1/4$. There are $H_0,A_0,q_0>0$ and a fixed
low-frequency annulus $H_0q<|\lambda-\ii Cq|<\Omega_0$ such that the
following statements hold for \eqref{eq:long-law} with
$0<q<q_0$, $q\le b_\infty\le3q$, $0\le\theta\le\theta_0$ and
$|A|\le A_0$. In this annulus the essential spectrum is
\[
 \lambda=\ii(Cq+s),\qquad |s|\ge\sqrt{E_{\rm e}} .
\]
The remaining spectrum is imaginary and consists of isolated semisimple
eigenvalues. For $\sigma\in\{-1,1\}$ and $H_0^2q^2<E<E_{\rm e}$ let
$\mathcal N_\sigma(E)$ count the eigenvalues, with algebraic multiplicity,
on $\lambda=\ii(Cq+\sigma s)$ with $H_0q<s<\sqrt E$. Then
\begin{equation}\label{eq:long-count}
 \mathcal N_\sigma(E)=
 \frac{\theta(q^2/b_\infty-b_\infty/4)_+}
 {2\sqrt{b_\infty(E_{\rm e}-E)}}+O(1),
 \qquad t_+=\max(t,0),
\end{equation}
uniformly in the stated parameters and in $E$. If $\theta>0$ and
$b_\infty<2q$, each gap contains an infinite sequence with squared
intrinsic frequencies $E_{j,\sigma}\uparrow E_{\rm e}$, and
\begin{equation}\label{eq:long-quantiles}
 \begin{aligned}
 &\sqrt{b_\infty(E_{\rm e}-E_{j,\sigma})}
 =\frac{\theta(q^2/b_\infty-b_\infty/4)}{2(j+O(1))}
 \qquad (j\to\infty).
 \end{aligned}
\end{equation}
For $b_\infty\ge2q$, each gap contains at most one eigenvalue. At $A=0$
it contains none.
\end{theorem}

\begin{proof}
In the annulus write $z_*=\lambda-\ii Cq$ and $r=q+|\lambda|$.
The two eliminations leading to \eqref{eq:mean-uniform} apply to
\eqref{eq:long-law}. The inverse on $W_*$ uses the uniform higher-harmonic
gaps, and the carrier inverse uses the rescaled off-diagonal entries
$t(\lambda-\ii q/2)/r$ and $-t(\lambda-\ii q/2)/r$, bounded away from
zero there. The material derivative terms of the mean are controlled
by $r^2D_q$. The rescaled phase load uses precisely the cancellation
of its constant-mean terms in \Cref{sec:origin}; the other loads use
the exponential decay of all departures from the reference drift.
These bounds depend on the steady constants and the uniform multiplier
bounds above. Thus the resulting Schur form is
\[
 \mathcal S_A(\lambda)=N_q+z_*^2D_q+\mathcal B_A(\lambda),
 \qquad
 |\mathcal B_A(\lambda)(v,w)|
 \le C|A|\,\mathcal I_{q,r}[v]^{1/2}\mathcal I_{q,r}[w]^{1/2},
\]
with $\mathcal I_{q,r}$ as in \eqref{eq:loc-bnd}. The two-slot estimate
uses the depth weight on each mean factor, including in the rescaled
phase load by $v(x)-v(0)=\int_0^x v'(y)\dd y$. The nonzero harmonic
couplings have no contribution from the horizontally constant
reference; hence insertion of either inverse preserves this estimate.
The same bounds on a slightly larger complex annulus give the Cauchy
bounds in $\lambda$ used below.

Conjugate by $R^{1/2}$ and temporarily impose zero trace at a large depth.
On the Dirichlet tail the reference form is a compact multiplication
perturbation of $-\partial_x^2+q^2+b_\infty^2/4+b_\infty z_*^2$:
the additional multiplication coefficients are bounded and tend to
zero. Away from the stated rays the constant-coefficient tail is
invertible. At fixed spectral parameters its inverse has a bound
independent of the depth cutoff. Taking the cutoff large makes the
tail correction and the off-diagonal operators from $\mathcal B_A$
small in the conjugated form norm. On the bounded interval the leading
derivative term is coercive after adding a compact mass and trace form.
Restoring the trace coordinate shows that the full pencil is Fredholm
of index zero. \Cref{prop:fredholm-transfer} gives the same for the
temporal operator. On the rays, use the mean states with conjugated
potentials $n^{-1/2}\chi((x-n)/n)\e^{\ii\xi x}$,
$\chi\in C_c^\infty(0,1)$ and
$\xi^2=b_\infty(s^2-E_{\rm e})$. Their form--mass states have weak
limit zero and norms bounded above and below for fixed parameters.
The cutoff errors tend to zero, as do the $O(x^{-1})$ reference
coefficients and the exponentially decaying wave errors on their
supports. In the mass residual the factors $\beta^{-1}$ are bounded
for fixed $b_\infty>0$. This is the singular sequence of
\Cref{prop:nonflat-iso-edge} with the additional vanishing
reference potential, and proves essential inclusion at and above the
edges.

For a root off the rays the bound by $N_q+r^2D_q$ first gives
$N_q[v]\asymp |z_*|^2D_q[v]$ and
$|\Im z_*|\asymp r$. The adjoint symmetry and the Cauchy bound give
\[
 |\Im\mathcal B_A(\lambda)(v,v)|
 \le C|A|\,|\Re\lambda|\,r^{-1}(N_q[v]+r^2D_q[v]).
\]
The imaginary part $2\Re\lambda\,\Im z_*D_q[v]$ of the reference
form forces $\Re\lambda=0$. Together with index zero this gives
invertible points off the imaginary axis. Analytic Fredholm theory
then gives isolated roots away from the rays. At any such imaginary
root the derivative in $s>0$ on the branch $\lambda=\ii(Cq+\sigma s)$
equals $-2sD_q[v]+O(|A|sD_q[v])$ on its kernel. It is strictly
negative and gives semisimplicity by reduction to the kernel.
At $s=H_0q$ the Schur form is positive, by $N_q\ge qD_q$ and the
relative estimate. Consequently $\mathcal N_\sigma(E)$ is exactly the
strict negative index of $\mathcal S_A(\ii(Cq+\sigma\sqrt E))$.

In the conjugated variable the form for that index lies between
$Q(E)\pm \mathcal U$, where, for fixed $L,\delta>0$, one may take
\[
 \mathcal U[u]=L|A|
 \left[\int_0^\infty\e^{-\delta x}(|u'|^2+|u|^2)\dd x+|u(0)|^2\right].
\]
This follows from $v'=R^{-1/2}(u'-\beta u/2)$ and uniform bounds on
$q,r,\beta$. A Dirichlet condition at $T$ changes the negative index
of either comparison form by at most one. The interval $[0,T]$
contributes $O_T(1)$ by uniform ellipticity and bounded potentials,
with the surface trace costing at most one further dimension.
On the tail, the derivative weights $1\pm L|A|\e^{-\delta x}$ can be
conjugated to one. Their first two derivatives, and division of the
potential by the derivative weights, add errors bounded by
$C|A|\e^{-\delta x}$. Fix $\varepsilon>0$ so that
$h_\theta-\varepsilon>-1/4$ uniformly on $[0,\theta_0]$. With a
fixed sufficiently large $T$ the tail potentials are bracketed by
\[
 k_E^2-\frac{a_E}{1+x}
       +\frac{h_\theta\pm\varepsilon}{(1+x)^2}.
\]

For $h>-1/4$, consider the Friedrichs form of
$-\partial_t^2-a/t+h/t^2$ on $(0,\infty)$. When $a>0$ its negative
eigenvalues are
\[
 -\frac{a^2}{4(j+1/2+\sqrt{1/4+h})^2},\qquad j=0,1,2,\ldots .
\]
Indeed with eigenvalue $-p^2$, the Friedrichs solution at zero
has the factor $t^{1/2+\sqrt{1/4+h}}$. After extracting this factor
and $\e^{-pt}$, the confluent hypergeometric equation has first
parameter $1/2+\sqrt{1/4+h}-a/(2p)$. Decay requires a terminating
series, giving the displayed levels \citep[Ch.~13]{NIST}.
For $a\le0$, Hardy's inequality gives nonnegativity. Hence the
negative index after adding $k_E^2$ is $(a_E)_+/(2k_E)+O(1)$.
To compare this full half-line count with the Dirichlet tail, restrict
at $t=1+T$. The restriction costs at most one dimension. The bounded
left interval contributes a uniformly bounded index: the strict Hardy
margin leaves a fixed positive multiple of $\int|u'|^2$, while
$|a_E|\int |u|^2/t$ is bounded by an arbitrarily small multiple of
$\int|u'|^2$ plus a bounded multiple of $\int|u|^2$ by
Cauchy--Schwarz and Hardy. Comparison with the Dirichlet Laplacian
on the fixed interval proves the bound. This also applies when
$a_E$ approaches zero. The two tail comparisons give
$\mathcal N_\sigma(E)=(a_E)_+/(2k_E)+O(1)$. Replacing
$(a_E)_+$ by $(a_{E_{\rm e}})_+$ in the count costs at most
$\theta k_E/(2b_\infty)$, which is bounded since $b_\infty\asymp q$.
This proves \eqref{eq:long-count}, and its two one-sided limits at
$E_{j,\sigma}$ give \eqref{eq:long-quantiles}.

For the last assertion, put $D=b_\infty/2-E_{\rm e}$ and
$W=\theta/(2(1+x))$. Completing the square in \eqref{eq:long-conjugate}
gives
\begin{equation}\label{eq:long-square}
 \begin{aligned}
 Q(E)[u]={}&\int_0^\infty|u'-Wu|^2\dd x\\
 &+D\left(\int_0^\infty\frac{\theta|u|^2}{1+x}\dd x+|u(0)|^2\right)\\
 &+(E_{\rm e}-E)
   \left(\int_0^\infty\beta|u|^2\dd x+|u(0)|^2\right).
 \end{aligned}
\end{equation}
If $b_\infty\ge2q$, then $D\ge0$. When $u(0)=0$,
Cauchy--Schwarz applied to $((1+x)^{-\theta/2}u)'$ gives
\[
 |u(x)|^2\le x(1+x)^\theta\|u'-Wu\|_2^2 .
\]
Using $u'=u'-Wu+Wu$, the exponential norm in $\mathcal U$ is
controlled by $C\|u'-Wu\|_2^2$. Thus the Schur form is strictly
positive on the zero-trace subspace for $E<E_{\rm e}$ and small $A$.
Its negative index is at most one. For $A=0$, \eqref{eq:long-square}
is positive on the full gap form domain. The crossing count now
proves the last assertion.
\end{proof}

\begin{theorem}\label{th:long-critical}
Fix sufficiently small $q>0$ and set $b_\infty=2q$ in
\eqref{eq:long-law}, so $E_{\rm e}=q$. There are real analytic
coefficients $\gamma_\sigma(q,\theta)$, $\sigma=\pm1$, on
$0\le\theta\le\theta_0$. For fixed $\theta$ and sufficiently small
nonzero $A$, the gap of sign $\sigma$ contains one simple eigenvalue
if $\gamma_\sigma<0$, and none if $\gamma_\sigma>0$. In the first case
its squared intrinsic frequency $E_\sigma(A)$ satisfies
\begin{equation}\label{eq:long-binding}
 \begin{aligned}
 &q-E_\sigma(A)=\frac{1}{2q}
 \left(\frac{-\gamma_\sigma(q,\theta)}{K_\theta}\right)^{2/(1-\theta)}
 |A|^{4/(1-\theta)}(1+o(1)),\\
 &K_\theta=
 2^\theta\frac{\Gamma((1+\theta)/2)}{\Gamma((1-\theta)/2)} .
 \end{aligned}
\end{equation}
The limit is at fixed $q,\theta$. For $\tau=\sigma\sqrt q$,
$\gamma_\sigma(q,0)=-2\tau q(q+\alpha_\tau^2)$ with $\alpha_\tau$
as in \Cref{sec:threshold}. In particular there is $\theta_*(q)>0$
such that only the positive gap contains an eigenvalue for
$0\le\theta<\theta_*(q)$.
\end{theorem}

\begin{proof}
At $b_\infty=2q$ set $k=k_E>0$. Writing $u=(1+x)^{\theta/2}F$
in \eqref{eq:long-square}, the flat minimum over $F(0)=1$ is
\begin{equation}\label{eq:long-impedance}
 J(k)=\inf_{F(0)=1}\left\{
 \int_0^\infty (1+x)^\theta
 \left[|F'|^2+k^2\left(1+\frac{\theta}{2q(1+x)}\right)|F|^2\right]\dd x
 +\frac{k^2}{2q}\right\}.
\end{equation}
The norm on the zero-trace space is coercive at each $k>0$.
Let $u_k$ be the normalized minimizer in the $u$ variable.
With $y=k(1+x)$, division by $k^{1-\theta}$ gives the reference
energy $\int_k^\infty y^\theta(|F_y|^2+|F|^2)\dd y$ and adds
$(\theta k/(2q))\int_k^\infty y^{\theta-1}|F|^2\dd y$ and
$k^{1+\theta}/(2q)$. The reference minimizer is
\[
 F(y)=\frac{y^\nu K_\nu(y)}{k^\nu K_\nu(k)},\qquad
 \nu=(1-\theta)/2 .
\]
Its energy is $k^\theta K_{1-\nu}(k)/K_\nu(k)$ by the boundary flux.
The small-argument expansions give the limit $K_\theta$
\citep[Ch.~10]{NIST}. If $\theta>0$, the extra integral on this test
is bounded for fixed $\theta$, since the normalized test is bounded
on $[k,1]$ and decays exponentially. For $\theta=0$ its coefficient
is zero. By upper and lower testing,
$J(k)=K_\theta k^{1-\theta}(1+o(1))$.
Moreover $\|u_k'-Wu_k\|_2^2\le J(k)\to0$.
The bound following \eqref{eq:long-square}, now applied to
$u_k-u_0$ with $u_0=(1+x)^{\theta/2}$, shows
$u_k\to u_0$ in the exponentially localized $H^1$ norm.

At fixed $q$ the nonzero block inverse is regular at the mean edge.
The conjugated form correction $\widetilde{\mathcal B}_{\sigma}(A,k)$
is analytic in $A$ and $E=q-k^2/(2q)$ as a two-slot localized form.
Translation by $\pi$ on the periodic variable fixes the mean and
conjugates the complement for $A$ and $-A$. Hence
\[
 \widetilde{\mathcal B}_\sigma(A,k)
 =A^2\mathcal B_{2,\sigma}(k)+O_{q,\theta}(A^4).
\]
After conjugation the flat coefficients depend analytically on
$\theta$ on fixed spaces. The localized coefficients also depend
analytically on $\theta$ by the steady construction and the
inversion off the mean. For fixed $q>0$ this applies on a complex
neighborhood of each point of $[0,\theta_0]$ since the real law has
$\beta\ge 2q$. The map $\theta\mapsto (1+x)^{\theta/2}$ is analytic
in the exponentially localized space, giving real analyticity of
the coefficients in the next display.
Define
\[
 \gamma_\sigma(q,\theta)=\mathcal B_{2,\sigma}(0)(u_0,u_0).
\]
The weighted convergence of $u_k$ and continuity of the coefficient
give
$\mathcal B_{2,\sigma}(k)(u_k,u_k)=\gamma_\sigma(q,\theta)+o(1)$.
At $\theta=0$, the normalized edge profile is constant in the
conjugated variable. Its quadratic trace coefficient is exactly
\eqref{eq:threshold-schur-coeff}. It is negative for $\sigma=1$
and positive for $\sigma=-1$, and the signs persist for
$0\le\theta<\theta_*(q)$.

For the nonflat normalized minimum, write $u=u_k+w$ with $w(0)=0$.
The flat cross term vanishes. The localized norm of $w$ is bounded
by $CQ(E)[w]^{1/2}$ by \eqref{eq:long-square}; the localized norm of
$u_k$ stays bounded as $k\downarrow0$. Minimization in $w$ consequently
changes the value at $u_k$ by $O(A^4)$, uniformly as $k\downarrow0$
at fixed $q,\theta$, by absorbing the mixed bound
$C A^2 Q(E)[w]^{1/2}$. Thus the trace Schur value is
\begin{equation}\label{eq:long-critical-reduction}
 K_\theta k^{1-\theta}(1+o(1))
   +A^2(\gamma_\sigma(q,\theta)+o(1))+O(A^4)
 \qquad (k\downarrow0).
\end{equation}
The zero-trace form is positive. If $\gamma_\sigma<0$, the scalar
value is negative for sufficiently small $k$ at small nonzero $A$.
The index rises to one and \Cref{th:long-count} gives precisely one
crossing. If $\gamma_\sigma>0$, the value is positive for all
sufficiently small $k$ and $A$, so the index there is zero and there
is no crossing. The crossing in the first case tends to the edge
as $A\to0$, by positivity
of the flat form and relative form convergence on compact
subintervals of the gap. Substituting the crossing into
\eqref{eq:long-critical-reduction} gives \eqref{eq:long-binding}.
\end{proof}

\begin{proposition}\label{prop:long-uniform-sign}
There are $q_1,\theta_1,c,C>0$ such that
\begin{equation}\label{eq:long-uniform-gamma}
 \begin{aligned}
 &|\gamma_\sigma(q,\theta)-\gamma_\sigma(q,0)|\le Cq\theta,
        &&0<q<q_1,\quad 0\le\theta\le\theta_1,\\
 &\gamma_+(q,\theta)\le-q^{5/2},
   \qquad \gamma_-(q,\theta)\ge q^{5/2},
        &&0<q<q_1,\quad 0\le\theta\le c q^{3/2}.
 \end{aligned}
\end{equation}
\end{proposition}

\begin{proof}
Work at $b_\infty=2q$ with
$\lambda=\ii(C(A)q+\sigma\sqrt q)$ and set $r=\sqrt q$.
The physical flat edge profile is $v_q(x)=\e^{-qx}$ and
$T_0(x)=R(-x)^{1/2}v_q(x)=(1+x)^{\theta/2}$.
In the mean reduction of \Cref{th:long-count}, let $J_\sigma(A,q,\theta)$
be the localized correction evaluated on this profile in both slots.
Then $\gamma_\sigma(q,\theta)=[A^2]J_\sigma(A,q,\theta)$.
In complex parameters the density factors in the trial and test
slots are extended from real parameters before evaluation, so this
scalar is holomorphic in $A$ and $\theta$.

We give the estimates for the coefficient without requiring a
positive bulk mass at complex $\theta$. The nonzero blocks can be
conjugated by $R^{1/2}$ and put on fixed form spaces, with bulk
multipliers depending on $2q+\theta/(1+x)$, its derivatives, and
the localized steady coefficients. Take $|\theta|$ in a fixed
small complex disc. The steady construction in \Cref{sec:branch}
is uniform there by its complementary inverse and the analytic
implicit function theorem. In fact its coefficients use
$\beta(H)$ and $\mathcal R(H)/R(-x)$, which are uniformly analytic
in $\theta$ on this disc and bounded with their depth derivatives
in the required weighted norms. The flat conjugated nonzero
block on $W_*$ is a uniformly small form perturbation of its
incompressible counterpart. Its inverse and the small-$A$
inverse therefore have uniform bounds. Use the phase and
amplitude lifts of \Cref{sec:cluster} on the remaining pair
of coordinates. Dividing the phase row and column by $r$
gives the block in the proof of \eqref{eq:mean-uniform}, with
off-diagonal leading coefficient proportional to
$(\lambda-\ii q/2)/r$ and separated from zero uniformly.
The phase kernel and the constant-load cancellations used in
that reduction continue holomorphically in $\theta$ because they
are identities for real $\theta$. All estimates there on the
nonzero coordinates use the nonzero-harmonic norms and uniform
bounds on the localized coefficients. Thus the rescaled block
inverse is uniform on fixed small complex $A,\theta$ discs.

On $v_q$, the localized horizontal and vertical derivative
factors are $O(q)$, and the localized material-derivative
factor and its trace are $O(r)$. Multiplication by the gauge
introduces at most $(1+x)^{|\theta|/2}$ after the factor
$\e^{-qx}$ is canceled by $\e^{qx}$; the fixed depth weights
absorb that polynomial. The direct localized mean pairing is
therefore $O(q)$ in both slots taken together. The loads on
$W_*$ and on the amplitude coordinate are $O(r)$ in either
slot. Before phase rescaling the linear phase load is $O(rq)$
by replacing the mean by $v_q-v_q(0)$ after the constant-load
cancellation. The quadratic phase load is $O(r^2)$, and the
stationary one vanishes by the phase kernel. The rescaled phase
load is therefore $O(r)$. Elimination through $W_*$ preserves
these bounds, as its coupling to the rescaled phase is bounded.
Contracting the two $O(r)$ loads with the bounded rescaled
carrier inverse gives $O(q)$. Consequently
$|J_\sigma(A,q,\theta)|\le Cq$ throughout smaller fixed discs.
Cauchy's estimates first for the $A^2$ coefficient and then
for the $\theta$ derivative give $|\partial_\theta\gamma_\sigma|
\le Cq$ uniformly on the real interval in the statement.
This proves the first inequality. By \Cref{th:long-critical},
$-\sigma\gamma_\sigma(q,0)=2\sqrt q\,q(q+\alpha_\tau^2)
\ge2q^{5/2}$. The first bound then gives the second after
decreasing $c$.
\end{proof}

\subsection{Joint limit at the acoustic edge}\label{sec:long-matched}
The count in \Cref{th:long-count} is uniform through the change of
sign of the $1/x$ tail. To resolve individual levels in that
transition, fix a small $q>0$ and $0<\theta\le\theta_0$.
Set
\begin{equation}\label{eq:long-match-scales}
 \begin{aligned}
 &D=b_\infty/4-q^2/b_\infty,\\
 &\ell_A=|A|^{2/(1-\theta)},\\
 &D/\ell_A\longrightarrow d_0\in\R\qquad(A\to0).
 \end{aligned}
\end{equation}
For each $A$ the acoustic edge is calculated at the corresponding
$b_\infty$. The coefficients $\gamma_\sigma$ below are evaluated at
$b_\infty=2q$ as in the proof of \Cref{th:long-critical}.

\begin{theorem}\label{th:long-match}
Let $\sigma=\pm1$ and use \eqref{eq:long-match-scales}.
On the weighted space $L^2((0,\infty),y^\theta\dd y)$ let
$\mathcal L_{\sigma,d_0}$ be the self-adjoint operator with form
\begin{equation}\label{eq:long-match-form}
 \mathcal Q_{\sigma,d_0}[f]
 =\int_0^\infty y^\theta
       \left(|f'|^2+\frac{\theta d_0}{y}|f|^2\right)\dd y
       +\gamma_\sigma(q,\theta)|f(0)|^2 .
\end{equation}
Its form domain consists of locally $H^1$ functions with
$\int_0^\infty y^\theta(|f|^2+|f'|^2)\dd y<\infty$.
If $\kappa>0$ and $-\kappa^2$ is not an eigenvalue of this operator,
then, for sufficiently small nonzero $A$,
\begin{equation}\label{eq:long-match-count}
 \mathcal N_\sigma(E_{\rm e}-\ell_A^2\kappa^2/b_\infty)
   =\#\{\mu\in\operatorname{spec}(\mathcal L_{\sigma,d_0})
                       :\mu<-\kappa^2\},
\end{equation}
where the count uses multiplicity. The negative eigenvalues of
$\mathcal L_{\sigma,d_0}$ are simple.

If $d_0<0$, the limit on each side has infinitely many negative
eigenvalues $-\kappa_{j,\sigma}^2$ ordered increasingly, $j\ge1$.
Their decay rates obey
\begin{equation}\label{eq:long-limit-interlace}
 \kappa_{j,\sigma}>
 \frac{-\theta d_0}{2(j-\theta/2)}>
 \kappa_{j+1,\sigma}.
\end{equation}
In particular the $j$th Stokes level, for each fixed $j$, is simple
for small $A$ and satisfies
\[
 \frac{b_\infty(E_{\rm e}-E_{j,\sigma})}{\ell_A^2}
          \longrightarrow \kappa_{j,\sigma}^2 .
\]
If $d_0\ge0$ and $D\ge0$ for all sufficiently small $A$, put
\[
 B_\theta=\theta^{1-\theta}\frac{\Gamma(\theta)}{\Gamma(1-\theta)} .
\]
The gap of sign $\sigma$ contains one simple eigenvalue if
$\gamma_\sigma+B_\theta d_0^{1-\theta}<0$, and none if the quantity
is positive. In the former case its normalized squared distance
converges to the magnitude of the unique negative eigenvalue of
$\mathcal L_{\sigma,d_0}$. For $0<\theta<\theta_*(q)$ this gives a
positive-gap cutoff at
\[
 d_*=\left(\frac{-\gamma_+(q,\theta)}{B_\theta}\right)^{1/(1-\theta)}
\]
in the limiting detuning, and the negative gap is empty.
\end{theorem}

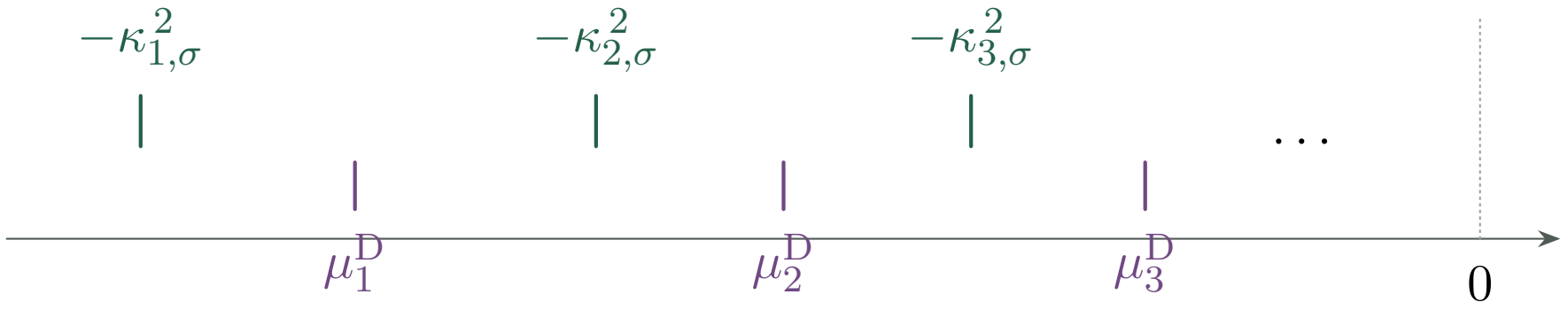
\begin{figure}[!htbp]
\centering
\begin{tikzpicture}[diagram,x=1cm,y=.92cm]
  \draw[axis] (0,0)--(11.6,0);
  \draw[guide] (11,0)--(11,1.8);
  \node[below=2pt] at (11,0) {$0$};
  \foreach \p/\n in {1.0/1,4.4/2,7.2/3} {
    \draw[curvegreen,thick] (\p,.75)--(\p,1.16);
    \node[curvegreen,above=1pt] at (\p,1.16) {$-\kappa_{\n,\sigma}^{\,2}$};
  }
  \foreach \p/\n in {2.6/1,5.8/2,8.5/3} {
    \draw[curveplum,thick] (\p,.24)--(\p,.62);
    \node[curveplum,below=1pt] at (\p,.24) {$\mu_{\n}^{\rm D}$};
  }
  \node at (9.7,.78) {$\cdots$};
\end{tikzpicture}
\caption{Ordering in \Cref{eq:long-limit-interlace} for $d_0<0$.
The Robin levels are shown above the Dirichlet levels
$\mu_j^{\rm D}$ on the same axis. The positions indicate order in the scaled shift from the edge.}
\label{fig:long-interlacing}
\end{figure}

\begin{proof}
Write $\ell=\ell_A$, $d_A=D/\ell$, and set
$E=E_{\rm e}-\ell^2\kappa^2/b_\infty$. In \eqref{eq:long-square} take
$u(x)=(1+x)^{\theta/2}f(\ell(1+x))$. Division of the reference form
by $\ell^{1-\theta}=A^2$ gives
\begin{equation}\label{eq:long-match-rescale}
 \begin{aligned}
 &\int_\ell^\infty y^\theta
 \left[|f'|^2+\kappa^2|f|^2
   +\frac{\theta(d_A+\ell\kappa^2/b_\infty)}{y}|f|^2\right]\dd y\\
 &\hspace{1em}+\ell^\theta(d_A+\ell\kappa^2/b_\infty)|f(\ell)|^2 .
 \end{aligned}
\end{equation}
Extend $f$ constantly to $[0,\ell]$. Denote the full weighted form
space by $\mathcal V$ and its closed subspace of such extensions by
$\mathcal V_\ell$. The trace inequality
\begin{equation}\label{eq:long-match-trace}
 |f(y)-f(0)|\le
 \left(\frac{y^{1-\theta}}{1-\theta}\right)^{1/2}
 \left(\int_0^y t^\theta|f'(t)|^2\dd t\right)^{1/2}
\end{equation}
gives a continuous trace on $\mathcal V$.
The potential $1/y$ is a compact form on $\mathcal V$.
Its part on $[0,\eta]$ has norm $O(\eta^\theta)$ by
\eqref{eq:long-match-trace}, its part on $[R,\infty)$ has norm
$O(R^{-1})$, and compactness on the middle interval follows from
the local $H^1$ embedding. The trace form has rank one. These
compact forms are infinitesimally bounded with respect to the
weighted derivative energy. Indeed a bound by that energy plus the
weighted mass holds, and failure of infinitesimal boundedness would
give a bounded sequence in $\mathcal V$ with mass tending to zero
and with its compact pairing bounded away from zero.
This proves closedness and semiboundedness of
\eqref{eq:long-match-form}. The associated operator is self-adjoint
by the representation theorem for closed forms \citep{Kato}.
At $-\kappa^2<0$ its shifted form is the positive form
$\int y^\theta(|f'|^2+\kappa^2|f|^2)$ plus compact forms, so its
strict negative index counts precisely its eigenvalues below
$-\kappa^2$.

The difference between \eqref{eq:long-match-rescale} and the volume
part of that shifted form has norm tending to zero on
$\mathcal V_\ell$, by \eqref{eq:long-match-trace} and
$d_A+\ell\kappa^2/b_\infty\to d_0$. For the wave correction, the
localized norm estimate in the proof of \Cref{th:long-critical}
gives
\[
 \|u-f(\ell)u_0\|_{H^1_{\rm loc,exp}}
 \le C\ell^{(1-\theta)/2}\|f\|_{\mathcal V}.
\]
Here $\|g\|_{H^1_{\rm loc,exp}}^2=\int_0^\infty
\e^{-\delta x}(|g'|^2+|g|^2)\dd x$ for the fixed depth weight in
the form bound. Indeed $u-f(\ell)u_0$ has zero trace, and the
square norm of its derivative minus $W$ times itself is
$\ell^{1-\theta}\int_\ell^\infty y^\theta|f'|^2\dd y$.
The localized coefficient $A^{-2}\widetilde{\mathcal B}_\sigma$
converges to $\mathcal B_{2,\sigma}(0)$ as $A\to0$, $D\to0$ and
$E\to q$, on the same fixed spaces used in that proof. Hence its
pairing after rescaling differs from
$\gamma_\sigma(q,\theta)|f(0)|^2$ by $o(1)\|f\|_{\mathcal V}^2$.

For each fixed $f\in\mathcal V$, replacing its part on $[0,\ell]$
by $f(\ell)$ gives convergence in $\mathcal V$.
If $-\kappa^2$ is outside the point spectrum, the limiting shifted
form is bounded away from zero on both its positive and negative
spectral subspaces in the positive form norm. Its negative
subspace is finite-dimensional. Approximating that subspace by
the constant extensions gives a lower bound for the negative
index of the rescaled Stokes form. Intersecting the limiting
positive subspace with $\mathcal V_\ell$ gives the upper bound,
since its codimension is at most the limiting index.
The spectral-flow identity of \Cref{th:long-count} proves
\eqref{eq:long-match-count}.

The eigenvalue equation has boundary condition
$\lim_{y\downarrow0}y^\theta f'(y)=\gamma_\sigma f(0)$.
The flux has a limit by integration of the equation and the trace
bound. The pair of trace and flux at zero determines a solution:
if both vanish, integrating the flux equation twice gives
$\sup_{0<y<s}|f(y)|\le Cs\sup_{0<y<s}|f(y)|$ for small $s$,
and ordinary uniqueness then applies. Thus eigenspaces are
one-dimensional. For $d_0<0$, the restriction $f(0)=0$ gives the
Friedrichs Coulomb form in $y^{\theta/2}f$. This identification
follows by integration by parts and density: a zero-trace function
can be cut off near zero since the contribution of the cutoff
derivative is bounded by $C\int_0^{2\eta}y^\theta|f'|^2\dd y$
using \eqref{eq:long-match-trace}. Its exact decay rates are
$-\theta d_0/[2(j-\theta/2)]$, by the calculation in
\Cref{th:long-count}. Restricting the trace has codimension one,
giving interlacing by min--max. Equality would give a common
negative eigenvalue. The finite-energy solution space at infinity
is one-dimensional since the weighted Wronskian tends to zero
along a sequence and is constant. A common eigenfunction would
have zero trace and flux, which is impossible. This proves strict
interlacing. The ordering is illustrated in \Cref{fig:long-interlacing}.
Applying \eqref{eq:long-match-count} on either side of each simple
level gives the level convergence and simplicity on the Stokes branch.

It remains to control the edge itself for $d_0\ge0$. For $d\ge0$
and $\kappa\ge0$ write
\[
 I(d,\kappa)=\inf_{f(0)=1}
 \int_0^\infty y^\theta
    (|f'|^2+\kappa^2|f|^2+\theta d|f|^2/y)\dd y ,
\]
using compactly supported tests with the specified trace. The
minimizer for $d>0$, $\kappa=0$, is proportional to
$s^{1-\theta}K_{1-\theta}(s)$, $s=2\sqrt{\theta d y}$.
It has trace one after normalization. The boundary flux, by the
small-argument Bessel formula, gives
$I(d,0)=B_\theta d^{1-\theta}$. Also $I(0,0)=0$ by dilated
cutoffs, and $I(0,\kappa)=K_\theta\kappa^{1-\theta}$.
For $\kappa>0$ the infimum has a unique minimizer and is strictly
increasing in $\kappa$. The function $I$ is continuous on the closed
positive quadrant: compact tests give upper semicontinuity,
relative form comparison gives continuity in the interior,
and the explicit axis formulas give the lower bound at the axes
by monotonicity. 

First consider sequences with $D\ge0$ when $d_0\ge0$.
The corresponding flat normalized minimum in
\eqref{eq:long-match-rescale} converges to $I(d_0,\kappa)$ uniformly for
$\kappa$ in bounded intervals, including $\kappa\downarrow0$.
Indeed constant extension bounds the missing energy by
$O(\ell^\theta)$, and restricting a near-minimizer changes its trace
by $O(\ell^{(1-\theta)/2})$ by \eqref{eq:long-match-trace}.
The surface term is $O(\ell^\theta)$ and continuity of $I$ handles
the shifted $d_A+\ell\kappa^2/b_\infty$.
The normalized wave correction tends to $\gamma_\sigma(q,\theta)$
by the same local estimates as above and the $O(A^4)$
zero-trace minimization error of \Cref{th:long-critical}.
Since the trace-zero form is positive, the sign of the resulting
scalar decides the index. The explicit value at $\kappa=0$
gives the alternatives in the statement. In the negative-sign
case for the scalar value at $\kappa=0$, strict increase in
$\kappa$ and the lower bound $I(0,\kappa)$ give a unique positive
decay rate. This also gives convergence by
\eqref{eq:long-match-count}.

\end{proof}

If $D<0$ and $D/\ell_A\to0$, the fixed-$\kappa$ convergence in
\eqref{eq:long-match-count} still holds. For $0<\theta<\theta_*(q)$
the additional attractive levels supplied by \Cref{th:long-count}
lie at squared-frequency distances $o(\ell_A^2)$ for each fixed
index beyond the positive surface level and for each fixed
index on the negative side.

\begin{theorem}\label{th:long-edge-state}
Fix a small $q>0$, $0<\theta\le\theta_0$ and a sign $\sigma$ with
$\gamma_\sigma(q,\theta)<0$. For small nonzero $A$ there is a unique
$b_{\infty,\sigma}^*(A)$ on the side $0\le D<D_0$ at which the acoustic
edge of sign $\sigma$ has a finite-energy eigenfunction, where $D_0>0$
is fixed at these $q,\theta$. The cutoff satisfies
\begin{equation}\label{eq:long-actual-cutoff}
 b_{\infty,\sigma}^*(A)=2q+
     2\left(\frac{-\gamma_\sigma(q,\theta)}{B_\theta}\right)^{1/(1-\theta)}
     |A|^{2/(1-\theta)}+o(|A|^{2/(1-\theta)}).
\end{equation}
The gap contains one simple eigenvalue for
$2q\le b_\infty<b_{\infty,\sigma}^*(A)$. At the cutoff the gap is empty and the
eigenspace at the edge is one-dimensional. Above the cutoff and
within $D<D_0$ the gap and edge have no eigenvalue. If
$\gamma_\sigma(q,\theta)>0$, the gap and edge have no eigenvalue
throughout $0\le D<D_0$ for small $A$.
\end{theorem}

\begin{proof}
Keep $q,\theta$ fixed and express $b_\infty$ as a function of $D$.
On the imaginary branch let $\widetilde{\mathcal B}_\sigma(A,D,E)$
be the conjugated correction to $Q(E)$. In a fixed neighborhood of
the edge at $D=0$ this form and its first derivatives in $D,E$ have
localized norm $O_{q,\theta}(A^2)$. This is the fixed-space even
analytic expansion used in \Cref{th:long-critical}, now with
$b_\infty$ variable near $2q$. For $D>0$ minimize the conjugated
Schur form at $E=E_{\rm e}$ on the affine space $u(0)=1$ built
from the completion of zero-trace tests in the norm
$Q(E_{\rm e})^{1/2}$. The localized estimate following
\eqref{eq:long-square} holds on this completion. It gives
coercivity on the zero-trace space for the perturbed form.
The resulting scalar minimum $M_\sigma(A,D)$ and minimizer $u_D$
depend differentiably on $D>0$, since the norms of the zero-trace
completions at nearby positive $D$ are equivalent. 

A fixed compact unit-trace test bounds the minimum from above
uniformly for $0<D<D_0$. Using the square bound for a difference
of equal traces and absorbing the localized correction shows that
$\|u_D'-Wu_D\|_2$ and the localized $H^1$ norm of $u_D$ are bounded
uniformly there. The first variation in the minimizer vanishes,
so \eqref{eq:long-square} gives
\[
 \partial_D M_\sigma(A,D)=1+
 \theta\int_0^\infty\frac{|u_D|^2}{1+x}\dd x+O_{q,\theta}(A^2)>0.
\]
The scalar minimum at $D=\ell_A d$ for fixed $d>0$ is
$A^2[B_\theta d^{1-\theta}+\gamma_\sigma(q,\theta)+o(1)]$.
This is the repulsive comparison in \Cref{th:long-match} with
$\kappa=0$. For $\gamma_\sigma<0$ the signs on either side of
$d=(-\gamma_\sigma/B_\theta)^{1/(1-\theta)}$ and strict
monotonicity give a unique zero. Its detuning divided by $\ell_A$
converges to that $d$. Since $\partial_{b_\infty}D=1/2$ at
$b_\infty=2q$, this gives \eqref{eq:long-actual-cutoff}.
For $\gamma_\sigma>0$ the same rescaled comparison is uniform
for $0<D\le\ell_A$, by constant extension and restriction as in
the proof of \Cref{th:long-match}. The minimum is positive there
for small $A$, and it is increasing on the full interval.

For $D>0$ the corresponding unit-trace minimum below the edge
converges to $M_\sigma$ as $E\uparrow E_{\rm e}$. A compact
approximation to $u_D$ gives the upper limit. For the lower
bound, the subedge minimizer has uniformly bounded localized
norm by the same test and the square bound. The extra mass term
in \eqref{eq:long-square}, including its surface contribution,
and the derivative bound for the correction give a lower bound
$M_\sigma+(E_{\rm e}-E)(1-O_{q,\theta}(A^2))$ near the edge.
Hence the gap count is one if $M_\sigma<0$ and zero if
$M_\sigma\ge0$, by the monotone index count in \Cref{th:long-count}.
At $D=0$ the gap assertion follows from \Cref{th:long-critical}.

It remains to verify finite energy at the edge zero. Set $t=1+x$.
The reference homogeneous bulk equation at $E_{\rm e}$ for
$D>0$ has solutions
\[
 \sqrt t\, I_{1-\theta}(2\sqrt{\theta Dt}),\qquad
 \sqrt t\, K_{1-\theta}(2\sqrt{\theta Dt}),
\]
with nonzero constant Wronskian, by the modified Bessel equation.
The inhomogeneous bulk load from the wave correction belongs to
an exponentially localized $H^{-1}$ space. More precisely it is
$g_0+\partial_x g_1$ on $x>0$, where $\|\e^{\delta' x}g_j\|_2$
is bounded by $C_{q,\theta}|A|^2\|u\|_{H^1_{\rm loc,exp}}$ for
some $\delta'>0$. This follows by duality in the localized form
estimate, testing with zero trace and representing the functional
on the weighted test and its first derivative. Variation of
constants with integration over $y\ge x$ gives an exponentially
decaying particular solution. In fact the kernel is the
antisymmetric product of the two displayed solutions, divided by
their Wronskian, and vanishes at $y=x$. Integration by parts in
the $g_1$ term gives kernels bounded by
$C\e^{C(\sqrt{1+x}+\sqrt{1+y})}$, also for the required first
derivatives, together with a local $g_1(x)$ term after
differentiation. The exponential bound on the load therefore gives
an $H^1$ particular solution. Every function in the affine
edge space has at most polynomial growth by the square bound.
Thus the growing $I_{1-\theta}$ component of $u_D$ vanishes, and
the $K_{1-\theta}$ component belongs to $H^1$. At the scalar zero
the unit-trace minimizer solves the full mean equation, so it
reconstructs a finite-energy eigenfunction by the nonzero block
inverse. Positivity on the zero-trace space gives geometric
multiplicity one and excludes an edge eigenfunction at any
nonzero scalar value.

At $D=0$ the two homogeneous solutions at the edge are
$t^{\theta/2}$ and $t^{1-\theta/2}$. The same terminal variation
of constants now gives an $H^1$ particular solution, whose localized
norm is at most $C_{q,\theta}|A|^2\|u\|_{H^1_{\rm loc,exp}}$ by the
polynomial kernel bounds. Neither homogeneous component can occur
in an $H^1$ eigenfunction. Absorbing this estimate shows that
the mean, and then the full eigenfunction, must vanish.
\end{proof}

\subsection{Quantitative levels and detachment from the edge}\label{sec:long-quantitative}
Fix $q>0$ and $0<\theta\le\theta_0$ as in \Cref{th:long-match}.
In this subsection the constants can depend on $q,\theta$ and on
the limiting spectral level. Write $\ell=\ell_A$, $d=D/\ell$,
$t=b_\infty(E_{\rm e}-E)/\ell^2$ and
$\gamma_\sigma=\gamma_\sigma(q,\theta)$. All the depth rescalings
refer to the conjugated horizontal mean. We use three consequences
of the exact rescaled form, including the regime $-D=o(\ell)$
in which the acoustic levels below the surface level are closer
to the edge than the scale of \Cref{th:long-match}.

\begin{theorem}\label{th:long-error}
Suppose $d\to d_0$ and $-t_0<0$ is a fixed eigenvalue of
$\mathcal L_{\sigma,d_0}$ in \Cref{th:long-match}. For small nonzero
$A$ the Stokes level corresponding to $-t_0$ is simple, and
\begin{equation}\label{eq:long-rate}
 \left|\frac{b_\infty(E_{\rm e}-E_\sigma)}{\ell^2}-t_0\right|
 \le C\big(|A|^2+|d-d_0|\big).
\end{equation}
\end{theorem}

\begin{theorem}\label{th:long-slope}
Assume $\gamma_\sigma<0$. Put
\[
 d_*=\left(\frac{-\gamma_\sigma}{B_\theta}\right)^{1/(1-\theta)},
 \qquad d_{*,A}=\frac{D(b_{\infty,\sigma}^*(A))}{\ell},
\]
with $b_{\infty,\sigma}^*(A)$ from \Cref{th:long-edge-state}.
Then
\begin{equation}\label{eq:long-sharp-cutoff}
 d_{*,A}=d_*+O(|A|^2),
 \qquad b_{\infty,\sigma}^*(A)=2q+2d_*\ell+O(\ell |A|^2).
\end{equation}
There are $a_0,\varepsilon_0,C>0$ such that for
$0<|A|<a_0$ and $0<d_{*,A}-d<\varepsilon_0$, the unique gap
eigenvalue satisfies
\begin{equation}\label{eq:long-linear-slope}
 \left|\frac{b_\infty(E_{\rm e}-E_\sigma)}
                 {\ell^2(d_{*,A}-d)}
       -\frac{6\theta d_*}{2-\theta}\right|
 \le C\big(|A|+d_{*,A}-d\big).
\end{equation}
In particular this estimate holds for arbitrarily small positive
distances to the exact cutoff at each sufficiently small amplitude.
\end{theorem}

\begin{theorem}\label{th:long-inner-ladder}
Suppose $\gamma_\sigma\ne0$, $D<0$ and $h=-D=o(\ell)$.
Let $m_\sigma=\mathbf 1_{\{\gamma_\sigma<0\}}$. Order the levels
of sign $\sigma$ by increasing squared intrinsic frequency
$E_{j,\sigma}$, starting with $j=1$ in the acoustic window of
\Cref{th:long-count}. For each fixed $j\ge1$ the level with index
$j+m_\sigma$ is simple for small $A$, and
\begin{equation}\label{eq:long-inner-rate}
 \left|
 \frac{b_\infty(E_{\rm e}-E_{j+m_\sigma,\sigma})}{h^2}
     -\frac{\theta^2}{4(j-\theta/2)^2}\right|
 \le C_j\left(|A|^2+\frac{h^{1-\theta}}{|A|^2}\right).
\end{equation}
If $m_\sigma=1$, the first level has distance of order $\ell^2$
in squared intrinsic frequency, as in \Cref{th:long-match} at $d_0=0$.
\end{theorem}

\begin{proof}[Proof of \Cref{th:long-error}]
Let $\mathcal V$ and $\mathcal V_\ell$ have the meaning in
\Cref{sec:long-matched}. Use the notation
\[
 \begin{aligned}
 &P_{d,t}[f]=\int_0^\infty y^\theta
       (|f'|^2+t|f|^2+\theta d|f|^2/y)\dd y,\\
 &T_\ell f(x)=(1+x)^{\theta/2} f(\ell(1+x)),\qquad
 u_0(x)=(1+x)^{\theta/2}.
 \end{aligned}
\]
Sesquilinear forms below are denoted by the same letters.
On $\mathcal V_\ell$, the rescaled Stokes form is exactly
\begin{equation}\label{eq:long-exact-scaled}
 P_{d+\ell t/b_\infty,t}[f]
 -\frac{t\ell^{1+\theta}}{1+\theta}|f(0)|^2
 +\mathcal R_A(d,t)[f],
 \qquad
 \mathcal R_A(d,t)[f]=A^{-2}\widetilde{\mathcal B}_\sigma
                 (A,D,E)[T_\ell f].
\end{equation}
Indeed the boundary term in \eqref{eq:long-match-rescale} equals
the integral of $\theta(d+\ell t/b_\infty)y^{\theta-1}|f|^2$
over the constant extension. Only the weighted mass on $[0,\ell]$
is subtracted. The fixed-$q$ analytic and even expansion gives
\begin{equation}\label{eq:long-scaled-analytic}
 \begin{aligned}
 &\|A^{-2}\widetilde{\mathcal B}_\sigma(A,D,E)-
                 \mathcal B_{2,\sigma}(0)\|_{\rm loc}
                 \le C(|A|^2+|D|+|E-q|),\\
 &\|\partial_d(A^{-2}\widetilde{\mathcal B}_\sigma)\|_{\rm loc}
        \le C\ell,\qquad
   \|\partial_t(A^{-2}\widetilde{\mathcal B}_\sigma)\|_{\rm loc}
        \le C\ell^2 .
 \end{aligned}
\end{equation}
The norm is that of a form on the exponentially localized
$H^1$ space in \Cref{sec:long-matched}. The last two bounds
follow by the chain rule, since $q$ is fixed and $d,t$ are bounded.
The estimate leading to \eqref{eq:long-match-count} gives
\begin{equation}\label{eq:long-corrector-scale}
 \|T_\ell f-f(0)u_0\|_{\rm loc}
 \le C\ell^{(1-\theta)/2}
   \left(\int_\ell^\infty y^\theta|f'|^2\dd y\right)^{1/2}.
\end{equation}
In particular the form difference from
$P_{d_0,t}+\gamma_\sigma|\operatorname{tr}|^2$ is
$O(|A|+|d-d_0|)$ on $\mathcal V_\ell$.

Let $\phi$ be the limiting eigenfunction at $-t_0$, normalized by
$\|\phi\|_{L^2(y^\theta\dd y)}=1$. Its equation and the trace bound give
$\phi(y)-\phi(0)=O(y^{1-\theta})$ and $|\phi'(y)|\le C y^{-\theta}$
for $0<y\le1$. Write $\phi_\ell$ for its constant extension from
$[\ell,\infty)$. Then
\begin{equation}\label{eq:long-clamp}
 \|\phi_\ell-\phi\|_{\mathcal V}\le C|A|,
 \qquad
 \|T_\ell\phi_\ell-\phi(0)u_0\|_{\rm loc}\le C|A|^2 .
\end{equation}
For the second bound integrate the derivative estimate up to
$y=\ell(1+x)\le1$ and differentiate the resulting pullback in
$x$. The remaining depth $x\ge\ell^{-1}-1$ is exponentially
small in the localized norm, by the global weighted $H^1$ bound.
If necessary normalize $\phi_\ell$ by its mass pairing with
$\phi$, which differs from one by $O(\ell^2)$ by integration on
$[0,\ell]$.

The limiting shifted form at $t_0$ has kernel $\operatorname{span}\{\phi\}$
and is invertible on the mass-orthogonal complement. Its restrictions
to the corresponding complements in $\mathcal V_\ell$ have uniformly
bounded inverses. Here is the compactness argument used also below.
The spaces of constant extensions approximate every vector in
$\mathcal V$ strongly. Subtracting its pairing with $\phi$ times
the normalized $\phi_\ell$ gives the same property on the complements.
A sequence of unit vectors with residual tending to zero on the
restricted complements would have a weak limit in the limiting kernel
on that complement, hence zero. The compact potential and trace forms
then tend to zero on the sequence. Testing against the sequence
contradicts coercivity of the derivative plus the $t_0$ mass form.
The same inverse bound holds for the perturbed forms at nearby $t$.

Eliminate this complement. At $t=t_0$ the reference diagonal
on $\phi_\ell$ is quadratic in $\phi_\ell-\phi$, since the
limiting form annihilates $\phi$. By \eqref{eq:long-scaled-analytic}
and \eqref{eq:long-clamp} the diagonal error at fixed $t_0$ is
$O(|A|^2+|d-d_0|)$. The mixed residual on the complement is
$O(|A|+|d-d_0|+|t-t_0|)$. The scalar equation therefore has
the form
\[
 (t-t_0)\|\phi_\ell\|_{L^2(y^\theta\dd y)}^2
 +O(|A|^2+|d-d_0|+|t-t_0|^2)=0 .
\]
By the counting convergence in \Cref{th:long-match}, the root exists,
is simple, and tends to $t_0$. Absorbing the quadratic term
proves \eqref{eq:long-rate}.
\end{proof}

\begin{proof}[Proof of \Cref{th:long-slope}]
Use $d$ in a compact positive neighborhood of $d_*$ and
$0\le t\le t_1$ with $t_1$ fixed. Write $d'=d+\ell t/b_\infty$,
and let $f_{d',t}$ minimize $P_{d',t}$ with trace one on the full
half-line. At $t=0$ use the finite derivative and $1/y$ potential
norm. Normalized minimizers obey $0\le f_{d',t}\le f_{\underline d,0}$
for a fixed $0<\underline d<d'$, by testing the scalar equation
against the negative part and the positive part of the difference.
The comparison function is the decaying Bessel solution in
\Cref{th:long-match}. The infimum and the flux at zero are bounded
uniformly by a compact test. Integrating the flux equation gives
$f_{d',t}(y)=1+O(y^{1-\theta})$ and
$|f'_{d',t}(y)|\le C y^{-\theta}$ for $0<y\le1$.

On $[\ell,\infty)$ the flat minimizing profile with trace one is
$f^\flat=f_{d',t}/f_{d',t}(\ell)$, extended constantly below $\ell$.
Its flat energy in \eqref{eq:long-exact-scaled} differs from
$P_{d',t}[f_{d',t}]$ by $O(|A|^2)$, by the flux and trace
bounds. Its pullback differs from $u_0$ in localized norm by
$O(|A|^2)$, as in \eqref{eq:long-clamp}. The mixed normalized
wave form against zero-trace variations is $O(|A|)$ in the
dual of $P_{d',t}^{1/2}$ by \eqref{eq:long-corrector-scale},
and its diagonal restriction there is $O(|A|^2)$ relatively.
If $f_A$ is the unit-trace minimizer of the full rescaled form,
then
\begin{equation}\label{eq:long-profile-energy}
 P_{d',t}[f_A-f^\flat]^{1/2}\le C|A|.
\end{equation}
The minimum differs from its value on $f^\flat$ by $O(|A|^2)$.
At $t=0$ this gives
\[
 A^{-2}M_\sigma(A,\ell d)=B_\theta d^{1-\theta}
                         +\gamma_\sigma+O(|A|^2).
\]
Since $d_{*,A}\to d_*$ and the derivative of $B_\theta d^{1-\theta}$
is positive there, $d_{*,A}=d_*+O(|A|^2)$. The expansion
$b_\infty=2q+2D+O_q(D^2)$ and $\ell=O(|A|^2)$ give
\eqref{eq:long-sharp-cutoff}.

To control the mass norm at $t=0$, set $w=f_A-f^\flat$ and test its
zero-trace equation with $p_R w$, where
$p_R(y)=1+\varepsilon\min(y,R)$ and $\varepsilon>0$ is small.
Taking the real part of $P_{d',t}(w,p_R w)$ controls
\[
 {\cal E}_R[w]=\int_\ell^\infty p_R y^\theta
            (|w'|^2+t|w|^2+|w|^2/y)\dd y .
\]
Indeed $(p'_R)^2 y/p_R^2\le\varepsilon/4$ and Cauchy--Schwarz
absorbs the cross term. The pullback of $p_R w$ in the localized
norm is bounded by $C|A|{\cal E}_R[w]^{1/2}$, uniformly in $R$.
To verify this, use the zero trace of $w$ at $\ell$ to bound
the pullback of $w$ by \eqref{eq:long-match-trace} and its
derivative estimate, as in \eqref{eq:long-corrector-scale}.
The extra factors $p_R(\ell(1+x))$ and its $x$ derivative are
bounded by a polynomial in $1+x$ uniformly in $R$, which
is absorbed by reducing the exponential depth weight.
The normalized wave form on the right is consequently bounded
by $C|A|{\cal E}_R[w]^{1/2}$ since $\|T_\ell f_A\|_{\rm loc}$
is bounded by \eqref{eq:long-profile-energy}. Letting $R\to\infty$
gives $\|w\|_{L^2(y^\theta\dd y)}\le C|A|$.

Let $f_*=f_{d_*,0}$, $J_0=\int y^\theta f_*^2\dd y$ and
$J_{-1}=\int y^{\theta-1} f_*^2\dd y$. The same multiplier
argument, now for the difference of the full flat solutions
$f_{d',t}-f_*$, shows
\[
 \|f_A-f_*\|_{L^2(y^\theta\dd y)}+
 \|f_A-f_*\|_{L^2(y^{\theta-1}\dd y)}
       \le C(|A|+|d-d_*|+t).
\]
In the flat comparison the forcing is
$(\theta(d_*-d')/y-t)f_*$ and is bounded against
$p_R(f_{d',t}-f_*)$ by $C(|d'-d_*|+t){\cal E}_R^{1/2}$,
using the stretched exponential decay of $f_*$. Normalizing
and extending at $\ell$ costs $O(|A|^2)$ in both weighted mass
norms by the near-zero trace bound and the same decay estimate.

Denote the minimum of \eqref{eq:long-exact-scaled} by $S_A(d,t)$.
Compare its values at $(d,t)$ and $(d_{*,A},0)$ by testing each
minimum in the other's form. The trace is one at both minima,
so \eqref{eq:long-exact-scaled}, \eqref{eq:long-scaled-analytic}
and the two mass estimates give
\[
 S_A(d,t)-S_A(d_{*,A},0)
 =\theta J_{-1}(d-d_{*,A})+J_0t
 +O\big((|A|+|d-d_{*,A}|+t)(|d-d_{*,A}|+t)\big).
\]
Here $S_A(d_{*,A},0)=0$. For $0<d_{*,A}-d<\varepsilon_0$,
the scalar is negative at $t=0$ and positive at
$t=C(d_{*,A}-d)$ for sufficiently large fixed $C$
by this bound. The minimum is continuous in $t\ge0$ in the
range considered. This follows from comparison on the two
minimizers and their uniform mass bounds. The unique spectral
root therefore has $t=O(d_{*,A}-d)$, and the displayed identity
gives its slope with error $O(|A|+d_{*,A}-d)$.

To evaluate the slope, put $a=\theta d_*$. The equation
$(y^\theta f_*')'=a y^{\theta-1}f_*$ and integration of
$(y^{\theta+2} f_*'^2)'$ give
\[
 (2-\theta)\int_0^\infty y^{\theta+1} f_*'^2\dd y
       =a(1+\theta)J_0 .
\]
Testing the same equation by $y f_*$ gives
$\int y^{\theta+1}f_*'^2=-a J_0+(\theta/2)J_{-1}$.
The boundary terms vanish by the derivative bound at zero
and the decay at infinity. Thus $\theta J_{-1}/J_0=6a/(2-\theta)$,
which proves \eqref{eq:long-linear-slope}.
\end{proof}

\begin{proof}[Proof of \Cref{th:long-inner-ladder}]
Use $h$ in place of $\ell$ in the pullback and denote the
new variable by $z=b_\infty(E_{\rm e}-E)/h^2>0$.
After division by $h^{1-\theta}$ the form on $\mathcal V_h$ is
\begin{equation}\label{eq:long-inner-form}
 P_{-1+h z/b_\infty,z}[f]
 -\frac{z h^{1+\theta}}{1+\theta}|f(0)|^2
 +h^{\theta-1}\widetilde{\mathcal B}_\sigma(A,D,E)[T_h f].
\end{equation}
Split the trace by a fixed smooth compact profile equal to one
near zero, and put $R_A=|A|^2/h^{1-\theta}\to\infty$. The trace
diagonal is $R_A(\gamma_\sigma+o(1))$ by the analytic localized
expansion. On the trace-zero subspace the wave term has norm
$O(R_A h^{1-\theta})=O(|A|^2)$ by \eqref{eq:long-corrector-scale}
with $h$ replacing $\ell$. The mixed term is
$O(1+R_A h^{(1-\theta)/2})$. Eliminating the trace changes the
zero-trace form by an operator of norm
\[
 O\big(R_A^{-1}+R_A h^{1-\theta}\big)
                 =O\big(h^{1-\theta}/|A|^2+|A|^2\big).
\]
These bounds hold uniformly for $z$ in compact positive intervals.
The trace diagonal contributes exactly $m_\sigma$ to the negative
index. The remaining form is a small perturbation of $P_{-1,z}$
with zero trace at zero. Its restrictions to profiles zero on
$[0,h]$ approximate that form by the trace inequality and cutoff
density argument of \Cref{th:long-match}. The compactness argument
in \Cref{th:long-error} proves convergence of their negative
indices whenever the limiting Dirichlet form has no kernel.
Together with \Cref{th:long-count} this shows that the $j$th
Dirichlet level matches the Stokes level with index $j+m_\sigma$.
The limiting decay rates are those of \eqref{eq:long-limit-interlace}
with $d_0=-1$. Counting on either side shows simplicity.

For the rate, the normalized limiting Dirichlet eigenfunction
is $O(y^{1-\theta})$ at zero, with derivative $O(y^{-\theta})$.
Cutting it off on $[0,h]$ and interpolating with a smooth
cutoff on $[h,2h]$ costs $O(h^{(1-\theta)/2})$ in the weighted
form norm. The limiting kernel equation makes the diagonal
error quadratic in this difference, hence $O(h^{1-\theta})$.
The remaining operator error is
$O(|A|^2+h^{1-\theta}/|A|^2+h)$ by \eqref{eq:long-inner-form}
and elimination of the trace. Applying the scalar complement
argument of \Cref{th:long-error} at the simple Dirichlet
root gives \eqref{eq:long-inner-rate}. The first level for
$m_\sigma=1$ follows from the fixed-$\kappa$ convergence in
\Cref{th:long-match} at $d_0=0$.
\end{proof}

\subsection{The joint small-compressibility limit}\label{sec:joint-long-corner}
In this subsection $k_E^2=b_\infty(E_{\rm e}-E)$, and $D=b_\infty/4-q^2/b_\infty$ as before. The cutoff on the positive intrinsic-frequency side is denoted by $D_*=D(b_{\infty,+}^*(A))$. We give a parameter sector in which the surface signs are known and a formulation in terms of the exact surface coefficients for general joint paths.

\begin{theorem}\label{th:corner-main}
There are absolute constants $c,A_0,q_0>0$ such that the following conclusions hold along every joint limit
\begin{equation}\label{eq:corner-sector}
 0<q<q_0,\qquad 0<|A|<A_0,\qquad 0<\theta\le c q^{3/2},
 \qquad (A,q,\theta)\longrightarrow(0,0,0).
\end{equation}
At $D=k_E=0$ let $-G_\sigma$ be the unit-trace minimum of the conjugated mean form of sign $\sigma$, with the zero-trace variations completed in the norm $\|u'-Wu\|_2$. Then
\begin{equation}\label{eq:corner-G}
 G_\sigma=2\sigma |A|^2q^{5/2}
       \big[1+O(A^2+q+\theta/q^{3/2})\big].
\end{equation}
In particular $G_+>0>G_-$ on the indicated range for small $c,A_0,q_0$. Put $s=G_+^{1/(1-\theta)}$. The positive cutoff satisfies
\[
 D_*=(G_+/B_\theta)^{1/(1-\theta)}(1+o(1))
                  =s(1+o(1)).
\]
Let $a_*=\theta D_*$ and $\delta=D_*-D>0$. If $\delta/a_*\to0$, the positive gap eigenvalue satisfies
\begin{equation}\label{eq:corner-linear}
 \frac{b_\infty(E_{\rm e}-E_+)}{\theta D_*\delta}
 =\frac{6}{2-\theta}
   +O\left(A^2+a_*^{(1-\theta)/2}+\frac{a_*}{q}
       +\frac{A^2a_*^{1+\theta}}{q}+\frac{\delta}{a_*}\right).
\end{equation}
The error is uniform down to every positive $\delta$ with $\delta/a_*\to0$.

More generally, if $\delta/a_*\to L\in(0,\infty)$, then
\begin{equation}\label{eq:corner-crossover}
 \frac{b_\infty(E_{\rm e}-E_+)}{a_*^2}\longrightarrow v_L,
 \qquad
 \begin{aligned}
 L&=\int_0^{v_L}\int_0^\infty F_v(y)^2\dd y\,\dd v\\
  &=\sqrt{v_L}-\log(2\sqrt{v_L})
                        -\psi\!\left(1+\frac1{2\sqrt{v_L}}\right).
 \end{aligned}
\end{equation}
Here $\psi$ is the digamma function, and $F_v(0)=1$ is the normalization of the decaying solution of
$-F_v''+(y^{-1}+v)F_v=0$ on $y>0$. For every $L>0$,
$v_L>3L$. Thus the linear law cannot hold uniformly over the
larger regime $\delta/D_*\to0$ alone.
\end{theorem}

\begin{theorem}\label{th:corner-ladder}
Assume \eqref{eq:corner-sector} and let $D=-h<0$ with $h/s\to0$.
There is one positive surface eigenvalue at $k_E/s\to1$.
For either sign $\sigma$, order the levels by increasing squared
intrinsic frequency as in \Cref{th:long-inner-ladder}. Put $m_+=1$,
$m_-=0$. For each fixed $j\ge1$, the level $j+m_\sigma$ is simple
for sufficiently small parameters and satisfies
\begin{equation}\label{eq:corner-ladder-rate}
 \left|
 \frac{b_\infty(E_{\rm e}-E_{j+m_\sigma,\sigma})}{(\theta h)^2}
 -\frac{1}{4(j-\theta/2)^2}\right|
 \le C_j\left(|A|^2+(h/s)^{1-\theta}\right),
\end{equation}
with $C_j$ independent of $q,\theta,A,h$. In particular the
two scales are $s$ and $\theta h$ in the depth decay variable.
\end{theorem}

\begin{corollary}\label{cor:corner-sign-conditional}
Along arbitrary joint limits $A,q,\theta\to0$ with $\theta>0$,
the estimates \eqref{eq:corner-linear} and
\eqref{eq:corner-crossover} and the cutoff asymptotic
$D_*=(G_+/B_\theta)^{1/(1-\theta)}(1+o(1))$ hold whenever
the exact coefficient defined in \Cref{th:corner-main} satisfies
$G_+>0$. If also $G_-<0$ and $|G_-|\asymp G_+$, then
\eqref{eq:corner-ladder-rate} and the surface-level conclusion hold
whenever $h/s\to0$. The constants in the latter assertions may
depend on the fixed comparability constants for $|G_-|/G_+$.
There is no restriction on the ratio $\theta/q$ in this formulation.
\end{corollary}

\begin{proof}[Uniform reduction]
In the physical depth variable $x$, write $T=1+x$,
$u_0=T^{\theta/2}$ and $W=u_0'/u_0$. Set $K=k_E^2$.
For $D\ge0$ the flat mean form from \eqref{eq:long-square} is
\begin{equation}\label{eq:corner-physical}
 Q_{D,K}[u]=\|u'-Wu\|_2^2
       +K\|u\|_2^2+(D+K/b_\infty)
                  \left(|u(0)|^2+\theta\int_0^\infty |u|^2/T\,\dd x\right).
\end{equation}
The same identity holds as a signed form for $D<0$.
Denote the localized wave correction in this variable by $\mathcal B$.
Uniformly when $b_\infty$ is near $2q$ and $E$ lies in a fixed
relative neighborhood of $q$, it satisfies
\begin{equation}\label{eq:corner-B-bounds}
 \begin{aligned}
 &\|\mathcal B\|_{\rm loc}+\|\partial_{b_\infty}\mathcal B|_E\|_{\rm loc}
                   +q\|\partial_E\mathcal B\|_{\rm loc}\le C A^2,\\
 &|\mathcal B(u_0,u_0)|\le CA^2 q,\qquad
   |\mathcal B(u_0,w)|+|\mathcal B(w,u_0)|
                         \le CA^2\sqrt q\,\|w\|_{\rm loc}.
 \end{aligned}
\end{equation}
These estimates are on fixed exponentially localized spaces.
To verify the parameter radii, keep $E/q$ on a fixed complex
disc about $1$ and vary $b_\infty$ in a fixed small disc about
zero. The steady inverse and the conjugated $W_*$ block in
\Cref{prop:long-uniform-sign} are uniform on these discs.
The rescaled phase and amplitude block has its two
off-diagonal entries proportional to
$(\lambda-\ii q/2)/\sqrt q$, bounded away from zero, and its
amplitude diagonal is $O(q+A^2)$. The rescaled phase row has a
uniform bound because its stationary term vanishes and its
first temporal and Floquet terms are divided by $\sqrt q$.
The phase diagonal starts at quadratic order before rescaling.
These identities hold for the full pressure law and extend
analytically, also when the parameters are complex. Thus the
same elimination and the localized two-slot bounds used in
\Cref{prop:long-uniform-sign} apply on these discs. Cauchy's
estimates in $b_\infty,E/q$ and evenness in $A$ give the first
line. On the physical profile $R^{-1/2}u_0=\e^{-b_\infty x/2}$
the localized spatial and
material factors are respectively $O(q)$ and $O(\sqrt q)$
when $b_\infty\asymp q$. The constant-mean cancellation in
the linear phase load gives the same $O(\sqrt q)$ bound
after rescaling. This gives the second line. These estimates
and their analytic versions at $D=K=0$ hold on a fixed small
complex disc in $\theta$. The same bounds extend to the
relative complex $E$ disc at real $b_\infty\asymp q$.
For a localized test write $u=\tau u_0+w$ and use the
quantity $\sqrt q|\tau|+\|w\|_{\rm loc}$, denoted by
$L_q(u)$ when such a decomposition is specified.
Cauchy's estimate in $E/q$ and the two-slot bounds give
\begin{equation}\label{eq:corner-refined-B}
 |\partial_E\mathcal B(u,v)|
              \le CA^2 q^{-1}L_q(u)L_q(v).
\end{equation}
In particular, if $\mathcal B_{D,K}$ denotes the form at
$E=E_{\rm e}(D)-K/b_\infty(D)$, then
\[
 \begin{aligned}
 |(\mathcal B_{D,K}-\mathcal B_{0,0})(u,v)|
 &\le CA^2\left[|D|\|u\|_{\rm loc}\|v\|_{\rm loc}
       +\frac{D^2+K}{q^2}L_q(u)L_q(v)\right],\\
 &\hspace{9em}|D|=o(q),\qquad K=o(q^2).
 \end{aligned}
\]
Here $E_{\rm e}(D)-q=O(D^2/q)$. All bounds in this
paragraph hold on arbitrary joint paths with small real
$\theta$; the sign sector is used in \eqref{eq:corner-G}
only to infer the signs and comparability.

For the minimum at $D=K=0$, write $u=u_0+w$ with zero trace
$w(0)=0$. The inverse of $w\mapsto w'-Ww$ is
$g\mapsto T^{\theta/2}\int_0^x(1+y)^{-\theta/2}g(y)\dd y$,
uniformly bounded from $L^2$ into the localized space and
analytic in $\theta$. The Schur minimum is holomorphic on
a smaller complex disc in $\theta$ and bounded by $CA^2q$
there by \eqref{eq:corner-B-bounds}; the correction from
minimization is bounded by $CA^4q$. In particular its variation
from $\theta=0$ is $O(A^2q\theta)$ for real $\theta$.
At $\theta=0$ it agrees with the physical threshold residual
in \eqref{eq:normalization-change} at $b=2q,\kappa=0$.
Indeed both are the normalized mean equation with the
bounded outgoing tail; the inverse on the zero-trace mean
space at zero energy is the Dirichlet inverse of
\eqref{eq:threshold-kernel}. By \Cref{th:cutoff-centre},
the signed root at $b=2q$ is
$\sigma\,2 A^2q^{5/2}[1+O(A^2+q)]$. The derivative of the
coordinate residual in $\kappa$ is $1+O(q+A^2)$ on the
segment joining this root to zero by \eqref{eq:joint-edge-factor}.
The normalization factor in \eqref{eq:normalization-controls}
is $1+O(|A|\sqrt q+A^2)$. This proves \eqref{eq:corner-G}.

We give one further uniform estimate for the mean profiles.
For $D\ge0$, let $\phi$ be the unit-trace flat minimizer of
\eqref{eq:corner-physical}. At $D=K=0$ set $\phi=u_0$.
For $D=O(s)$ and $K=O(s^2)$, the unit-trace perturbed minimizer
has the representation
\begin{equation}\label{eq:corner-profile}
 u=(1+\alpha)\phi+z,\qquad
 |\alpha|+\|\e^{\eta x}z\|_{H^1}\le CA^2
\end{equation}
with fixed $\eta>0$. In fact its right-hand side can be
replaced by $CA^2\sqrt q$. To prove it, the flat ground-state
form controls the localized norm on zero-trace variations by
\eqref{eq:long-square}. The preceding estimate at $D=K=0$
gives $G_+\le CA^2q$ on any path with $G_+>0$, and
$s^{1-\theta}=G_+$. Testing $\phi$ with a smooth constant
extension at the scale $s$ shows $Q_{D,K}[\phi]\le Cs^{1-\theta}$
for $D=O(s)$ and $K=O(s^2)$. In the scaled variables the
surface term is the missing $(0,s)$ integral of
$\theta y^{\theta-1}$. Both that integral and its extension
to a fixed compact interval are bounded uniformly in $\theta$.
It follows that $\|\phi-u_0\|_{\rm loc}\le C\sqrt{G_+}\le C|A|\sqrt q$.
Using \eqref{eq:corner-B-bounds} on $\phi$ now yields the
improved bound $CA^2\sqrt q$ for $\|u-\phi\|_{\rm loc}$.
Consequently the stationary equation for $u-\phi$ has
an exponentially localized bulk load of the form
$g_0+\partial_xg_1$ with $\sum\|\e^{\eta_0x}g_i\|_2\le CA^2\sqrt q$.
The Dirichlet Green function is $p(\min(x,y))\phi(\max(x,y))$,
where $p(0)=0,p'(0)=1$. The Wronskian normalization is one.
The flat potential is
$K+\theta(D+K/b_\infty)/T+\theta(\theta-2)/(4T^2)$.
It is uniformly small in supremum norm on the stated sector.
The first-order system, with its derivative component scaled
by a fixed small constant, bounds $|p|+|p'|+|\phi|+|\phi'|$
by $C\e^{\eta_0x/4}$ after decreasing the parameter neighborhood.
The initial derivative of $\phi$ is bounded by the flat trace
minimum and the boundary coefficient in \eqref{eq:corner-physical}.
Extract the coefficient of $\phi$ by integrating $p$ against
the load on the whole half-line. The remaining integral is
over $y>x$. Integration by parts on the $g_1$ term and the
Wronskian jump give the claimed exponential $H^1$ bound.
This representation also applies at $D=K=0$ in the completed
space, since $p$ then has infinite derivative energy in the
ground-state norm and the bounded-energy Dirichlet solution
is unique.
\end{proof}

\begin{proof}[Proof of \Cref{th:corner-main}]
For $0<\theta\le1/4$, let $F_{\theta,c,v}$ be the trace-one
minimizer on the half-line for
\[
 \int_0^\infty y^\theta
      (|F'|^2+(c/y+v)|F|^2)\dd y,\qquad
       1/2\le c\le2,\qquad 0\le v\le V.
\]
The derivative energy is uniformly bounded. To see this,
subtract a fixed compact unit-trace function and solve for
the zero-trace difference. The potential on this fixed
test gives a uniformly bounded dual load because
$|w(y)|\le C y^{(1-\theta)/2}\|y^{\theta/2}w'\|_2$ near zero.
The resulting energy bound implies
$F_{\theta,c,v}(y)=1+O(y^{(1-\theta)/2})$ there, uniformly.
Comparison gives $0\le F_{\theta,c,v}\le F_{\theta,1/2,0}$.
The latter is the explicitly normalized Bessel solution of
\Cref{th:long-match} and decays uniformly at the rate
$C\e^{-\eta\sqrt{y}}$ for $y\ge1$. In particular
\begin{equation}\label{eq:corner-flat-moments}
 \begin{aligned}
 &\theta\int_0^\infty y^{\theta-1}F_{\theta,c,v}^2\dd y
                                                   =1+O(\theta),\\
 &J_\theta(c,v)=\int_0^\infty y^\theta F_{\theta,c,v}^2\dd y
                      \ \longrightarrow\ J_0(c,v)
 \end{aligned}
\end{equation}
uniformly for $c,v$ in compact subsets of the indicated range.
For the last assertion use compactness of the scalar equation
on interior intervals, the uniform trace modulus, and the
decaying comparison function; uniqueness follows from
the homogeneous Dirichlet energy identity. The mass and
the harmonic moment $\theta\int y^{\theta-1}F^2$ are locally
Lipschitz in $c,v$, uniformly in $\theta$. The difference
has zero trace and forcing $(\Delta c/y+\Delta v)F$.
Testing first in the positive form and then with the
multiplier $1+\varepsilon\min(y,R)$ as in
\Cref{th:long-slope} gives the Lipschitz estimate in the
weighted $L^2$ norm. For the harmonic moment use the
positive form bound in $L^2(y^{\theta-1}\dd y)$ and
$\theta\int y^{\theta-1} F^2=O(1)$.

Let $M(D,K)$ be the positive-branch scalar minimum with
trace one. At $K=0$, $a=\theta D>0$, the flat profile in
\eqref{eq:corner-profile} is
$T^{\theta/2}F_{\theta,1,0}(aT)/F_{\theta,1,0}(a)$.
Comparisons of the minima by their minimizers, or
differentiation of the unit-trace minimum, give
\[
 \partial_D M(D,0)
  = a^{-\theta}\left[
     \theta\int_0^\infty y^{\theta-1} F_{\theta,1,0}^2\dd y
                      +O\big(A^2+a^{(1-\theta)/2}\big)\right].
\]
For clarity, the flat potential term and the surface term
in this derivative combine by extending the normalized
profile constantly to $[0,a]$. The error from the extension
and from the normalization at $a$ is $O(a^{(1-\theta)/2})$.
The representation \eqref{eq:corner-profile} bounds the
effect of the short-depth correction by $O(A^2)$ in the
bracket. The derivative of $\mathcal B$ contributes
$O(A^2(1+D/q))$ before normalization by \eqref{eq:corner-refined-B},
since $L_q(u)=O(\sqrt q)$ and the edge frequency derivative is
$O(D/q)$. This is $O(A^2)$ on $D=O(s)$ because $s\lesssim A^2q$.
These estimates hold for every positive $D$ in that range.
At $K=0$ the flat rescaled minimum with coefficient $c/y$
is $\Gamma(\theta)c^{1-\theta}/\Gamma(1-\theta)$.
Differentiating in $c$ at one, or testing the two
minima against one another, gives the harmonic moment in
the last display. Integrating in $D$, with initial value
$-G_+$, gives $M(D,0)=-G_++B_\theta D^{1-\theta}(1+o(1))$.
Continuity at $D=0$ follows by compact trace-one tests
and the uniform coercivity on zero trace. Thus the zero
lies at the stated $D_*$; the derivative estimate gives
strict monotonicity on $D=O(s)$. The threshold and nearby
gap assertions of \Cref{th:long-edge-state} apply also
here. In particular at the zero the decaying zero-energy
Coulomb profile and the exponential remainder in
\eqref{eq:corner-profile} belong to $H^1$.

Now keep $a_*=\theta D_*$ fixed in each comparison and
write $v=K/a_*^2$, $c'=(D+K/b_\infty)/D_*$.
The flat normalized profile is
$T^{\theta/2} F_{\theta,c',v}(a_*T)/F_{\theta,c',v}(a_*)$.
For $|D-D_*|=O(a_*)$ and bounded $v$, the same argument gives
\begin{equation}\label{eq:corner-partials}
 \begin{aligned}
 a_*^\theta\,\partial_D M
   &=\theta\int y^{\theta-1}F_{\theta,c',v}^2\dd y+o(1),\\
 a_*^{1+\theta}\,\partial_K M
   &=J_\theta(c',v)+o(1).
 \end{aligned}
\end{equation}
The two errors in \eqref{eq:corner-partials} are bounded
by $C(A^2+a_*^{(1-\theta)/2}+a_*/q+A^2a_*^{1+\theta}/q)$.
The first two terms use \eqref{eq:corner-profile} and the
uniform trace bound of the flat profiles. The extra
$1/b_\infty$ mass from differentiating $K/b_\infty$ costs
$O(a_*/q)$ in the second line, and $\partial_K\mathcal B$
costs at most $CA^2/q$ before normalization, by
\eqref{eq:corner-refined-B}. All four terms tend to zero
since $a_*\lesssim s\lesssim A^2q$. This proves the estimates
also under the sign hypothesis of \Cref{cor:corner-sign-conditional}.
All estimates include $K=0$ as one-sided statements.
The derivative formulas can alternatively be obtained
as secant estimates using the two minimizers in each
comparison. Formula \eqref{eq:corner-profile} and the
uniform decaying Bessel comparison give continuity of the
two moments at $K=0$ for positive $D$.

For $\delta/a_*\to0$, \eqref{eq:corner-partials} and
the positive lower bound on $J_\theta$ first give
$v=O(\delta/a_*)$ at the unique root. The ratio of the
two moments at $c'=1,v=0$ is $6/(2-\theta)$ by the
two integrations in the proof of \Cref{th:long-slope},
with $a=1$. The uniform Lipschitz bounds give
\eqref{eq:corner-linear} after comparing to the actual
zero $M(D_*,0)$. In this comparison $|c'-1|+v
\le C\delta/a_*$. Since $D_*=a_*/\theta$, the ratio
between the linear terms in \eqref{eq:corner-partials}
is precisely the ratio in \eqref{eq:corner-linear}. If $\delta/a_*\to L>0$, integrate
\eqref{eq:corner-partials} along segments in $D$ and $K$,
and use \eqref{eq:corner-flat-moments} and $c'\to1$.
This gives \eqref{eq:corner-crossover} on every compact
interval of $v$. The integral as a function of $v$
is strictly increasing and unbounded. Indeed for
large $v$, monotone comparison on the scale $\sqrt v\,y$
with the problem of coefficient one and mass one
gives $J_0(1,v)\ge C/\sqrt v$.
The uniform formulas at two fixed trial values of $v$
then bracket the root for every finite $L$.
For the explicit curve, put $z=2\sqrt v\,y$ and
$p=1/(2\sqrt v)$. The Whittaker solution with trace one has
the integral representation \citep[\S\S13.4, 13.14]{NIST}
\[
 F_v(y)=\e^{-z/2}z\int_0^\infty \e^{-zt}
                                  \left(\frac{t}{1+t}\right)^p\dd t .
\]
Subtract $1-p/(1+t)$ in the integral. The remaining term is
integrable and its integral is
$p(\psi(1+p)+\gamma_{\rm E}-1)$, by the substitution
$t/(1+t)$ and integration by parts. Using
$\int_0^\infty \e^{-zt}(1+t)^{-1}\dd t
=-\log z-\gamma_{\rm E}+o(1)$ gives
$F_v(y)=1+y\log y+c(v)y+o(y)$, with
\[
 c(v)=\log(2\sqrt v)+\psi(1+p)+2\gamma_{\rm E}-1-\sqrt v .
\]
The expansion also gives the differentiated boundary flux
by the scalar equation. At zero, the Bessel solution gives
$c(0)=2\gamma_{\rm E}-1$. The Wronskian of $F_v,F_w$
satisfies $c(v)-c(w)=(w-v)\int F_v F_w$.
Thus $\int_0^v J_0(1,w)\dd w=c(0)-c(v)$, as asserted.
Finally $J_0(1,0)=1/3$ by the ratio identity and
\eqref{eq:corner-flat-moments}. Strict comparison at $v>0$
gives $J_0(1,v)<1/3$, which implies $v_L>3L$.
\end{proof}

\begin{proof}[Proof of \Cref{th:corner-ladder}]
At $D=K=0$ let $u_{\sigma,0}$ be the minimizer used to define
$G_\sigma$. By \eqref{eq:corner-profile} it equals
$(1+\alpha)u_0+z_0$ with $|\alpha|+\|\e^{\eta x}z_0\|_{H^1}
\le CA^2$. This profile is orthogonal to every zero-trace
variation for the full form at $D=K=0$. Use it to split
the trace at the smaller scale $a=\theta h$, $D=-h$,
$K=a^2 v$ with $v$ in compact positive intervals. For
a smooth compact function $\chi$ equal to one near zero
take the trace lift
\[
 U(x)=(1+\alpha)u_0(x)\chi(aT)+z_0(x).
\]
After the rescaling $u=u_0 f(aT)$ and division by
$a^{1-\theta}$, the trace-zero block is a perturbation,
of norm $O(A^2+\theta a/b_\infty)$, of the Dirichlet form
\[
 \int_0^\infty y^\theta
          (|f'|^2+(v-1/y)|f|^2)\dd y,\qquad f(0)=0,
\]
restricted to functions zero on $[0,a]$. This follows
from the exact square \eqref{eq:corner-physical}; the
localized norm of a pulled-back zero-trace variation
is bounded by $Ca^{(1-\theta)/2}$ times its form norm.
Conjugating by $y^{\theta/2}$ puts these Dirichlet
forms on the fixed $H^1_0$ space, with potential
$\theta(\theta-2)/(4y^2)-1/y$. Hardy's inequality
gives uniform equivalence of the derivative norms
and a uniform lower bound.

The trace diagonal divided by $a^{1-\theta}$ is
\[
 -G_\sigma/a^{1-\theta}
              +O(1/\theta+A^2 h/a^{1-\theta}).
\]
Indeed the change of the lift from $u_{\sigma,0}$
has zero trace. Its derivative energy is $O(a^{1-\theta})$,
and its stationary mixed pairing vanishes by orthogonality.
The Coulomb term and the surface term from $D=-h$
are bounded by $C a^{1-\theta}/\theta$ before division.
The diagonal change of the wave form evaluated on $U$ is
$O(A^2(h+h^2/q))=O(A^2h)$ by \eqref{eq:corner-refined-B}.
Here $L_q(U)=O(\sqrt q)$, by the improved estimate in
\eqref{eq:corner-profile} and the fact that the cutoff equals
one at short depth. The trace diagonal therefore has sign
$-\operatorname{sgn}G_\sigma$:
$|G_\sigma|\asymp s^{1-\theta}$ and
$a^{1-\theta}/(\theta |G_\sigma|)
\lesssim (h/s)^{1-\theta}$ since $\theta^{-\theta}$ is bounded.
The off-diagonal load is
$O(1+A^2(h+h^2/q^{3/2})/a^{(1-\theta)/2})$ in the scaled norm,
using \eqref{eq:corner-refined-B} with zero trace in the
test slot.
For the stationary term this uses the orthogonality of
$u_{\sigma,0}$ and the energy of the tail cutoff.
For the scaled Coulomb term the integral with $\chi$
is uniformly bounded on zero trace by
$|f(y)|\le C y^{(1-\theta)/2}\|y^{\theta/2}f'\|_2$.
The part containing $z_0$ obeys the same bound by
exponential decay. The wave-form difference gives
the displayed localized-load term. Thus eliminating
the trace changes the Dirichlet block by a form of norm
\[
 O\big(a^{1-\theta}/|G_\sigma|
                +A^4(h+h^2/q^{3/2})^2/|G_\sigma|\big)
 =O\big((h/s)^{1-\theta}+A^2\big),
\]
where we used $s\lesssim A^2q$ and $|G_\sigma|\asymp s^{1-\theta}$.
The trace contributes $m_\sigma$ to the negative index.

The limiting Dirichlet levels are
$v_j=1/[4(j-\theta/2)^2]$ by the Coulomb calculation
in \Cref{th:long-match}. For each fixed $j$ they are
uniformly simple and separated on $0\le\theta\le\theta_1$
by this formula and the one-dimensional endpoint
condition. The corresponding normalized eigenfunction
is $O(y^{1-\theta})$ with derivative $O(y^{-\theta})$
in the weighted variable, uniformly for fixed $j$.
These bounds also follow from the terminating
confluent hypergeometric representation with parameters
in a compact set. Cutting it off on $[0,a]$ costs
$O(a^{(1-\theta)/2})$ in form norm. The kernel property
makes the diagonal error quadratic in this cost.
On the complement the inverse is uniformly bounded
by the argument of \Cref{th:long-error}. For uniformity
as $\theta\to0$, use the conjugated fixed $H^1_0$
space, compactness of the $1/y$ form there, and the
Hardy bound on the difference of the inverse-square
coefficients. The scalar complement estimate and the
index identity of \Cref{th:long-count} now give
\eqref{eq:corner-ladder-rate} and simplicity.

For the larger scale $K=s^2v$ with $v$ in a compact
positive interval, let $\phi_s$ be the unit-trace flat
minimizer of $Q_{-h,s^2v}$, and take the corrected lift
$u_{\sigma,0}+(1+\alpha)(\phi_s-u_0)=(1+\alpha)\phi_s+z_0$.
The rescaled zero-trace block is positive and coercive
since the Coulomb strength $\theta h/s$ tends to zero
and the localized wave term is $O(A^2)$. For the trace-one
flat minimum the extra Coulomb coefficient contributes
$O(h/s+s/b_\infty)$, using the constant extension and
the bound $\theta\int_0^1 y^{\theta-1}|f|^2\le C$
for bounded trace and derivative norm. The same form
comparison with the flat Bessel minimizer bounds
$\|(\phi_s-u_0)'-W(\phi_s-u_0)\|_2\le Cs^{(1-\theta)/2}$.
Thus the flat scaled minimum is
$K_\theta v^{(1-\theta)/2}+o(1)$.

The corrected lift uses stationary orthogonality of
$u_{\sigma,0}$ at the origin of parameter space and flat
orthogonality of $\phi_s$ at $(-h,s^2v)$. The stationary
diagonal consists of $-G_\sigma$ and the stationary
form on the zero-trace difference $(1+\alpha)(\phi_s-u_0)$.
In that difference the wave term costs $O(A^2s^{1-\theta})$.
The change of the flat form from the origin contributes
$(Q_{-h,s^2v}-Q_{0,0})[\phi_s](1+O(A^2))$
up to $O(A^2(h+s^2/q))$, by the localized $z_0$.
The wave-form change on the lift is
$O(A^2(h+s^2/q))=o(s^{1-\theta})$ by \eqref{eq:corner-refined-B}.
In using this estimate the local difference $\phi_s-u_0$
is bounded by $C s^{(1-\theta)/2}\le C|A|\sqrt q$.
For the mixed residual, the two orthogonalities leave
only the wave term on the zero-trace difference, the flat
form change paired with $z_0$, and the wave-form change.
Their rescaled dual norms are bounded by
$CA^2+C A^2(h+s^2/q^{3/2})/s^{(1-\theta)/2}=o(1)$.
Eliminating the coercive block therefore gives the scaled
trace residual $K_\theta v^{(1-\theta)/2}-G_\sigma/s^{1-\theta}+o(1)$.
The index changes by one near $v=1$ on the positive side,
and is zero on the negative side for each fixed $v>0$.
This identifies the positive surface level at $k_E/s\to1$.
The proof uses only the signs, the comparability of
$|G_-|$ with $G_+$, and the uniform upper bound $s\lesssim A^2q$
outside the explicit sign sector. This proves the remaining
assertions of \Cref{cor:corner-sign-conditional}.
\end{proof}

\subsection{Stability under changes of the pressure law}\label{sec:long-robust}
The exact reciprocal-depth law can be replaced by a class of laws with
the same leading tail. Fix $\mu>0$ and consider
\begin{equation}\label{eq:robust-law}
 \beta(H)=b_\infty+\theta g(H),\qquad
 g(H)=\frac1{1+H}+r(H).
\end{equation}
Assume $c_g/(1+x)\le g(x)\le C_g/(1+x)$ and $g'(x)\le0$ for
$x\ge0$. The functions are real on the real axis and holomorphic on a
fixed complex neighborhood of $[0,\infty)$. On that neighborhood
assume $|\partial_H^j r(H)|\le C_g(1+\Re H)^{-1-\mu-j}$ for
$0\le j\le2$, with the neighborhood taken small enough that
$1+\Re H>0$. Constants below are uniform on classes with fixed
$c_g,C_g,\mu$ and fixed holomorphic neighborhood.
Write
\[
 \begin{aligned}
 &T=1+x,\qquad P_g(x)=\exp\!\left(\theta\int_0^x g(y)\dd y\right),
 \qquad u_g=P_g^{1/2},\qquad W_g=\frac{\theta}{2}g,\\
 &m_g=\exp\!\left(\theta\int_0^\infty r(y)\dd y\right),
 \qquad
 P_g(x)=m_g T^\theta
       \exp\!\left(-\theta\int_x^\infty r(y)\dd y\right).
 \end{aligned}
\]
The symbols $D,E_{\rm e},K=b_\infty(E_{\rm e}-E)$ are as in
\Cref{sec:joint-long-corner}. Let $-G_\sigma^g$ denote the
unit-trace minimum of the full conjugated mean form at $D=K=0$
with zero-trace variations completed in the norm $\|u'-W_g u\|_2$.
We write $\gamma_\sigma^g=-[A^2]G_\sigma^g$ for its
quadratic boundary coefficient with the sign convention of
\Cref{th:long-critical}. The symbols $B_\theta$ and $K_\theta$ are the constants in
\Cref{th:long-match,th:long-critical}.

\begin{theorem}\label{th:robust-tail}
In the joint sector \eqref{eq:corner-sector}, with $c$ sufficiently
small uniformly on the class \eqref{eq:robust-law},
\begin{equation}\label{eq:robust-G}
 \begin{aligned}
 &G_\sigma^g=2\sigma A^2q^{5/2}
            +O\big(A^2q^{5/2}(A^2+q)+A^2q\theta\big),\\
 &G_+^g>0>G_-^g,\qquad
   s_g=\left(\frac{G_+^g}{m_g}\right)^{1/(1-\theta)} .
 \end{aligned}
\end{equation}
The acoustic edge remains at $E_{\rm e}=q^2/b_\infty+b_\infty/4$.
The positive cutoff $D_*^g$ is unique in a neighborhood of its scale,
supports a finite-energy eigenfunction, and for every
$0<\rho<\min\{\mu,(1-\theta_0)/2\}$ satisfies
\begin{equation}\label{eq:robust-cutoff}
 D_*^g=\left(\frac{G_+^g}{m_g B_\theta}\right)^{1/(1-\theta)}
          \left[1+O\big(A^2+(\theta s_g)^\rho\big)\right].
\end{equation}
Let $a_*^g=\theta D_*^g$ and $\delta=D_*^g-D>0$.
For $\delta/a_*^g\to0$ the positive gap eigenvalue satisfies
\begin{equation}\label{eq:robust-slope}
 \begin{aligned}
 &\frac{b_\infty(E_{\rm e}-E_+)}{a_*^g\delta}
       =\frac{6}{2-\theta}+O(\epsilon_*+\delta/a_*^g),\\
 &\epsilon_* = A^2+(a_*^g)^\rho+\frac{a_*^g}{q}
                         +\frac{A^2(a_*^g)^{1+\theta}}{q}.
 \end{aligned}
\end{equation}
If $\delta/a_*^g\to L\in(0,\infty)$, then
$b_\infty(E_{\rm e}-E_+)/(a_*^g)^2\to v_L$, with precisely the
curve \eqref{eq:corner-crossover}.

If $D=-h<0$, $h/s_g\to0$, then the positive surface eigenvalue has
$k_E/s_g\to1$. For each fixed $j\ge1$, the levels of either
intrinsic-frequency sign satisfy
\begin{equation}\label{eq:robust-ladder}
 \left|\frac{b_\infty(E_{\rm e}-E_{j+m_\sigma,\sigma})}{(\theta h)^2}
            -\frac1{4(j-\theta/2)^2}\right|
 \le C_j\left(A^2+(h/s_g)^{1-\theta}+(\theta h)^\rho\right).
\end{equation}
Here $m_+=1$ and $m_-=0$. Each level so indexed is simple for small parameters.
Outside \eqref{eq:corner-sector}, the cutoff and detachment
conclusions hold on joint paths with $G_+^g>0$. The surface-level
and shallow-level conclusions also require $G_-^g<0$ and
$|G_-^g|\asymp G_+^g$. In these conditional statements the same
definition of $s_g$ is used. If $\mu\ge1$, the bounded-remainder
count \eqref{eq:long-count} also holds for \eqref{eq:robust-law}
in the acoustic gaps of \Cref{th:long-count}.
\end{theorem}

\begin{corollary}\label{cor:robust-Robin}
Fix small $q>0$ and $0<\theta\le\theta_0$. Let
$\ell_A=|A|^{2/(1-\theta)}$ and suppose $D/\ell_A=d_A\to d_0$.
The scaled counting identity \eqref{eq:long-match-count} holds at
each $v>0$ for which $-v$ is outside the point spectrum of the
operator with form
\[
 \int_0^\infty y^\theta
       (|f'|^2+\theta d_0 |f|^2/y)\dd y
        +\frac{\gamma_\sigma^g}{m_g}|f(0)|^2 .
\]
For each fixed negative eigenvalue $-v_0$ of this operator the
corresponding scaled gap differs from $v_0$ by at most
$C(A^2+\ell_A^\rho+|d_A-d_0|)$ for sufficiently small $A$.
\end{corollary}

For example, $\displaystyle g(x)=\int (x+\ell)^{-1}\dd\nu(\ell)$,
where $\nu$ is any probability measure supported on a fixed compact
subinterval of $(0,\infty)$, satisfies \eqref{eq:robust-law} with
$\mu=1$. In this case $m_g=\exp(-\theta\int\log\ell\,\dd\nu(\ell))$.
Another example is $g(x)=1/(1+x)+c_1/(1+x)^{1+\mu}$ for $c_1\ge0$
in a bounded interval. The exact cutoff incorporates $m_g$ and
$G_+^g$. The slope and the crossover in the variables based on
the actual cutoff use neither of these coefficients.

\begin{proof}[Conjugation and surface coefficient]
The hydrostatic density is $R(-x)=\e^{b_\infty x}P_g(x)$. Expand
the ground-state square with $W_g=(\beta-b_\infty)/2$ in the
conjugated flat mean equation. The coefficient of $|u|^2$ in
the interior before completing the square is
$q^2+\beta'/2+\beta^2/4-E\beta$, and the boundary coefficient
is $\beta(0)/2-E$. Hence the flat form is exactly
\begin{equation}\label{eq:robust-square}
 Q^g_{D,K}[u]=\|u'-W_g u\|_2^2+K\|u\|_2^2
  +(D+K/b_\infty)
       \left(|u(0)|^2+\int_0^\infty\theta g(x)|u|^2\dd x\right).
\end{equation}
The leading constant of the conjugated interior operator is $K$,
and the remainder in its potential is
\[
 \frac{\theta(D+K/b_\infty)}{T}
 +\frac{\theta(\theta-2)}{4T^2}
 +O\big(\theta|D+K/b_\infty| T^{-1-\mu}
                  +\theta T^{-2-\mu}\big).
\]
The decaying terms are compact after restriction to a Dirichlet
tail. The singular-sequence argument and the Fredholm reduction in
\Cref{th:long-count} therefore identify the same acoustic edges.
For $D<0$, disjoint Dirichlet trials on intervals $[R,2R]$ give
arbitrarily many negative directions at $K=0$, since the negative
$1/T$ term dominates the derivative energy of order $R^{-2}$.
Any finite collection remains negative for sufficiently small
$K>0$. The strict index counts thus diverge on approaching the edge.
For $\mu\ge1$, the error in the displayed tail potential is
$O((|a_E|+\theta/T)T^{-2})$, where
$a_E=-\theta(D+K/b_\infty)$. The coefficient $|a_E|$ is
uniformly small in the low-frequency window. The localized wave
error after Dirichlet bracketing and conjugating the derivative
weights is exponentially small, as in \Cref{th:long-count}.
On a uniformly large tail the potentials are therefore bracketed
by $K-a_E/T+(h_\theta\pm\varepsilon)/T^2$ for a fixed
$\varepsilon>0$ with $h_\theta-\varepsilon>-1/4$.
The inverse-square Coulomb comparison in \Cref{th:long-count}
gives \eqref{eq:long-count} with its bounded remainder.

We explain why the localized wave estimates remain uniform.
The branch construction in \Cref{sec:branch} uses uniform
ellipticity and analytic coefficient bounds. For \eqref{eq:robust-law}
these follow from $\sup|\beta|\le |b_\infty|+C|\theta|$ and
from the expression for $\mathcal R(H)/R(-x)$ as the exponential
of an integral of $\beta$ over a bounded enthalpy increment.
All estimates extend to fixed small complex discs in
$b_\infty,\theta$. The departures of the wave coefficients
from those of the flat reference after conjugation are still
exponentially localized, by exponential decay of the wave and
the bounded derivatives of $\beta$. The nonzero $W_*$ block
is inverted on the same fixed spaces. The amplitude and phase
inversion uses the stationary translation kernel and the two
constant-mean load identities from \Cref{sec:origin}. Their
derivations use the steady equations and
$\mathcal R'=\beta\mathcal R$, which hold for \eqref{eq:robust-law}.
At $|\lambda-\ii Cq|\asymp\sqrt q$ division of the phase row
and column by $\sqrt q$ leaves the off-diagonal entries
bounded away from zero, as in the proof of
\eqref{eq:corner-B-bounds}. On the flat edge trial
$R^{-1/2}u_g=\e^{-b_\infty x/2}$ the localized spatial and
temporal factors have sizes $O(q)$ and $O(\sqrt q)$.
The phase coupling to this trial has the latter size after
rescaling because its first-order constant-mean term cancels.
Consequently \eqref{eq:corner-B-bounds} and
\eqref{eq:corner-refined-B} hold with $u_g$ in place of $u_0$.
This argument uses only the displayed bounds on the pressure law;
in particular its constants are independent of $r$ within the class.
The Fredholm and crossing arguments following the first reduction
in \Cref{th:long-count} use those same bounds, positivity of the
real mass, and the hydrostatic inequality $N_q\ge qD_q$.
The inequality follows from the flat square identity in
\Cref{th:factor}. Thus eigenvalues in the open acoustic gaps
are imaginary and semisimple, and their count is the strict
negative index of the reduced form, as used below. For this
argument on the full annulus, use $q+|\lambda|$ in the
phase rescaling instead of $\sqrt q$, as in \Cref{th:long-count};
the leading off-diagonal entries remain bounded away from zero
for the same choice of the inner radius.

For zero-trace variations the inverse of $u'-W_g u$ is
\[
 z\ \longmapsto\ u_g(x)\int_0^x z(y)/u_g(y)\dd y .
\]
It maps $L^2$ into the localized norm with uniform bound and
analytic dependence on $\theta$ on a fixed complex disc.
The minimum at $D=K=0$ therefore has modulus at most $CA^2q$
there, by the direct $O(A^2q)$ pairing and the square of
the $O(A^2\sqrt q)$ zero-trace load. At $\theta=0$ the law
is isothermal, and the physical mean residual is the one
used in \Cref{th:corner-main}. Cauchy's estimate in $\theta$
gives \eqref{eq:robust-G}. The same argument shows Lipschitz
dependence of this coefficient on the short-range profile.
If the analytic weighted norm of $r_1-r_2$ in \eqref{eq:robust-law}
is $d>0$, vary the law from $\beta_2$ in the direction
$(r_1-r_2)/d$ on a fixed complex disc. The uniform
$CA^2q$ bound on the stationary minimum on a smaller disc
gives $|G_\sigma^{g_1}-G_\sigma^{g_2}|\le CA^2q\,\theta d$.
In particular the same upper bound
$G_+^g\le CA^2q$ holds on the conditional paths, and
$s_g\lesssim A^2q$ when $G_+^g>0$.
\end{proof}

\begin{proof}[Scaled flat profile]
Here and below $a>0$ denotes a depth rescaling parameter.
Take $u(x)=u_g(x) f(aT)$ and define, for $y\ge a$,
\[
 w_a(y)=y^\theta \exp\!\left(-\theta\int_{y/a-1}^\infty r(x)\dd x\right).
\]
Extend $f$ constantly on $[0,a]$ and set $w_a=y^\theta/m_g$
on this interval. The weight is continuous at $a$.
With $K=a^2 v$, division of \eqref{eq:robust-square} by
$m_g a^{1-\theta}$ gives the exact expression
\begin{equation}\label{eq:robust-scaled}
 \int_a^\infty w_a(|f'|^2+v|f|^2)\dd y
    +\frac{D+K/b_\infty}{a}\int_0^\infty w_a'|f|^2\dd y.
\end{equation}
Indeed $P_g'=\theta g P_g$ and the extension contributes
$\int_0^a w'_a=w_a(a)=a^\theta/m_g$. This last term is
the original surface term in \eqref{eq:robust-square}.
For $y\ge a$ put $\omega_a(y)=\min(1,(a/y)^\mu)$ and
take $\omega_a=1$ for $y<a$. Then
\begin{equation}\label{eq:robust-w}
 \begin{aligned}
 &w_a\asymp y^\theta,\qquad w'_a\asymp\theta y^{\theta-1},\\
 &|w_a-y^\theta|\le C\theta\omega_a y^\theta,\qquad
 |w'_a-\theta y^{\theta-1}|\le C\theta\omega_a y^{\theta-1}.
 \end{aligned}
\end{equation}

For the repulsive profile put $c'=\theta(D+K/b_\infty)/a$
in a compact subset of $(0,\infty)$ and take bounded $v\ge0$.
Let $f_a^g$ minimize \eqref{eq:robust-scaled} with trace one
and $F=F_{\theta,c',v}$ be the comparison profile from the proof
of \Cref{th:corner-main}. The following moment estimates are
uniform in these parameters:
\begin{equation}\label{eq:robust-moments}
 \begin{aligned}
 \int_0^\infty w'_a |f_a^g|^2\dd y
    &=\theta\int_0^\infty y^{\theta-1}|F|^2\dd y+O(a^\rho),\\
 \int_a^\infty w_a |f_a^g|^2\dd y
    &=\int_0^\infty y^\theta |F|^2\dd y+O(a^\rho).
 \end{aligned}
\end{equation}
Here is a quantitative comparison including $v=0$.
The normalized clamp $\widehat F(y)=F(y)/F(a)$ for $y\ge a$,
extended by one on $[0,a]$, solves the reference variational
equation on the zero-trace subspace. The comparison by
$F_{\theta,\underline c,0}$, for fixed $0<\underline c<c'$,
bounds $F$ by $C\e^{-\eta\sqrt y}$ for $y\ge1$.
At zero, the uniform trace estimate of
\Cref{th:corner-main} gives $F(y)-1=O(y^{(1-\theta)/2})$.
In addition
\[
 |F'(y)|\le C y^{-\theta}(1+|\log y|),\qquad 0<y\le1 .
\]
Indeed the minimum at $v=0$ is
$(c')^{1-\theta}\Gamma(\theta)/\Gamma(1-\theta)$.
A bounded mass test for $v\ge0$ shows that the flux at zero
is $-c'/\theta+O(1)$. Integration of the flux equation
then gives the derivative bound using
$|y^\theta-1|\le\theta|\log y|$.

For $z=f_a^g-\widehat F$ test the difference equation by
$p_R z$, where $p_R=1+\varepsilon\min(y,R)$ and $\varepsilon>0$
is fixed small. The real part of the left side controls
\[
 \mathcal E_R[z]=\int_a^\infty
         p_R y^\theta (|z'|^2+v|z|^2+|z|^2/y)\dd y.
\]
This uses \eqref{eq:robust-w} and
$y(p_R')^2/p_R^2\le\varepsilon/4$. The right side contains
only the coefficient differences acting on $\widehat F$.
On $[a,1]$, the derivative term is bounded by Cauchy--Schwarz
using
$\int_a^1\omega_a^2 y^{-\theta}(1+|\log y|)^2
  \dd y\le C_\rho a^{2\rho}$.
For the potential term use the zero trace at $a$ and
$|z(y)|\le C y^{(1-\theta)/2}\mathcal E_R[z]^{1/2}$.
The resulting integral of $\omega_a y^{(\theta-1)/2}$ is
$O(a^\rho)$. The mass term and the terms containing $p_R'$
obey the same estimate. On $[1,\infty)$ the coefficient
differences carry a factor $a^\mu$ and the test profile decays.
Thus $\mathcal E_R[z]^{1/2}\le Ca^\rho$ uniformly in $R$.
Letting $R\to\infty$ controls both weighted mass norms,
$L^2(y^\theta\dd y)$ and $L^2(y^{\theta-1}\dd y)$.
The clamping and normalization contribute $O(a^\rho)$
in comparing the moments of $\widehat F$ with those of $F$.
For the weighted difference norm at zero one uses
$\int_a^1 y^{\theta-1}\dd y\le|\log a|$, absorbed by
the strict inequality $\rho<(1-\theta_0)/2$.
In the first moment the potentially singular coefficient
difference at zero is treated by the identity
\[
 \int_0^\infty (w'_a-\theta y^{\theta-1})|F|^2\dd y
      =-2\Re\int_0^\infty (w_a-y^\theta) F'\overline F\dd y .
\]
The weight difference tends to zero at the origin and $F$
decays at infinity. The derivative bound and
\eqref{eq:robust-w} make the right side $O(a^\rho)$.
For the profile difference in this moment one uses
$\theta\int y^{\theta-1}|F|^2=O(1)$ and the zero-trace
weighted norm of the difference. This proves
\eqref{eq:robust-moments}.
\end{proof}

\begin{proof}[Cutoff and crossover]
The perturbed unit-trace minimizer satisfies
\begin{equation}\label{eq:robust-local-structure}
 u=(1+\alpha)\phi_g+z,\qquad
      |\alpha|+\|\e^{\eta x}z\|_{H^1}\le CA^2\sqrt q ,
\end{equation}
where $\phi_g$ is the flat minimizer and $\eta>0$ is fixed.
Here $D,K\ge0$ lie at the cutoff scale, and the same statement
holds at $D=K=0$ with $\phi_g=u_g$. For completeness
\eqref{eq:robust-square} controls the localized norm on zero
trace uniformly. A compact scaled trial in \eqref{eq:robust-scaled}
at $a=s_g$ gives $Q^g_{D,K}[\phi_g]\le C s_g^{1-\theta}$
for $D=O(s_g)$ and $K=O(s_g^2)$. The localized distance from
$u_g$ is then $O(|A|\sqrt q)$ by \eqref{eq:robust-G} and the
upper bound on $G_+^g$. These bounds and the two-slot estimate
give an exponentially localized bulk load of size
$CA^2\sqrt q$ on the difference of the minimizers. The
Dirichlet kernel is the product of the regular solution
$p(0)=0,p'(0)=1$ at the smaller depth and $\phi_g$ at the
larger depth. The coefficient in that equation is
$W_g'+W_g^2+K+\theta g(D+K/b_\infty)$, uniformly small in
supremum norm. The same small-exponential growth bound on
the two solutions as in \Cref{sec:joint-long-corner} applies.
Extracting the coefficient of $\phi_g$ and integrating the
remaining tail after one integration by parts on the
derivative of the load yields \eqref{eq:robust-local-structure}.
This applies at criticality by the completed zero-trace norm
in \eqref{eq:robust-square}.

Let $M_g(D,K)$ be the positive-sign unit-trace minimum.
At $K=0$, choose $a=\theta D$ in \eqref{eq:robust-scaled},
so $c'=1$. Comparing the two minima as $D$ varies and using
\eqref{eq:robust-moments}--\eqref{eq:robust-local-structure} gives
\[
 \partial_D M_g(D,0)=m_g(\theta D)^{-\theta}
 \left[\theta\int_0^\infty y^{\theta-1}
             |F_{\theta,1,0}(y)|^2\dd y+O(A^2+(\theta D)^\rho)\right].
\]
The factor $m_g$ arises before rescaling the total surface
and bulk trace term. The localized wave derivative costs
$O(A^2(1+D/q))$ in physical variables by
\eqref{eq:corner-refined-B}, and is included in the error.
At $D=0$ the minimum is $-G_+^g$ by density of compact
trace-one tests and uniform coercivity on zero trace.
Integrating the derivative using the reference value
$B_\theta D^{1-\theta}$ for $r=0$ gives
\[
 M_g(D,0)=-G_+^g+
        m_g B_\theta D^{1-\theta}
                        [1+O(A^2+(\theta D)^\rho)]
\]
uniformly on fixed multiples of the cutoff scale.
Strict positivity of the derivative gives the unique zero in
that neighborhood. At it the zero-energy flat repulsive
solution decays like $O(\e^{-\eta_D\sqrt x})$ for fixed positive
$D$. On a sufficiently deep tail the potential is bounded
below by a positive multiple of $T^{-1}$, and $\e^{-\eta_D\sqrt T}$
is a supersolution for small $\eta_D>0$. The comparison in
the tail energy space, with the positive part of the
difference as test, gives the asserted bound. By
\eqref{eq:robust-local-structure} the threshold state is
in $H^1$, and reconstruction gives the physical finite-energy
eigenfunction.

Now take $a=a_*^g$ fixed in the comparisons giving the two
derivatives. Set $v=K/a^2$ and $c'=(D+K/b_\infty)/D_*^g$.
For $|D-D_*^g|=O(a)$ and $v$ bounded,
\begin{equation}\label{eq:robust-partials}
 \begin{aligned}
 \frac{a^\theta}{m_g}\,\partial_D M_g
   &=\theta\int y^{\theta-1}|F_{\theta,c',v}|^2\dd y+O(\epsilon_*),\\
 \frac{a^{1+\theta}}{m_g}\,\partial_K M_g
   &=\int y^\theta|F_{\theta,c',v}|^2\dd y+O(\epsilon_*).
 \end{aligned}
\end{equation}
The derivatives of the flat form are the sum of the surface
and integrated $P_g'$ terms, and the mass derivative, exactly
as in \eqref{eq:robust-square}. The additional mass from
$K/b_\infty$ contributes $O(a/q)$ in the scaled derivative.
The wave-form derivative in $K$ is $O(A^2/q)$ on the
normalized profile by \eqref{eq:corner-refined-B}. The errors
from the profile and the weights are those in
\eqref{eq:robust-moments} and \eqref{eq:robust-local-structure}.
Equivalently the derivatives can be taken as secant
comparisons, testing each unit-trace minimum in the other's
form. The moments are continuous at $K=0$ for $D>0$ by the
positive rescaled form and the weighted comparison above.
In particular $\partial_K M_g$ is positive for bounded $v$
and small parameters.

Divide the equation $M_g(D,K)-M_g(D_*^g,0)=0$ by
$m_g a^{1-\theta}$. In the linear regime the two moment
coefficients have ratio $6/(2-\theta)$, by the integrations
in \Cref{th:long-slope}, with coefficient of $1/y$ equal to
one. Their uniform Lipschitz dependence on $c',v$ gives
\eqref{eq:robust-slope}, since the positive mass derivative
first implies $v=O(\delta/a)$. In the transition regime
$c'\to1$, and \eqref{eq:robust-partials} gives
$L=\int_0^{v_L}J_0(1,v)\dd v$.
This is exactly \eqref{eq:corner-crossover}. In both regimes
the two derivatives carry the same factor $m_g$, which
cancels in comparing them at the exact cutoff.
\end{proof}

\begin{proof}[Separation of the two attractive scales]
Set $D=-h$, $a=\theta h$, $K=a^2v$, with $v$ in compact
positive intervals. Denote by $u_{\sigma,0}$ the exact
critical unit-trace minimizer defining $G_\sigma^g$.
Use \eqref{eq:robust-local-structure} at the origin and split
off the unit-trace lift
\[
 U=(1+\alpha)u_g\,\chi(aT)+z
\]
where $\chi$ is compact and equals one near zero.
The difference from $u_{\sigma,0}$ is a zero-trace tail
cutoff, and its pairing with $u_{\sigma,0}$ vanishes for
the full form at $D=K=0$. After division by
$m_g a^{1-\theta}$ the trace diagonal is
\[
 -\frac{G_\sigma^g}{m_g a^{1-\theta}}
        +O\!\left(\theta^{-1}+\frac{A^2h}{a^{1-\theta}}\right).
\]
The first error contains the cutoff energy and the signed
term proportional to $h$ in \eqref{eq:robust-square}.
It follows from \eqref{eq:robust-w} and the bound
$\theta\int_0^1 y^{\theta-1}|\chi|^2\dd y\le C$.
The wave-form diagonal change is $O(A^2h)$ in physical
variables by \eqref{eq:corner-refined-B}, since
$L_q(U)=O(\sqrt q)$ and $E-q=O(h^2/q)$.
On the zero-trace subspace the pulled-back localized norm
is bounded by $Ca^{(1-\theta)/2}$ times the scaled form
norm. The mixed scalar load is consequently bounded by
$C(1+A^2(h+h^2/q^{3/2})/a^{(1-\theta)/2})$.
Here the part of size one uses the stationary
orthogonality, the cutoff, and the zero-trace bound
$|f(y)|\le C y^{(1-\theta)/2}\|y^{\theta/2}f'\|_2$.
The rest is the localized wave-form change.
Eliminating the trace contributes $m_\sigma$ to the negative
index and changes the zero-trace form in norm by at most
$C(A^2+(h/s_g)^{1-\theta})$, as follows by squaring the
mixed bound and dividing by the trace diagonal.
The inequalities used here are
$|G_\sigma^g|\asymp s_g^{1-\theta}$,
$s_g\lesssim A^2q$, $h/s_g\to0$ and boundedness of
$\theta^{-\theta}$.

On the scaled zero-trace subspace the flat operator has
reference form $\int y^\theta (|f'|^2+(v-1/y)|f|^2)$.
In the derivative term the weight change has norm $O(\theta)$,
by \eqref{eq:robust-w}. In the Coulomb term its norm is
$O(a^{\min(\mu,1)})$. On $y\le1$ this follows from the
weighted Hardy bound by using
$y\omega_a(y)\le C a^{\min(\mu,1)}$. On $y\ge1$ it
follows directly from \eqref{eq:robust-w}.
On each cut off reference Dirichlet eigenfunction the
form error of the derivative term, including its dual
pairing, is $O_j(a^\rho)$, since that eigenfunction is
$O_j(y^{1-\theta})$ at zero with derivative $O_j(y^{-\theta})$.
The weight difference in the bounded mass term obeys the
same row estimate. At each fixed level the reference
complement has a uniform inverse by the Coulomb separation
and the weighted Hardy inequality, as in the proof of
\Cref{th:corner-ladder}. It remains invertible for small
$\theta_0$ and small parameters under the above perturbations.
The cutoff costs $O_j(a^{(1-\theta)/2})$ in form norm.
Away from the reference eigenvalues the Dirichlet index
agrees with the reference index. This follows from the
uniform inverse on compact subintervals off the isolated
levels, density of the cutoff subspaces, and smallness
of the form perturbation there. At a level the scalar
complement estimate uses the $O_j(a^\rho)$ row bound and
the cutoff error squared in the diagonal. The total index
counts its crossing with offset $m_\sigma$. This proves
\eqref{eq:robust-ladder}, including simplicity.

At the larger scale $K=s_g^2 v$ with $v$ in a compact
positive interval, use the corrected lift
$(1+\alpha)\phi_s^g+z$, with $\phi_s^g$ the flat trace-one
minimizer. The scaled zero-trace block is positive since
$h/s_g\to0$. The flat trace minimum after division by
$m_g s_g^{1-\theta}$ is $K_\theta v^{(1-\theta)/2}+o(1)$.
Indeed the signed trace term in \eqref{eq:robust-scaled}
costs $O(h/s_g+s_g/q)$ on a compact normalized trace test
and relatively on zero trace. The derivative weight
can be compared to the Bessel minimizer by the
difference-test estimates of \eqref{eq:robust-moments}
using now the bounded positive mass. The corrected lift
uses the exact orthogonality at $D=K=0$. Its mixed
residual after rescaling tends to zero and its scalar
wave contribution is $-G_\sigma^g/(m_g s_g^{1-\theta})+o(1)$.
To see the residual bound, the difference of the flat lift
from $u_g$ has localized norm $O(s_g^{(1-\theta)/2})$
by the flat energy estimate. The wave term on this
difference costs $O(A^2)$ after rescaling, and the
flat form change paired with $z$ and the wave-form change
cost at most $CA^2(h+s_g^2/q^{3/2})/s_g^{(1-\theta)/2}$.
The corresponding diagonal changes are
$O(A^2(h+s_g^2/q))$ before division by
$m_g s_g^{1-\theta}$. These bounds tend to zero in the
scaled form using $s_g\lesssim A^2q$.
The scalar equation is therefore
$K_\theta v^{(1-\theta)/2}-G_\sigma^g/(m_g s_g^{1-\theta})+o(1)=0$.
Its positive-sign crossing tends to one in the joint
limit, while the negative sign has no crossing on this
scale. This completes the separation.
\end{proof}

\begin{proof}[Proof of \Cref{cor:robust-Robin}]
In \eqref{eq:robust-scaled} take $a=\ell_A$ and
$K=a^2v$ with $v$ on compact positive intervals.
The coefficient $(D+K/b_\infty)/a=d_A+O(a)$.
The constant extension and \eqref{eq:robust-w} give
the reference weighted derivative, Coulomb and mass
forms up to a perturbation tending to zero on
fixed smooth test functions. More precisely, the
derivative error on the full form space is $O(\theta)$,
and its dual action on a reference eigenfunction
cut off by constant extension is $O(a^\rho)$.
In this last estimate a Robin eigenfunction has
$F(y)-F(0)=O(y^{1-\theta})$ and
$F'(y)=O(y^{-\theta})$ by the weighted flux equation.
The potential error on the full space is $O(a^\rho)$:
integrate $(w_a'-\theta y^{\theta-1})f\bar g$ by parts
on $[0,1]$ and use the uniform trace bound, then use
the direct decaying coefficient estimate on $[1,\infty)$.
The missing mass on $[0,a]$ is $O(a^{1+\theta})$.
The zero-trace localized pullback estimate is
\[
 \|u_g(f(aT)-f(0))\|_{\rm loc}
       \le C a^{(1-\theta)/2}\|y^{\theta/2}f'\|_2.
\]
On the cutoff reference eigenfunction this improves
to $O(a^{1-\theta})$. The wave form therefore tends
to $\gamma_\sigma^g|f(0)|^2/m_g$ in form norm, with
error $O(A+a+|d_A-d_0|)$ on the full space; its
evaluation on the reference eigenfunction has error
$O(A^2+|d_A-d_0|+a)$.
For completeness, no smallness relative to a particular
reference spectral gap is needed for the derivative
weight when $\theta$ is fixed. The derivative
and positive mass with weight $w_a$ are uniformly
coercive. For a sequence of unit vectors with a
vanishing residual on the complement, testing against
fixed smooth cutoffs gives a weak limit solving the
limiting equation, by the vanishing error on those tests.
On the complement this limit is zero. The potential and
trace forms are compact there, so testing against the
sequence contradicts that coercivity. The same argument
and finite-dimensional approximation of the negative
subspaces give index convergence off the limiting
levels. The limiting levels are simple by the
weighted flux and Wronskian argument of
\Cref{th:long-match}. Clamping an eigenfunction costs
$O(a^{(1-\theta)/2})$ in norm; the diagonal cost from
the reference kernel equation is quadratic.
Eliminating the reference complement as in
\Cref{th:long-error}, with the stated row and diagonal
bounds, gives the asserted rate.
\end{proof}

\subsection{The isothermal essential spectrum}\label{sec:essential-iso}

We next locate the isothermal acoustic edge on the Stokes branch.
Essential spectral points are the values for which
\(\lambda-\mathcal L_{A,q}\) fails to be Fredholm. We establish
this condition through the quadratic pencil.

\begin{proposition}\label{prop:nonflat-iso-edge}
In the isothermal case, the acoustic rays
\begin{equation}\label{eq:nonflat-rays}
 \lambda=\ii C(A,b)q+\ii s,\qquad
 |s|\ge\sqrt{q^2/b+b/4},
\end{equation}
belong to the essential spectrum of the energy realization. In a sufficiently small low-frequency disk and for $q>0$ small, outside the carrier disk $|\lambda|<C_1q$, these are exactly the essential spectral points. The assertion identifies the edge for each nonflat wave on the small branch. It does not classify isolated eigenvalues arbitrarily close to the edge.
\end{proposition}

\begin{proof}
Fix real $b,q>0$ and a small real $A$. In the far half-space all coefficients and their required derivatives approach the flat hydrostatic coefficients in the wave frame with drift $C(A,b)$, after division of the density coefficient by $R$. Fix $s$ on one of the rays and choose $\kappa\in\mathbb R$ with $s^2=(q^2+b^2/4+\kappa^2)/b$. With $x=-z$ take a horizontal mean potential
\[
 f_n(z)=\e^{bz/2} n^{-1/2}\chi((-z-n)/n)\e^{\ii\kappa z},
\]
where $\chi$ is smooth, nonzero and compactly supported in $(0,1)$. For these functions the boundary terms vanish. After conjugation by $R^{1/2}=\e^{-bz/2}$, the flat residual in the bulk is the constant-coefficient operator
\[
 -\partial_z^2+q^2+b^2/4+b(\lambda-\ii Cq)^2
\]
applied to $R^{1/2} f_n$. Its $L^2$ norm tends to zero by the cutoff derivative bounds and the relation defining $\kappa$. The discrepancy on the nonflat wave tends to zero in the mass-dual norm, since the coefficient differences are exponentially small on the support and the first two conjugated derivatives of $f_n$ are bounded in $L^2$. In the first-order realization take states $(f_n,\lambda f_n)$. They are in the operator domain, have norms bounded above and below, converge weakly to zero after normalization, and their residual under $\lambda-\mathcal L_{A,q}$ tends to zero. The usual singular-sequence argument \citep[Sec.~XIII.4]{ReedSimon} applies: a Fredholm operator cannot have such a sequence, by its estimate on the complement of its finite-dimensional kernel. This proves inclusion, including at $\kappa=0$.

For exclusion away from the rays in the stated annulus, use the mean Schur complement \eqref{eq:mean-uniform}. The argument for that complement and its localized estimate \eqref{eq:loc-bnd} also applies to the isothermal law: it uses the coefficient decay and the phase cancellation, with $\beta=b$ and the same steady weight $\delta>b$. In particular the residual $\mathcal B_A(u,v)$ is bounded by $C|A|\mathcal I_{q,r}[u]^{1/2}\mathcal I_{q,r}[v]^{1/2}$. This two-slot estimate follows directly from the localized load estimates in the proof of \eqref{eq:loc-bnd}.

Impose $v(-T)=0$ temporarily on the mean. This changes the form domain by one dimension. After conjugation by $R^{1/2}$ the reference form splits into a finite interval and a tail. The Dirichlet tail is the displayed constant-coefficient operator. Its inverse from $H^{-1}$ to $H^1_0$ exists whenever the constant $q^2+b^2/4+b(\lambda-\ii Cq)^2$ avoids $(-\infty,0]$. Indeed on the shifted half-line the sine transform diagonalizes the Dirichlet Laplacian, and the multiplier $(1+\xi^2)/(\xi^2+q^2+b^2/4+b(\lambda-\ii Cq)^2)$ is bounded. The inverse bound at fixed spectral parameters is independent of $T$. On the tail the localized residual norm tends to zero as $T\to\infty$ relative to the conjugated $H^1$ norm, so the perturbed tail is invertible for large $T$. On the finite interval the real part of the leading derivative form is positive for small $A$, by \eqref{eq:loc-bnd}. Adding a sufficiently large positive bulk mass and a surface trace form makes it coercive there. Both additions are compact on the form space for each fixed $T$. Equivalently one may choose the bulk and trace additions to give a coercivity constant in the conjugated $H^1$ norm bounded below independently of $T$, since the coefficients of the conjugated operator are bounded and all the lower-order terms admit a uniform bound by this norm. The off-diagonal terms between the finite interval and the tail come only from the localized correction and have norm tending to zero with $T$. Thus after the compact additions the split problem is invertible for sufficiently large $T$. Removing the additions and restoring the single trace coordinate gives a Fredholm form of index zero. Reinstating the boundedly invertible nonzero blocks preserves Fredholmness. \Cref{prop:fredholm-transfer} transfers the Fredholm property and index zero to the first-order spectral realization. This proves the exclusion away from the rays.
\end{proof}

\FloatBarrier
\section{Isothermal cutoffs and acoustic scattering}\label{chap:threshold}

\subsection{The isothermal surface mode at the acoustic threshold}\label{sec:threshold}
Fix a small \(q>0\) and vary \(b\) near \(2q\). In the first
calculation the amplitude radius and Taylor constants may depend on
\(q\). We distinguish the two signs of the intrinsic frequency at
the same positive Floquet exponent.

Write $\tau=\pm\sqrt q$, and define
\[
 h_\tau=\sqrt{1-4q(1+\tau)},\qquad
 \alpha_\tau=\frac{2q}{1+h_\tau},\qquad
 \omega_{\rm e}(b,q)=\sqrt{q^2/b+b/4}.
\]
All square roots in these definitions are positive for the small $q$ under consideration.

\begin{theorem}\label{th:threshold}
For each fixed \(q>0\) as above and \(\tau=\pm\sqrt q\),
there is a cutoff \(b_\tau(A,q)\) near \(2q\), even and analytic
in \(A\), with
\begin{equation}\label{eq:cutoff-shift}
 b_\tau(A,q)
 =2q+4\tau q(q+\alpha_\tau^2)A^2+O_q(A^4).
\end{equation}
In a neighborhood of the corresponding acoustic edge, the unique continued surface root has a real acoustic decay rate $\kappa_\tau(A,b,q)$ that is analytic in $A,b$, with
\[
 \kappa_\tau=0\quad\Longleftrightarrow\quad b=b_\tau(A,q),
 \qquad
 \partial_b\kappa_\tau=-\tfrac12+O_q(A^2).
\]
For $b<b_\tau(A,q)$ this root is a simple finite-energy surface eigenvalue,
\begin{equation}\label{eq:threshold-lambda}
 \lambda=\ii C(A,b)q+
       \ii\operatorname{sgn}(\tau)
       \sqrt{\omega_{\rm e}(b,q)^2-\kappa_\tau(A,b,q)^2/b}.
\end{equation}
At the cutoff the conjugated profile has a nonzero constant tail.
For \(b>b_\tau(A,q)\), the continuation is a pole of the weighted
resolvent on the sheet \(\kappa_\tau<0\). The physical sheet
then has no finite-energy surface eigenvalue in this neighborhood.
For \(b<b_\tau(A,q)\), the distance in intrinsic frequency to the
continuum satisfies
\[
 \omega_{\rm e}-|\Im\lambda-Cq|
 =\frac{\kappa_\tau^2}{2b\,\omega_{\rm e}}+O_q(\kappa_\tau^4).
\]
In particular for each fixed small $q>0$ and sufficiently small nonzero $A$, the negative intrinsic-frequency cutoff is below $2q$ and the positive one is above $2q$.
\end{theorem}

\subsubsection{An analytic scalar equation across the edge}
Use the local spectral coordinate $\kappa$ in \eqref{eq:threshold-lambda}, allowing complex values near zero and setting the sign of the intrinsic frequency by $\tau$. This coordinate makes the two continuations of the mean acoustic solution explicit. Let $x=-z\ge0$ be flattened depth. Conjugate the potential by $R^{1/2}=\e^{-bz/2}$. At $A=0$ the horizontal mean form in this coordinate is
\begin{equation}\label{eq:threshold-flat-form}
 \int_0^\infty (v'\bar w'+\kappa^2 v\bar w)\dd x
      +(b/2-\omega^2)v(0)\bar w(0),\qquad
 \omega^2=\omega_{\rm e}^2-\kappa^2/b.
\end{equation}
This is an identity for sufficiently decaying profiles. Its use with growing profiles and localized tests is by continuation, or by integration by parts before removing the depth cutoffs. The coefficient $b/2$ is the boundary term from conjugating the derivative. We use conjugated spaces for all modes when varying $b$, so the spaces are fixed near $b=2q$.

The nonzero harmonics have a bounded inverse at $A=0,b=2q,\kappa=0$ for each fixed $q$. Indeed the two first-harmonic trace roots are at temporal frequencies of order $q$, while the edge is at order $\sqrt q$. The nonzero zero-trace bulk problems and higher trace modes are invertible by the splitting of \Cref{sec:interior}. Equivalently the rescaled trace inverse of \Cref{sec:cluster} applies here. Small perturbation leaves these inverses holomorphic in the parameters. Eliminate the entire nonzero block, using the horizontal mean as the retained variable. The resulting form is \eqref{eq:threshold-flat-form} plus a localized perturbation $\mathcal B(A,b,\kappa)$, even in $A$ by half-period translation. For fixed $q$ it is $O_q(A^2)$ in the localized operator norm below. The direct mean change is even and zero at $A=0$, and the eliminated correction is a product of two $O(A)$ off-diagonal loads. The reference drift is $C(A,b)$, so the difference from the reference in the bulk coefficients decays exponentially.

Here are details for the threshold inversion in those norms. Fix a small $\eta>0$, less than one quarter of the available decay rate of the nonflat coefficients. Let $X_{-\eta}=\{v:\e^{-\eta x}v\in H^1(0,\infty)\}$ and let $X_{-\eta,0}$ be its zero-trace subspace. Exponential localization gives a bounded map
$\mathcal B:X_{-\eta}\to X_{-\eta}'$, analytic in the parameters. For the direct mean perturbation this follows by putting the two weights on the two mean factors. Each mean-to-nonzero load is bounded on $X_{-\eta}$ by the same localization, using the usual nonzero energy norm in the other slot. The bounded nonzero inverse thus preserves the claimed weighted estimate. At fixed $q$ the conjugated flat Dirichlet Green kernel is
\begin{equation}\label{eq:threshold-kernel}
 G_\kappa(x,y)=
 \frac{\e^{-\kappa|x-y|}-\e^{-\kappa(x+y)}}{2\kappa}.
\end{equation}
At $\kappa=0$ it has the analytic value $\min(x,y)$. It maps $X_{-\eta,0}'$ into $X_{-\eta,0}$ holomorphically for $|\kappa|<\eta/2$. To verify this weighted estimate, sandwich the kernel and its first derivatives by $\e^{-\eta(x+y)}$. The resulting kernels are bounded in $L^2(\dd x\dd y)$, by exponential domination also at zero. A functional in the dual can be represented by an $L^2$ function and a first derivative in the weighted variable. The mixed derivative of the sandwiched kernel has one additional diagonal delta term, which gives a bounded multiplication operator, and an $L^2$ kernel. This gives the $H^{-1}$-to-$H^1$ bound and analytic dependence. The kernel imposes the $\e^{-\kappa x}$ continuation, including the bounded solution at $\kappa=0$.

For the same weight $\eta$, a dual load on zero-trace tests can be represented
as $f=f_0+\partial_x f_1$, where
$\|\e^{\eta x}f_0\|_2+\|\e^{\eta x}f_1\|_2\lesssim\|f\|_{X_{-\eta,0}'}$.
This follows by representing the functional on $\e^{-\eta x}v$ and
its first derivative. Put $S_\kappa(y)=\sinh(\kappa y)/\kappa$, with
$S_0(y)=y$. The Dirichlet inverse \eqref{eq:threshold-kernel} gives
\begin{equation}\label{eq:edge-tail-extraction}
 G_\kappa f(x)=\e^{-\kappa x}L_\kappa(f)+E_\kappa(f)(x).
\end{equation}
The coefficients are
\[
 \begin{aligned}
 &L_\kappa(f)=\int_0^\infty
     [S_\kappa(y)f_0(y)-S_\kappa'(y)f_1(y)]\dd y,\\
 &E_\kappa(f)(x)=\int_x^\infty
     [-S_\kappa(y-x)f_0(y)+S_\kappa'(y-x)f_1(y)]\dd y .
 \end{aligned}
\]
For $|\kappa|<\eta/4$ the two kernels and their first derivatives grow
at most like $C(1+y)\e^{\eta y/4}$. Cauchy--Schwarz bounds
$L_\kappa$, and the convolution estimate on the half-line bounds
$\e^{\eta_1 x}E_\kappa$ in $H^1$ for $0<\eta_1<\eta/2$.
Differentiating the lower limit gives the term $-f_1(x)$, which
obeys the same weighted bound. Thus these estimates and the
decomposition hold also at $\kappa=0$ and on either imaginary ray.

For prescribed trace one, the Neumann inverse around
$\e^{-\kappa x}$ gives a conjugated tail
$c_\kappa\e^{-\kappa x}$ with $c_\kappa=1+O_q(A^2)$ by
\eqref{eq:edge-tail-extraction}. Testing the remaining trace
equation with a localized unit-trace function defines the scalar
residual $\mathcal F_\tau$. At $A=0$,
\begin{equation}\label{eq:threshold-flat-F}
 \mathcal F_\tau(0,b,\kappa;q)
 =\kappa+b/2-\omega^2
 =\frac{(\kappa+b/2)^2-q^2}{b}.
\end{equation}
For real $A,b,\kappa>0$ near the base point it is real by the Hermitian property on the imaginary temporal axis and the zero-trace equation. Its analytic continuation is real also for real $\kappa$ of either sign. The scalar residual is even in $A$.

At $A=0,b=2q,\kappa=0$ the derivatives in $\kappa$ and $b$ are $1$ and $1/2$, respectively. The implicit function theorem therefore gives a unique analytic real root $\kappa_\tau$ and a unique analytic cutoff $b_\tau$. The slope in $b$ determines the signs on the two sides. At
$\Re\kappa>0$ the outgoing profile decays and every finite-energy
solution is outgoing. At $\kappa=\ii\sigma k$ ($k>0$), subtract the
Dirichlet solution \eqref{eq:edge-tail-extraction} from its
zero-trace part. A nonzero homogeneous correction carries an
incoming wave. At $\kappa=0$ this correction grows linearly.
Finite energy excludes either correction, so any eigenfunction on
the ray must be outgoing. The only scalar zero is real, and at
zero the conjugated tail constant is nonzero for fixed $q$.
The signed root is a simple pole in the continued variable
$\kappa$; if it is positive, $\partial_\kappa\lambda\ne0$ and
it gives a simple eigenvalue. The detachment formula follows
from \eqref{eq:threshold-lambda}.

\subsubsection{The quadratic cutoff coefficient}
At $b=2q$ and $\kappa=0$ the flat threshold profile in physical coordinates is $u^{(0)}=\e^{qY}$. Its Schur coefficient at order $A^2$ is
\begin{equation}\label{eq:threshold-schur-coeff}
 F_2=D_2-\ell^*L^{-1}\ell=-2\tau q(q+\alpha_\tau^2),\qquad \tau^2=q.
\end{equation}
Here $D_2$ is the direct change, $L$ the flat nonzero block and $\ell$ the first-order load. The calculation in Supplement~S3 subtracts the flat outgoing form before expansion. Only the harmonic $n=-1$ occurs in $\ell$, because $\ii\Phi_X+\Phi_Y$ at order $A$ is $\ii\e^Y\e^{-\ii X}A$. The formulas before cancellation are
\[
 \begin{aligned}
 &D_2=-2\tau q-2q^2-4\tau q^2-2q^3-2\tau q^3,\\
 &\ell^*L^{-1}\ell
   =-2q(1+\tau)\left[q(1+q)
       -\frac{2q(1+2q/(1+h_\tau))}{h_\tau-1-2\tau}\right].
\end{aligned}
\]
Their difference uses $(h_\tau-1-2\tau)(h_\tau+1+2\tau)=-4\tau(1+\tau)^2$. Since $\partial_b\mathcal F_\tau=1/2$ at the base point, the implicit equation gives the coefficient $-2F_2$ of $A^2$ in \eqref{eq:cutoff-shift}. The next step controls the higher-amplitude terms uniformly as $q\downarrow0$.

\subsubsection{Uniform joint limit and the distance between cutoffs}\label{sec:uniform-threshold}
The expansion \eqref{eq:cutoff-shift} is at fixed \(q\). To
compare the cutoffs as \(q\downarrow0\), we use the vertical
translation of the incompressible wave to obtain a cancellation
uniform in small \(A\).

\begin{theorem}\label{th:joint-cutoff}
There are positive constants $A_0,q_0,\delta_0$ such that for $|A|\le A_0$ and $0<q<q_0$ the two thresholds of \Cref{th:threshold} are defined in $|b/q-2|<\delta_0$. The local continuation can be taken in neighborhoods with $|\kappa|/q$ bounded by a fixed small constant. Uniformly in these parameters,
\begin{align}
 &b_\pm(A,q)=2q\pm4q^{5/2}A^2[1+O(q)]+O(q^2A^4),\label{eq:uniform-individual}\\
 &b_+(A,q)-b_-(A,q)=8q^{5/2}A^2[1+O(q+A^2)] .\label{eq:uniform-distance}
\end{align}
Here $+$ and $-$ label the sign of the intrinsic frequency at the same positive Floquet exponent. Consequently $b_-<b_+$ for every sufficiently small nonzero $A$ throughout this joint limit. Between the two thresholds only the positive intrinsic-frequency surface mode is a finite-energy eigenvalue in these edge neighborhoods. If $|A|=o(q^{1/4})$, in particular on $|A|\asymp q$, the two cutoffs also lie on opposite sides of $2q$ and their individual shifts have leading terms $\pm4q^{5/2}A^2$.
\end{theorem}

\begin{proof}
Introduce a \emph{signed} parameter $r$ and scaled parameters $B,K$ by
\[
 q=r^2,\qquad b=r^2 B,\qquad \kappa=r^2 K,\qquad
 \Lambda=\ii r\, s(B,K),\qquad
 s(B,K)=\sqrt{1/B+B/4-K^2/B}.
\]
Use the branch of the square root that equals one at $(B,K)=(2,0)$ and put $\lambda=\ii C(A,b)q+\Lambda$. The two signs of $r$ give the two edge problems. We show that a common analytic scalar equation has the form
\begin{equation}\label{eq:joint-edge-factor}
 \mathcal F(A,r,B,K)
   =r^2\frac{(K+B/2)^2-1}{B}
      +r^4 A^2\,\mathcal H(A^2,r,B,K)
\end{equation}
on a fixed parameter neighborhood. All analytic extensions below use the polynomial form convention of \Cref{sec:interior}. Estimates on real parameters, in particular identities using the Hermitian form, determine the analytic Taylor coefficients.

Use hydrostatically conjugated variables and the weighted mean spaces of \Cref{sec:threshold}. At $b=0$ the isothermal steady equation, including its branch construction, is well defined and reduces to the incompressible potential problem. The branch in the fixed exponential spaces is analytic jointly in $A,b$ at $b=0$. Indeed the constant coefficient $b$ occurs analytically in the steady equation and in the flat odd Neumann inverse, and the steady transversality is nonzero at $b=0$. Thus the steady coefficient bounds and exponential localization used in the form hold for a fixed complex parameter neighborhood. The conjugation removes $R$ from the principal bulk norm, with derivative $\partial_z+b/2$ in physical-coordinate derivatives. The nonflat coefficient differences remain exponentially localized uniformly near $b=0$.

Decompose the nonzero variables using the exact phase lift $p_A$ and an amplitude lift $r_A$ as in \Cref{sec:fixed-amplitude}. The first trace coordinate is still retained even if its lift contains a mean at finite depth. Eliminate the nonzero zero-carrier-trace space first. Its inverse is bounded and analytic at $r=0$. The stationary phase identity makes the phase row and column vanish at $r=0$. The diagonal phase entry starts at $r^2$, by the skewness of the linear spectral term on a real trial. Hence the remaining trace matrix, with the phase slot divided by $r$ on each side, extends analytically through $r=0$. At $A=r=0$ its off-diagonal entries are $\pm t\,\ii s(B,K)$, with $t$ the nonzero carrier constant at zero compressibility, and its amplitude diagonal is zero. The phase diagonal is bounded. The matrix is therefore invertible near the base point. The scaled phase coupling to the weighted mean is analytic as well, since the unscaled coupling vanishes at $r=0$. The remaining mean differs from the flat half-line problem by an analytic localized perturbation that is zero at $A=0$ and even in $A$. Thus the zero-trace mean inverse using \eqref{eq:threshold-kernel} is uniform for this elimination. The Dirichlet Green kernel is used on localized dual loads as in \Cref{sec:threshold}. These constructions define the scalar equation analytically in a fixed neighborhood of $r=0$, without relying on the norm of the unscaled carrier inverse.

For the isothermal branch at its current $b$, set $p=\Phi_X$, $f=\Phi_Y$ and $L=w\cdot\nabla$, in unflattened graph coordinates. Let $\mathcal B,\mathcal G,\mathcal M$ be the stationary, linear temporal, and quadratic temporal forms at zero Floquet exponent. In particular the bulk and surface weights of $\mathcal M$ are $\rho b$ and $a_s^{-1}$. With $\lambda=\ii Cq+\Lambda$, the material factor in
\eqref{eq:weakp} is $L+\Lambda+\ii qp$, with the tangential
version on the surface. The centered pencil is
\begin{equation}\label{eq:full-cutoff-pencil}
 \mathcal B+\Lambda\mathcal G+\ii q\mathcal Q+\Lambda^2\mathcal M
       +\ii q\Lambda\mathcal N+q^2\mathcal P .
\end{equation}
Here $\mathcal N(u,v)=2\mathcal M(pu,v)$ and $\mathcal P$ is the quadratic Floquet coefficient. The form $\mathcal Q$ has bulk term
\[
 \int_{Y<\zeta}\rho
 \left[u\,\overline{v_X}-u_X\bar v
     +bp\{(Lu)\bar v-u\overline{Lv}\}\right]
\]
and surface term
$\int a_s^{-1}p_s W\big((\partial_Xu_s)\bar v_s-u_s\overline{\partial_Xv_s}\big)$
with $W=w_1^s$. On real arguments $\mathcal Q$ and $\mathcal G$ are skew. We use them on affine trial functions only against periodic decaying tests, with the derivatives indicated in their formulas.

The exact phase kernel is $\mathcal B(p,\cdot)=0$. The vertical
translation $\Phi(X,Y-h)-hT$ has enthalpy $H(X,Y-h)$ and
surface elevation $\zeta+h$. Differentiating at $h=0$ gives
the potential variation $-f-T$. Its stationary residual gives the
first of the following identities.
\begin{equation}\label{eq:extended-shift-id}
 \mathcal B(f,\cdot)=-\mathcal G(1,\cdot),\qquad
 \mathcal B(Y,\cdot)=\mathcal G(f,\cdot)+\mathcal M(1,\cdot),\qquad
 \mathcal Q(1,\cdot)=\mathcal G(p,\cdot).
\end{equation}
For the second identity, use $LY=f$ and
$\rho_Y=-\rho b(1+Lf)$. The bulk difference
$\mathcal B(Y,v)-\mathcal G(f,v)-\mathcal M(1,v)$ integrates to the boundary trace $\int\bar v_s$. The surface terms give minus that trace, using $W\zeta'=f_s$ and $1+(Lf)^s=a_s$. For the third identity one first reads from the forms that
$\mathcal Q(1,\cdot)=\mathcal B(X,\cdot)+C\mathcal G(1,\cdot)$.
The Galilean family
$\Phi(X-hT,Y)+h(X+CT)-h^2T/2$, with surface $\zeta(X-hT)$, gives the linearized potential $X+CT-Tp$. Its constant-in-time equation is $\mathcal B(X,\cdot)+\mathcal G(C-p,\cdot)=0$. The affine function $X$ here is interpreted through its derivatives, or through the linearized Galilean family, whose velocity and enthalpy variations are periodic.

At $b=0$, write $a_s=1+W\partial_X f_s$. The first identity
in \eqref{eq:extended-shift-id} becomes
\begin{equation}\label{eq:vertical-identity}
 \mathcal B(f,\cdot)+\mathcal G(1,\cdot)=0 \qquad (b=0).
\end{equation}
Testing by $f$ and restoring the surface term of $\mathcal B$ gives
\begin{equation}\label{eq:vertical-energy}
 \int_{Y<\zeta}|\nabla f|^2\dd X\dd Y=\int (a_s-1)\dd X .
\end{equation}
The second identity in \eqref{eq:extended-shift-id} and the
stationary phase equation give, at the current isothermal $b$,
\begin{equation}\label{eq:vertical-phase}
 \mathcal G(f,p_A)+\mathcal M(1,p_A)=\mathcal B(Y,p_A)=0.
\end{equation}
These affine pairings follow by depth cutoffs, since the phase
lift decays exponentially.

Use the unflattened outgoing trial
\[
 U=E+\Lambda f,\qquad E=\e^{\alpha Y},\qquad
 \alpha=b/2+\kappa .
\]
Let $\ell$ be the physical mean trace and $c_1,s_1$ the cosine
and sine first-harmonic trace coefficients. The coordinate mean
trace is $\ell_c(u)=\ell(u-c_1(u)p_A-s_1(u)r_A)$. Since $f_s$ is
odd, $\ell(r_A)=0$, and $c_1(E_s)=O(r^2)$, both $\ell(U)$ and
$\ell_c(U)$ equal $1+O(r^2)$. In the flattened and conjugated
variables $E$ differs from the flat outgoing exponential by
a localized $O(r^2)$ function. In bulk pairings subtract the
flat reference with the same drift $C$ before Taylor expanding.
The bulk coefficient differences are exponentially localized,
and $\alpha=O(r^2)$ and $\Lambda=O(r)$, so the Taylor remainders
are uniform on the fixed scaled patch.

On the unscaled eliminated tests the first-order term is
$\Lambda[\mathcal B(f,\cdot)+\mathcal G(1,\cdot)]$, which
vanishes by \eqref{eq:extended-shift-id}. The residual is $O(r^2)$
there in the localized dual norms. On the phase lift the terms
of order two are
\[
 \alpha\mathcal B(Y,p_A)+\ii q\mathcal Q(1,p_A)
       +\Lambda^2\bigl[\mathcal G(f,p_A)+\mathcal M(1,p_A)\bigr].
\]
The first term and the last bracket vanish by
\eqref{eq:vertical-phase}. Also
$\mathcal Q(1,p_A)=\mathcal G(p,p_A)=0$ because $p_A$ is a
real multiple of $p$ and $\mathcal G$ is skew on real arguments.
The unscaled phase residual is therefore $O(r^3)$. Measuring
the phase coefficient by $|r|\,|c_1|$ gives $O(r^2)$ in the
scaled dual. The adjoint gives the same dual-slot estimate
for real parameters with $\kappa>0$, and the holomorphic
pencil convention extends the estimates to the scaled patch.
Write $\widehat U=U/\ell_c(U)$ and let $J_{\rm tr}$ and
$J_{\rm te}$ be its trial and test residuals on the
eliminated space. If $D_0^c$ denotes the scaled complementary
inverse, the Schur correction to the direct pairing is
the contraction of $J_{\rm te}$ against $D_0^c J_{\rm tr}$,
with a minus sign. Thus its absolute value is bounded by
\[
 C\|J_{\rm tr}\|_{{\rm sc},*}\|J_{\rm te}\|_{{\rm sc},*}\lesssim r^4,
\]
where $\|\cdot\|_{{\rm sc},*}$ is the dual norm with the phase
test measured by $|r|\,|c_1|$. In the primal scaled norm,
the corrected lift differs from $\widehat U$ by $O(r^2)$.

For the direct pairing take real parameters with $\kappa>0$,
so $\Lambda=\ii rs$ is imaginary. The spatial factor is
\[
 \nabla_q U
   =\alpha E\,\boldsymbol e_Y+\Lambda\nabla f
          +\ii q E\,\boldsymbol e_X+\ii q\Lambda f\,\boldsymbol e_X .
\]
The real vertical term has zero cross term with the imaginary
terms. Through degree three, the difference from the flat
reference has the volume contribution
\[
 r^2s^2\int_{Y<\zeta}|\nabla f|^2\dd X\dd Y
   +2rsq\int_{Y<\zeta}\partial_X f\dd X\dd Y .
\]
Here the integrals use the incompressible wave at the same
amplitude. The change in its profile and in the density
coefficients costs $O(b)=O(r^2)$ in the localized terms of order
two or higher. The terms with the spatial exponential alone
are $O(r^4)$ after the flat subtraction. The volume material
term is also $O(r^4)$ in the difference, since its weight is
$b$ and its factors start at order $r$.

On the surface one has
\[
 D_\lambda^s U_s
    =\Lambda a_s+\ii q p_s+(\alpha+\Lambda^2)f_s+O(r^3).
\]
The term $(\alpha+\Lambda^2)f_s$ is real, so only $\ii q p_s$
pairs with $\Lambda a_s$ at degree three. After subtracting
the flat surface form and replacing the profiles by their
incompressible values in the displayed terms, the surface
contribution is
\[
 -r^2s^2\int(a_s-1)\dd X-2rsq\int p_s\dd X .
\]
The degree-two terms cancel by \eqref{eq:vertical-energy}.
The degree-three terms cancel by
$\int_{Y<\zeta}\partial_X f=-\int f_s\zeta'$ and
$\int(p_s+f_s\zeta')=0$. The last identity is periodicity of
the surface potential. The squared trace normalization is
$1+O(r^2)$ and multiplies a flat pairing of order $r^2$.
Consequently the Schur residual differs from the flat
scalar equation by $O(r^4)$. Localized subtraction and
holomorphy extend this order to $\kappa=0$ and the continued
sheet. Half-period translation makes the difference even
in $A$, and it vanishes at $A=0$. Its analytic Taylor
series therefore has the factor $r^4A^2$ in
\eqref{eq:joint-edge-factor}.

At $r=0$ the scaled scalar function in \eqref{eq:joint-edge-factor} has derivatives $1$ in $K$ and $1/2$ in $B$ at $(2,0)$. A uniform implicit function theorem gives the continued root in $K$, and at $K=0$ a single analytic function $\mathfrak b(A^2,r)$ giving the cutoff in the variable $B$. For each sign of $r$ the corresponding $b$ is $r^2\mathfrak b(A^2,r)$. The flat root is $K_0(B)=1-B/2$. The analytic implicit
function and \eqref{eq:joint-edge-factor} give
$K(A,r,B)-K_0(B)=O(r^2A^2)$ on a fixed complex neighborhood of
$B=2$. In fact the flat equation factors as
$(K-K_0)(K+B/2+1)/B$, with second factor bounded away from zero.
Cauchy's estimate on a smaller neighborhood gives
$\partial_B K=-1/2+O(r^2A^2)$. This preserves the side
classification of \Cref{th:threshold} uniformly. The cutoff satisfies
\[
 \mathfrak b(A^2,r)=2+r^2A^2\,j(A^2,r)
\]
for a real analytic $j$. Its value at zero amplitude is fixed by \eqref{eq:cutoff-shift}. With $\alpha_r=2r^2/(1+\sqrt{1-4r^2(1+r)})$, it gives
\[
 j(0,r)=4r\left(1+\frac{\alpha_r^2}{r^2}\right)
       =4r[1+O(r^2)] .
\]
This proves \eqref{eq:uniform-individual} by analyticity. For the difference of the two cutoffs, all terms even in $r$ cancel. In particular
\[
 j(A^2,r)-j(A^2,-r)=8r[1+O(r^2+A^2)] .
\]
Multiplying by $r^4A^2$ now gives \eqref{eq:uniform-distance}. This extra factor of $r$ in the difference is the reason that the ordering is uniform even where the individual error bound in \eqref{eq:uniform-individual} is larger than an individual quadratic shift.
\end{proof}

\begin{corollary}\label{cor:threshold-midpoint}
At the midpoint $b_{\mathrm{mid}}=(b_++b_-)/2$ with $A\ne0$, only the positive intrinsic-frequency root remains in the finite-energy spectral space near the two edges. Its vertical decay rate and its frequency distance to the continuum satisfy
\[
 \kappa_+=2q^{5/2}A^2[1+O(q+A^2)],\qquad
 \omega_{\rm e}(b_{\mathrm{mid}},q)-|\Im\lambda-Cq|
   =q^{7/2} A^4[1+O(q+A^2)] .
\]
These estimates are uniform in the range of \Cref{th:joint-cutoff}.
\end{corollary}
\begin{proof}
The flat solution of the scaled equation is $K=1-B/2$. Equation \eqref{eq:joint-edge-factor} and the implicit function theorem give $\partial_b\kappa=\partial_BK=-1/2+O(qA^2)$ uniformly. Integration from the positive cutoff to the midpoint gives the first estimate by \eqref{eq:uniform-distance}. The midpoint has $b_{\mathrm{mid}}=2q[1+O(qA^2)]$, and hence $\omega_{\rm e}=\sqrt q[1+O(qA^2)]$. Rationalizing the difference of the two square roots in \eqref{eq:threshold-lambda} gives the second estimate.
\end{proof}

\subsubsection{Cancellation of the leading common displacement}\label{sec:cutoff-centre}
The estimate \eqref{eq:uniform-individual} allows a common
displacement of order \(q^2A^4\). The horizontal Galilean and
vertical-translation identities cancel this term. We can then
compare each cutoff with \(2q\) uniformly for small \(A\).

\begin{theorem}\label{th:cutoff-centre}
For all sufficiently small $q>0$ and $0<|A|\le A_0$, with $A_0$ independent of $q$, the cutoffs of \Cref{th:joint-cutoff} satisfy
\begin{equation}\label{eq:uniform-sides}
 b_\pm(A,q)=2q\pm4q^{5/2}A^2[1+O(A^2+q)] .
\end{equation}
In particular $b_-<2q<b_+$ throughout this joint parameter range. The common displacement obeys the sharper estimate
\begin{equation}\label{eq:centre-expansion}
 \frac{b_++b_-}{2}-2q
   =8q^5A^2+O(q^6A^2+q^3A^4).
\end{equation}
At the flat cutoff $b=2q$ only the positive intrinsic-frequency surface mode is a finite-energy eigenvalue near the two edges. Its distance in intrinsic frequency from the acoustic edge is $q^{7/2}A^4[1+O(A^2+q)]$.
\end{theorem}

\begin{proof}
Use the signed variable $r$ of \Cref{th:joint-cutoff}, and work first at $B=2,K=0$. Thus $q=r^2$, $b=2r^2$ and $\lambda=\ii Cq+\ii r$. We prove that the full order-four coefficient of $\mathcal F(A,r,2,0)$ vanishes for every small real $A$. All calculations are with normalized period integrals.

In \eqref{eq:full-cutoff-pencil} take $\Lambda=\ii r$.
The forms and the identities \eqref{eq:extended-shift-id} are evaluated
on the isothermal branch at its current $b$.

Use the improved unflattened trial
\[
 U=\e^{qY}+rV,\qquad V=-p+\ii f.
\]
Its conjugated tail equals the flat threshold tail. Its mean trace is $1+O_A(r)$, so it can be normalized by a nonzero analytic factor. At $B=2,K=0$ the scalar reference residual is zero, and this normalization has no effect on a first nonvanishing order-four coefficient. The identities \eqref{eq:extended-shift-id} show that the order-$r$ and order-$r^2$ residuals of \eqref{eq:full-cutoff-pencil} vanish: at order two the stationary affine term is $\mathcal B(Y,\cdot)$ and the other contributions are $\ii\mathcal G(V,\cdot)+\ii\mathcal Q(1,\cdot)-\mathcal M(1,\cdot)$. These cancellations can be used at the current $b$ and therefore do not require differentiating the traveling-wave profiles in $b$.

The coefficient of $r^3$ on the unnormalized phase test $p$, evaluated at $b=0$, is
\[
 \big[\ii\mathcal G(Y,\cdot)+\ii\mathcal Q(V,\cdot)
                   -\mathcal M(V,\cdot)-\mathcal N(1,\cdot)\big](p)
   =-\mathcal M(p,p)-\mathcal Q(f,p).
\]
The terms $\mathcal G(Y,p)$ and $\mathcal M(f,p)$ vanish by reflection parity, and $\mathcal Q(p,p)=0$. In the incompressible bulk $p_X=-f_Y$ and $p_Y=f_X$. The bulk part of $\mathcal Q(f,p)$ therefore equals $-\tfrac12\int(p_s^2+f_s^2)$. Its surface part equals
$\int [p_s^2(1-a_s^{-1})+p_s f_s\zeta']$, by $W\partial_X f_s=a_s-1$ and $W\partial_X p_s=-a_s\zeta'$. Consequently the displayed residual is
\begin{equation}\label{eq:third-phase-contour}
 -\tfrac12\int (p_s^2-f_s^2+2p_s f_s\zeta')\,\dd X=0 .
\end{equation}
The equality follows by the complex potential identity
\begin{equation}\label{eq:square-contour}
 \int (p_s-\ii f_s)^2(1+\ii\zeta')\dd X=0
 \qquad(b=0).
\end{equation}
Indeed $p-\ii f$ is holomorphic on the incompressible fluid domain, and the integral over a full period of the graph can be moved to a horizontal line at depth. The vertical-period-side integrals cancel, and the line integral tends to zero by the exponential velocity decay. Taking the real part gives \eqref{eq:third-phase-contour}.

These residual computations concern localized differences from the flat outgoing trial, so the analytic estimates of \Cref{sec:uniform-threshold} apply to them. The residual on the phase still vanishes to the required order for the normalized phase lift: the coefficient divided by its first trace coefficient vanishes for $A\ne0$ and then by analyticity at zero amplitude. The unscaled phase residual is $O(r^4)$ and the other residuals are $O(r^3)$. After the phase rescaling they are all $O(r^3)$, in both slots, with their mean parts in the localized dual spaces. The bounded inverses of \Cref{sec:uniform-threshold} imply that correcting $U$ by the eliminated equations changes the trace pairing by $O(r^6)$. In particular the direct order-four coefficient gives the order-four coefficient of the scalar equation.

We compute for real $r$, using the quadratic form at imaginary temporal parameter. As at the threshold in \Cref{sec:threshold}, the pairing on the outgoing trial is interpreted by subtracting the flat outgoing reference, so all integrals for the change have localized coefficients. The same calculation follows by positive-$K$ continuation and then setting $K=0$. The squared spatial gradient of $U$ is, through order four,
\[
 2q^2\e^{2qY}+r^2(|\nabla p|^2+|\nabla f|^2)
       +2r^4(f p_X-p f_X).
\]
The potential cross terms of order three cancel by $p_Y=f_X$. The material factor is
\[
 D_\lambda U=
 -r Lp+\ii r(1+Lf)+r^3[-p f+\ii(Y-p^2)]+O(r^4)
\]
in the localized expansion. For example the two real terms $qf\e^{qY}$ and $-r^2f$ cancel at order two. On the boundary $Lp=-a_s\zeta'$ and $1+Lf=a_s$. Consequently the surface contribution to the direct form, through order four, is
\[
 -r^2\int a_s(1+\zeta'^2)\dd X
       -2r^4\int(\zeta-p_s^2-\zeta'p_s f_s)\dd X .
\]
In the bulk the reference spatial term cancels the reference acoustic term since $br^2=2q^2$. The remaining acoustic difference through order four is
\[
 -br^2\int_{Y<\zeta}\rho\big((Lp)^2+(Lf)^2+2Lf\big)\dd X\dd Y .
\]
In this last expression the integrand is localized, and terms of order six or higher are irrelevant. Density and moving-boundary contributions in the reference terms cancel pointwise, which is why no reference integral at infinity remains.

For the leading squared gradients use the exact identities $\mathcal B(p,p)=0$ and $\mathcal B(f,f)=-\mathcal G(1,f)$ at the current $b$. They give
\[
 \int_{Y<\zeta}\rho (|\nabla p|^2+|\nabla f|^2)
 = b\int_{Y<\zeta}\rho\big((Lp)^2+(Lf)^2+Lf\big)
   +\int \big(a_s\zeta'^2+a_s-1\big).
\]
Thus their contribution cancels the leading surface difference and the bulk acoustic change, since $\int_{Y<\zeta}\rho Lf=0$ by steady mass conservation, surface tangency, and decay at depth. The remaining order-four coefficient can be evaluated at $b=0$. It is
\[
 2\int_{Y<\zeta}(f p_X-p f_X)
        -2\int(\zeta-p_s^2-\zeta'p_s f_s)
 =\int(p_s^2-f_s^2+2\zeta'p_s f_s)-2\int\zeta .
\]
The first integral vanishes by \eqref{eq:square-contour}. The second one vanishes too in the present Bernoulli normalization. Indeed the surface Bernoulli relation is
$\zeta=Cp_s-(p_s^2+f_s^2)/2$ and
$\int p_s=-\int f_s\zeta'$. Since $f_s=(p_s-C)\zeta'$, these give
$2\int\zeta=-\int(p_s^2-f_s^2+2\zeta'p_s f_s)=0$.
Hence the direct order-four coefficient vanishes, completing the claimed cancellation.

By \eqref{eq:joint-edge-factor} the residual at $B=2,K=0$ was already divisible by $r^4 A^2$ as an analytic function. The calculation shows that it is divisible by $r^5 A^2$. The analytic implicit function for the scaled cutoff therefore has the form
\[
 \mathfrak b(A^2,r)=2+r^3A^2 J(A^2,r),
\]
with $J$ real analytic near the origin. Its coefficient at zero amplitude from \eqref{eq:cutoff-shift} is
\[
 J(0,r)=4\left(1+\frac{4r^2}{(1+\sqrt{1-4r^2(1+r)})^2}\right).
\]
Since $J(0,r)=4+O(r^2)$, the two choices of sign give \eqref{eq:uniform-sides}. For the midpoint use the odd part of $J$. Taylor expansion gives
\[
 J(0,r)-J(0,-r)=16r^5+O(r^7),\qquad
 J(A^2,r)-J(A^2,-r)-[J(0,r)-J(0,-r)]=O(A^2r).
\]
Multiplying by $r^5A^2/2$ gives \eqref{eq:centre-expansion}. Finally $b_+-2q=4q^{5/2}A^2[1+O(A^2+q)]$. The uniform slope $\partial_b\kappa_+=-1/2+O(qA^2)$ in \Cref{th:joint-cutoff} gives $\kappa_+(A,2q,q)=2q^{5/2}A^2[1+O(A^2+q)]$. At $b=2q$, the exact identity
$\omega_{\rm e}-\omega_a=a^2/[b(\omega_{\rm e}+\omega_a)]$
has denominator $4q^{3/2}[1+O(q+A^2)]$ with
$a=\kappa_+(A,2q,q)$. This proves the uniform detachment
estimate.
\end{proof}

\subsection{Acoustic reflection and the surface response at the split thresholds}\label{sec:acoustic-scattering}
The continued half-line equation of \Cref{sec:threshold} gives
the reflection coefficient for an incident acoustic wave. We also
compute the jump of the surface resolvent and integrate it against
a smooth frequency cutoff to obtain a localized trace response.

Fix one intrinsic-frequency sign $\sigma\in\{+1,-1\}$ and retain $q>0$ small, $|A|$ small and $|b/q-2|$ small. The speed $C$ and all frequencies are dimensionless. Set
\[
 \lambda_\sigma(\kappa)=\ii Cq+\ii\sigma\sqrt{\omega_{\rm e}^2-\kappa^2/b},
 \qquad
 \omega_{\rm e}=\sqrt{q^2/b+b/4}.
\]
The square root is the branch positive at $\kappa=0$. Use the continued root $\kappa_\sigma^*=\kappa_\sigma(A,b,q)$ established in \Cref{th:joint-cutoff}. At real frequency on the continuum write $\kappa=\ii\sigma k$ with $k>0$. In the depth variable $x=-z$ the factor $\e^{-\ii\sigma k x}$ is outgoing into the depth in the temporal convention $\e^{\lambda t}$. Indeed the vertical group velocity of $\e^{\ii\sigma\omega t+\ii k_xx}$ is $-\sigma k_x/(b\omega)$. The same choice follows by taking the limit from $\Re\lambda>0$ of the acoustic square root with $\Re\kappa>0$.

\subsubsection{Coordinate trace and physical mean trace}\label{sec:mean-trace-conversion}
We distinguish the horizontal mean $\ell(u)=\langle u_s\rangle$ from the trace used in the scaled complementary inverse. With $c_1$ and $s_1$ the first cosine and sine trace coefficients, let
\[
 \ell_c(u)=\ell\bigl(u-c_1(u)p_A-s_1(u)r_A\bigr).
\]
Use the lifts $p_A,r_A$ of \Cref{sec:origin}, pulled back to the same strip as $u$. The scaled complement is $\ker\ell_c$, with phase coefficient $c_1(u)$ measured by $r|c_1(u)|$, where $r=\sqrt q$. Its continued inverse $D_0^c$ is the bounded weighted inverse of \Cref{sec:uniform-threshold}. Write $\Psi_\kappa^c$ for the outgoing profile of coordinate trace one and $F_c(\kappa)$ for its scalar residual. Thus $K_A(\Psi_\kappa^c,v)=F_c(\kappa)\overline{\ell_c(v)}$ on localized tests, and $F_c=\mathcal F(A,\sigma r,B,K)$ in \eqref{eq:joint-edge-factor}, with $B=b/q$ and $K=\kappa/q$.

\begin{tracelemma}
On a fixed complex scaled patch containing the signed root $a=\kappa_\sigma^*$, set
\[
 h(\kappa)=\ell(\Psi_\kappa^c),\quad
 h^\sharp(\kappa)=\overline{h(\bar\kappa)},\quad
 W_\ell(\kappa)=D_0^c(\kappa)(\ell^*|_{\ker\ell_c}),\quad
 Q_\ell(\kappa)=\ell(W_\ell(\kappa)),
\]
where $\ell^*(v)=\overline{\ell(v)}$. Define $H_c=hh^\sharp+F_c Q_\ell$. Uniformly on a smaller patch,
\begin{equation}\label{eq:normalization-controls}
 h=1+O(|A|\sqrt q),\qquad Q_\ell=O(A^2/q),\qquad
 H_c=1+O(|A|\sqrt q+A^2).
\end{equation}
The outgoing profile $\Psi_\kappa$ of physical mean trace one and its residual $F_\sigma$ are
\begin{equation}\label{eq:normalization-change}
 \Psi_\kappa=\frac{h^\sharp\Psi_\kappa^c+F_c W_\ell}{H_c},
 \qquad
 F_\sigma(\kappa)=\frac{F_c(\kappa)}{H_c(\kappa)} .
\end{equation}
In particular the physical and coordinate reductions have the same signed root, and
\begin{equation}\label{eq:normalization-residue}
 F_\sigma'(a)=\frac{F_c'(a)}{|h(a)|^2},\qquad
 \Psi_a=\frac{\Psi_a^c}{h(a)}.
\end{equation}
\end{tracelemma}

\begin{proof}
Reflection gives $\ell(r_A)=0$. Write $p=\Phi_X$ and $f=\Phi_Y$. The derivative of the boundary potential has zero period average, so
\[
 \langle p_s\rangle=-\langle f_s\zeta'\rangle,\qquad
 |\ell(p_A)|\lesssim |A|.
\]
Here $f_s,\zeta'=O(A)$, and the phase normalizer in \Cref{sec:origin} is $A+O(A^2)$. On $\ker\ell_c$, $\ell$ is solely the phase contribution $\ell(p_A)c_1(u)$. Thus its norm there is $O(|A|/r)$, and the same bound for the load and the uniform bound on $D_0^c$ give $Q_\ell=O(A^2/q)$.

Use the same outgoing trial $U=\e^{\alpha Y}+\Lambda f$
as in the proof of \Cref{th:joint-cutoff}, with
$\alpha=b/2+\kappa$ and $\Lambda=\lambda_\sigma(\kappa)-\ii Cq$.
The unit-coordinate-trace residual in that proof is $O(q)$ in the
scaled dual. Thus
\begin{equation}\label{eq:coordinate-trial-bound}
 \Psi_\kappa^c=U/\ell_c(U)+O(q)\quad\text{in the scaled norms}.
\end{equation}
In particular $c_1(\Psi_\kappa^c)=O(r)$. This proves the estimate for $h$. The scaled formula for $F_c$ gives $F_c=O(q)$ and thus \eqref{eq:normalization-controls}.

For a solution of physical mean trace $f_0$ and scalar load $z\ell^*$, first solve on $\ker\ell_c$ and write $u=t\Psi_\kappa^c+zW_\ell$. Testing the remaining coordinate gives $F_ct-h^\sharp z=0$, and imposing the actual mean trace gives $ht+Q_\ell z=f_0$. For real positive $\kappa$ the coefficient $h^\sharp$ follows by testing with $\Psi_\kappa^c$ and using Hermitian symmetry. The identity extends holomorphically with the conjugate parameter in the dual lift. The determinant is $H_c$, bounded away from zero by \eqref{eq:normalization-controls} after shrinking $A_0,q_0$. The same two rows, with inhomogeneous right-hand sides, also solve the zero-physical-trace complementary problem. Taking $f_0=1$ gives \eqref{eq:normalization-change}, and evaluating and differentiating at the real root gives \eqref{eq:normalization-residue}.
\end{proof}

In particular $F_\sigma=(\kappa-a)g_\sigma$, where $g_\sigma=g_\sigma^c/H_c$ and $g_\sigma^c=F_c/(\kappa-a)$. Both factors and their inverses are uniformly bounded on smaller scaled patches. The potential rank-one residue in the two trace conventions is the same, since \eqref{eq:normalization-residue} gives
\[
 \frac{\Psi_a\otimes\Psi_a^*}{F_\sigma'(a)}
 =\frac{\Psi_a^c\otimes(\Psi_a^c)^*}{F_c'(a)}.
\]

\subsubsection{Finite-energy exclusion at the acoustic edges}
\begin{lemma}\label{lem:uniform-tail-exclusion}
On a fixed scaled patch of \Cref{sec:mean-trace-conversion}, let
$a=\kappa_\sigma^*(A,b,q)$ and let $\Psi_a$ have physical mean trace one.
There are fixed $\eta_1>0$ and $C_1>0$ such that, for real parameters
and either sign of $a$,
\begin{equation}\label{eq:uniform-tail-profile}
 \begin{aligned}
 &R^{1/2}\Psi_a=c_a\e^{-ax}+R_a,\\
 &|c_a-1|+\|\e^{\eta_1 x}R_a\|_{H^1(\mathbb R_+\times\mathbb T)}
           +\|(R_a)_s\|_{H^1(\mathbb T)}\le C_1\sqrt q.
 \end{aligned}
\end{equation}
The exponential term belongs to the horizontal mean. At $a=0$ the
outgoing homogeneous solution space is spanned by $\Psi_0$ and its
conjugated mean has a nonzero limit $c_a|_{a=0}\ne0$. On the physical acoustic ray in
this patch, including its endpoint, there is no finite-energy
eigenfunction.
\end{lemma}

\begin{proof}
Work in the flattened, hydrostatically conjugated variables.
In this proof denote the transported pencil by $K$ and the flat
pencil at the same drift by $K_{\rm fl}$. Set $r=\sqrt q$ and apply
\eqref{eq:coordinate-trial-bound} at $\kappa=a$. Write
\[
 \widehat U=U/\ell_c(U),\qquad
 \Psi_a^c-\widehat U=w_0+w_*+\gamma p_A+\delta r_A .
\]
Here $w_0$ is the mean coordinate, with $w_0(0)=0$,
and $w_*$ has zero horizontal mean and zero first-harmonic
surface trace. The lifts in the decomposition are pulled back and
conjugated as well. With $\|w_*\|_*$ denoting its $H^1$ bulk
and $H^1$ surface trace norm, the scaled inverse gives
\[
 \|w_0\|_{X_{-\eta}}+\|w_*\|_*+r|\gamma|+|\delta|\lesssim q.
\]
The mean coordinate is taken after subtracting the lifts so that
their mean components are accounted for separately.

For compact-depth zero-trace mean tests $v$, the mean
equation gives $(-\partial_x^2+a^2)w_0=J_0$ in distributions,
where
\[
 J_0(v)=-K(\widehat U,v)-(K-K_{\rm fl})(w_0,v)
                   -K(w_*,v)-\gamma K(p_A,v)-\delta K(r_A,v).
\]
The flat operator on $w_0$ is given by
\eqref{eq:threshold-flat-form}. The estimates below extend
$J_0$ to $X_{-\eta,0}'$ with a uniform bound.
\[
 \begin{aligned}
 &|K(\widehat U,v)|\lesssim q\|v\|_{X_{-\eta}},\\
 &|(K-K_{\rm fl})(w_0,v)|+|K(w_*,v)|
     \lesssim \bigl(\|w_0\|_{X_{-\eta}}+\|w_*\|_*\bigr)
                                            \|v\|_{X_{-\eta}},\\
 &|K(p_A,v)|\lesssim r\|v\|_{X_{-\eta}},\qquad
   |K(r_A,v)|\lesssim\|v\|_{X_{-\eta}} .
 \end{aligned}
\]
The first bound is the unscaled residual estimate of
\Cref{th:joint-cutoff}. In the second bound, flat
mean-to-nonzero couplings vanish by Fourier orthogonality.
For the mean-to-mean perturbation, exponential coefficient
decay absorbs both weights $e^{\eta x}$. For the third bound,
the stationary form annihilates $p_A$ against every test, and
the localized lift makes the difference from the stationary
form $O(|\Lambda|+q)=O(r)$ on weighted mean tests. The
amplitude lift has bounded localized norm. These estimates
give the uniform load bound
\[
 \|J_0\|_{X_{-\eta,0}'}
 \lesssim q+\|w_0\|_{X_{-\eta}}+\|w_*\|_*+r|\gamma|+|\delta|
 \lesssim q .
\]
In particular the unscaled phase size $O(r)$ contributes only
$O(r^2)$ to $J_0$. The outgoing condition gives
$w_0=G_aJ_0$. By \eqref{eq:edge-tail-extraction}, its tail
coefficient and its exponentially weighted $H^1$ remainder
are both $O(q)$, including at $a=0$.

The nonzero block has a uniformly bounded inverse also with a
small positive depth weight $e^{\eta_1 x}$.
Indeed, conjugating by this weight shifts the depth derivative
by $\eta_1$ in the block of \Cref{sec:uniform-threshold}, a
bounded $O(\eta_1)$ change from the unweighted inverse
problem. The weighted load on $w_*$ is bounded by
$q+\|w_0\|_{X_{-\eta}}+r|\gamma|+|\delta|$.
For the contribution of $w_0$ this uses Fourier orthogonality
and exponential decay of the coefficient differences, with
$\eta_1+\eta$ smaller than the decay rate. For the phase
contribution it uses the stationary kernel as above, now
tested on the nonzero block. The trial residual has the same
localized $O(q)$ bound on these tests. It follows that
$\|e^{\eta_1 x}w_*\|_*\lesssim q$. The lift terms are bounded
in the same localized bulk and trace norms by $C(|\gamma|+|\delta|)
\lesssim r$.

The conjugated exponential in $\widehat U$ has coefficient
$1/\ell_c(U)=1+O(q)$ and differs from this multiple of
$e^{-ax}$ by a localized $O(q)$ profile. The term containing
$f$ is $O(r)$ in the localized norms. Combining the
estimates and using $\Psi_a=\Psi_a^c/h(a)$ with
$h(a)=1+O(|A|r)$ proves \eqref{eq:uniform-tail-profile}
on either side of $a=0$.

To relate the continuation to the original spectral problem, let
$u$ be a finite-energy homogeneous solution on the acoustic ray.
Its conjugated horizontal mean $v$ is in $H^1(0,\infty)$ for each
$b>0$: the bulk mass controls its $L^2$ norm and the form controls
its derivative. By exponential localization of the coefficient
differences, its mean equation is
$(-\partial_x^2+\kappa^2)v=f$ with $f\in X_{-\eta,0}'$
after reducing $\eta$ if necessary. Subtracting
$v(0)\e^{-\kappa x}+G_\kappa f$ leaves a multiple of $S_\kappa(x)$.
For $\kappa=\ii\sigma k$, $k>0$, a nonzero multiple has an incoming
coefficient, while the subtracted expression has only an outgoing
coefficient by \eqref{eq:edge-tail-extraction}. The sum of the
two plane waves is in $L^2$ only when both coefficients vanish, as
seen by averaging its squared modulus over increasing depth
intervals. At $\kappa=0$ the linear term and then the constant term
must vanish for the same $L^2$ condition. In both cases $u$ satisfies
the outgoing equation. The nonzero modes satisfy the finite-energy
complementary equations on the same patch.

Invertibility of the continued complement and
\eqref{eq:normalization-change} now require $u=t\Psi_\kappa$ with
$tF_\sigma(\kappa)=0$. The only zero of $F_\sigma$ there is the
real signed root $a$. For $k>0$ this forces $t=0$. At $\kappa=a=0$,
\eqref{eq:uniform-tail-profile} gives $|c_a|\ge 1/2$ after
shrinking $q_0$, so $t\Psi_0$ has finite energy only if $t=0$.
\end{proof}

\subsubsection{Uniform reflection formula}
\begin{theorem}\label{th:edge-reflection}
For the parameters just described and $0<k<cq$, with fixed sufficiently small $c>0$, the generalized solution with incident mean acoustic amplitude one has exactly one outgoing mean acoustic amplitude. It is
\begin{equation}\label{eq:edge-reflection}
 \mathcal R_\sigma(k)=
 \frac{\ii\sigma k+\kappa_\sigma^*}{\ii\sigma k-\kappa_\sigma^*}
 \frac{h_\sigma(-\ii\sigma k)}{h_\sigma(\ii\sigma k)} .
\end{equation}
The function $h_\sigma$ is analytic and nonzero on a fixed scaled neighborhood $|\kappa|/q<c'$ that contains the root. It is real on the real $\kappa$ axis and
\[
 \left|\frac{h_\sigma(-\ii\sigma k)}{h_\sigma(\ii\sigma k)}-1\right|
   \le C k/q .
\]
All bounds are uniform as $q$ tends to zero within a sufficiently small fixed parameter neighborhood. In particular $|\mathcal R_\sigma(k)|=1$. Its limit at $k=0$ is $+1$ on the cutoff $b=b_\sigma(A,q)$ and $-1$ off that cutoff. As a meromorphic function of $\kappa$, the reflection coefficient has one simple pole at $\kappa_\sigma^*$ if this point is nonzero, and one simple zero at $-\kappa_\sigma^*$. At the cutoff the pole and zero cancel in the reflection coefficient.
\end{theorem}

\begin{proof}
The physical-trace solution \eqref{eq:normalization-change} has
conjugated mean tail $c_\sigma(\kappa)\e^{-\kappa x}$.
In \eqref{eq:edge-tail-extraction}, the mean loads for the correction
in \eqref{eq:coordinate-trial-bound} and for $W_\ell$ are
$O(q)$ and $O(|A|/\sqrt q)$, respectively, in the fixed localized
dual norm. The latter occurs in \eqref{eq:normalization-change}
with the factor $F_c=O(q)$. Thus $c_\sigma$ is bounded and
holomorphic on a fixed complex scaled patch. Half-period translation
leaves its mean unchanged, and $c_\sigma=1$ at $A=0$. Cauchy's
estimate in $A$ yields $c_\sigma=1+O(A^2)$. The nonzero modes
decay exponentially by the shifted inverse used in
\Cref{lem:uniform-tail-exclusion}. Hence only the mean mode has a
propagating vertical component.

The mean equation respects conjugation in the coordinate $\kappa$. Indeed the combined reversal and conjugation on the full Bloch equation acts on potential profiles, up to a common sign, by $u(X,z)\mapsto\overline{u(-X,z)}$, and sends $\lambda$ to $-\bar\lambda$ at fixed real $q$. This maps the choice $\lambda_\sigma(\kappa)$ to $\lambda_\sigma(\bar\kappa)$. The mean trace datum is real and the outgoing continuation maps to the one at $\bar\kappa$. Uniqueness of the eliminated equations gives $c_\sigma(\bar\kappa)=\overline{c_\sigma(\kappa)}$ and $F_\sigma(\bar\kappa)=\overline{F_\sigma(\kappa)}$.

Normalize $J_\kappa=\Psi_\kappa/c_\sigma(\kappa)$ so that its leading mean tail has coefficient one. Its trace residual is
\[
 E_\sigma(\kappa)=F_\sigma(\kappa)/c_\sigma(\kappa).
\]
The continued parameters $\kappa$ and $-\kappa$ have the same temporal parameter. The linear combination $J_{-\kappa}+\mathcal R_\sigma(k)J_\kappa$ meets the full homogeneous trace equation exactly when $\mathcal R_\sigma=-E_\sigma(-\kappa)/E_\sigma(\kappa)$. The incoming coefficient is then one by construction. Any difference of two such solutions has just an outgoing component and would require $F_\sigma(\kappa)=0$. There is no such root at $k>0$ in this neighborhood by \Cref{th:joint-cutoff}, so the reflection coefficient is unique.

Factor $E_\sigma(\kappa)=(\kappa-\kappa_\sigma^*)h_\sigma(\kappa)$. The scaled derivative of the flat equation in \eqref{eq:joint-edge-factor} is bounded away from zero near the base point, and the analytic nonlinear perturbation is small on this fixed scaled domain. Thus $h_\sigma$ is bounded and bounded away from zero there. The analytic scaled bound and Cauchy's estimate give the $O(k/q)$ estimate on its quotient. Real conjugation gives modulus one for that quotient on the imaginary axis. These facts prove \eqref{eq:edge-reflection}, its limits, and its pole and zero assertions.
\end{proof}

For a nonzero pole location the reflection formula also gives the threshold phase slope. With a continuous phase of $-\mathcal R_\sigma(k)$ equal to zero at $k=0$,
\[
 \left.\partial_k\arg[-\mathcal R_\sigma(k)]\right|_{k=0}
    =2\sigma\left(\frac1{\kappa_\sigma^*}
                -\frac{h_\sigma'(0)}{h_\sigma(0)}\right).
\]
The second term in parentheses is $O(q^{-1})$. Hence if $|\kappa_\sigma^*|\ll q$, the slope determines the sign of the pole location after the temporal sign convention is accounted for.

\subsubsection{Surface trace resolvent and the scaled transition}
Force the retained mean trace equation by one, with zero interior and zero nonzero-mode residuals. The mean trace of the resulting continued solution is the scalar function
\[
 \mathcal G_\sigma(\kappa)=\frac1{F_\sigma(\kappa)} .
\]
This normalization uses a unit trace load in the form \eqref{eq:weakp}, so the scalar response is specified independently of a choice of propagating-wave normalization. On the imaginary $\kappa$ axis its two boundary values are conjugate. Define the continuum response density of this observable by
\begin{equation}\label{eq:trace-jump-density}
 \rho_\sigma(d)=-\frac{\sigma}{\pi}\Im \mathcal G_\sigma(\ii\sigma k),
 \qquad d=\sqrt{\omega_{\rm e}^2+k^2/b}-\omega_{\rm e}>0 .
\end{equation}
The variable $d$ is intrinsic frequency distance above the continuum edge. This density is a normalized resolvent jump for the indicated trace load and trace observable.

\begin{proposition}\label{prop:edge-density}
Write $F_\sigma(\kappa)=(\kappa-\kappa_\sigma^*)g_\sigma(\kappa)$. Then $g_\sigma(0)>0$, and uniformly near the cutoff,
\begin{equation}\label{eq:edge-density}
 \rho_\sigma(d)=
 \frac{1}{\pi g_\sigma(0)}
 \frac{k}{k^2+(\kappa_\sigma^*)^2}
 \left[1+O\!\left(\frac{k+|\kappa_\sigma^*|}{q}\right)\right].
\end{equation}
In the scaled split interval, take $A\ne0$, and set
\[
 b=2q+4q^{5/2}A^2\xi,\qquad
 k_*=2q^{5/2}A^2,\qquad d_*=q^{7/2}A^4 .
\]
As $q,A\to0$, for $\xi$ in a bounded interval and $\nu$ in any compact subinterval of $(0,\infty)$, the following limits are uniform:
\begin{align}
 &\pi k_*\,\rho_\sigma(d_*\nu)
    \longrightarrow \frac{\sqrt{\nu}}{\nu+(\sigma-\xi)^2},
       \label{eq:scaled-density}\\
 &\mathcal R_\sigma\big(k(d_*\nu)\big)
    \longrightarrow
      \frac{\ii\sigma\sqrt{\nu}+\sigma-\xi}
           {\ii\sigma\sqrt{\nu}-\sigma+\xi}.
       \label{eq:scaled-reflection}
\end{align}
Here $k(d)=\sqrt{b(2\omega_{\rm e}d+d^2)}$. The density is positive for all sufficiently small $k/q$ and $|\kappa_\sigma^*|/q$.
\end{proposition}
\begin{proof}
The factor $g_\sigma$ is real on the real axis. It is positive at zero by the positive flat derivative in \eqref{eq:joint-edge-factor} and the nonvanishing factor $H_c$ in \eqref{eq:normalization-change}. On the scaled neighborhood the same Cauchy estimate as above gives
$g_\sigma(\ii\sigma k)^{-1}=g_\sigma(0)^{-1}+O(k/q)$.
The imaginary part of $1/(\ii\sigma k-\kappa_\sigma^*)$ is $-\sigma k/(k^2+(\kappa_\sigma^*)^2)$. The error in multiplying by $g_\sigma^{-1}$ is bounded in modulus by $C(k/q)(k^2+(\kappa_\sigma^*)^2)^{-1/2}$. Dividing by the leading term gives \eqref{eq:edge-density}.

By \Cref{th:cutoff-centre} and the inverse slope in the proof of \Cref{cor:threshold-midpoint},
\[
 \kappa_\sigma^*/k_*=\sigma-\xi+O(A^2+q).
\]
Also $b=2q[1+o(1)]$, $\omega_{\rm e}=\sqrt q[1+o(1)]$, and the definition of $k(d)$ gives $k(d_*\nu)/k_*=\sqrt\nu[1+o(1)]$ on the stated compact sets. Equations \eqref{eq:joint-edge-factor} and \eqref{eq:normalization-change} give $g_\sigma(0)\to1$ along this scaling, since $H_c\to1$ and the flat multiplier derivative tends to one. The quotient of $h_\sigma$ in \eqref{eq:edge-reflection} tends to one because $k_*/q\to0$. These relations prove the limits.
\end{proof}

\begin{figure}[!htbp]
\centering
\begin{tikzpicture}[diagram,x=1.62cm,y=1.13cm]
  \draw[->] (0,0)--(4.45,0) node[right] {$\nu$};
  \draw[->] (0,0)--(0,3.37) node[above] {$\pi k_*\,\rho_\sigma(d_*\nu)$};
  \draw[primary,domain=0.102:4.2,samples=140]
       plot (\x,{1/sqrt(\x)});
  \draw[tertiary,domain=0:4.2,samples=140]
       plot (\x,{sqrt(\x)/(\x+1)});
  \draw[secondary,domain=0:4.2,samples=140]
       plot (\x,{sqrt(\x)/(\x+4)});
  \draw[primary] (2.14,2.74)--(2.54,2.74);
  \node[anchor=west] at (2.58,2.74) {$|\sigma-\xi|=0$};
  \draw[tertiary] (2.14,2.18)--(2.54,2.18);
  \node[anchor=west] at (2.58,2.18) {$|\sigma-\xi|=1$};
  \draw[secondary] (2.14,1.62)--(2.54,1.62);
  \node[anchor=west] at (2.58,1.62) {$|\sigma-\xi|=2$};
  \draw (1,0.043)--(1,-0.043) node[below] {$1$};
  \draw (4,0.043)--(4,-0.043) node[below] {$4$};
\end{tikzpicture}
\caption{Profiles from the limiting trace response \eqref{eq:scaled-density}. At the cutoff, the continuum jump has an integrable $\nu^{-1/2}$ singularity. At fixed nonzero detuning it vanishes proportionally to $\sqrt\nu$ at the edge.}
\label{fig:trace-response}
\end{figure}
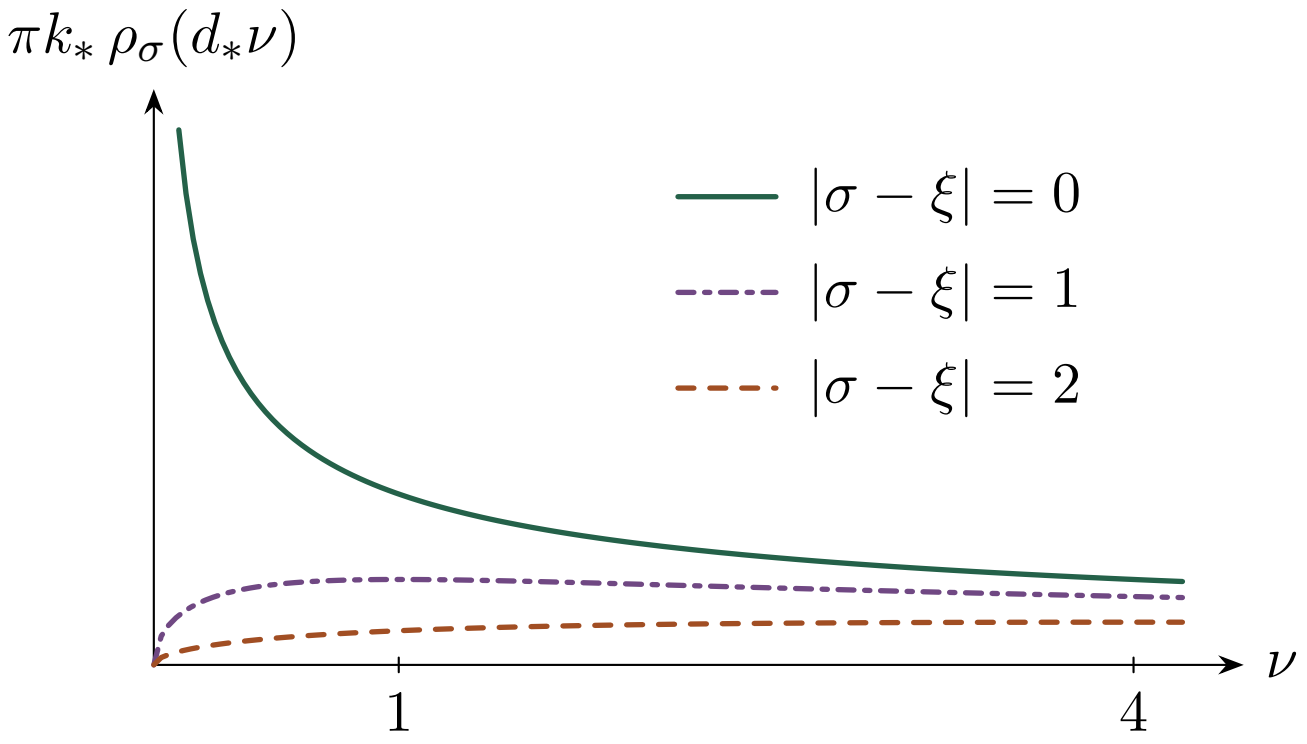

\Cref{fig:trace-response} compares the limiting density at zero and nonzero detuning.

\FloatBarrier
\subsubsection{Time dependence of the localized continuum observable}
\begin{corollary}\label{cor:edge-time}
Fix small $A,b,q$ in the above domain, let $\chi(d)$ be smooth, equal to one near zero and compactly supported in the edge neighborhood, and define the demodulated response
\[
 \mathcal T_\sigma(t)=\int_0^\infty
            \e^{\ii\sigma dt}\chi(d)\rho_\sigma(d)\dd d .
\]
At the cutoff $b=b_\sigma(A,q)$,
\[
 \mathcal T_\sigma(t)=
 \frac{\Gamma(1/2)\e^{\ii\sigma\pi/4}}
      {\pi g_\sigma(0)\sqrt{2b\omega_{\rm e}}}\,t^{-1/2}
 +O(t^{-3/2}).
\]
Off the cutoff, for parameters sufficiently close to it,
\[
 \mathcal T_\sigma(t)=
 \frac{\sqrt{2b\omega_{\rm e}}\,[g_\sigma(0)-\kappa_\sigma^* g_\sigma'(0)]}
      {\pi(\kappa_\sigma^*)^2 g_\sigma(0)^2}
       \Gamma(3/2)\e^{\ii\sigma 3\pi/4}\,t^{-3/2}
 +O(t^{-5/2}).
\]
The remainders are at fixed parameters.
\end{corollary}
\begin{proof}
At the cutoff $\mathcal G_\sigma(\kappa)=g_\sigma(0)^{-1}\kappa^{-1}+c_0+O(\kappa)$, with $c_0$ real. Using $k(d)=\sqrt{2b\omega_{\rm e}}\, d^{1/2}[1+O(d)]$ gives $\rho_\sigma(d)=d^{-1/2}/(\pi g_\sigma(0)\sqrt{2b\omega_{\rm e}})+O(d^{1/2})$. Off the cutoff $\mathcal G_\sigma$ is analytic at zero with real coefficients. Its first derivative there is
$-[g_\sigma(0)-\kappa_\sigma^*g_\sigma'(0)]/[(\kappa_\sigma^*)^2g_\sigma(0)^2]$.
Taking the jump gives the stated coefficient of $d^{1/2}$ and a remainder $O(d^{3/2})$. The remainder functions have expansions in the succeeding powers of $d$ by analyticity in $k$. The endpoint Fourier integrals of $d^{-1/2}$ and $d^{1/2}$ with a smooth cutoff give the displayed gamma factors, for example by inserting an exponential damping factor and integrating the difference away from the endpoint by parts. Applying the same estimate to the next powers bounds the remainders.
\end{proof}

\begin{corollary}\label{cor:edge-scaled-time}
Under the scaling of \Cref{prop:edge-density}, take a fixed smooth compactly supported cutoff $\chi_*$ on $[0,\infty)$ and define
\[
 \mathcal T^{\rm sc}_\sigma(t)=\int_0^\infty
       \e^{\ii\sigma dt}\chi_*(d/d_*)\rho_\sigma(d)\dd d .
\]
Then uniformly for real $T,\xi$ in bounded intervals,
\[
 \frac{\pi k_*}{d_*}\,\mathcal T^{\rm sc}_\sigma(T/d_*)
 \longrightarrow \int_0^\infty
       \e^{\ii\sigma T\nu}\chi_*(\nu)
       \frac{\sqrt{\nu}}{\nu+(\sigma-\xi)^2}\dd\nu .
\]
The resulting time scale for the trace response is $d_*^{-1}=q^{-7/2}A^{-4}$.
\end{corollary}
\begin{proof}
Change variables $d=d_*\nu$ and apply \eqref{eq:scaled-density} uniformly away from $\nu=0$. Near zero the scaled density is bounded by a constant times $\nu^{-1/2}$ uniformly in $\xi$, by \eqref{eq:edge-density} and $k(d_*\nu)/k_*\asymp\sqrt\nu$. This bound also holds for the limiting integrand, including $\xi=\sigma$. Integrating first away from zero and then sending the lower cutoff to zero gives the assertion.
\end{proof}

The time integral here concerns a localized trace observable
of the continuum. The distinction between this integral and the
evolution on the form--mass spectral space is explained in
\Cref{sec:low-complete}.

\subsection{The complete isothermal transition and its localized resolvent}\label{sec:complete-cutoff}
We first give the full spectrum in a window containing both
isothermal edges. We then combine the singular continuum density
with the bound-state residue on the time scale of the split cutoffs.

\subsubsection{The full spectrum in a window that meets the acoustic rays}
\begin{theorem}\label{th:threshold-complete-window}
There are fixed constants $S>1$, $\delta>0$, $q_0>0$ and $A_0>0$ with the following property. For $0<q<q_0$, $0<|A|<A_0$ and $|b/q-2|<\delta$, define
\[
 \mathcal W=\{\lambda:|\lambda-\ii C(A,b)q|<S\sqrt q\}.
\]
In $\mathcal W$, set $\mathcal S_{\rm ac}=\{\ii Cq+\ii s:|s|\ge\omega_{\rm e}\}$ and denote the two carrier roots by $\lambda_\pm^{\rm c}$. Then
\[
 \begin{aligned}
 &\operatorname{spec}(\mathcal L_{A,q})\cap\mathcal W
 =\{\lambda_\pm^{\rm c}\}\cup(\mathcal S_{\rm ac}\cap\mathcal W)
     \cup\{\lambda_\sigma(\kappa_\sigma^*):\sigma=\pm1,\ b<b_\sigma\},\\
 &\operatorname{spec}_{\rm p}(\mathcal L_{A,q})\cap
        \mathcal S_{\rm ac}\cap\mathcal W=\varnothing,\qquad
 N=2+\mathbf 1_{\{b<b_-\}}+\mathbf 1_{\{b<b_+\}} .
\end{aligned}
\]
The count $N$ uses algebraic multiplicity, including when the carrier
pair collides. The last set in the first line consists of simple
imaginary eigenvalues. At $b=b_\sigma$ the corresponding ray endpoint
has the outgoing threshold profile of \Cref{lem:uniform-tail-exclusion}.
\end{theorem}

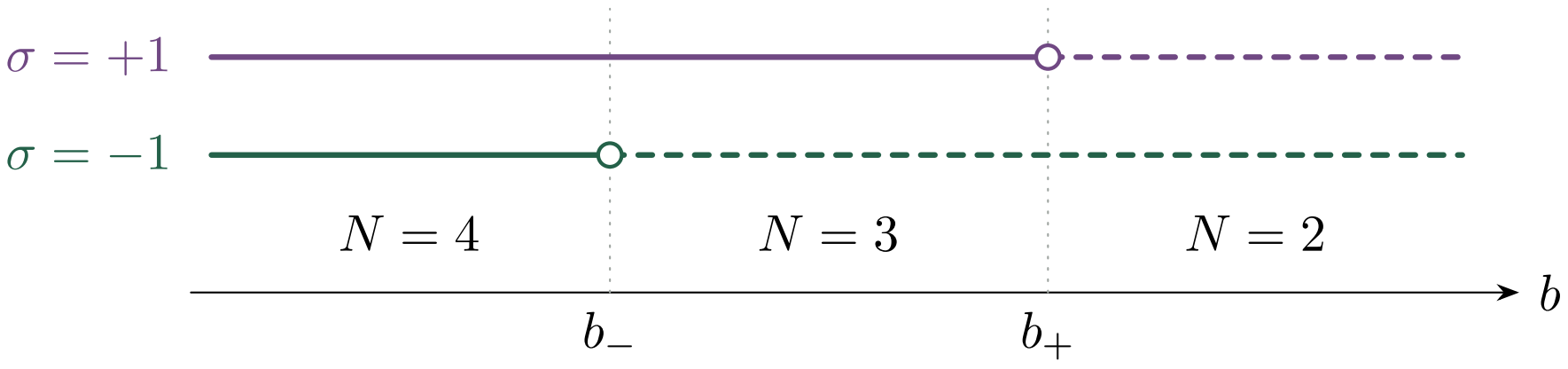
\begin{figure}[!htbp]
\centering
\begin{tikzpicture}[diagram,x=1.18cm,y=.82cm]
 \draw[->] (0,0)--(8.4,0) node[right] {$b$};
 \draw[PaperMuted!55,dotted] (2.65,0)--(2.65,2.58);
 \draw[PaperMuted!55,dotted] (5.42,0)--(5.42,2.58);
 \draw[curvegreen,very thick] (.13,1.25)--(2.65,1.25);
 \draw[curvegreen,very thick,dashed] (2.65,1.25)--(8.04,1.25);
 \draw[curveplum,very thick] (.13,2.14)--(5.42,2.14);
 \draw[curveplum,very thick,dashed] (5.42,2.14)--(8.04,2.14);
 \draw[curvegreen,thick,fill=white] (2.65,1.25) circle[radius=2.5pt];
 \draw[curveplum,thick,fill=white] (5.42,2.14) circle[radius=2.5pt];
 \node[left,curvegreen] at (0,1.25) {$\sigma=-1$};
 \node[left,curveplum] at (0,2.14) {$\sigma=+1$};
 \node[below] at (2.65,0) {$b_-$};
 \node[below] at (5.42,0) {$b_+$};
 \node at (1.38,.54) {$N=4$};
 \node at (4.03,.54) {$N=3$};
 \node at (6.73,.54) {$N=2$};
\end{tikzpicture}
\caption{Isolated counts $N=4,3,2$ in the acoustic cutoff window. Solid segments denote $\kappa_\sigma^*>0$, circles $\kappa_\sigma^*=0$, and dashed segments $\kappa_\sigma^*<0$.}
\label{fig:cutoff-count}
\end{figure}

\begin{proof}
Set $s=(\lambda-\ii Cq)/\sqrt q$ and $B=b/q$. The two local continuations use the scaled coordinate
\[
 K^2=(\kappa/q)^2=1+B^2/4+B s^2 .
\]
First fix a radius $K_*>0$ allowed by the two scaled continuation
patches. Choose disjoint disks $D_\sigma=\{|s-\ii\sigma|<\varepsilon\}$
with $0<\varepsilon<1/4$ so that $3\varepsilon(2+\varepsilon)<K_*^2/2$.
Fix $S=1+\varepsilon/2$ and then reduce $\delta$ so that
$1<B<3$, $(B-2)^2/4<K_*^2/2$, and
\[
 \frac{\omega_{\rm e}}{\sqrt q}
   =\sqrt{1+\frac{(B-2)^2}{4B}}<S\qquad (|B-2|<\delta).
\]
On $D_\sigma$ the identity $K^2=(B-2)^2/4+B(s^2+1)$ and
$|s^2+1|\le\varepsilon(2+\varepsilon)$ give $|K|<K_*$.
The part of each acoustic ray in $|s|<S$ therefore lies in
its continuation disk, since its scaled intrinsic frequency
has modulus at least one.

On $|\lambda|\le C_1q$, the inner count in the proof of
\Cref{th:joint-windows} uses the carrier-scale inverse and the
phase-rescaled determinant on the circle. It gives algebraic
multiplicity two. For $|\lambda|>C_1q$ and
$s\notin D_+\cup D_-$, use $\operatorname{spec}(\mathcal T_q)
\subset[0,1]$, by $N_q\ge qD_q$. For $0\le t\le1$, a zero of
$1+s^2t$ with $|s|\le S$ must lie within $S-1$ of $\ii$ or
$-\ii$. Compactness of the closed parameter set outside the
two disks therefore gives a uniform lower bound on $|1+s^2t|$.
The reference inverse is bounded there, and
\eqref{eq:joint-Schur} then gives invertibility by a Neumann series.

In $D_\sigma$, off the acoustic ray, the pencil is Fredholm of
index zero by \Cref{prop:nonflat-iso-edge}. The physical sheet
has $\Re\kappa>0$, so a spectral point there is precisely the
simple real root $\kappa_\sigma^*>0$. This root exists on that
sheet exactly for $b<b_\sigma$ by \Cref{th:joint-cutoff}.
On the ray, \Cref{lem:uniform-tail-exclusion} excludes point
spectrum throughout the scaled patch, including the endpoint.
The rays themselves lie in the essential spectrum by
\Cref{prop:nonflat-iso-edge}. On reducing the fixed parameter
neighborhood the two endpoints and all the discrete roots lie
inside $\mathcal W$. This proves the formula for $N$.
\end{proof}

\[
 \mathcal W\cap\operatorname{spec}(\mathcal L_{A,q})
       \cap\{\Re\lambda>0\}
   =\{\lambda_+^{\rm c}\}\cap\{\Re\lambda>0\},
 \qquad
 \Re\lambda_+^{\rm c}>0\ \Longleftrightarrow\ 0<q<q_c\quad(0<q\le K|A|).
\]
Here the characterization inside the Benjamin--Feir band is as in \Cref{th:poly8} and the uniform carrier estimates of \Cref{sec:joint}. \Cref{fig:cutoff-count} shows the isolated count as the two surface modes reach their respective acoustic edges.

\subsubsection{Rank-one response for localized loads}
Fix real parameters in the cutoff neighborhood and one sign $\sigma$. Use the depth variable and conjugation of \Cref{sec:threshold}. Define $\mathcal X$ as the direct sum of $X_{-\eta}$ for the mean and the hydrostatically conjugated nonzero-mode form space of \Cref{sec:interior}, including its trace norm. Its anti-dual $\mathcal X'$ allows exponentially localized mean loads and general bounded nonzero-mode form loads. Write $\ell$ for the horizontal mean surface trace and $\mathcal X_0=\ker\ell$. For a profile $P\in\mathcal X$, use $P\otimes P^*$ to denote the map $f\mapsto P f(P)$ from $\mathcal X'$ to $\mathcal X$. Denote by $\mathcal G_\sigma(\kappa)$ the continued inverse of the potential pencil for such loads, with outgoing mean continuation and the finite-energy solution on nonzero modes. Put
\[
 a=\kappa_\sigma^*,\qquad
 \omega_a=\sqrt{\omega_{\rm e}^2-a^2/b},\qquad
 \Delta_a=\omega_{\rm e}-\omega_a.
\]
For real $a$, $\Psi_a$ is the continued profile of mean trace one from \Cref{sec:acoustic-scattering}, evaluated at $\kappa=a$. Set
\[
 \mathcal B_a=\frac{\Psi_a\otimes\Psi_a^*}{g_\sigma(a)} .
\]
All the spaces in this construction can be fixed when $b$ varies near the cutoff, using the conjugated variables.

\begin{theorem}\label{th:threshold-rank-one}
For each sufficiently small $q>0$, the inverse from $\mathcal X'$ to $\mathcal X$ has the meromorphic decomposition
\begin{equation}\label{eq:rank-resolvent}
 \mathcal G_\sigma(\kappa)=\frac{\mathcal B_a}{\kappa-a}
                           +\mathcal D_\sigma(\kappa).
\end{equation}
The remainder is holomorphic on a smaller cutoff neighborhood, with locally uniform bounds for fixed $q$, including through $a=0$. The rank-one map $\mathcal B_a$ is positive as a pairing on loads, since $g_\sigma(a)>0$. In the frequency variable $d$ of \eqref{eq:trace-jump-density} the operator jump is
\begin{equation}\label{eq:rank-jump}
 -\frac{\sigma}{2\pi\ii}
    [\mathcal G_\sigma(\ii\sigma k)-\mathcal G_\sigma(-\ii\sigma k)]
   =\frac{k\mathcal B_a}{\pi(k^2+a^2)}+O_q(k).
\end{equation}
The error is an operator norm bound, uniform near the cutoff for fixed $q$. For $a>0$ the positive weight, defined as minus the residue in $d$ on the physical sheet at $d=-\Delta_a$, is
\begin{equation}\label{eq:rank-weight}
 \mathcal W_a=\frac{a}{b\omega_a}\mathcal B_a .
\end{equation}
At $a=0$ the inverse has a square-root singularity in $d$ and the corresponding pole weight tends to zero. For $a<0$ the pole is on the continued sheet.
\end{theorem}

\begin{proof}
Solve the pencil on $\mathcal X_0$ with zero physical mean trace using the coordinate inverse and the two remaining rows of \Cref{sec:mean-trace-conversion}. Denote the resulting continued solution map, applied to the restriction of a load, by $D_0(\kappa)$. It is holomorphic on the scaled patch and bounded there on smaller patches for each fixed $q$. The remaining one-dimensional equation has trial lift $\Psi_\kappa$, scalar residual $F_\sigma(\kappa)$ and dual lift $\Psi_{\bar\kappa}$. For the dual identification, first take real positive $\kappa$, when the unconjugated spectral parameter is imaginary, the form is Hermitian and the lifts decay. The homogeneous condition on all zero-trace tests then annihilates the cross term with $D_0(\kappa)f$. The same identity for general $\kappa$ follows by analytic continuation with the conjugate test variable. One can first do this with localized smooth loads, for which the Hermitian identities are finite-energy pairings, and pass by density in $\mathcal X'$ and boundedness. Thus
\[
 \mathcal G_\sigma(\kappa)f=D_0(\kappa)f+
    \frac{\Psi_\kappa f(\Psi_{\bar\kappa})}{F_\sigma(\kappa)} .
\]
The numerator is holomorphic as a bounded operator, since the loads act antilinearly on the test. Insert $F_\sigma(\kappa)=(\kappa-a)g_\sigma(\kappa)$ and subtract the numerator divided by $g_\sigma$ at $\kappa=a$. Its divided difference extends holomorphically at $a$. This proves \eqref{eq:rank-resolvent} and the uniformity for fixed $q$. At $k>0$ subtraction of the two pole values gives \eqref{eq:rank-jump}. The difference of the two holomorphic remainder values is $O_q(k)$. For $a>0$ the function $d(\kappa)=\sqrt{\omega_{\rm e}^2-\kappa^2/b}-\omega_{\rm e}$ has derivative $-a/(b\omega_a)$ at $a$. This gives \eqref{eq:rank-weight}. At zero this function has a quadratic critical point, so the simple pole in $\kappa$ gives the inverse square-root singularity in frequency. The physical sheet selects positive real $\kappa$ at a real frequency in the gap, completing the proof.
\end{proof}

The singular range persists when the potential solution is reconstructed in the surface displacement or density variables. Indeed the reconstruction maps \eqref{eq:bloch-reconstruct} and \eqref{eq:bloch-dyn} are holomorphic in $\lambda_\sigma(\kappa)$, with values in the corresponding localized bulk and trace norms. If one also reconstructs the first-order resolvent of \Cref{sec:low-complete}, the input map is $(f,g)\mapsto Mg+(G+\lambda M)f$ and the singular output is $(u,\lambda u)$. These maps depend holomorphically on $\kappa$ and are even in $\kappa$. Thus the singular part still has rank at most one for each such input and output, and has rank one whenever both maps retain its coefficient. This statement holds for inputs with exponentially localized conjugated mean, so that the resulting pencil load belongs to $\mathcal X'$. At a cutoff, \eqref{eq:rank-jump} yields a frequency-localized time response of leading order $t^{-1/2}$ in these local norms whenever the threshold coefficient survives. If only that coefficient is annihilated by the input or observation, the jump is $O_q(k)$ there. Off the cutoff the whole jump is $O_q(k)$ as $k\to0$, with the constant also allowed to depend on the distance to the cutoff. The corresponding endpoint estimates follow as in \Cref{cor:edge-time} by expanding the holomorphic remainder in $k$ and using the same cutoff Fourier integrals.

\subsubsection{Uniform spectral projections at the cutoff}\label{sec:joint-cutoff-projectors}
For spectral and scattering theory for fixed Schr\"odinger
operators, see \citep{Agmon,JensenKato}. The half-line threshold
expansions in \citep{JensenNenciuUnified,JensenNenciu} give a related
resolvent calculation. In the Euler pencil the same temporal
parameter enters the bulk and boundary conditions, and the edge
moves to zero in the joint limit.

The isothermal surface eigenfunction spreads in depth as the
edge is approached, and its localized residue tends to zero.
The signed scalar equation also gives bounds on the Riesz
projections in \(\mathbb E_q\) for general data in that space. Write
\[
 B=b/q,\qquad r=\sqrt q,\qquad
 \kappa_0=q-b/2,\qquad a=\kappa_\sigma^*(A,b,q),\qquad
 \omega_a=(\omega_{\rm e}^2-a^2/b)^{1/2}.
\]

\begin{theorem}\label{th:joint-cutoff-projectors}
There are fixed $A_0,q_0,\delta>0$ such that the following holds for $|A|<A_0$, $0<q<q_0$ and $|B-2|<\delta$. For each sign $\sigma$, the signed root satisfies
\begin{equation}\label{eq:edge-matched-mode}
 \begin{aligned}
 &|a-\kappa_0|\le C A^2q^2\bigl(|B-2|+\sqrt q\bigr),\\
 &\omega_a=\sqrt q+O(A^2q^{3/2}).
\end{aligned}
\end{equation}
On the bound-state side $a>0$, let $P_{{\rm s},\sigma}$ be its Riesz projection. Uniformly, including $a/q\to0$ and $q\to0$ simultaneously,
\begin{equation}\label{eq:joint-pole-projection}
 \|P_{{\rm s},\sigma}\|_{\mathbb E_q\to\mathbb E_q}\le C .
\end{equation}
More precisely, if both components of a spectral datum $X$ are supported in $0\le x\le L$ in the flattened coordinates, then
\begin{equation}\label{eq:localized-pole-projection}
 \|P_{{\rm s},\sigma}X\|_{\mathbb E_q}
       \le C_L\sqrt{a/q}\,\|X\|_{\mathbb E_q}.
\end{equation}
The time component may include its independent surface datum. For data with that independent trace the factor $\sqrt{a/q}$ is sharp up to constants, for every fixed $L>0$. At fixed positive $q$, after hydrostatic identification of the spaces as $b$ varies, $P_{{\rm s},\sigma}$ converges strongly to zero as $a\downarrow0$ and has no operator-norm limit there.
\end{theorem}

\begin{proof}
\emph{Matching the signed dispersion relation.}
Use the scaled scalar equation \eqref{eq:joint-edge-factor}. By the proof of \Cref{th:cutoff-centre}, its analytic remainder satisfies $\mathcal H(A^2,0,2,0)=0$ for all small $A$. At $K_0=\kappa_0/q=1-B/2$ this gives
\[
 |\mathcal H(A^2,\sigma r,B,K_0)|\lesssim |B-2|+r .
\]
The flat term vanishes at $K_0$, and the derivative of $q^{-1}\mathcal F$ in $K$ is bounded away from zero. The mean-value theorem gives the first estimate in \eqref{eq:edge-matched-mode}. For the second, use
\[
 \omega_{\rm e}^2-\kappa_0^2/b=q,\qquad
 \omega_a-\sqrt q=\frac{\kappa_0^2-a^2}{b(\omega_a+\sqrt q)}.
\]
These comparisons concern the signed root on either sheet.

For $a>0$ we use the physical-trace profile and the uniform estimate
\eqref{eq:uniform-tail-profile} from \Cref{lem:uniform-tail-exclusion}.

\emph{Full-space and localized projections.}
Let $W_a=(\Psi_a,\lambda_\sigma(a)\Psi_a)$ in actual trace normalization. Since $b\asymp q$, $\omega_a\asymp r$ and $0<a\lesssim q$, \eqref{eq:uniform-tail-profile} gives
\begin{equation}\label{eq:joint-pole-state}
 \|\Psi_a\|_q\lesssim q/\sqrt a,\quad
 \|\Psi_a\|_{\mathcal M}\lesssim \sqrt{q/a},\quad
 \|W_a\|_{\mathbb E_q}\lesssim q/\sqrt a .
\end{equation}
For the upper estimates, the tail has squared conjugated
$L^2$ norm $|c_a|^2/(2a)$, its original vertical derivative
costs $\alpha=O(q)$, and the bulk mass carries the weight
$b\asymp q$. The surface contribution has the required size
since $a\lesssim q$. The fixed-weight remainder costs at most
$O(r)$ in the first component. To obtain the lower bound
even at $a\asymp q$, retain only the horizontal-mean part of
the Bloch horizontal derivative in the form norm. By
\eqref{eq:uniform-tail-profile},
\[
 \|W_a\|_{\mathbb E_q}
 \ge q\|c_a\e^{-ax}+(R_a)_0\|_{L^2(\mathbb R_+)}
 \ge q\left(\frac{|c_a|}{\sqrt{2a}}-C\sqrt q\right)
 \gtrsim \frac{q}{\sqrt a},
\]
where $(R_a)_0$ is the horizontal mean of the remainder.

At the simple root the normalized Schur pairing differentiated in $\kappa$ gives the exact identity
\begin{equation}\label{eq:edge-skew-identity}
 F_\sigma'(a)=\lambda_\sigma'(a)\,\mathfrak s(W_a,W_a),
 \qquad
 \lambda_\sigma'(a)=-\ii\sigma\,a/(b\omega_a).
\end{equation}
To verify it, take real positive $\kappa$, for which $F_\sigma$ is the Hermitian pairing on the corrected unit-trace lift. Differentiate at $a>0$. The profile derivative contributes zero since the lift is in the kernel there. Moreover $(\partial_\lambda K_A)(\Psi_a,\Psi_a)=G(\Psi_a,\Psi_a)+2\lambda_\sigma(a)M(\Psi_a,\Psi_a)=\mathfrak s(W_a,W_a)$. By \eqref{eq:joint-edge-factor} or \Cref{prop:edge-density}, $F_\sigma'(a)$ is bounded above and below by positive constants. Hence
\[
 |\mathfrak s(W_a,W_a)|\asymp b\omega_a/a\asymp q^{3/2}/a .
\]
For a general datum $X=(f,g)$, the mass estimate
$\|f\|_{\mathcal M}\lesssim q^{-1/2}\|f\|_q$, the form bound for $G$ in \Cref{sec:carrier-energy}, and \eqref{eq:joint-pole-state} give
\[
 |\mathfrak s(X,W_a)|\lesssim\sqrt{q/a}\,\|X\|_{\mathbb E_q}.
\]
The rank-one skew quotient
$P_{{\rm s},\sigma}X=W_a\mathfrak s(X,W_a)/\mathfrak s(W_a,W_a)$
then proves \eqref{eq:joint-pole-projection}, since
\[
 \frac{(q/\sqrt a)\sqrt{q/a}}{q^{3/2}/a}=1 .
\]
For data supported in $[0,L]$, the potential datum has a local mass bound without the factor $q^{-1/2}$, by integrating its mean derivative from $L$ and using the nonzero horizontal derivatives. The state $W_a$ on this support has potential mass bounded by $C_L$ and first spatial norm bounded by $C_Lr$, directly from \eqref{eq:uniform-tail-profile}. Restricting the skew form to this support thus gives $|\mathfrak s(X,W_a)|\lesssim C_L\|X\|_{\mathbb E_q}$. The rank-one quotient now yields \eqref{eq:localized-pole-projection}. To see sharpness, take a datum with zero potential and zero interior time component, and independent surface time datum $a_s$. Its norm is bounded above and below, and its skew pairing with $W_a$ is exactly one by the mean trace normalization. The lower bound in \eqref{eq:joint-pole-state} discussed above and \eqref{eq:edge-skew-identity} then give the matching $\sqrt{a/q}$ lower bound. At fixed $q$, strong convergence follows by density and the uniform bound. Every nonzero projection has norm at least one, which excludes operator-norm convergence.
\end{proof}

At a flat wave below the threshold one has $a=q-b/2$, $\Psi_a=\e^{qz}$ and $\omega_a=\sqrt q$. The scales above then follow from the exact identities
\[
 \|\Psi_a\|_q^2=q^2/a+q^2,\qquad
 M(\Psi_a,\Psi_a)=q/a,\qquad
 \mathfrak s(W_a,W_a)=2\ii\sigma q^{3/2}/a .
\]
In particular the small local projection in \eqref{eq:localized-pole-projection} measures delocalization. The full projection is still the identity on its own one-dimensional range.

\begin{theorem}\label{th:sharp-edge-projection}
Use the cutoff patch and normalizations of \Cref{th:joint-cutoff-projectors}. For a bound state put
\[
 \mu=a/q,\qquad r=\sqrt q,\qquad
 T_a=\e^{-(b/2+a)x},\qquad V_a=(T_a,\ii\sigma r T_a).
\]
Let $Q_a$ be the orthogonal projection in $\mathbb E_q$ onto $\mathbb C V_a$. Uniformly for $q$ and $\mu>0$ sufficiently small,
\begin{equation}\label{eq:edge-near-orthogonal}
 \|P_{{\rm s},\sigma}-Q_a\|_{\mathbb E_q\to\mathbb E_q}
   \le C(r+\sqrt\mu),\qquad
 1\le \|P_{{\rm s},\sigma}\|_{\mathbb E_q\to\mathbb E_q}
   \le 1+C(q+\mu).
\end{equation}
Fix $L>0$ and let $\mathbb E_q(L)$ consist of data with bulk components supported in $[0,L]$, with the full independent surface datum of the time component. Set $S_A=w_{1,A,0}^s/a_{s,A,0}$, where the subscript $0$ denotes the incompressible steady branch in the same coordinates, and define
\begin{equation}\label{eq:edge-local-coeff}
 \mathcal C_L(A)^2
   =\left\langle a_{s,A,0}^{-1}\right\rangle
       +\sum_{n\ne0}
         \frac{n^2|\widehat S_A(n)|^2}{\,n^2+|n|\coth(|n|L)\,}.
\end{equation}
The horizontal averages and Fourier coefficients use normalized period measure. Then
\begin{equation}\label{eq:edge-sharp-proj-norm}
 \|P_{{\rm s},\sigma}|_{\mathbb E_q(L)}\|
  =\sqrt{\frac{\mu}{2}}\,
      [\,\mathcal C_L(A)+O_L(r+\sqrt{\mu})\,],
 \qquad
 \mathcal C_L(A)=1-\tfrac12 A^4+O_L(A^6).
\end{equation}
\end{theorem}

\begin{proof}
\emph{The right and left tail profiles.}
Write $\lambda_\sigma(a)=\ii\tau$ and $W_a=(\Psi_a,\ii\tau\Psi_a)$. The edge matching estimate gives
\[
 b/q=2+O(\mu+A^2q^{3/2}),\qquad
 \tau=\sigma r+O(q).
\]
By \eqref{eq:uniform-tail-profile}, $\Psi_a=c_a T_a+R^{-1/2}R_a$, with $|c_a|\asymp1$. The fixed-weight remainder has $\mathcal H_q$ norm $O(r)$ and mass norm $O(r)$. This follows by conjugation and the trace estimate in that formula. Put $p_q^2=q^2+b^2/4$ and $\gamma_q=b/2+q^2$. Direct integration in the mean and use of the localized coefficient difference from the hydrostatic mass form give
\[
 \|T_a\|_q^2=\frac{p_q^2+a^2}{2a}+\gamma_q,\qquad
 M(T_a,T_a)=\frac b{2a}+O(1).
\]
Consequently
\begin{equation}\label{eq:edge-right-tail-asymptotic}
 \|V_a\|_{\mathbb E_q}
  =\frac{\sqrt2\,r}{\sqrt\mu}[1+O(\mu+r)],
 \qquad
 \|W_a-c_a V_a\|_{\mathbb E_q}
       \lesssim (r+\sqrt\mu)\|V_a\|_{\mathbb E_q}.
\end{equation}

Write $\ell_a(X)=\mathfrak s(X,W_a)$ for the left functional with $X=(f,g)$. If $v=R^{1/2}f_0$ is the conjugated horizontal mean, let $\mathcal I_a(f)=\int_0^\infty v(x)\e^{-ax}\dd x$. We first compare the left functional with its constant-coefficient bulk expression:
\begin{equation}\label{eq:edge-left-tail-asymptotic}
 \ell_a(X)=\bar c_a\bigl[M(g,T_a)+\ii b(\tau-2Cq)\mathcal I_a(f)\bigr]
                  +O(\|X\|_{\mathbb E_q}).
\end{equation}
Indeed the bound for $G$ in \Cref{sec:carrier-energy} and $\|f\|_{\mathcal M}\lesssim q^{-1/2}\|f\|_q$ give an $O(\|X\|_{\mathbb E_q})$ error from the localized remainder. The flat bulk parts are $b\mathcal I_a(f)$ for $M(f,T_a)$ and $-2\ii Cq b\mathcal I_a(f)$ for $G(f,T_a)$. In the difference from these bulk parts the coefficients are localized, with an additional surface term. For the mass term, the prefactor $|\tau|\lesssim r$ offsets the bound $q^{-1/2}$ on the undifferentiated potential. For the $G$ term a derivative on $f$ is controlled in $\|\cdot\|_q$, including the surface tangential derivative. A derivative on $T_a$ costs $O(q)$ in the fixed localized norm, also for the tangential derivative at the surface. The resulting undifferentiated $f$ costs at most $q^{-1/2}\|f\|_q$ in the mass norm. These bounds prove \eqref{eq:edge-left-tail-asymptotic}.

Integration in the mean, with the scalar product linear in its first argument, gives
\[
 \langle f,T_a\rangle_q
    =(p_q^2-a^2)\mathcal I_a(f)+(\gamma_q+a)v(0),\qquad
 |\mathcal I_a(f)|\le\frac{\|f\|_q}{p_q\sqrt{2a}},
 \qquad |v(0)|\lesssim q^{-1/2}\|f\|_q .
\]
The coefficient difference
$b(\tau-2Cq)-(\sigma/r)(p_q^2-a^2)$ is $O(q^{3/2}(r+\mu))$. The boundary term multiplied by $1/r$ is $O(\|f\|_q)$. Since the time component of $V_a$ is $\ii\sigma r T_a$, these estimates give
\[
 \left|\ell_a(X)-\frac{\ii\sigma}{r}
                 \langle X,c_a V_a\rangle_{\mathbb E_q}\right|
  \lesssim (r+\sqrt\mu)\frac{\|V_a\|_{\mathbb E_q}}{r}
                                  \|X\|_{\mathbb E_q}.
\]
By \eqref{eq:edge-right-tail-asymptotic}, the same comparison holds with $W_a$ in place of $c_aV_a$. In particular
\begin{equation}\label{eq:edge-sharp-dual-norm}
 \|\ell_a\|_{\mathbb E_q'}
    =|c_a|\sqrt{2/\mu}\,[1+O(r+\sqrt\mu)] .
\end{equation}

Let $\Pi_{W_a}$ be the orthogonal projection onto the exact eigenline. In the skew quotient for $P_{{\rm s},\sigma}$, replace $\ell_a$ by $(\ii\sigma/r)\langle\cdot,W_a\rangle_{\mathbb E_q}$ in both numerator and denominator. The last comparison bounds the resulting difference of projections by $C(r+\sqrt\mu)$. The same bound controls $\|\Pi_{W_a}-Q_a\|$ by \eqref{eq:edge-right-tail-asymptotic}. Finally a rank-one projection $P$ and the orthogonal projection $\Pi$ onto its range satisfy
$\|P\|^2=1+\|P-\Pi\|^2$, by writing $P$ in the orthogonal decomposition of the range and its complement. This proves \eqref{eq:edge-near-orthogonal}.

\emph{The local dual norm.}
On the fixed slab, let $\mathcal H_{0,L}$ be the $q=b=0$ restriction of the potential form norm to potentials supported in $[0,L]$. Its mean is anchored at $x=L$. Thus all its local traces and its local $L^2$ norm are controlled, and the corresponding $q,b$ norms on this slab are equivalent with relative error $O_L(q)$. By \eqref{eq:uniform-tail-profile}, $\Psi_a=c_a+O_L(r)$ in the local first-order and surface trace norms. The coefficients on this slab converge to the incompressible ones with $O_L(b)$ error by \Cref{prop:weak-b-regularity}. In the $f$ component of $\ell_a$ the leading term is
\[
 \bar c_a\left\langle S_A\,\partial_X f_s\right\rangle.
\]
Here the bulk part of $G$ has a factor $b$, and the term multiplied by $\tau$ is $O_L(r)\|f\|_q$. The surface part involving a derivative on $\Psi_a$ has the same error. In the $g$ component the leading term is $\bar c_a\langle g_s/a_{s,A,0}\rangle$. The bulk term is $O_L(r)\|g\|_{\mathcal M}$ because the local mass weight is $O(b)$. Hence the norm of $\ell_a$ on $\mathbb E_q(L)$, divided by $|c_a|$, is
\[
 \left(\left\|\left\langle S_A\,\partial_X(\cdot)_s\right\rangle
                            \right\|_{\mathcal H_{0,L}'}^2
         +\left\langle a_{s,A,0}^{-1}\right\rangle\right)^{1/2}
       +O_L(r).
\]
For a prescribed trace in Fourier mode $n\ne0$, the minimum of the bulk form in $[0,L]$ with zero trace at $L$ is $|n|\coth(|n|L)$ times the squared trace. The spectral norm adds $n^2$ times that squared trace. Taking the dual norm of the surface derivative functional therefore gives exactly the sum in \eqref{eq:edge-local-coeff}. Since
\[
 \|P_{{\rm s},\sigma}|_{\mathbb E_q(L)}\|
  =\|P_{{\rm s},\sigma}\|\,
     \frac{\|\ell_a|_{\mathbb E_q(L)}\|}{\|\ell_a\|_{\mathbb E_q'}},
\]
equations \eqref{eq:edge-near-orthogonal} and \eqref{eq:edge-sharp-dual-norm} give the first part of \eqref{eq:edge-sharp-proj-norm}.

The direct surface expansion in Supplement~S4 gives
$\langle a_{s,A,0}^{-1}\rangle=1-A^4+O(A^6)$ and
$S_A-\langle S_A\rangle=O(A^3)$ in the surface trace norm. In \eqref{eq:edge-local-coeff} the latter gives an $O_L(A^6)$ sum. Taking the square root gives the expansion in \eqref{eq:edge-sharp-proj-norm}.
\end{proof}

\begin{corollary}\label{cor:sharp-split-projection}
On the split scale $b=2q+4q^{5/2}A^2\xi$ with $A\ne0$, give the surface projection value zero for the sign for which no bound state exists. For each fixed $L>0$,
\[
 \frac{\|P_{{\rm s},\sigma}|_{\mathbb E_q(L)}\|}
      {|A|q^{3/4}}\ \longrightarrow\ \sqrt{(\sigma-\xi)_+}
 \qquad(A,q\to0)
\]
uniformly for $\xi$ in compact intervals, including both cutoff points. At $b=2q$ the plus sign has limit one after this normalization, and the minus sign has no bound state for small nonzero $A$.
\end{corollary}
\begin{proof}
The cutoff asymptotics and the root derivative in \Cref{th:joint-cutoff,th:cutoff-centre} give
$a/(2q^{5/2}A^2)=\sigma-\xi+O(A^2+q)$. Use the positive part for a nonexisting eigenvalue. In \eqref{eq:edge-sharp-proj-norm} one has $\mu=a/q$ on the bound-state side. The map $y\mapsto\sqrt{y_+}$ is $1/2$-H\"older on $\mathbb R$, so this substitution is uniform through $a=0$.
\end{proof}

\begin{figure}[!htbp]
\centering
\begin{tikzpicture}[diagram,x=1cm,y=1cm]
\begin{scope}[x=1.22cm,y=1.47cm]
  \draw[axis] (-2.22,0)--(1.8,0) node[right] {$\xi$};
  \draw[axis] (-2.18,0)--(-2.18,1.99) node[above] {$\mathcal P_{\sigma,L}(\xi)$};
  \draw[guide] (-1,0)--(-1,1.66) (1,0)--(1,1.66)
    (-2.18,1)--(0,1);
  \draw[primary] plot[domain=0:1.77,samples=90] ({1-\x*\x},\x);
  \draw[secondary] plot[domain=0:1.075,samples=80] ({-1-\x*\x},\x);
  \draw[primary,fill=white] (1,0) circle[radius=1.8pt];
  \draw[draw=curverust,line width=1pt,fill=white] (-1,0) circle[radius=1.8pt];
  \fill[curvegreen] (0,1) circle[radius=1.45pt];
  \node[below] at (-1,0) {$-1$};
  \node[below] at (0,0) {$0$};
  \node[below] at (1,0) {$1$};
  \node[left] at (-2.18,1) {$1$};
  \node[curvegreen,anchor=west] at (.11,1.07) {$\sigma=+1$};
  \node[curverust,anchor=west] at (-1.06,.45) {$\sigma=-1$};
  \node at (-.09,2.03) {\textup{(a)}};
\end{scope}
\begin{scope}[shift={(4,0)},x=2.6cm,y=2.75cm]
  \draw[axis] (-.035,0)--(1.81,0) node[right] {$aL$};
  \draw[axis] (0,-.02)--(0,1.064) node[above] {$F(aL)$};
  \draw[guide] (0,1)--(1.73,1);
  \draw[primary] plot[domain=0:1.72,samples=90]
    (\x,{1-exp(-2*\x)});
  \draw[secondary] (0,0)--(.39,.78);
  \node[left] at (0,1) {$1$};
  \node[below left] at (0,0) {$0$};
  \draw (.5,0)--(.5,-.023) node[below] {$\tfrac12$};
  \draw (1,0)--(1,-.023) node[below] {$1$};
  \node[curverust,anchor=south west] at (.27,.64) {$2aL$};
  \node at (.91,1.086) {\textup{(b)}};
\end{scope}
\end{tikzpicture}
\caption{(a) The normalized local projection limit $\mathcal P_{\sigma,L}(\xi)=\sqrt{(\sigma-\xi)_+}$ in \Cref{cor:sharp-split-projection}. Open circles mark the disappearance of the bound state. (b) For the conjugated exponential $\e^{-ax}$ in \eqref{eq:uniform-tail-profile}, the fraction of its squared bulk $L^2$ norm in $[0,L]$ is $F(aL)=1-\e^{-2aL}$. The dashed line is its tangent at zero.}
\label{fig:sharp-split-projection}
\end{figure}
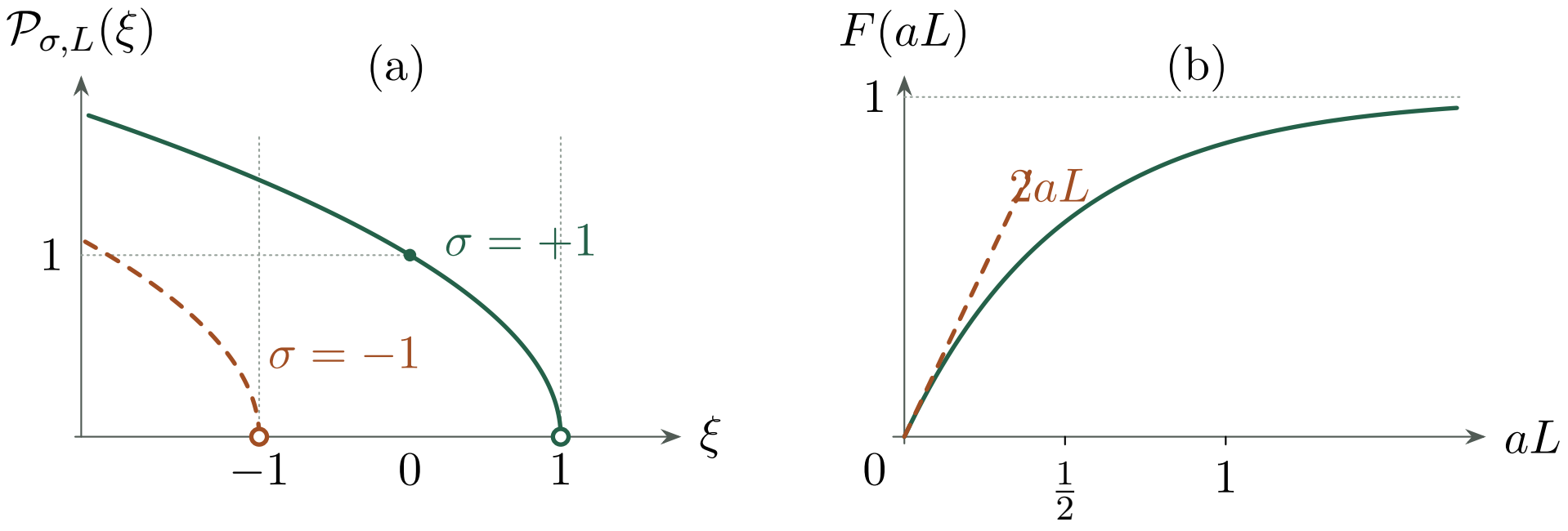

\Cref{fig:sharp-split-projection} compares the local projection limit with the depth distribution of the conjugated far-field tail in \eqref{eq:uniform-tail-profile}.

\begin{corollary}\label{cor:uniform-isolated-projection}
In the cutoff window of \Cref{th:threshold-complete-window}, the sum of the carrier projection and the projections of all the finite-energy surface eigenvalues satisfies
\[
 P_{\rm iso}=P_{\rm c}+\sum_{\{\sigma:\,b<b_\sigma(A,q)\}}P_{{\rm s},\sigma},
 \qquad
 \|P_{\rm iso}\|_{\mathbb E_q\to\mathbb E_q}\le C
 \quad (0<q\le K|A|).
\]
In particular the bound is uniform in the part of the split layer with three isolated eigenvalues. The surface contribution that disappears at either cutoff satisfies \eqref{eq:localized-pole-projection} up to the cutoff.
\end{corollary}
\begin{proof}
The carrier projection estimate in the proof of \Cref{th:ultralong-four} uses the inverse in $|\lambda|=O(q)$ and the stationary localized identities. No surface gap enters that proof up through \eqref{eq:ultralong-dual-cancellation} and the carrier skew-quotient estimate. Those bounds are therefore uniform here, where $b\asymp q$. Apply \Cref{th:joint-cutoff-projectors} to each of the existing surface eigenvalues. The cutoff itself contributes no finite-energy eigenspace by \Cref{th:threshold-complete-window}.
\end{proof}

\begin{corollary}\label{cor:matched-isothermal-window}
For the isothermal law, fix $K>2\sqrt2$. For sufficiently small fixed $\delta>0$, and all sufficiently small $0<q\le K|A|$ with $0<b/q<2+\delta$, there is a scaled low-frequency window containing the carrier pair and all the gravity surface eigenvalues. The window may be chosen with one radius for $b/q\le2-\delta/2$ and one for $|b/q-2|<\delta$. In it, the isolated count and the corresponding projection satisfy
\[
 N_{\rm iso}=
 \begin{cases}
 4,&b/q\le 2-\delta/2,\\
 2+\mathbf 1_{\{b<b_-\}}+\mathbf 1_{\{b<b_+\}},&|b/q-2|<\delta,
 \end{cases}
 \qquad
 \|P_{\rm iso}\|_{\mathbb E_q\to\mathbb E_q}\le C .
\]
The choices select the same modes on the overlap. At each existing surface eigenvalue throughout these windows,
$\lambda_{{\rm s},\sigma}=\ii Cq+\ii\sigma\sqrt q+O(A^2 q^{3/2})$.
In the split regime $|b-2q|\le C_0q^{5/2}A^2$, every existing surface projection obeys
\[
 \|P_{{\rm s},\sigma}X\|_{\mathbb E_q}
       \le C_{L,C_0}|A|q^{3/4}\|X\|_{\mathbb E_q}
 \qquad (\operatorname{supp}X\subset[0,L]).
\]
\end{corollary}
\begin{proof}
Use \Cref{th:ultralong-surface,th:ultralong-four} for $b/q\le2-\delta/2$, and \Cref{th:threshold-complete-window} and \Cref{cor:uniform-isolated-projection} for the edge region. On the overlap both modes are separated from the flat acoustic edge by a fixed scaled gap and both constructions continue the same simple flat eigenvalues. Equivalently one may choose common sufficiently small discs around $\pm\ii$ in the scaled frequency variable there and use uniqueness of the root in each disc. The dispersion estimates are \eqref{eq:ultralong-assertions} and \eqref{eq:edge-matched-mode}. In the split regime $a=O_{C_0}(q^{5/2}A^2)$ by \eqref{eq:edge-matched-mode} and $|\kappa_0|=|q-b/2|$. Insert this in \eqref{eq:localized-pole-projection}.
\end{proof}

\subsubsection{A joint time profile including the disappearing eigenvalue}
For the unit mean trace load and mean trace observation, write
\begin{equation}\label{eq:scalar-bound-weight}
 w_a=\frac{a}{b\omega_a g_\sigma(a)}\quad(a>0).
\end{equation}
This is the scalar version of \eqref{eq:rank-weight}, since $\ell(\Psi_a)=1$. Keep the scaling $b=2q+4q^{5/2}A^2\xi$, $k_*=2q^{5/2}A^2$ and $d_*=q^{7/2}A^4$ of \Cref{prop:edge-density}, with $A\ne0$. Let $L=q^2/(2b\omega_{\rm e})$ and fix a smooth cutoff $\chi$ on $[0,\infty)$ that is one in a neighborhood of zero and has support sufficiently close to zero that $k(d)/q$ stays in the continuation neighborhood on the support of $\chi(d/L)$. This cutoff has a fixed size in the acoustic frequency scale. Define the demodulated contribution, including the gap eigenvalue when it exists, by
\begin{equation}\label{eq:total-local-response}
 \mathcal U_\sigma(t)
 =\boldsymbol 1_{\{a>0\}}w_a\e^{-\ii\sigma\Delta_a t}
  +\int_0^\infty\e^{\ii\sigma dt}\chi(d/L)\rho_\sigma(d)\dd d .
\end{equation}
An absent eigenvalue contributes zero in this formula. The demodulation removes the factor $\e^{\ii(Cq+\sigma\omega_{\rm e})t}$. For bounded $\xi$ the bound eigenvalue, when present, has detuning much smaller than $L$.

\begin{theorem}\label{th:total-cutoff-profile}
Let $m=\sigma-\xi$ and let $T$ range in a compact subset of $(0,\infty)$. As $A,q\to0$ on the above scale, uniformly for bounded real $\xi$,
\begin{align}
 &\frac{\pi k_*}{d_*}\,\mathcal U_\sigma(T/d_*)
 \longrightarrow
 \int_0^\infty\e^{\ii\sigma T\nu}\frac{\sqrt\nu}{\nu+m^2}\dd\nu
       +2\pi m_+\e^{-\ii\sigma T m^2} \label{eq:total-profile-integral}\\
 &= \frac{\sqrt\pi}{\sqrt{-\ii\sigma T}}+
       \pi m\,\e^{-\ii\sigma T m^2}
            \operatorname{erfc}\!\bigl(-m\sqrt{-\ii\sigma T}\bigr).
       \label{eq:total-profile-erfc}
\end{align}
Here $m_+=\max(m,0)$, the integral converges as an improper oscillatory integral, and the square root is the principal one. The result is independent of the chosen cutoff $\chi$ with the stated properties. In particular the continuum term alone is even in $m$, whereas the combined response distinguishes the two sides by the weight of the bound state.
\end{theorem}

\begin{proof}
By \Cref{th:cutoff-centre}, $a/k_*=m+O(A^2+q)$ and $g_\sigma(a)\to1$ uniformly for bounded $\xi$. Also $b\omega_a=(2+o(1))q^{3/2}$. The exact relation $\Delta_a=a^2/[b(\omega_{\rm e}+\omega_a)]$ gives $\Delta_a/d_*\to m^2$. Hence the rescaled atomic weight in \eqref{eq:total-local-response} tends to $2\pi m_+$, uniformly up to and including $m=0$, since the positive-part function is Lipschitz.

For the continuum, set $d=d_*\nu$. On bounded intervals of $\nu$, apply \Cref{prop:edge-density} and the dominated convergence argument of \Cref{cor:edge-scaled-time}: the uniform bound at zero is $C\nu^{-1/2}$. We give uniform tail estimates, since $L/d_*\asymp(q/k_*)^2$ tends to infinity. Let $V(\nu)=\pi k_*\chi(d_*\nu/L)\rho_\sigma(d_*\nu)$. On the support of the cutoff, $k(d_*\nu)\asymp k_*\sqrt\nu$ and $|\partial_\nu k(d_*\nu)|\lesssim k_*/\sqrt\nu$. On a slightly larger scaled complex patch the function $1/g_\sigma$ is uniformly bounded and holomorphic, by \eqref{eq:joint-edge-factor}. The scalar pole subtraction gives
\[
 \frac1{F_\sigma(\kappa)}
   =\frac{1}{g_\sigma(a)(\kappa-a)}+
      H_\sigma(\kappa),\qquad
 |H_\sigma|\lesssim q^{-1},\quad |H_\sigma'|\lesssim q^{-2}.
\]
Here the bounds follow from the divided difference and Cauchy's estimates on the scaled patch. The pole gives $|V(\nu)|\lesssim\nu^{-1/2}$ and $|V'(\nu)|\lesssim\nu^{-3/2}$ for $\nu\ge1$, by differentiating $k/(k^2+a^2)$. For the analytic remainder, the jump is bounded by $Ck/q^2$ and its $k$ derivative by $C/q^2$. After multiplication by $k_*$, these give $C(k_*/q)^2\sqrt\nu$ and $C(k_*/q)^2/\sqrt\nu$ for the function and its $\nu$ derivative. They satisfy the same desired estimates since $(k_*/q)^2\nu$ is bounded on the cutoff support. The derivative of the cutoff contributes a factor of order $d_*/L$, also bounded by $C/\nu$ where it acts. One integration by parts bounds the integral from $N\ge1$ to infinity by $C N^{-1/2}/T$. The limiting density obeys the same estimates. This proves convergence of the continuum term, uniformly for the indicated $T$ and $\xi$.

To evaluate the limiting integral, first set $z$ in the open right half-plane. Use
\[
 \frac{\sqrt\nu}{\nu+m^2}=\nu^{-1/2}
      -\frac{m^2}{\sqrt\nu(\nu+m^2)}
\]
when $m\ne0$. In the second integral write $(\nu+m^2)^{-1}=\int_0^\infty\e^{-(\nu+m^2)y}\dd y$. Evaluation of the inner Gamma integral gives
\[
 \int_0^\infty\e^{-z\nu}\frac{\sqrt\nu}{\nu+m^2}\dd\nu
   =\frac{\sqrt\pi}{\sqrt z}-\pi|m|\e^{m^2 z}
         \operatorname{erfc}(|m|\sqrt z).
\]
For positive real $z$ this follows by changing variables in the remaining integral, and holomorphic continuation gives the formula in the right half-plane. At $m=0$ only the first term remains. Taking $z\to-\ii\sigma T$ from the right is justified by the same tail estimate, with exponential damping, and the integral bound near zero. Adding the atomic term and using $\operatorname{erfc}(-z)=2-\operatorname{erfc}(z)$ yields \eqref{eq:total-profile-erfc}.
\end{proof}

\subsubsection{Frequency-localized pressure and displacement}
Let $\mathcal P=L^2(\mathbb T)$ with normalized period measure, for the periodic part of a Bloch amplitude. An exterior pressure perturbation with periodic amplitude $-\rho_a c_0^2j$ changes \eqref{eq:bloch-dyn} to
\begin{equation}\label{eq:forced-dynamic-pressure}
 D_\lambda^s u_s+a_s\mathfrak h=j,\qquad j\in\mathcal P .
\end{equation}
Keep the bulk and kinematic equations homogeneous. At $\lambda=\lambda_\sigma(\kappa)$ let $\mathcal J_\sigma(\kappa)j=\mathfrak h$ be the displacement of the continued outgoing solution in physical graph coordinates. Define the rank-one operator
\[
 v_A=1-\ii\zeta_{A,0}',\qquad
 \mathcal V_A j=v_A\langle j,v_A\rangle_{L^2},
\]
where $\zeta_{A,0}$ is the incompressible Stokes surface at the same amplitude. The inner product is linear in its first slot.

Write $a=\kappa_\sigma^*$, $\omega_a=(\omega_{\rm e}^2-a^2/b)^{1/2}$ and $\Delta_a=\omega_{\rm e}-\omega_a$. For $d>0$ use $k=k(d)$ as in \Cref{prop:edge-density} and set
\[
 \mathcal Z_\sigma(d)=-\frac{\sigma}{2\pi\ii}
       \bigl[\mathcal J_\sigma(\ii\sigma k)-\mathcal J_\sigma(-\ii\sigma k)\bigr].
\]
If $a>0$, denote by $\mathcal V_a$ minus the residue of this transfer operator in the variable $d$ at $d=-\Delta_a$. Use the cutoff $\chi(d/L)$ of \eqref{eq:total-local-response} and the scales $k_*=2q^{5/2}A^2$ and $d_*=q^{7/2}A^4$. Define
\[
 \mathcal U_\sigma^{\rm p}(t)
   =\mathbf1_{\{a>0\}}\e^{-\ii\sigma\Delta_a t}\mathcal V_a
     +\int_0^\infty \e^{\ii\sigma dt}\chi(d/L)\mathcal Z_\sigma(d)\dd d .
\]

At $A=0$, restrict to the horizontal mean, put $\Lambda=\lambda-\ii Cq$ and $\alpha=b/2+\kappa$, and write $u=U\e^{\alpha Y}$. The forced dynamic and kinematic relations reduce to
\[
 \Lambda U+\mathfrak h=j,\qquad \Lambda\mathfrak h=\alpha U,
 \qquad
 \mathcal J_{\sigma,\rm flat}j
    =\frac{\alpha}{\alpha+\Lambda^2}\,j
    =\left(1+\frac{\omega^2}{F_{\rm flat}(\kappa)}\right)j .
\]
Here $F_{\rm flat}=\alpha-\omega^2$ and $\Lambda^2=-\omega^2$. This identity fixes the sign and the leading pressure factor $\omega^2\sim q$.

Set $\lambda_{{\rm e},\sigma}=\ii(Cq+\sigma\omega_{\rm e})$. On the local frequency chart $d=-\ii\sigma(\lambda-\lambda_{{\rm e},\sigma})$. The resolvent on the right of the imaginary axis uses $\kappa=\ii\sigma k$ and the continuation from the left uses $\kappa=-\ii\sigma k$. In the inverse Laplace convention $(2\pi\ii)^{-1}\int_{c-\ii\infty}^{c+\ii\infty}\e^{\lambda t}(\cdot)\dd\lambda$, the localized jump on the oriented vertical axis contributes the difference of these two values with density $\dd d/(2\pi)$ after reversing the integration limits for the negative edge. By the definition of $\mathcal Z_\sigma$ the density is therefore $-\ii\sigma\mathcal Z_\sigma(d)\dd d$. At $a>0$, the change of variable gives
\[
 \operatorname{Res}_{\lambda}\mathcal J_\sigma
 =\frac{-\mathcal V_a}{-\ii\sigma}=-\ii\sigma\mathcal V_a .
\]
The frequency-localized pressure-to-displacement kernel of this
cut and pole is
\begin{equation}\label{eq:physical-pressure-demodulation}
 \mathcal K_\sigma^{\rm p,loc}(t)
   =-\ii\sigma\,\e^{\lambda_{{\rm e},\sigma}t}\mathcal U_\sigma^{\rm p}(t).
\end{equation}
The steady term $a_s^{-1}j$ contributes neither a jump nor a pole
in this window. The operator acts on spatial Bloch pressure
amplitudes. The time parameter comes from the localized spectral
integral.

\begin{theorem}\label{th:pressure-displacement}
Let $\mathcal U_\sigma^{\rm p}$ be the frequency-localized kernel
after removal of the acoustic edge phase and scalar factor in
\eqref{eq:physical-pressure-demodulation}. The input space is
$\mathcal P=L^2(\mathbb T)$ for spatial Bloch amplitudes.
Measure the detuning from the exact cutoff of sign $\sigma$ by
\[
 b=b_\sigma(A,q)-4q^{5/2}A^2m .
\]
As $q\downarrow0$, uniformly for $0<|A|\le A_0$, bounded real $m$, and $T$ in a compact subset of $(0,\infty)$, we have
\begin{equation}\label{eq:pressure-time-limit}
 \frac{\pi k_*}{q d_*}\mathcal U_\sigma^{\rm p}(T/d_*)
 \longrightarrow
 \left[
  \frac{\sqrt\pi}{\sqrt{-\ii\sigma T}}
  +\pi m\,\e^{-\ii\sigma Tm^2}
        \operatorname{erfc}\!\bigl(-m\sqrt{-\ii\sigma T}\bigr)
 \right]\mathcal V_A
 \quad\text{in }\mathcal L(\mathcal P).
\end{equation}
On compact subintervals of \(0<\nu<\infty\),
\[
 \frac{\pi k_*}{q}\mathcal Z_\sigma(d_*\nu)
   \longrightarrow \frac{\sqrt{\nu}}{\nu+m^2}\mathcal V_A .
\]
Both errors in operator norm are $O(\sqrt q)$ with the constants uniform on the indicated parameter sets. The even-to-even compression of $\mathcal V_A$ is the projection $P_0j=\langle j\rangle\,1$ onto constants. In the split coordinate $b=2q+4q^{5/2}A^2\xi$ of \Cref{th:total-cutoff-profile}, the limits as $q,A\to0$ are obtained by taking $m=\sigma-\xi$ and $\mathcal V_A=P_0$ on the right-hand sides.
\end{theorem}

\begin{proof}
Since $a=0$ at $b=b_\sigma(A,q)$ and $\partial_b a=-1/2+O(qA^2)$ by \eqref{eq:joint-edge-factor}, integration along this detuning gives
\[
 a/k_*=m[1+O(qA^2)],\qquad b/(2q)=1+O(q^{3/2}A^2),\qquad
 \omega_a/\sqrt q\longrightarrow1 .
\]
The estimates are uniform over the stated range, including fixed nonzero $A$. In particular $a=0$ exactly at $m=0$.

Use the coordinate trace $\ell_c$, its continued complementary inverse $D_0^c$, and the outgoing lift $\Psi_\kappa^c$ of \Cref{sec:mean-trace-conversion}. In particular the phase coefficient is measured with the factor $r=\sqrt q$. The scalar residual $F_c=(\kappa-a)g_\sigma^c$ is the one of \eqref{eq:joint-edge-factor}, and
\[
 g_\sigma^c(a)=1+2a/b+O(qA^2).
\]
Its inverse is bounded uniformly on a smaller scaled disk by the same analytic equation.

Define $B_\lambda v=-a_s^{-1}D_\lambda^s v_s$. The nonphase trace norms control the tangential derivative. The phase lift $p_A$ has bounded trace in $H^1(\mathbb T)$, so its coefficient $z_{\rm ph}/r$ costs a factor $r^{-1}$ in the observation. Consequently the observation from the scaled space into $\mathcal P$ and its dual load into the scaled dual have norms $O(r^{-1})$, uniformly on the scaled disk. The stationary contribution of the phase is kept here.

By integration by parts in the forced kinematic condition and substitution of \eqref{eq:forced-dynamic-pressure}, the weak problem is
\[
 K_A(q,\lambda)(u,v)=\langle j,B_{-\bar\lambda}v\rangle_{L^2},
 \qquad
 \mathfrak h=a_s^{-1}j+B_\lambda u ,
\]
where the inner product is linear in its first slot. The sign follows from
$\langle\lambda\mathfrak h+\partial_q(w_1^s\mathfrak h),v_s\rangle
=-\langle\mathfrak h,D_{-\bar\lambda}^s v_s\rangle$.

To estimate the observed coordinate-trace lift, use \eqref{eq:coordinate-trial-bound} with $U=\e^{\alpha Y}+\Lambda f$, $\alpha=b/2+\kappa$, $\Lambda=\lambda-\ii Cq$, and $f=\Phi_Y$. On the surface
$1+w_1^s\partial_X f_s=a_s$, so $D_\lambda^s U_s=\Lambda a_s+O(q)$ in $L^2$. The $O(r^{-1})$ observation applied to the $O(q)$ complementary correction gives
\begin{equation}\label{eq:pressure-observed-lift}
 \|B_\lambda\Psi_\kappa^c\|_{\mathcal P}\lesssim r
\end{equation}
on the entire fixed scaled patch.

To compute the leading observed lift at the root, use the improved trial from \Cref{sec:cutoff-centre} at $(B,K)=(2,0)$, with $B=b/q$, $K=\kappa/q$. In terms of the positive $r=\sqrt q$ it is
\[
 U_\sigma=\e^{qY}+\sigma r(-p+\ii f),\qquad p=\Phi_X .
\]
The cancellations in \eqref{eq:extended-shift-id} and \eqref{eq:third-phase-contour} leave residual $O(r^3)$ in the rescaled complementary dual. Upon normalizing its coordinate trace $1+O(r)$, the complementary correction is $O(r^3)$ in the scaled norm and therefore $O(r^2)$ in the observation. At the surface, the identities $w_1^s\partial_X p_s=-a_s\zeta'$ and $1+w_1^s\partial_X f_s=a_s$ yield
\[
 -a_s^{-1}D_\lambda^s (U_\sigma)_s
       =-\sigma r(\ii+\zeta')+O_{\mathcal P}(q).
\]
The isothermal steady profiles are analytic at $b=0$, so $\zeta'$ can be replaced in this expression by $\zeta_{A,0}'$ at a cost $O(rq)$. The observed coordinate-trace lift is holomorphic in $(B,K)$ and bounded by \eqref{eq:pressure-observed-lift}. Cauchy's estimate therefore bounds its change from $(2,0)$ to $(b/q,a/q)$ by $Cr(|b/q-2|+|a/q|)$. Both scaled differences are $O(q^{3/2}A^2)$ on the exact detuning scale. It follows that
\begin{equation}\label{eq:pressure-full-profile}
 B_{\lambda_\sigma(a)}\Psi_a^c
       =-\ii\sigma r v_A+O_{\mathcal P}(q).
\end{equation}

The complement reduction gives
\begin{equation}\label{eq:pressure-reduction}
 \mathcal J_\sigma(\kappa)=\mathcal J_{0,\sigma}(\kappa)
  +\frac{\mathcal N_\sigma(\kappa)}{F_c(\kappa)},\qquad
 \mathcal N_\sigma(\kappa)j
  =B_{\lambda_\sigma(\kappa)}\Psi_\kappa^c\,
     \langle j,B_{\lambda_\sigma(\bar\kappa)}\Psi_{\bar\kappa}^c\rangle_{L^2}.
\end{equation}
The regular term consists of the direct displacement and the observation of $D_0^c$ applied to the load. It is holomorphic and $O(q^{-1})$ on the disk by the two $O(r^{-1})$ bounds. The numerator is holomorphic since the second slot of the inner product is conjugate linear. This formula follows for real positive $\kappa$ by the Hermitian pairing of the lift and complementary solution, and then by holomorphic continuation. Estimate \eqref{eq:pressure-observed-lift} gives $\|\mathcal N_\sigma\|\lesssim q$. At the signed real root the numerator is the nonnegative rank-one operator built from the same observed lift in both slots. Hence
\[
 \mathcal J_\sigma(\kappa)
  =\frac{\mathcal B_a^{\rm p}}{\kappa-a}+\mathcal H_\sigma^{\rm p}(\kappa),
 \qquad \mathcal B_a^{\rm p}=\mathcal N_\sigma(a)/g_\sigma^c(a),
 \qquad \bigl\|q^{-1}\mathcal B_a^{\rm p}-\mathcal V_A\bigr\|\lesssim\sqrt q .
\]
The estimate follows from \eqref{eq:pressure-full-profile} and $g_\sigma^c(a)=1+2a/b+O(qA^2)$. The divided difference of $\mathcal N_\sigma/g_\sigma^c$ is $O(1)$ by Cauchy's estimate on the disk of radius proportional to $q$. The $O(q^{-1})$ regular term then gives
\[
 \|\partial_\kappa^j\mathcal H_\sigma^{\rm p}\|\lesssim q^{-1-j},
 \qquad j=0,1,2
\]
on a smaller fixed scaled disk containing the cutoff support. At a bound state the derivative of $d$ in $\kappa$ gives $\mathcal V_a=a\mathcal B_a^{\rm p}/(b\omega_a)$.

For the rescaled jump the pole part equals
\[
 \frac{k_* k(d_*\nu)}{k(d_*\nu)^2+a^2}\frac{\mathcal B_a^{\rm p}}q,
\]
after multiplication by $\pi k_*/q$. For $0<\nu\le q^{-1}$ the cutoff equals one and
\[
 k(d_*\nu)=k_*\sqrt{\nu}\,[1+O(qA^2)],\qquad
 a=k_*m[1+O(qA^2)] .
\]
For the first estimate, use the exact factorization
\[
 \frac{k(d_*\nu)^2}{k_*^2\nu}
 =\frac{b}{2q}\frac{\omega_{\rm e}}{\sqrt q}
       \left(1+\frac{d_*\nu}{2\omega_{\rm e}}\right).
\]
Here $b/(2q)=1+O(q^{3/2}A^2)$ and
$\omega_{\rm e}/\sqrt q=1+O(q^3A^4)$, by
$\omega_{\rm e}^2/q=1+(B-2)^2/(4B)$. Also
$d_*\nu/\sqrt q=O(q^2A^4)$ for $\nu\le q^{-1}$. The scalar factor thus differs from $\sqrt{\nu}/(\nu+m^2)$ by $O(qA^2\nu^{-1/2})$, also at $m=0$. Its absolute integral up to $q^{-1}$ costs $O(\sqrt q)$, and the tail costs $O(\sqrt q/T)$ by the derivative and cutoff bounds for the scalar pole in \Cref{th:total-cutoff-profile}, applied with lower endpoint $q^{-1}$. The limiting scalar oscillatory integral is uniformly bounded on the stated time sets. Multiplying by $\mathcal B_a^{\rm p}/q=\mathcal V_A+O(\sqrt q)$ now retains that error. Also
\[
 \Delta_a/d_*=m^2[1+O(qA^2)],\qquad
 \frac{\pi k_*}{q d_*}\mathbf1_{\{a>0\}}\mathcal V_a
   =2\pi m_+\mathcal V_A+O(\sqrt q),
\]
by $\Delta_a=a^2/[b(\omega_{\rm e}+\omega_a)]$ and the residue formula. These estimates give the same error for the time-dependent bound-state term.

For the regular contribution, put $\epsilon=k_*/q$ and let $E(\nu)$ denote its rescaled jump multiplied by $\chi(d_*\nu/L)$. The jump is $O(k/q^2)$, and its first and second $k$ derivatives are $O(q^{-2})$ and $O(q^{-3})$. For $k=k(d_*\nu)$ one has $|\partial_\nu^j k|\lesssim k_*\nu^{1/2-j}$ for $j=0,1,2$ on the cutoff support, where $\epsilon\sqrt\nu\lesssim1$. The cutoff derivatives are $O(\nu^{-j})$ on their transition region. Thus
\[
 \|\partial_\nu^j E(\nu)\|
       \lesssim \frac{\epsilon^2}{q}\,\nu^{1/2-j},\qquad j=0,1,2 .
\]
The portion of its time integral near zero is bounded absolutely by $C\epsilon^2/q$. Use a smooth partition equal to one for $\nu\le1$ and zero for $\nu\ge2$ to separate this portion. On the other portion two integrations by parts give a bound $CT^{-2}\epsilon^2/q$, since $\nu^{-3/2}$ is integrable at infinity. As $\epsilon^2/q=4q^2A^4\to0$, the regular contribution vanishes uniformly on compact positive time intervals. Adding the pole and the residue and using \eqref{eq:total-profile-erfc} gives \eqref{eq:pressure-time-limit}. In the split coordinate of \Cref{th:total-cutoff-profile}, \Cref{th:cutoff-centre} gives $m=\sigma-\xi+O(A^2+q)$, and $\mathcal V_A\to P_0$. The profile is continuous in $m$ uniformly on the stated time intervals.
\end{proof}

\Needspace{8\baselineskip}
Let $E_{\rm e}$ and $E_{\rm o}$ be the orthogonal parity projections and use $f\otimes g^*$ for $j\mapsto f\langle j,g\rangle_{L^2}$. In the even and odd decomposition of the pressure and displacement spaces,
\[
 \mathcal V_A=
 \begin{pmatrix}
 P_0 & \ii\,1\otimes(\zeta_{A,0}')^*\\
 -\ii\,\zeta_{A,0}'\otimes 1^* & \zeta_{A,0}'\otimes(\zeta_{A,0}')^*
 \end{pmatrix}.
\]
The cross blocks have norm
$\|\zeta_{A,0}'\|_{L^2}=|A|/\sqrt2+O(A^2)$ by
\Cref{prop:analytic-profile}, and the odd-to-odd block has norm
$\|\zeta_{A,0}'\|_{L^2}^2$. For fixed nonzero $A$ and a nonzero
scalar factor in \eqref{eq:pressure-time-limit}, an odd pressure
paired with $\zeta_{A,0}'$ produces an even displacement in
the limiting profile. The same leading cross response is resolved
by the operator-norm estimate in a joint small-amplitude limit
if $\sqrt q=o(|A|)$, with the scalar factor bounded away from zero.
In particular this applies at $m=0$ for rescaled times in compact
subsets of $(0,\infty)$.

\subsection{Physical energy for pressure forcing}\label{sec:physical-linear-energy}
Use dimensionless time $t$ in this subsection. For the isothermal law write $v,h,\mathfrak h$ for perturbation velocity, enthalpy and surface displacement, measured in the physical graph coordinates of the steady wave. Let $W=w_1^s$, $v_\perp=v_2^s-\zeta'v_1^s$ and $D_q=\partial_t+w\cdot\nabla_q$. For a normalized exterior pressure input $j$ with physical pressure amplitude $-\rho_a c_0^2j$, the linearized equations are
\begin{equation}\label{eq:physical-linear-system}
 \begin{aligned}
 &D_qv+(v\cdot\nabla)w=-\nabla_q h,\qquad  b\rho D_qh+\nabla_q\cdot(\rho v)=0,\\
 &h_s=a_s\mathfrak h-j,\qquad  \partial_t\mathfrak h+\partial_q(W\mathfrak h)=v_\perp .
\end{aligned}
\end{equation}
In the irrotational class $v=\nabla_q u$, $h=-D_q u$. The pressure sign follows by varying the boundary enthalpy, whose increment on the moving graph is $h_s-a_s\mathfrak h$.

\begin{energyproposition}
For smooth finite-energy solutions of \eqref{eq:physical-linear-system}, define
\[
 \mathcal E(v,h,\mathfrak h)=
 \frac12\int_{Y<\zeta}\rho(|v|^2+b|h|^2)\dd X\dd Y+
 \frac12\int a_s|\mathfrak h|^2\dd X .
\]
All horizontal integrals use normalized period measure. Then
\begin{equation}\label{eq:physical-energy-identity}
 \frac{\dd}{\dd t}\mathcal E
 =-\Re\int_{Y<\zeta}\rho\,\bar v\cdot[(v\cdot\nabla)w]\dd X\dd Y
  +\frac12\int (Wa_s'-a_sW')|\mathfrak h|^2\dd X
  +\Re\int j\overline{v_\perp}\dd X .
\end{equation}
In particular $|\mathcal E'|\le C|A|\mathcal E$ for $j=0$. Let $\vartheta$ be smooth, supported in a fixed surface collar, with $\vartheta(0)=1$. Define
\[
 z=Y-\zeta(X),\qquad
 J(t,X,Y)=\vartheta(z)(\e^{z\langle D_X\rangle}j(t,\cdot))(X),
 \qquad \mathcal E_J(t)=\mathcal E(v,h+J,\mathfrak h),
\]
where $\langle D_X\rangle$ has symbol $(1+n^2)^{1/2}$ on the periodic factor.
For $t\ge0$ one has the forced estimate
\begin{equation}\label{eq:physical-pressure-energy}
 \mathcal E_J(t)^{1/2}\le
 \e^{C|A|t}\mathcal E_J(0)^{1/2}
 + C\int_0^t\e^{C|A|(t-s)}
       \bigl[\|j(s)\|_{H^{1/2}(\mathbb T)}+
             \sqrt b\,\|\partial_sj(s)\|_{H^{-1/2}(\mathbb T)}\bigr]\dd s .
\end{equation}
The constants are uniform for small $|A|,q$ and $0<b\le b_0<1$ on the uniform isothermal branch.
\end{energyproposition}

\begin{proof}
Use $\nabla\cdot(\rho w)=0$ and the tangency of $w$ to remove transport from the volume energy. For real $q$ the Bloch terms cancel in the real part. Pair the first two equations with $\rho v$ and $h$, respectively, in the energy calculation. Their combined boundary flux is $-\Re\int h_s\overline{v_\perp}$. Differentiating the surface energy and substituting the last equation in \eqref{eq:physical-linear-system} cancels the part $-\Re\int a_s\mathfrak h\,\overline{v_\perp}$. Periodic integration by parts in the surface transport gives
\[
 -\Re\int a_s\overline{\mathfrak h}\,\partial_q(W\mathfrak h)
 =\tfrac12\int (Wa_s'-a_sW')|\mathfrak h|^2 .
\]
This proves \eqref{eq:physical-energy-identity}. The depth integrals can be justified with cutoffs since the energy is finite at each fixed $b>0$. The branch estimates give $\|\nabla w\|_\infty+\|a_s'\|_\infty+\|W'\|_\infty\lesssim |A|$ and $a_s$ bounded below.

For the forced estimate, replace $h$ by $h+J$. The surface condition is then homogeneous, and the volume equations have sources $\nabla_q J$ and $b\rho D_qJ$ in their first and second equations. Hence
\[
 \left|\frac{\dd}{\dd t}\mathcal E_J\right|
 \le C|A|\mathcal E_J+
 C\mathcal E_J^{1/2}
  \bigl(\|\sqrt\rho\,\nabla_q J\|_2+\|\sqrt{b\rho}\,D_q J\|_2\bigr).
\]
The collar coefficients, density and slope are bounded uniformly. In the coordinate $z$, Parseval's identity and
$\int_{-\infty}^0 \e^{2z\langle n\rangle}\dd z=(2\langle n\rangle)^{-1}$
give
\[
 \|J\|_2+\|J_t\|_2
   \lesssim \|j\|_{H^{-1/2}}+\|j_t\|_{H^{-1/2}},
 \qquad
 \|\nabla_q J\|_2\lesssim\|j\|_{H^{1/2}} .
\]
The derivative across the graph adds the bounded coefficient $-\zeta'$ times the $z$ derivative. Thus the first source norm is controlled by $\|j\|_{H^{1/2}}$, and the second by $\sqrt b(\|j_t\|_{H^{-1/2}}+\|j\|_{H^{1/2}})$. Applying the scalar Gronwall inequality to $\mathcal E_J^{1/2}$, or to a positive regularization of that square root, gives \eqref{eq:physical-pressure-energy}.
\end{proof}

Estimate \eqref{eq:physical-pressure-energy} applies to smooth forced solutions and gives an a priori bound in the physical variables. The forcing norms here are $H^{1/2}(\mathbb T)$ for the spatial
pressure trace and $H^{-1/2}(\mathbb T)$ for its time derivative.
In \Cref{th:pressure-displacement}, $L^2(\mathbb T)$ is the
space of spatial amplitudes in the frequency-localized resolvent
calculation. General finite-energy well-posedness under exterior
pressure would require an initial-boundary value construction in
the physical variables.

\FloatBarrier
\section{Constant physical vorticity}\label{chap:rotation}

\subsection{Classification for spatially constant physical vorticity}\label{sec:rigidity}
We impose constant physical vorticity on the nonlinear
traveling wave in infinite depth. Supplement~S2 treats linear
perturbations of hydrostatic affine shear. General background
for wave propagation on shears can be found in
\citep{LeBlondMysak,Miles}.

\begin{theorem}\label{th:rigidity}
Let \(g>0\) and let \(P=P(\rho)\) with \(\rho>0\) and \(P'>0\).
Consider a classical periodic traveling wave in a connected fluid
domain below a periodic graph. Suppose that the velocity grows at
most polynomially in \(|y|\) at depth, uniformly over the period.
If the physical vorticity equals a constant \(\Omega\ne0\), the
surface is flat, the density is hydrostatic, and the relative
velocity is \((B-\Omega y,0)\) for some constant \(B\).
There is no restriction on the wave amplitude or the sign of
\(\Omega\). Stagnation is allowed.
\end{theorem}
\begin{proof}
Let $W=(U,V)$ denote the velocity relative to the traveling frame, $D=W\cdot\nabla$, and $H'(\rho)=P'(\rho)/\rho$. The steady mass and momentum equations are
\[
 D\rho=-\rho\,\nabla\cdot W,\qquad DW=-\nabla H(\rho)-g e_y .
\]
Taking the curl of momentum gives $D\Omega=-\Omega\nabla\cdot W$ with $\Omega=V_x-U_y$. Constancy and $\Omega\ne0$ force $\nabla\cdot W=0$. Hence $D\rho=DH=0$. Taking the scalar product of momentum with $W$ gives the pointwise identity
\begin{equation}
 D\big(\tfrac12|W|^2+gy\big)=0.\label{eq:rigidity-bernoulli}
\end{equation}
No division by $W$ or by a horizontal component has been used.

Set $S=-\Omega$. Below the trough both components of $W$ are harmonic, by constant curl and zero divergence. Their means over a period satisfy $\langle U\rangle'=S$, $\langle V\rangle'=0$. The vertical flux of this divergence-free velocity through a horizontal section is zero: integrate over one period up to the free surface, use the kinematic boundary condition there and cancel the side contributions. Thus $\langle V\rangle=0$ and $\langle U\rangle=L(y):=B+Sy$. Write $W=(L+u,v)$ with $u,v$ of zero mean on each such section. Let the period be $2\pi/k$. For $n\ne0$ the Fourier coefficient of each harmonic component is a combination of $\exp(\pm|n|ky)$. Polynomial growth removes the increasing exponential at depth. Also $u_x=-v_y$. Thus if $v$ has no nonzero harmonics then $u=0$ as well.

Suppose instead that $m\ge1$ is the least positive Fourier index of $v$ with nonzero coefficient. Put $q=mk$. Choose the vertical origin as in the preceding sections and absorb constants into the complex coefficient $a\ne0$, so that $\widehat v_m(y)=a\e^{qy}$. Both defects and all their first derivatives are $O(\e^{qy})$ uniformly in $x$ on the far tail. Indeed one may start at any fixed line below the trough, bound its Fourier coefficients by their supremum norm and sum the differentiated series one unit of depth farther down. Expanding \eqref{eq:rigidity-bernoulli} at the affine shear gives
\[
 L^2u_x+(SL+g)v+R=0,\qquad
 |R|\le C(1+|y|)\e^{2qy}\quad(y\to-\infty).
\]
Every term in $R$ has at least two perturbation factors, counting derivatives, and at most one factor of $L$. Taking the $m$-th coefficient and using $\widehat{u_x}_m=-q\widehat v_m$ yields
\[
 a[-qL(y)^2+SL(y)+g]=O\big((1+|y|)\e^{qy}\big).
\]
After division by $y^2$, the left-hand side tends to $-a q S^2\ne0$ while the right-hand side tends to zero. This contradiction removes every nonzero harmonic. The components of $W-(L,0)$ are harmonic throughout the connected fluid, so vanishing on the tail extends throughout by unique continuation. Momentum then gives $\nabla H=-g e_y$. As the surface pressure is constant and $P'>0$, the enthalpy is constant on the surface. The identity $H+gy=\text{constant}$ makes the surface horizontal.
\end{proof}

\begin{corollary}\label{cor:classification}
Fix an equation of state and strictly subsonic carrier as in \Cref{th:poly8} when $\Omega=0$. Within the class of \Cref{th:rigidity}, the local irrotational Stokes branch at $\Omega=0$ has Benjamin--Feir sideband instability for every sufficiently small nonzero first-harmonic amplitude. For every $\Omega\in\R\setminus\{0\}$ there is no nonflat traveling wave of spatially constant physical vorticity to which a Stokes-wave sideband classification could apply.
\end{corollary}
\begin{proof}
The modes of \Cref{th:poly8} belong to the irrotational subspace and hence also solve the full linearized equations. The remaining assertion is \Cref{th:rigidity}.
\end{proof}
The rigidity conclusion holds under the pressure hypotheses of
\Cref{th:rigidity}. The instability at zero vorticity uses
\eqref{eq:eos-class}. The proof of rigidity uses
\(D\rho=0\Rightarrow DH=0\). In incompressible flow the pressure is
an independent variable. For the separate problem of isobaric
streamlines in that setting, see \citep{isobars}.

\begin{figure}[!htbp]
\centering
\begin{tikzpicture}[diagram,x=1.65cm,y=1.4cm]
  \fill[top color=continuum,bottom color=white,draw=none]
    (-2.13,-2.5) rectangle (2.13,0);
  \draw[black!65] (-2.15,0)--(2.28,0) node[right] {$y=0$};
  \draw[axis] (0,.13)--(0,-2.35) node[below] {$-y$};
  \draw[axis] (0,0)--(2.17,0) node[above] {$U(y)-B$};
  \draw[primary] (0,0)--(1.72,-2.01);
  \draw[secondary] (0,0)--(-1.72,-2.01);
  \fill (0,0) circle[radius=1.4pt];
  \node[above left] at (0,0) {$0$};
  \node[curvegreen,anchor=west] at (1.02,-.95) {$\Omega>0$};
  \node[curverust,anchor=east] at (-1.02,-.95) {$\Omega<0$};
  \node[anchor=west] at (.64,-2.40) {$U(y)-B=-\Omega y$};
\end{tikzpicture}
\caption{The affine shear profiles \(U(y)=B-\Omega y\) in the traveling frame, shown relative to the horizontal surface velocity \(B\). Either sign of the constant physical vorticity is compatible with the flat hydrostatic surface.}
\label{fig:vorticity-shear}
\end{figure}
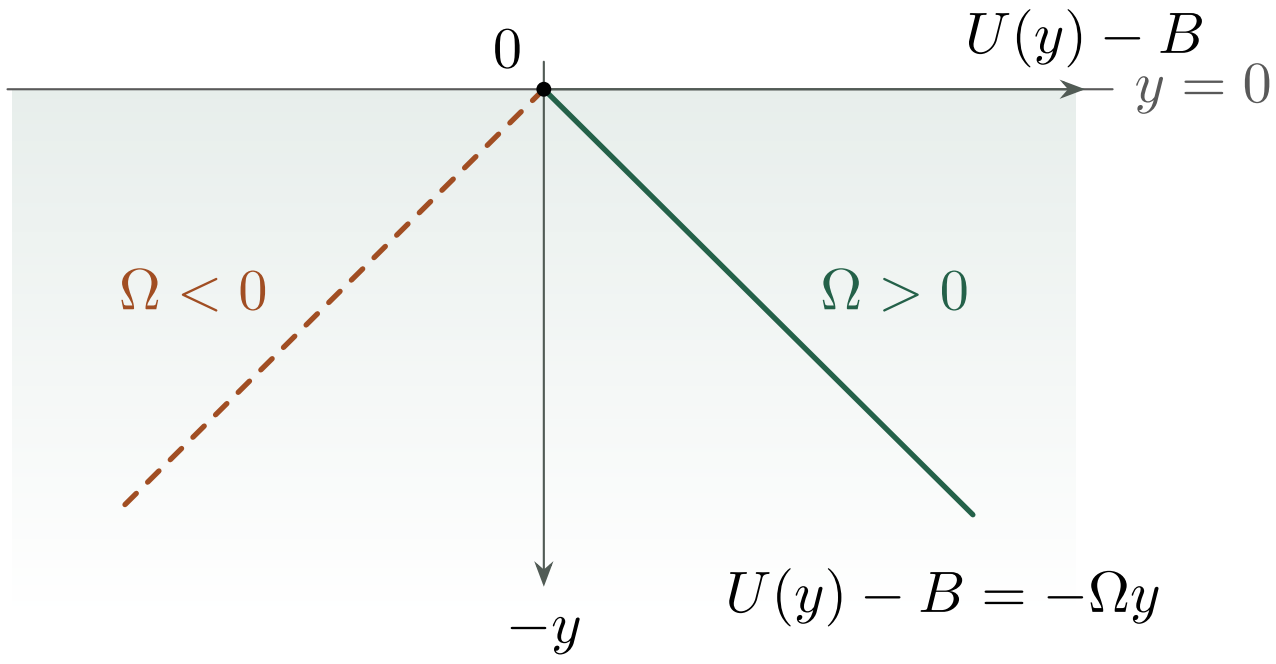

\Cref{fig:vorticity-shear} depicts the velocity profiles allowed by \Cref{th:rigidity} at both signs of the physical vorticity.
\FloatBarrier

The affine shear branch has no regular finite-energy neutral carrier of nonzero wave number at real phase speed for the isothermal or polytropic pressure laws. Supplement~S2 proves this by reducing the enthalpy amplitude to an oscillatory tail equation and treating the critical level separately. This excludes bifurcation through such a neutral mode. The spectrum at complex phase speed and the stability of the affine shear remain separate questions.

\FloatBarrier

\end{document}